\documentclass[11pt]{amsart}
\usepackage[margin=1.05in]{geometry}
\usepackage{amsmath,amssymb,amsthm,mathrsfs,enumitem,booktabs}
\usepackage[dvipsnames]{xcolor}
\usepackage[colorlinks=true,linkcolor=blue!50!black,citecolor=blue!50!black,urlcolor=blue!50!black,hypertexnames=false]{hyperref}
\usepackage{comment}

\theoremstyle{plain}
\newtheorem{theorem}{Theorem}[section]
\newtheorem{proposition}[theorem]{Proposition}
\newtheorem{lemma}[theorem]{Lemma}
\newtheorem{corollary}[theorem]{Corollary}
\newtheorem{conjecture}[theorem]{Conjecture}
\newtheorem{mainthm}{Theorem}

\newtheorem{maincor}[mainthm]{Corollary}
\theoremstyle{definition}
\newtheorem{definition}[theorem]{Definition}
\newtheorem{example}[theorem]{Example}
\newtheorem{construction}[theorem]{Construction}
\theoremstyle{remark}
\newtheorem{remark}[theorem]{Remark}
\newtheorem*{remark*}{Remark}
\numberwithin{equation}{section}
\newcommand{\bg}{\bar{\mathfrak g}}
\newcommand{\bh}{\bar{\mathfrak h}}
\newcommand{\bnm}{\bar{\mathfrak n}_-}
\newcommand{\bnp}{\bar{\mathfrak n}_+}
\newcommand{\bn}{\bar{\mathfrak n}_+}
\newcommand{\bbm}{\bar{\mathfrak b}_-}
\newcommand{\bW}{\bar W}
\newcommand{\bD}{\bar\Delta}
\newcommand{\hD}{\widehat\Delta}
\newcommand{\bI}{\bar I}
\newcommand{\rv}{\bar\rho^\vee}
\newcommand{\rb}{\bar\rho}
\newcommand{\cm}{\check\mu}
\newcommand{\cP}{\check P_+}
\newcommand{\Lg}{{}^L\bg}
\newcommand{\Zg}{Z(\bg)}
\newcommand{\U}{U(\bg)}
\newcommand{\hgt}{\operatorname{ht}}
\newcommand{\len}{\ell}

\newcommand{\mf}{\mathfrak m}
\newcommand{\n}{\mathfrak n}
\newcommand{\m}{\mathfrak m}
\newcommand{\C}{\mathbb C}
\newcommand{\cW}{\mathcal W}
\newcommand{\cF}{\mathcal F}
\newcommand{\cO}{\mathcal O}
\newcommand{\cC}{\mathcal C_1}
\newcommand{\cS}{\mathcal S}

\newcommand{\cY}{\mathcal Y}
\newcommand{\tY}{\widetilde{\mathcal Y}}
\newcommand{\cD}{\mathcal D}
\newcommand{\Dch}{\mathcal D^{ch}}
\newcommand{\KL}{\mathrm{KL}_k}
\newcommand{\Ofin}{\mathcal O^{\mathrm{fin}}_k}
\newcommand{\OL}{\mathcal O^{L}_k}
\newcommand{\OR}{\mathcal O^{R}_k}
\newcommand{\bM}{\mathbf M}
\newcommand{\bL}{\mathbf L}
\newcommand{\one}{\mathbf 1}
\newcommand{\ket}[1]{|#1\rangle}
\newcommand{\IO}[3]{I\binom{#1}{#2\ #3}}
\newcommand{\Zh}{\mathrm{Zh}}

\newcommand{\Der}{\mathrm{Der}}
\newcommand{\Ind}{\operatorname{Ind}}
\newcommand{\Hom}{\operatorname{Hom}}
\newcommand{\End}{\operatorname{End}}
\newcommand{\Ext}{\operatorname{Ext}}
\newcommand{\Wh}{\operatorname{Wh}}
\newcommand{\wt}{\operatorname{wt}}
\newcommand{\ch}{\operatorname{ch}}
\newcommand{\gr}{\operatorname{gr}}
\newcommand{\rad}{\operatorname{rad}}

\newcommand{\cl}{\operatorname{cl}}
\newcommand{\ev}{\mathrm{ev}}
\newcommand{\coev}{\mathrm{coev}}
\newcommand{\id}{\mathrm{id}}
\newcommand{\Sug}{\mathrm{Sug}}
\newcommand{\Hp}{H^0_+}
\newcommand{\Hm}[1]{H^{#1}_{-}}

\newcommand{\Dn}{D_{\mathrm{new}}}
\newcommand{\cp}{\mathfrak c'}
\newcommand{\cpp}{\mathfrak c''}
\newcommand{\Lp}{\Lambda^{+}}
\newcommand{\Mp}{M^{+}}
\newcommand{\tg}{\mathfrak t_-}
\newcommand{\Phc}{\Phi_\chi}
\newcommand{\Yk}[1]{\mathsf Y_{#1}}
\newcommand{\Rt}{R_2}
\newcommand{\naf}{\widetilde N^{\rm aff}}
\newcommand{\nafd}{\widetilde N^{\mathrm{aff},\natural}}
\newcommand{\Kaf}{K^{\rm aff}}
\newcommand{\Qaf}{Q^{\rm aff}}

\newcommand{\CS}{\C[\cS]}
\newcommand{\CSi}{\C[\cS_\infty]}
\newcommand{\Mb}{\bar M}

\begin{document}

\title%[Tensor structures arising from $\mathcal W^k(\bar{\mathfrak g})$]
{The Aganagic--Frenkel--Okounkov Conjecture at Irrational Levels}
\author{Tomoyuki Arakawa}
\address{Okinawa Institute of Science and Technology, Okinawa, Japan 904-0495}
\email{tomoyuki.arakawa@oist.jp}
\author{Hao Li}
\address{Okinawa Institute of Science and Technology, Okinawa, Japan 904-0495}
\email{hao.li@oist.jp}

\begin{abstract}
Let $\bg$ be a finite-dimensional simple Lie algebra and $k\in\mathbb C\setminus\mathbb Q$.
We prove the braided tensor category version of the Aganagic--Frenkel--Okounkov conjecture
at irrational levels for all simple Lie algebras. More precisely, we show that
Drinfeld--Sokolov reduction induces a braided tensor equivalence between the
Kazhdan--Lusztig category of $\bg$ at level $k$ and the tensor category generated
by the reductions of its Weyl modules.

Our proof establishes several structural results for $C_1$-cofinite modules over the
principal $\mathcal W$-algebra $\mathcal W^k(\bg)$. We show that the simple modules
$T_{\lambda,\check\mu}$, parametrized by dominant integral weights and coweights,
are the maximal $C_1$-cofinite quotients of their Verma modules. We prove that the
category of finite direct sums of these modules is a semisimple rigid braided tensor
category and determine its fusion rules in terms of the tensor product multiplicities
of $\bg$ and its Langlands dual. We further describe this category as a tensor product
of two Kazhdan--Lusztig categories, with an explicit bicharacter correction to the
braiding, and characterize the integral level shifts for which the corresponding
braided tensor equivalence exists.
\end{abstract}

\maketitle

%======================================================================
\section*{Introduction}\label{sec:intro}
Let $\bg$ be a finite-dimensional simple Lie algebra over $\mathbb C$, and let
$k\in\mathbb C\setminus\mathbb Q$. The principal $\cW$-algebra $\cW^k(\bg)$
is obtained from the universal affine vertex algebra $V^k(\bg)$ by quantized
Drinfeld--Sokolov reduction \cite{FF90} (see also \cite{FBZ,KW04,Ara07}).
Understanding how this reduction interacts with tensor products of representations
is a fundamental problem in the representation theory of vertex algebras.

In their work on the quantum $q$-Langlands correspondence, Aganagic, Frenkel and
Okounkov conjectured that Drinfeld--Sokolov reduction induces an equivalence of
braided tensor categories between an appropriate Kazhdan--Lusztig category and a
category of modules over the principal $\cW$-algebra
\cite[Conjecture~6.2]{AFO}. The purpose of this paper is to establish the
braided tensor category assertion of this conjecture at irrational levels for
every simple Lie algebra.

At irrational levels, the affine side is well understood. The Weyl modules
$V_k(\lambda)$, indexed by dominant integral weights $\lambda\in P_+$, are simple,
and their finite direct sums form a semisimple rigid braided tensor category
\cite{KL,EP,McR}. In the language of vertex operator algebras,
its tensor structure is the one constructed by Huang, Lepowsky and Zhang
\cite{HLZ,Zha08,Hua17}. Its fusion rules are given by the tensor product
multiplicities of finite-dimensional $\bg$-modules.

On the $\cW$-algebra side, Arakawa and Frenkel introduced a family of simple
modules $T_{\lambda,\cm}$, indexed by dominant integral weights
$\lambda\in P_+$ and dominant integral coweights $\cm\in\cP$ \cite{ArF}.
The modules $T_{\lambda,0}$ are obtained by Drinfeld--Sokolov reduction of the
affine Weyl modules, while the general modules $T_{\lambda,\cm}$ arise from
twisted reductions. Under Feigin--Frenkel duality
$\cW^k(\bg)\cong\cW^{\check k}(\Lg)$ \cite{FF91}, where $\Lg$ is the
Langlands dual Lie algebra and
$r^\vee(k+h^\vee)(\check k+{}^Lh^\vee)=1$, the two labels are exchanged:
$T^k_{\lambda,\cm}\cong{}^LT^{\check k}_{\cm,\lambda}$ \cite{ArF}.

For simply-laced $\bg$, Creutzig, Dhillon and Nakatsuka recently established
fusion rules using a coset realization and stated the corresponding braided tensor
equivalence \cite[Theorems~4.6 and~5.2]{CDN}. Our approach works directly with
BRST reduction and applies uniformly to all simple Lie algebras, including
non-simply-laced types. In particular, we construct the tensor structure on the
reduction functor and prove its compatibility with associativity and braiding
without using a coset realization or a mirror equivalence.

A key ingredient is a recent theorem of Huang \cite{Hua25}, which establishes a natural
vertex tensor category structure on the category of $C_1$-cofinite grading-restricted
generalized modules over a vertex operator algebra. Our first task is therefore to
investigate the $C_1$-cofinite modules of $\cW^k(\bg)$.

Throughout the paper, $k\in\mathbb C\setminus\mathbb Q$, $\kappa:=k+h^\vee$ and $\cW:=\cW^k(\bg)$. Zhu's algebra of $\cW$ is the
center $\Zg$ of $\U$ \cite{Ara07}. For a character $\gamma$ of $\Zg$ we denote by $\bM(\gamma)$ the Verma module of
$\cW$ with highest weight $\gamma$ and by $\bL(\gamma)$ its simple quotient. For $\xi\in\bh^*$ let $\gamma_\xi$ be the
central character of the Verma module of $\bg$ with highest weight $\xi$, and for $(\lambda,\cm)\in P_+\times\cP$ put
$\gamma_{\lambda,\cm}:=\gamma_{\lambda-\kappa\nu(\cm+\rv)}$, where $\nu:\bh\to\bh^*$ is induced by the normalized invariant
form and $\rv$ is the half-sum of the positive coroots. Then we have
\[
T_{\lambda,\cm}=\bL(\gamma_{\lambda,\cm}).
\]
For a module $M$ over a vertex operator algebra $V$, we denote by $C_1(M)$ the span of the vectors $a_{(-1)}m$ with $a\in V$ of positive conformal weight and $m\in M$. We say that $M$ is \emph{$C_1$-cofinite} if $M/C_1(M)$ is finite-dimensional. If $M$
has a unique maximal proper submodule $N$, we say that $M/N$ is the \emph{maximal $C_1$-cofinite quotient} of $M$ if
$M/N$ is $C_1$-cofinite and $M/N'$ is not $C_1$-cofinite for any submodule $N'\subsetneq N$.

\begin{mainthm}\label{intro:thmI}
Let $k\in\mathbb C\setminus\mathbb Q$.
\begin{enumerate}[label=\textup{(\alph*)}]
\item For any $(\lambda,\cm)\in P_+\times\cP$, the module $T_{\lambda,\cm}$ is the maximal $C_1$-cofinite quotient
of its Verma module $\bM(\gamma_{\lambda,\cm})$. Consequently, a highest weight $\cW$-module with simple quotient
$T_{\lambda,\cm}$ is $C_1$-cofinite if and only if it is isomorphic to $T_{\lambda,\cm}$.
\item Let $\eta\in P$ and $\cm\in\cP$. Then $\bL(\gamma_{\eta-\kappa\nu(\cm+\rv)})$ is $C_1$-cofinite if and only if
$\eta\in P_+$, i.e.\ if and only if it is $T_{\eta,\cm}$. The same holds with the roles of the two labels
exchanged. More generally, for a large class of characters $\gamma$, which contains all characters if
$\bg=\mathfrak{sl}_2$, the module $\bL(\gamma)$ is $C_1$-cofinite if and only if it is isomorphic to some
$T_{\lambda,\cm}$.
\end{enumerate}
\end{mainthm}

We conjecture that (b) holds for all characters $\gamma$, i.e.\ that the $T_{\lambda,\cm}$ are the only $C_1$-cofinite
modules among the simple modules $\bL(\gamma)$; see Conjecture~\ref{l71:conj}.

Let $\cC$ be the category of lower-bounded $C_1$-cofinite generalized $\cW$-modules, and let $\Ofin$ be the category
of generalized $\cW$-modules of finite length all of whose composition factors are of the form $T_{\lambda,\cm}$.

\begin{mainthm}\label{intro:thmII}
Let $k\in\mathbb C\setminus\mathbb Q$. The category $\cC$ has a natural structure of a braided tensor category
\textup{(}a vertex tensor category in the sense of Huang--Lepowsky--Zhang\textup{)}. Its full subcategory $\Ofin$ is
closed under the tensor product. It is a semisimple rigid braided tensor category, with simple objects the pairwise
non-isomorphic modules $T_{\lambda,\cm}$, $(\lambda,\cm)\in P_+\times\cP$. An object of $\cC$ belongs to $\Ofin$, equivalently, is
a finite direct sum of modules $T_{\lambda,\cm}$, if and only if all its simple quotients are of the form
$T_{\lambda,\cm}$. In particular $\cC=\Ofin$ if and only if the $T_{\lambda,\cm}$ are the only simple objects of $\cC$.
This holds for $\bg=\mathfrak{sl}_2$.
\end{mainthm}

We denote the tensor product of $\cC$ by $\boxtimes$. Let $c^\nu_{\lambda\lambda'}$ and $\check c^{\check\nu}_{\cm\cm'}$ be
the tensor product multiplicities of $\bg$ and of $\Lg$. Recall that $\cP$ is the set of dominant integral weights of
$\Lg$.

\begin{mainthm}\label{intro:thmIII}
Let $k\in\mathbb C\setminus\mathbb Q$. For all $\lambda,\lambda'\in P_+$ and $\cm,\cm'\in\cP$, we have
\[
T_{\lambda,0}\boxtimes T_{0,\cm}\cong T_{\lambda,\cm},\qquad
T_{\lambda,0}\boxtimes T_{\lambda',0}\cong\bigoplus_{\nu\in P_+}T_{\nu,0}^{\oplus c^\nu_{\lambda\lambda'}},
\]
and in general
\[
T_{\lambda,\cm}\boxtimes T_{\lambda',\cm'}\ \cong\bigoplus_{\nu\in P_+,\ \check\nu\in\cP}
T_{\nu,\check\nu}^{\oplus\, c^{\nu}_{\lambda\lambda'}\,\check c^{\check\nu}_{\cm\cm'}} .
\]
\end{mainthm}

Let $\OL$ and $\OR$ be the full subcategories of $\cC$ of finite direct sums of the modules $T_{\lambda,0}$,
$\lambda\in P_+$, and $T_{0,\cm}$, $\cm\in\cP$, respectively. By Theorem~\ref{intro:thmIII} they are closed under
$\boxtimes$. Let
\[
H:\KL(\bg)\longrightarrow\OL,\qquad V_k(\lambda)\longmapsto T_{\lambda,0},
\]
be the Drinfeld--Sokolov reduction functor, that is, the ``$+$'' reduction $\Hp$ of \cite{Ara07} restricted to
$\KL$.

\begin{mainthm}\label{intro:thmIV}
Let $\bg$ be a simple Lie algebra and $k\in\mathbb C\setminus\mathbb Q$. The BRST reduction of intertwining operators
defines natural isomorphisms $J_{X,Y}:H(X)\boxtimes H(Y)\to H(X\boxtimes Y)$, and
\[
(H,J):\KL(\bg)\xrightarrow{\ \sim\ }\OL
\]
is an equivalence of braided tensor categories. Consequently, by Feigin--Frenkel duality, the Drinfeld--Sokolov
reduction of $\Lg$ at the dual level $\check k$ gives an equivalence of braided tensor categories
\[
\mathrm{KL}_{\check k}(\Lg)\xrightarrow{\ \sim\ }\OR .
\]
\end{mainthm}

\begin{maincor}\label{intro:corV}
Let $\boxtimes_{\mathrm D}$ denote Deligne's tensor product of categories. The functor
$\OL\boxtimes_{\mathrm D}\OR\to\Ofin$, $(A,B)\mapsto A\boxtimes B$, is an equivalence of tensor categories. Therefore, we have
\[
\Ofin\ \simeq\ \KL(\bg)\boxtimes_{\mathrm D}\mathrm{KL}_{\check k}(\Lg)
\]
as tensor categories. The double braiding of $T_{\lambda,0}$ and $T_{0,\cm}$ is the scalar
$e^{-2\pi i\langle\lambda,\cm\rangle}$, and the equivalence is braided when the braiding of the product is modified by
this bicharacter of $P/\bar Q\times\check P/\check Q$.
\end{maincor}

The main results fit together as follows. Theorem \ref{intro:thmI} establishes the maximality
of the $C_1$-cofinite quotients and gives a partial classification of simple
$C_1$-cofinite modules. Theorem \ref{intro:thmII} identifies a semisimple rigid braided tensor
subcategory, while Theorem \ref{intro:thmIII} determines its fusion rules. Theorem \ref{intro:thmIV} is the
central categorical result: it proves that Drinfeld--Sokolov reduction is a
braided tensor equivalence onto one of the two distinguished tensor subcategories.
Feigin--Frenkel duality provides the corresponding equivalence for the other
subcategory. Together, these results establish the braided tensor category
assertion of the Aganagic--Frenkel--Okounkov conjecture at irrational levels
and yield the tensor product decomposition in Corollary \ref{intro:corV}.
For Langlands dual global forms, restriction to the corresponding
character lattices makes this decomposition braided for the componentwise
braiding (Theorem~\ref{cons:thm:forms}). These pairs of lattices are
precisely the maximal ones with this property for the multiplication
functor (Corollary~\ref{cons:cor:forms}).
Note that $H$ preserves the twists $e^{2\pi iL_0}$ only up to the sign character
$\lambda\mapsto e^{-2\pi i\langle\lambda,\rv\rangle}$ of $P/\bar Q$. Thus, Theorem~\ref{intro:thmIV} gives an equivalence
of braided tensor categories, but in general not of ribbon categories, as explained in Remark~\ref{tf:rem:twist}. For the shifted levels in \cite[Conjecture~6.4]{AFO},
Theorem~\ref{cons:thm:AFO64} gives a necessary and sufficient condition for a braided tensor equivalence:
$N(\cm|\cm)\in2\mathbb Z$ for every $\cm\in\check P$. Corollary~\ref{cons:cor:shift-types} lists the conditions by type. In particular, $4\mid N$ is necessary and sufficient for $\bg=\mathfrak{sl}_2$.

We now explain the main ingredients of the proofs, focusing on the
maximality of the $C_1$-cofinite quotients, the semisimplicity of the
resulting category, and the tensor compatibility of Drinfeld--Sokolov
reduction.

We prove the maximality of $T_{\lambda,\cm}$ using Whittaker
coinvariants. For a quotient $Z$ of an affine Verma module, we construct a map from the reduction of $Z$ to the
Whittaker coinvariants of $Z$. It vanishes on $C_1$, and it intertwines the zero modes of the generators of $\cW$ with
the action of the centralizer of the principal nilpotent element \cite{Kos78}. This reduces the $C_1$-cofiniteness of
the quotients of the Verma module to a computation of Whittaker coinvariants.

The semisimplicity of $\Ofin$ is proved by
the method of Gorelik and Kac \cite{GK11}, which we transfer to $\cW$ by the ``$-$'' reduction.

The compatibility of the
reduction with the associativity isomorphisms follows from a finiteness property of the weights of the affine tensor factor, proved in Lemma~\ref{tf:lem:fin}. To show that the reduction is an equivalence, we reduce the invertibility of the
tensorators to two conditions, namely that the reductions of the pairings
$V_k(\lambda)\times V_k(\lambda^*)\to V^k(\bg)$ are nonzero and that $T_{\lambda,0}\boxtimes T_{\lambda^*,0}$ is
semisimple. The first condition is equivalent to the simplicity of the equivariant $\cW$-algebra, which is proved in
\cite{Ara18}, and the second follows from Theorems~\ref{intro:thmI}(b) and~\ref{intro:thmII} together with a bound for
intertwining operators by Frenkel--Zhu bimodules.

For $\bg=\mathfrak{sl}_2$, $\cW$ is the Virasoro vertex operator algebra of generic central charge. In this case the
category of $C_1$-cofinite modules, its tensor structure, its semisimplicity and rigidity, and its fusion rules were
determined by Creutzig, Jiang, Orosz Hunziker, Ridout and Yang \cite{CJORY}. Several of our arguments in Section~\ref{sec:cat} follow theirs. 
For simply-laced $\bg$, Creutzig, Dhillon and Nakatsuka \cite{CDN} obtained the
$C_1$-cofiniteness and fusion rules of the modules $T_{\lambda,\cm}$ by means of a
coset realization and stated a braided tensor equivalence induced by Drinfeld--Sokolov
reduction \cite[Theorem~5.2]{CDN}. Two technical issues merit particular care in a
direct BRST approach: establishing the injectivity of the reduction map on spaces of
intertwining operators, and proving compatibility with associativity, including the
convergence of products and iterates. The identification
$T_{\lambda,0}/C_1(T_{\lambda,0})\cong E_\lambda$ alone does not immediately
settle the former, since vectors $v\otimes\one$ need not be BRST cocycles.

We address both issues independently. A finiteness argument establishes compatibility
of the BRST reduction of intertwining operators with genus-zero operations and yields
a braided lax monoidal structure. We combine the simplicity of the equivariant
$\cW$-algebra and our semisimplicity results to prove that the tensorators are
isomorphisms. In particular, injectivity of the reduction map and rigidity of the
essential image follow from the tensor equivalence rather than being assumed.
This approach applies uniformly to all simple Lie algebras, including non-simply-laced
types. See Section~\ref{sec:DS} and Remark~\ref{tf:rem:CDN} for details.

\smallskip

The paper is organized as follows. In Section~\ref{sec:prelim} we recall the results from the literature that we use.
In Section~\ref{sec:C1} we prove Theorem~\ref{intro:thmI} and count the intertwining operators of type
$\binom{\bL(\gamma)}{T_{\lambda,0}\ T_{0,\cm}}$. In Section~\ref{sec:ss} we prove the semisimplicity of $\Ofin$.
In Section~\ref{sec:cat} we prove Theorem~\ref{intro:thmII}, except for the closure of $\Ofin$ under $\boxtimes$ and rigidity,
and the first fusion rule of Theorem~\ref{intro:thmIII}. In Section~\ref{sec:DS} we prove the first part of
Theorem~\ref{intro:thmIV} and the second fusion rule. Finally, in Section~\ref{sec:cons} we complete the proofs of
Theorems~\ref{intro:thmII}--\ref{intro:thmIV} and prove Corollary~\ref{intro:corV}. Two technical lemmas of Section~\ref{sec:ss} are proved in Appendix~\ref{app:proofs}.
%======================================================================

\bigskip
\noindent \textbf{Acknowledgements}.
We thank Victor Kac for discussions on semisimplicity and for explaining to us the main
ideas of \cite{GK11}. We thank Simon Lentner for useful discussions on associativity
isomorphisms and on the compatibility of tensor functors with them.
Tomoyuki Arakawa is partially supported by JSPS KAKENHI Grant Numbers
25K21659 and 26H01997. 
Part of this paper was written during his stay at SLMath 
for the program
``Representation Theory Under the Influence of Quantum Field Theory''.
%as the Mirzakhani Professor. 
He thanks the institute for its excellent working environment.
Hao Li was partially supported by JSPS KAKENHI Grant Number 21H04993 while he was at
Kyoto University. He presented parts of this work at ``Representation Theory XIX'' in
Dubrovnik, Croatia, and at ``RIMS Satellite Seminars: VOAs, Number Theory, and
Combinatorics'', and he thanks the organizers of both meetings.

\section{Preliminaries}\label{sec:prelim}

In this section we fix the notation and recall the results from the literature that are used in the paper. The first
three subsections concern Lie-theoretic data. Sections~\ref{pre:ss:C1}--\ref{pre:ss:tensor} concern vertex algebras,
$C_1$-cofiniteness and tensor categories, and Sections~\ref{pre:ss:KL}--\ref{pre:ss:cdo} concern the affine vertex algebra, the
$\cW$-algebra with its two reduction functors, the modules $T_{\lambda,\cm}$, and chiral differential operators.

\subsection{Lie-theoretic data}\label{pre:ss:lie}
Let $\bg$ be a finite-dimensional simple Lie algebra over $\mathbb C$ of rank $r$, with Cartan subalgebra $\bh$, roots
$\bD\supset\bD_+$, simple roots $\alpha_1,\dots,\alpha_r$, coroots $\alpha^\vee\in\bh$, Chevalley generators $e_i,f_i$,
Weyl group $\bW$ with simple reflections $s_i$, length function $\len$, Bruhat order $\le$ and longest element $w_0$,
half-sums $\rb$ of the positive roots and $\rv$ of the positive coroots, highest root $\theta$, dual Coxeter number
$h^\vee$ and lacing number $r^\vee$. Let $\bnp$ and $\bnm$ be the sums of the positive and of the negative root
spaces, and $\bbm=\bh\oplus\bnm$. We write $\bar Q\supset\bar Q_+:=\sum_i\mathbb Z_{\ge0}\alpha_i$ for the root lattice
and its positive cone, $P\supset P_+$ for the weight lattice and the set of dominant integral weights, and
$\check Q\subset\check P\subset\bh$, $\cP\subset\check P$ for the coroot lattice, the coweight lattice and the set of
dominant integral coweights. The fundamental weights and coweights are denoted by $\varpi_i$ and $\check\varpi_i$. For
$\nu,\nu'\in\bh^*$ we write $\nu'\le\nu$ if $\nu-\nu'\in\bar Q_+$. For $\alpha\in\bD$ put
$\hgt(\alpha):=\langle\alpha,\rv\rangle$, and for $\lambda\in P_+$, $\cm\in\cP$ put $\lambda^*:=-w_0\lambda\in P_+$ and
$\cm^*:=-w_0\cm\in\cP$.

The invariant form $(\cdot|\cdot)$ is normalized by $(\theta|\theta)=2$, and $\nu:\bh\xrightarrow{\sim}\bh^*$ is the
induced isomorphism, which is $\bW$-equivariant. For $\alpha\in\bD$ and $b\in\bh$,
\begin{equation}\label{ss:eq:nupair}
\langle\nu(b),\alpha^\vee\rangle=\tfrac{2}{(\alpha|\alpha)}\,\langle\alpha,b\rangle .
\end{equation}
Let $\bh^*_{\mathbb Q}\subset\bh^*$ be the $\mathbb Q$-span of $\bD$ and $\bh_{\mathbb Q}\subset\bh$ the $\mathbb Q$-span of
the coroots. Then $\bh^*_{\mathbb Q}$ contains $P$ and $\nu(\check P)$, and
$\langle\bh^*_{\mathbb Q},\alpha^\vee\rangle\subset\mathbb Q$ for all $\alpha\in\bD$.

For $\eta\in\bh^*$, we denote by $\bar M(\eta)$ the Verma module of $\bg$ and by $\bar L(\eta)$ its simple quotient. For
$\lambda\in P_+$ we write $E_\lambda:=\bar L(\lambda)$, with weight spaces $E_\lambda(\beta)$, and
\[
c^\nu_{\lambda\mu}:=\dim\Hom_{\bg}(E_\lambda\otimes E_\mu,E_\nu)\qquad(\lambda,\mu,\nu\in P_+).
\]
The dot action is $w\cdot\eta=w(\eta+\rb)-\rb$. Let $\Zg$ be the center of $\U$ and
$\gamma_\eta:\Zg\to\mathbb C$ the central character of $\bar M(\eta)$, so that
$\gamma_\eta(z)=\mathrm{HC}(z)(\eta+\rb)$ for the Harish-Chandra isomorphism
$\mathrm{HC}:\Zg\xrightarrow{\sim}S(\bh)^{\bW}$. We have
\begin{equation}\label{pre:eq:HC}
\gamma_\eta=\gamma_{\eta'}\iff\eta'+\rb\in\bW(\eta+\rb),
\end{equation}
and any character of $\Zg$ is some $\gamma_\eta$. We put $\mf_\eta:=\ker\gamma_\eta$. A weight $\eta\in\bh^*$ is
\emph{anti-dominant} if $\langle\eta+\rb,\alpha^\vee\rangle\notin\{1,2,3,\dots\}$ for all $\alpha\in\bD_+$,
equivalently if $\bar M(\eta)$ is simple \cite[Section~2.5]{Ara07}.

The principal grading is $\bg=\bigoplus_m\bg_m$, $\bg_m=\{x:[\rv,x]=mx\}$. We fix the principal
nilpotent element $f\in\bg_{-1}$ of \cite[Section~2.1]{Ara07} and write
\begin{equation}\label{mc:eq:f}
f=\sum_{i=1}^rc_if_i,\qquad c_i\neq0\ \text{for all }i.
\end{equation}
Note that an element of $\bg_{-1}$ is principal nilpotent if and only if all its coordinates are nonzero. Its centralizer
$\bg^f\subset\bnm$ is abelian of dimension $r$, with basis $P_1,\dots,P_r$, $P_i\in\bg_{-d_i}$, where
$1=d_1<d_2\le\dots\le d_r$ are the exponents \cite{Kos59}, \cite[Section~2.1]{Ara07}. Since the exponent $1$ has
multiplicity one, $\bg^f\cap\bg_{-1}=\mathbb Cf$, and hence
\begin{equation}\label{mc:eq:P1}
P_1=c\,f\qquad\text{for some }c\in\mathbb C^\times .
\end{equation}

Let $\Lg$ be the Langlands dual of $\bg$, i.e.\ the simple Lie algebra whose root system is the coroot system of $\bg$. Its
Cartan subalgebra is identified with $\bh^*$ and the dual of its Cartan subalgebra with $\bh$. Then its weight lattice is
$\check P$, its dominant integral weights are $\cP$, its Weyl group is $\bW$, and its half-sum of positive roots is
$\rv$. We write ${}^LE_{\cm}$ for the simple $\Lg$-module of highest weight $\cm\in\cP$,
$\check c^{\check\nu}_{\cm\cm'}:=\dim\Hom_{\Lg}({}^LE_{\cm}\otimes{}^LE_{\cm'},{}^LE_{\check\nu})$, and ${}^Lh^\vee$ for
the dual Coxeter number of $\Lg$. The restriction of $(\cdot|\cdot)$ to $\bh$ is $r^\vee$ times the form induced on
$\bh$ by the normalized invariant form of $\Lg$. Hence, the isomorphism $\check\nu:\bh^*\xrightarrow{\sim}\bh$ induced
by the normalized form of $\Lg$ is
\begin{equation}\label{pre:eq:cnu}
\check\nu=r^\vee\,\nu^{-1}.
\end{equation}

We use the following standard fact on a finite root system $\Phi$ with positive system $\Phi_+$ and Weyl group
$W(\Phi)$.

\begin{lemma}\label{pre:lem:F}
If $y$ satisfies $\langle y,\beta^\vee\rangle\in\mathbb Z_{\ge0}$ for all $\beta\in\Phi_+$, then
$y-uy\in\mathbb Z_{\ge0}\Phi_+$ for any $u\in W(\Phi)$.
\end{lemma}

\begin{proof}
We use induction on the length of $u$. If $u=s_\gamma u'$ with $\gamma$ simple and $\len(u)=\len(u')+1$, then
$u'^{-1}\gamma\in\Phi_+$, and we get $y-uy=(y-u'y)+\langle y,(u'^{-1}\gamma)^\vee\rangle\gamma$.
\end{proof}

\subsection{Levels}\label{pre:ss:level}
Throughout the paper,
\[
k\in\mathbb C\setminus\mathbb Q,\qquad \kappa:=k+h^\vee\notin\mathbb Q .
\]
The \emph{dual level} $\check k$ is defined by
\begin{equation}\label{pre:eq:dual}
r^\vee\,\kappa\,\check\kappa=1,\qquad \check\kappa:=\check k+{}^Lh^\vee ;
\end{equation}
then $\check k\notin\mathbb Q$. By \eqref{pre:eq:cnu},
\begin{equation}\label{pre:eq:dualnu}
\check\kappa\,\check\nu=\kappa^{-1}\nu^{-1}:\bh^*\longrightarrow\bh .
\end{equation}
The parameter of \cite{AFO} is $\beta=r^\vee\kappa=1/\check\kappa$. Since $\kappa$ is irrational, the two terms of an
element $p+\kappa q$ with $p,q\in\bh^*_{\mathbb Q}$ can be separated.

\begin{lemma}\label{ss:lem:sep}
If $p+\kappa q=p'+\kappa q'$ with $p,q,p',q'\in \bh^*_{\mathbb Q}$, then $p=p'$ and $q=q'$.
\end{lemma}

\begin{proof}
In a $\mathbb Q$-basis of $\bh^*_{\mathbb Q}$ the coordinates satisfy $p_i-p'_i=\kappa(q'_i-q_i)$ with all
$p_i,p'_i,q_i,q'_i\in\mathbb Q$. Since $\kappa\notin\mathbb Q$, this forces $q_i=q'_i$, and then
$p_i=p'_i$.
\end{proof}

\subsection{The affine Lie algebra and category \texorpdfstring{$\cO$}{O}}\label{pre:ss:affine}
Let $\mathfrak g=\bg\otimes\mathbb C[t,t^{-1}]\oplus\mathbb CK\oplus\mathbb CD$ be the affine Kac--Moody algebra, with
$x(n):=x\otimes t^n$, $[x(m),y(n)]=[x,y](m+n)+m\delta_{m+n,0}(x|y)K$, $[D,x(n)]=nx(n)$ and $K$ central. Let
$\mathfrak h=\bh\oplus\mathbb CK\oplus\mathbb CD$ and $\mathfrak h^*=\bh^*\oplus\mathbb C\Lambda_0\oplus\mathbb C\delta$,
with $\Lambda_0,\delta$ dual to $K,D$. For $y\in\mathfrak h^*$ let $\bar y\in\bh^*$ be its classical part and
$\langle y,K\rangle$ its level, and let $\mathfrak h^*_k$ be the set of weights of level $k$. Put
$\rho:=\rb+h^\vee\Lambda_0$ and $w\circ y:=w(y+\rho)-\rho$. If $y$ has level $k$, then $y+\rho$ has level $\kappa$. The
real roots are $\beta=\alpha+n\delta$ ($\alpha\in\bD$, $n\in\mathbb Z$), with coroot
$\beta^\vee=\alpha^\vee+\frac{2n}{(\alpha|\alpha)}K$. Such a $\beta$ is positive if and only if $n>0$, or $n=0$ and
$\alpha\in\bD_+$. For $y$ of level $\ell$,
\begin{equation}\label{ss:eq:pair}
\langle y,\beta^\vee\rangle=\langle\bar y,\alpha^\vee\rangle+\tfrac{2n}{(\alpha|\alpha)}\,\ell .
\end{equation}
Let $\hD_+$ be the set of positive roots, $\widehat Q_+$ the cone spanned by it, $\mathfrak n_\pm$ the corresponding
nilradicals, and
\[
\tg:=\bg\otimes t^{-1}\mathbb C[t^{-1}],\qquad \mathfrak g_-:=\tg\oplus\bnm ,\qquad
\hat{\mathfrak n}_+:=\bnp\oplus\bg\otimes t\mathbb C[t],
\]
where $\bnm=\bnm\otimes1$, and we have $\mathfrak g_-=\mathfrak n_-$ and $\hat{\mathfrak n}_+=\mathfrak n_+$. Let $\cO_k$ be
the category of \cite[Section~6.1]{Ara07}. For $\Lambda\in\mathfrak h^*_k$ let $M(\Lambda)$ be the Verma module with
highest weight vector $v_\Lambda$, $N(\Lambda)$ its maximal proper submodule, $L(\Lambda)=M(\Lambda)/N(\Lambda)$,
and $M(\Lambda)^*$ the dual Verma module. The map $U(\mathfrak g_-)\to M(\Lambda)$,
$u\mapsto uv_\Lambda$, is bijective. For a $\mathfrak g$-module $Z$ on which $D$ acts semisimply, $Z_d$ denotes the
$D$-eigenspace of eigenvalue $d$. If $a=\langle\Lambda,D\rangle$, then
$M(\Lambda)=\bigoplus_{d\in a-\mathbb Z_{\ge0}}M(\Lambda)_d$ and
$M(\Lambda)_a=U(\bnm)v_\Lambda\cong\bar M(\bar\Lambda)$, which we call the \emph{$D$-top}. We put $\Dn:=D+\rv$
\cite[Section~4.6]{Ara07}, where $\rv\in\bh$ acts through the $\bh$-weight.

The \emph{integral roots} of $\Lambda$ are
$\Delta(\Lambda):=\{\beta\text{ real}:\langle\Lambda+\rho,\beta^\vee\rangle\in\mathbb Z\}$. Put
$\Delta(\Lambda)_+:=\Delta(\Lambda)\cap\hD_+$ and let $W(\Lambda)$ be the group generated by the $s_\beta$,
$\beta\in\Delta(\Lambda)$.

\begin{theorem}[Kac--Kazhdan {\cite[Theorem~2]{KK79}}]\label{pre:KK}
Let $\Lambda\in\mathfrak h^*_k$. If $L(\mu)$ is a composition factor of $M(\Lambda)$, then there are $m\ge0$ and
$\beta_1,\dots,\beta_m\in\Delta(\Lambda)_+$ such that, with $\mu_0:=\Lambda$ and $\mu_i:=s_{\beta_i}\circ\mu_{i-1}$, we have
$\langle\mu_{i-1}+\rho,\beta_i^\vee\rangle\in\mathbb Z_{>0}$ for $1\le i\le m$ and $\mu_m=\mu$. Imaginary roots do not occur, since $\kappa\neq0$. In particular $\Lambda-\mu\in\widehat Q_+$ and $\mu=u\circ\Lambda$ for some $u\in W(\Lambda)$.
Since $\kappa\notin\mathbb Q$, for
each $\alpha\in\bD$ at most one $\alpha+n\delta$ is integral for $\Lambda$, which implies that $\Delta(\Lambda)$ is a finite root
system, $\Delta(\Lambda)_+$ is a positive system of it, $W(\Lambda)$ is finite, and $M(\Lambda)$ has finite length.
\end{theorem}

\begin{theorem}[Kac--Kazhdan determinant {\cite[Theorem~1]{KK79}}]\label{pre:KKdet}
For $\zeta\in\widehat Q_+$ let $B_\zeta(\Lambda)$ be the matrix of the Shapovalov pairing
$U(\mathfrak n_+)_\zeta\times U(\mathfrak n_-)_{-\zeta}v_\Lambda\to\mathbb C$ in PBW bases. Then
\[
\det B_\zeta(\Lambda)=c_\zeta\prod_{\beta\in\hD_+}\prod_{n\ge1}\big(2(\Lambda+\rho|\beta)-n(\beta|\beta)\big)^{\mathrm{mult}(\beta)\,\mathcal P(\zeta-n\beta)},\qquad c_\zeta\in\mathbb C^\times,
\]
where $\mathcal P$ is the Kostant partition function.
\end{theorem}

\begin{theorem}[{\cite{Fie06}}, {\cite{Hum08}}]\label{pre:fiebig}
Let $\Lambda'\in\mathfrak h^*_k$ be such that $\Delta(\Lambda')$ is a finite root system of rank $r$, $\Lambda'$ is regular
dominant for it, and $\beta'_1,\dots,\beta'_r$ are its simple roots. By Fiebig's theorem the block of $\Lambda'$ is
equivalent to a regular block of the BGG category $\cO$ of a finite-dimensional semisimple Lie algebra with the same
Coxeter system, by an equivalence that sends $M(w\circ\Lambda')$ to the Verma module labeled by $w$. Therefore, we have the following.
\begin{enumerate}[label=\textup{(\alph*)}]
\item $M(\Lambda')$ has finite length. Its composition factors are the $L(w\circ\Lambda')$, $w\in W(\Lambda')$, and
$[M(x\circ\Lambda'):L(y\circ\Lambda')]=P_{x,y}(1)$, the value at $1$ of the Kazhdan--Lusztig polynomial of
$W(\Lambda')$. This number is nonzero if and only if $x\le y$ in the Bruhat order. In particular
\[
[M(\Lambda'):L(\Lambda')]=1,\qquad [M(\Lambda'):L(s_{\beta'_j}\circ\Lambda')]=1\quad(1\le j\le r).
\]
\item $\dim\Hom(M(x\circ\Lambda'),M(y\circ\Lambda'))\le1$, nonzero maps are injective, and
$M(x\circ\Lambda')$ embeds in $M(y\circ\Lambda')$ if and only if $y\le x$.
\item The maximal submodule of $M(\Lambda')$ is $N(\Lambda')=\sum_jM(s_{\beta'_j}\circ\Lambda')$.
\end{enumerate}
\end{theorem}

\noindent The multiplicities in (a) are not all equal to $1$ in general. For $\bg=\mathfrak{sl}_4$ we have
$P_{s_2,\,s_2s_1s_3s_2}(1)=2$.

\subsection{Vertex algebras, modules and \texorpdfstring{$C_1$}{C1}-cofiniteness}\label{pre:ss:C1}
Let $V=\bigoplus_{n\ge0}V_n$ be a vertex operator algebra with $V_0=\mathbb C\ket0$. In this paper $V$ is an affine
vertex algebra or a $\cW$-algebra. For $a\in V$ and a weak $V$-module $M$ we write
$Y_M(a,z)=\sum_{n\in\mathbb Z}a_{(n)}z^{-n-1}$, and $V_+:=\bigoplus_{n>0}V_n$. The Virasoro operators are denoted by $L_n$, so that $L_{-1}$ is the translation operator and $L_0$ is the Hamiltonian.

A \emph{generalized $V$-module} is a weak module $M=\bigoplus_{h\in\mathbb C}M_{[h]}$, where
\[
M_{[h]}:=\{v\in M:\ (L_0-h)^mv=0\ \text{for } m\gg0\}
\]
is the generalized $L_0$-eigenspace. It is \emph{lower bounded} if for each $h$ we have $M_{[h-n]}=0$ for $n\gg0$,
and \emph{grading-restricted} if moreover $\dim M_{[h]}<\infty$ for all $h$. A grading-restricted generalized module on
which $L_0$ acts semisimply is an \emph{ordinary} module. For a coset $c\in\mathbb C/\mathbb Z$, the subspace
$M^{(c)}:=\bigoplus_{h\in c}M_{[h]}$ is a submodule, and $M=\bigoplus_cM^{(c)}$. If the generalized
$L_0$-eigenvalues of $M\neq0$ lie in $h+\mathbb Z_{\ge0}$ with $M_{[h]}\neq0$, we call $h$ the
\emph{lowest weight} of $M$ and $M_{[h]}$ its \emph{lowest weight space}. The \emph{character} of a generalized module
with finite-dimensional generalized eigenspaces is $\ch M:=\sum_h\dim M_{[h]}\,q^h$.

For a weak $V$-module $M$ put
\[
C_1(M):=\operatorname{span}\{a_{(-1)}m:\ a\in V_+,\ m\in M\},\qquad d(M):=\dim M/C_1(M).
\]
We say that $M$ is \emph{$C_1$-cofinite} if $d(M)<\infty$.

\begin{definition}\label{pre:def:max}
Let $M$ be a $V$-module with a unique maximal proper submodule $N$. We say that $M/N$ is the \emph{maximal
$C_1$-cofinite quotient} of $M$ if $M/N$ is $C_1$-cofinite and $M/N'$ is not $C_1$-cofinite for any submodule
$N'\subsetneq N$.
\end{definition}

\begin{lemma}\label{mc:lem:C1basic}
Let $Y$ be a weak $V$-module.
\begin{enumerate}[label=\textup{(\alph*)}]
\item If $V$ is strongly generated by homogeneous elements $W_1,\dots,W_r\in V_+$, then
$C_1(Y)=\sum_{i=1}^r\sum_{n\ge1}(W_i)_{(-n)}Y$.
\item If $U\subseteq Y$ is a submodule, then $C_1(Y/U)=(C_1(Y)+U)/U$. In particular quotients of
$C_1$-cofinite modules are $C_1$-cofinite.
\item Let $0\to S\to Y\to T'\to0$ be exact with $T'$ $C_1$-cofinite. Then
\[
d(Y)=d(T')+\dim S/(S\cap C_1(Y)).
\]
It follows that $Y$ is $C_1$-cofinite if and only if $S\cap C_1(Y)$ has finite codimension in $S$, which holds if $S$ is
$C_1$-cofinite. In particular extensions of $C_1$-cofinite modules are $C_1$-cofinite.
\item If $Y$ is a generalized module and $h\in\mathbb C$ is such that $Y_{[h-n]}=0$ for all
$n\in\mathbb Z_{\ge1}$, then $Y_{[h]}\cap C_1(Y)=0$. In particular, if $Y$ is lower bounded and $Y=C_1(Y)$, then
$Y=0$.
\end{enumerate}
\end{lemma}

\begin{proof}
(a) Write $Y_1$ for the right-hand side. Since $(L_{-1}^{n-1}A)_{(-1)}=(n-1)!\,A_{(-n)}$, we have
$Y_1\subseteq C_1(Y)$. Conversely, $V_+$ is spanned by the words $B=(W_{i_1})_{(-n_1)}\cdots(W_{i_s})_{(-n_s)}\ket0$
with $s\ge1$ and all $n_t\ge1$. Write $B=(W_{i_1})_{(-n_1)}B'$. By the Borcherds identity \cite[Section~3.2]{Ara07}, for
$p\ge1$ the operator $B_{(-p)}$ is a combination of the operators $(W_{i_1})_{(-n_1-t)}B'_{(-p+t)}$ and
$B'_{(-n_1-p-t)}(W_{i_1})_{(t)}$ with $t\ge0$. The former map $Y$ into $Y_1$, while the latter vanish if $B'=\ket0$, and
map $Y$ into $Y_1$ by induction on $s$ otherwise. It follows that $B_{(-p)}Y\subseteq Y_1$ for all $p\ge1$.

(b) is immediate from the definition. 

(c) By (b), $Y/(S+C_1(Y))\cong T'/C_1(T')$, and
$(S+C_1(Y))/C_1(Y)\cong S/(S\cap C_1(Y))$. Finally $C_1(S)\subseteq S\cap C_1(Y)$.

(d) If $u\in V_\Delta$ with $\Delta>0$, then $u_{(-1)}$ maps $Y_{[h']}$ to $Y_{[h'+\Delta]}$, which implies
$C_1(Y)=\bigoplus_{h'}\big(C_1(Y)\cap Y_{[h']}\big)$, and $C_1(Y)\cap Y_{[h]}$ is spanned by vectors $u_{(-1)}m$ with
$m\in Y_{[h-\Delta]}=0$. If $Y\neq0$ is lower bounded, choose $h$ with $Y_{[h]}\neq0$ and $Y_{[h-n]}=0$ for $n\ge1$.
\end{proof}

For a generalized module $N$ put $\Omega(N):=\{v\in N:\ a_{(n)}v=0\ \text{for all homogeneous }a\in V\text{ and }
n\ge\wt a\}$, the space of vectors killed by all modes that lower the $L_0$-degree. A weak module $M$ is \emph{$\mathbb N$-gradable} if
$M=\bigoplus_{n\ge0}M(n)$ with $a_{(m)}M(n)\subseteq M(n+\wt a-m-1)$ for homogeneous $a\in V$. Zhu's algebra $A(V)$ acts on
$\Omega(N)$ by the zero modes $o(a)=a_{(\wt a-1)}$ \cite[Theorem~2.1.2]{Zhu96}. If $N_{[h-n]}=0$ for all $n\ge1$, then
$N_{[h]}\subseteq\Omega(N)$.

\subsection{Intertwining operators and tensor categories}\label{pre:ss:tensor}
We use the logarithmic tensor category theory of Huang--Lepowsky--Zhang \cite{HLZ} (see also the summaries \cite[Section~3]{CKM}, \cite[Section~2.4]{CY}). Let $V$ be as in Section~\ref{pre:ss:C1}.

(a) For generalized $V$-modules $W_1,W_2,W_3$, a (logarithmic) \emph{intertwining
operator} of type $\binom{W_3}{W_1\,W_2}$ is a linear map $\cY(\cdot,x)\cdot:W_1\otimes W_2\to W_3\{x\}[\log x]$ satisfying
lower truncation, the Jacobi identity and the $L_{-1}$-derivative property \cite[Part~II, Section~3]{HLZ}. These operators
form a vector space $\IO{W_3}{W_1}{W_2}$. We write $I_V\binom{W_3}{W_1\,W_2}$ when the vertex algebra has to be
specified. If $f:W_3\to W_3'$ is a module map, then $f\circ\cY$ is again an intertwining operator. The $L_0$-bracket
formula $[L_0,\cY(w,x)]=x\frac{d}{dx}\cY(w,x)+\cY(L_0w,x)$ holds. An intertwining operator without logarithms is an
intertwining operator in the sense of \cite{FHL}, with non-integral powers of the variable allowed.

\begin{lemma}\label{fr:lem:nolog}
Let $W_1,W_2,W_3$ be generalized $V$-modules on which $L_0$ acts semisimply. Then no intertwining operator of type
$\binom{W_3}{W_1\ W_2}$ involves $\log x$.
\end{lemma}

\begin{proof}
Let $w_1,w_2$ be $L_0$-eigenvectors with eigenvalues $h_1,h_2$, and write $w_1\{n,j\}w_2$ for the coefficient of
$x^{-n-1}(\log x)^j$ in $\cY(w_1,x)w_2$. The $L_0$-bracket formula gives
$(L_0-h_1-h_2+n+1)\,w_1\{n,j\}w_2=(j+1)\,w_1\{n,j+1\}w_2$. Since $L_0$ acts semisimply on $W_3$, by descending induction on $j$, the right-hand side
vanishes for all $j\ge0$.
\end{proof}

(b) For $r>0$, $\cY(w_1,r)w_2\in\overline{W_3}=\prod_hW_{3[h]}$ is obtained by the
substitution $x^s\mapsto e^{s\ln r}$, $\log x\mapsto\ln r$. Products $\cY_1(w_1,r_1)\cY_2(w_2,r_2)w_3$ for $r_1>r_2>0$
and iterates $\cY_3(\cY_4(w_1,r_1-r_2)w_2,r_2)w_3$ for $r_2>r_1-r_2>0$ are defined by inserting the projections onto the
generalized $L_0$-eigenspaces of the intermediate module and pairing with the contragredient $W_4'$. A category
$\mathcal D$ of generalized $V$-modules satisfies the \emph{convergence condition} if these series converge absolutely
\cite[Part~V, Definition~7.4]{HLZ}. Module maps commute with these sums.

(c) Let $\mathcal D$ be a category of generalized $V$-modules for which the theory of
\cite{HLZ} applies. For $W_1,W_2\in\mathcal D$ there are an object $W_1\boxtimes W_2=W_1\boxtimes_{P(1)}W_2$ of
$\mathcal D$ and an intertwining operator $\cY_{W_1,W_2}\in\IO{W_1\boxtimes W_2}{W_1}{W_2}$ such that for any
$W\in\mathcal D$ the map
\begin{equation}\label{tf:eq:univ}
\Hom(W_1\boxtimes W_2,W)\longrightarrow\IO{W}{W_1}{W_2},\qquad f\longmapsto f\circ\cY_{W_1,W_2},
\end{equation}
is bijective \cite[Part~III, Definition~4.15, Proposition~4.17]{HLZ}. For morphisms $f_i:W_i\to W_i'$, the morphism
$f_1\boxtimes f_2$ is characterized by $(f_1\boxtimes f_2)\circ\cY_{W_1,W_2}=\cY_{W_1',W_2'}\circ(f_1\otimes f_2)$.

(d) For $\cY\in\IO{W_3}{W_2}{W_1}$ and $r\in\mathbb Z$,
$\Omega_r(\cY)(w_1,x)w_2:=e^{xL_{-1}}\cY\big(w_2,e^{(2r+1)\pi i}x\big)w_1$ defines a linear isomorphism
$\Omega_r:\IO{W_3}{W_2}{W_1}\to\IO{W_3}{W_1}{W_2}$ with inverse $\Omega_{-r-1}$, which commutes with composition by
module maps \cite[Part~II]{HLZ}, \cite[Proposition~5.4.7]{FHL}.

(e) The unit object is $V$. The unit isomorphisms $l_W:V\boxtimes W\to W$,
$r_W:W\boxtimes V\to W$ and the braiding $c_{W_1,W_2}:W_1\boxtimes W_2\to W_2\boxtimes W_1$ are characterized by
\[
l_W\circ\cY_{V,W}=Y_W,\qquad r_W\circ\cY_{W,V}=\Omega_0(Y_W),\qquad c_{W_1,W_2}\circ\cY_{W_1,W_2}=\Omega_0(\cY_{W_2,W_1}).
\]

(f) The associativity isomorphism $A_{W_1,W_2,W_3}:W_1\boxtimes(W_2\boxtimes W_3)\to(W_1\boxtimes W_2)\boxtimes W_3$ is
characterized by
\begin{equation}\label{tf:eq:assoc}
\big\langle w',\overline{A}\big(\cY_{W_1,W_2\boxtimes W_3}(w_1,r_1)\cY_{W_2,W_3}(w_2,r_2)w_3\big)\big\rangle
=\big\langle w',\cY_{W_1\boxtimes W_2,W_3}\big(\cY_{W_1,W_2}(w_1,r_1-r_2)w_2,r_2\big)w_3\big\rangle
\end{equation}
for all $w_i$, $w'$ and all $r_1>r_2>r_1-r_2>0$ \cite[Part~VI, Section~10]{HLZ}.

(g) With these data $\mathcal D$ is a braided tensor category \cite[Part~VIII]{HLZ}, with twist
$\theta=e^{2\pi iL_0}$ when $V$ is $\mathbb Z$-graded.

\begin{lemma}\label{tf:lem:span}
For $W_1,W_2\in\mathcal D$, the coefficients of $\cY_{W_1,W_2}(w_1,x)w_2$, $w_i\in W_i$, span $W_1\boxtimes W_2$.
\end{lemma}

\begin{proof}
Let $U$ be their span. By the commutator formula
\[
a_{(m)}\cY(w_1,x)=\cY(w_1,x)a_{(m)}+\sum_{j\ge0}\binom mj x^{m-j}\cY(a_{(j)}w_1,x),
\]
$U$ is a submodule, and by the $L_0$-bracket formula it is graded. The quotient $(W_1\boxtimes W_2)/U$ lies in
$\mathcal D$, since both categories to which we apply this lemma are closed under quotients. Indeed, $\KL$ is semisimple, and a
quotient of a $C_1$-cofinite grading-restricted generalized module is again of this kind. Therefore, the quotient map
$q:W_1\boxtimes W_2\to(W_1\boxtimes W_2)/U$ is a morphism in $\mathcal D$ with $q\circ\cY_{W_1,W_2}=0$, and $q=0$ by the
uniqueness in \eqref{tf:eq:univ}.
\end{proof}

The categories to which we apply this theory are provided by the following theorem of Huang.

\begin{theorem}[Huang {\cite[Theorem~1.2]{Hua25}}]\label{pre:huang}
Let $V$ be a vertex operator algebra. The category of $C_1$-cofinite grading-restricted generalized $V$-modules has a
natural vertex tensor category structure in the sense of \cite{HLZ}. In particular it is closed under the tensor
product $\boxtimes=\boxtimes_{P(1)}$, it satisfies the convergence condition, and with the data
\textup{(c)}--\textup{(g)} above it is a braided tensor category with twist $e^{2\pi iL_0}$.
\end{theorem}

We also use
Miyamoto's earlier results on fusion products.

\begin{theorem}[Miyamoto {\cite{Miy}}]\label{pre:miy}
Let $U,W$ be $C_1$-cofinite $\mathbb N$-gradable $V$-modules, and let $T$ be an $\mathbb N$-gradable $V$-module. If
there is a surjective intertwining operator of type $\binom{T}{U\ W}$, i.e.\ one that does not factor through a proper
submodule of $T$, then $T$ is $C_1$-cofinite.
\end{theorem}

\subsection{The affine vertex algebra and the Kazhdan--Lusztig category}\label{pre:ss:KL}
Let $V^k(\bg)$ be the universal affine vertex algebra of level $k$, with the Sugawara conformal vector, whose Virasoro
operators are written $L_n^{\Sug}$. For $\lambda\in P_+$ let
\[
V_k(\lambda):=U(\mathfrak g)\otimes_{U(\bg[t]\oplus\mathbb CK\oplus\mathbb CD)}E_\lambda
\]
be the Weyl module, on which $K$ acts by $k$ and $D$ acts by $0$ on $E_\lambda$. Since $k\notin\mathbb Q$, it is simple, i.e.\ $V_k(\lambda)=L(\lambda+k\Lambda_0)$, and $V^k(\bg)=V_k(0)$. On $V_k(\lambda)$ we have $L_0^{\Sug}=h_\lambda-D$,
with
\[
h_\lambda:=\frac{(\lambda|\lambda+2\rb)}{2\kappa}.
\]
Let $\KL=\KL(\bg)$ be the category of finite direct sums of the modules $V_k(\lambda)$, $\lambda\in P_+$. For
$M\in\KL$ the operators $L_0^{\Sug}$ and $h_{(0)}$ ($h\in\bh$) act semisimply and commute. For $\beta\in\bh^*$ and
$s\in\mathbb C$ let $M^\beta_s$ be the joint eigenspace, and $M^\beta:=\bigoplus_sM^\beta_s$. Each $M^\beta_s$ is
finite-dimensional. For $h\in\bh$, the commutator formula for the weight-one vector $h(-1)\ket0$ gives
$[h_{(0)},\cY(w,x)]=\cY(h_{(0)}w,x)$ for any intertwining operator $\cY$ among $V^k(\bg)$-modules. Therefore, for
$V^k(\bg)$-modules $M_i$ on which $\bh$ acts semisimply, we have
\begin{equation}\label{tf:eq:hweight}
\cY\big(M_1^{\beta_1},x\big)M_2^{\beta_2}\subset M_3^{\beta_1+\beta_2}\{x\}[\log x].
\end{equation}

\begin{theorem}[{\cite{KL}, \cite{FZ92}, \cite{Li99}, \cite{HLZ}, \cite{Zha08}, \cite{Hua17}}]\label{pre:KL}
\begin{enumerate}[label=\textup{(\alph*)}]
\item $\KL$ is semisimple, with simple objects $V_k(\lambda)$, $\lambda\in P_+$, and $\End(V_k(\lambda))=\mathbb C$.
\item For $\lambda,\mu,\nu\in P_+$ there is an isomorphism
$\IO{V_k(\nu)}{V_k(\lambda)}{V_k(\mu)}\cong\Hom_{\bg}(E_\lambda\otimes E_\mu,E_\nu)$, which sends $\cY$ to the
$\bg$-module map $\iota$ with
\[
\cY(u,x)v=\iota(u\otimes v)\,x^{h_\nu-h_\lambda-h_\mu}+(\text{higher powers of }x)\qquad(u\in E_\lambda,\ v\in E_\mu).
\]
\item $\KL$ has a vertex tensor category structure in the sense of \cite{HLZ}. In particular the statements of
Section~\ref{pre:ss:tensor} hold for $\mathcal D=\KL$, and $\KL$ is a braided tensor category with
$V_k(\lambda)\boxtimes V_k(\mu)\cong\bigoplus_\nu V_k(\nu)^{\oplus c^\nu_{\lambda\mu}}$.
\item $\KL$ is rigid, and the dual of $V_k(\lambda)$ is isomorphic to $V_k(\lambda^*)$.
\end{enumerate}
\end{theorem}

For (d), see \cite{KL}, \cite[Corollary~1.3]{EP} and \cite[Theorem~4.8]{McR}.

\subsection{\texorpdfstring{$\cW$}{W}-algebras and the two reductions}\label{pre:ss:W}

Let $Cl$ be the Clifford superalgebra with odd generators $\psi_\alpha(n)$ ($\alpha\in\bD$, $n\in\mathbb Z$) and
relations $[\psi_\alpha(m),\psi_\beta(n)]=\delta_{\alpha+\beta,0}\delta_{m+n,0}$. Let $\cF$ be the $Cl$-module generated
by a vector $\one$ with $\psi_\alpha(n)\one=0$ whenever $\alpha+n\delta$ is a positive real root
\cite[Section~4.4]{Ara07}. Explicitly, for $\alpha\in\bD_+$, we have
\begin{equation}\label{gen:eq:fockvac}
\psi_\alpha(n)\one=0\ \ (n\ge0),\qquad \psi_{-\alpha}(n)\one=0\ \ (n\ge1).
\end{equation}
The \emph{creation operators} are the $\psi_\alpha(n)$ with $\alpha\in\bD_+$, $n\le-1$, and the $\psi_{-\alpha}(n)$ with
$\alpha\in\bD_+$, $n\le0$. The ordered monomials in the creation operators applied to $\one$ form a basis of $\cF$.
The \emph{charge} of $\psi_\alpha(n)$ is $-1$ if $\alpha\in\bD_+$ and $+1$ if $\alpha\in\bD_-$,
and $\one$ has charge $0$. We write $\cF=\bigoplus_{p\in\mathbb Z}\cF^p$ for the decomposition by charge. The algebra
$\mathfrak h$ acts on $\cF$ with $\one$ of weight $0$ and $\psi_\alpha(n)$ of weight $\alpha+n\delta$.
It follows that $D$ acts on $\cF$ with eigenvalues in $\mathbb Z_{\le0}$, its $0$-eigenspace is spanned by
the monomials in the $\psi_{-\alpha}(0)$ ($\alpha\in\bD_+$) applied to $\one$, all of positive charge except $\one$, and
so
\begin{equation}\label{gen:eq:F0}
\{\,\omega\in\cF:\ D\omega=0,\ \text{charge}(\omega)=0\,\}=\mathbb C\one .
\end{equation}
The space $\cF$ is a vertex superalgebra with vacuum $\one$, generated by the odd fields
\[
\psi_\alpha(z)=\sum_{n\in\mathbb Z}\psi_\alpha(n)z^{-n-1},\qquad
\psi^*_\alpha(z):=\psi_{-\alpha}(z)=\sum_{n\in\mathbb Z}\psi_{-\alpha}(n)z^{-n}\qquad(\alpha\in\bD_+).
\]
Its parity is the charge modulo $2$. In terms of Borcherds modes,
$(\psi_\alpha(-1)\one)_{(n)}=\psi_\alpha(n)$ and $(\psi_{-\alpha}(0)\one)_{(n)}=\psi_{-\alpha}(n+1)$. We write $Y_{\cF}$
for its vertex operator and $T_{\cF}$ for its translation operator.

Let $C_k:=V^k(\bg)\otimes\cF$, a vertex superalgebra with vacuum $\ket0=\ket0\otimes\one$. For a smooth
$\mathfrak g$-module $Z$ of level $k$ (for instance $Z\in\cO_k$ or $Z\in\KL$) put
\[
C(Z):=Z\otimes\cF,\qquad C^p(Z):=Z\otimes\cF^p .
\]
It is a $C_k$-module, and $C_k=C(V^k(\bg))$. The differential is \cite[Section~4.5]{Ara07}
\begin{equation}\label{mc:eq:Q}
Q_+=\sum_{\alpha\in\bD_+,\,n\in\mathbb Z}J_\alpha(-n)\psi_{-\alpha}(n)
-\tfrac12\!\!\sum_{\substack{\alpha,\beta,\gamma\in\bD_+\\ k+l+m=0}}\!\!c^\gamma_{\alpha,\beta}\psi_{-\alpha}(k)\psi_{-\beta}(l)\psi_\gamma(m)
+\sum_{i=1}^r(f|J_{\alpha_i})\,\psi_{-\alpha_i}(1),
\end{equation}
where $J_\alpha\in\bg_\alpha$ are root vectors and $[J_\alpha,J_\beta]=\sum_\gamma c^\gamma_{\alpha,\beta}J_\gamma$. It is a zero mode, i.e.\ $Q_+=G_{(0)}$ for an odd element $G\in C_k$ of charge $1$. The first two terms of
\eqref{mc:eq:Q} form the zero mode $Q_{\rm st}:=(G_{\rm st})_{(0)}$ of the standard BRST current $G_{\rm st}$, and the
last term is the zero mode of $\sum_i(f|J_{\alpha_i})\psi_{-\alpha_i}(0)\ket0$, since
$(\psi_{-\alpha}(0)\ket0)_{(0)}=\psi_{-\alpha}(1)$. We have $Q_+^2=0$ on any $C(Z)$
\cite[Section~4]{Ara07}, \cite[Chapter~15]{FBZ}, \cite{KW04}, and
\[
H^\bullet_+(Z):=H^\bullet(C(Z),Q_+)
\]
\cite[Section~6.4]{Ara07}. For a cocycle $c\in Z^0(C(Z)):=\{c\in C^0(Z):Q_+c=0\}$ we write $[c]$ or $\cl(c)$ for its
class in $\Hp(Z)$.

The principal $\cW$-algebra is the vertex algebra
\[
\cW=\cW^k(\bg):=\Hp(V^k(\bg))=H^0(C_k,Q_+)
\]
\cite[Section~4]{Ara07}. It acts on $\Hp(Z)$ for any $Z$ as above. If $\tilde A\in Z^0(C_k)$ represents $A\in\cW$, then
$[Q_+,\tilde A_{(n)}]=(Q_+\tilde A)_{(n)}=0$, which implies that $\tilde A_{(n)}$ preserves cocycles and coboundaries, and
$A_{(n)}[c]:=[\tilde A_{(n)}c]$ \cite[Section~6.4]{Ara07}. The functor $\Hp$ is the ``$+$'' reduction of \cite{Ara07}. For
the principal nilpotent element $f$ it coincides with the Drinfeld--Sokolov reduction functor
$H^0_{DS}=H^{\infty/2+0}_f$ of \cite{Ara15a,Ara15b}.

Let $D$ act on $C_k$ with $D\ket0=0$, and let $\bh$ act diagonally. The operator $L_0:=-\Dn$ on
$C_k$ is the Hamiltonian $\omega_{(1)}$ of the conformal vector $\omega$ of $C_k$ used in \cite{KW04,FBZ,Ara07}, where $\omega$ is the sum of the
Sugawara vector, a derivative of the Cartan current $\rv$, and the conformal vector of $\cF$ for which
$\psi_\alpha$ and $\psi^*_\alpha$ have conformal weights $1-\hgt\alpha$ and $\hgt\alpha$. Each term of
\eqref{mc:eq:Q} has $\Dn$-degree $0$, which implies that $G$ has conformal weight $1$ and $[L_0,Q_+]=0=[L_{-1},Q_+]$. The class of
$\omega$ is the conformal vector of $\cW$, and thus $\cW$ is a vertex operator algebra graded by conformal weight, with
\[
\cW=\bigoplus_{\Delta\ge0}\cW_\Delta,\qquad \cW_0=\mathbb C\ket0,\qquad \cW_+:=\bigoplus_{\Delta>0}\cW_\Delta .
\]
More generally, for $M\in\KL$ we put on $C(M)$
\begin{equation}\label{tf:eq:L0}
L_0:=\big(L_0^{\Sug}-\rv_{(0)}\big)\otimes1+1\otimes L_0^{\cF},\qquad L_{-1}:=L_{-1}^{\Sug}\otimes1+1\otimes T_{\cF},
\end{equation}
where $L_0^{\cF}$ is the grading of $\cF$ just described. These operators commute with $Q_+$ and induce the operators
$L_0$ and $L_{-1}$ of $\cW$ on $\Hp(M)$.

By \cite[Proposition~4.12.1]{Ara07}, $\cW$ is strongly generated by elements
$W_1,\dots,W_r$, where $W_i$ has conformal weight $d_i+1$. For $A\in\cW$ of conformal weight $\Delta_A$ we use the
Borcherds modes $A_{(n)}$ and the conformal modes $A(m):=A_{(m+\Delta_A-1)}$, so that $[L_0,A(m)]=-mA(m)$. In particular
\[
W_i(n)=(W_i)_{(n+d_i)},\qquad (W_i)_{(0)}=W_i(-d_i).
\]
Thus, the Borcherds zero mode $(W_i)_{(0)}$ raises the $L_0$-eigenvalue by $d_i$, while the mode $W_i(0)$ preserves it. By Lemma~\ref{mc:lem:C1basic}(a), for any weak $\cW$-module $Y$,
\begin{equation}\label{pre:eq:C1W}
C_1(Y)=\sum_{i=1}^r\sum_{n\ge1}(W_i)_{(-n)}Y .
\end{equation}
For a generalized $\cW$-module $N$ we have $W_i(n)N_{[h]}\subseteq N_{[h-n]}$, and, by the PBW theorem
\cite[Theorem~3.14.1]{Ara07},
\[
\Omega(N)=\{v\in N:\ W_i(n)v=0\ \text{for all } i \text{ and } n\geq1\}.
\]

Zhu's algebra $\Zh(\cW)$ acts on $\Omega(N)$ by zero modes \cite[Theorem~2.1.2]{Zhu96}, and
$\Zh(\cW)\cong\Zg$ \cite[Theorem~4.16.3(ii)]{Ara07}. We identify the two throughout, as in
\cite{Ara15a}. The characters of $\Zh(\cW)$ are the $\gamma_y$, $y\in\bh^*$, of
Section~\ref{pre:ss:lie}. For a character $\gamma$ let
\[
\Der_\gamma:=\{\tau:\Zg\to\mathbb C\ \text{linear}:\ \tau(zz')=\gamma(z)\tau(z')+\tau(z)\gamma(z')\},
\]
the tangent space of $\operatorname{Spec}\Zg$ at $\gamma$. Since $\Zg\cong S(\bh)^{\bW}$ is a polynomial algebra in $r$
variables by Chevalley's theorem \cite[Section~3.5]{Hum90}, we have $\dim\Der_\gamma=r$.

Let $U(\cW)=\bigoplus_{n\in\mathbb Z}U(\cW)_n$ be the current algebra, graded so that $W_i(n)$ has
degree $n$, and put $U(\cW)_{\ge0}=\bigoplus_{n\ge0}U(\cW)_n$ and $U(\cW)_{>0}=\bigoplus_{n>0}U(\cW)_n$.
A finite-dimensional $\Zg$-module $E$ is regarded as a $U(\cW)_{\ge0}$-module through
$U(\cW)_{\ge0}\to U(\cW)_0/\sum_{n>0}U(\cW)_{-n}U(\cW)_n=\Zh(\cW)$ \cite[Section~3.12]{Ara07}, so that $U(\cW)_{>0}$
acts by $0$. Put
\[
\Ind(E):=U(\cW)\otimes_{U(\cW)_{\ge0}}E,\qquad \bM(\gamma):=\Ind(\mathbb C_\gamma)\ \ \text{\cite[Section~5.1]{Ara07}}.
\]
Let $\bL(\gamma)$ be the unique simple quotient of $\bM(\gamma)$, and $\ket\gamma\in\bM(\gamma)$ the
canonical vector.

A vector $y$ of a $\cW$-module $N$ is a \emph{highest weight vector of weight $\gamma$} if $y\in\Omega(N)$ and $\Zg$ acts
on $y$ through $\gamma$. Equivalently, we have $A(m)y=0$ for all $A\in\cW$ and $m>0$, and the degree-zero modes act on $y$
through $\gamma$. A module generated by such a vector is a \emph{highest weight module}.

\begin{theorem}[{\cite[Section~5.1, Theorem~5.3.1, Proposition~5.6.4]{Ara07}}]\label{pre:hw}\leavevmode
\begin{enumerate}[label=\textup{(\alph*)}]
\item Let $E$ be a finite-dimensional $\Zg$-module, $N$ a weak $\cW$-module, and $f:E\to\Omega(N)$ a
$\Zg$-linear map. Then $f$ extends uniquely to a homomorphism $\Ind(E)\to N$. In particular, if
$v\in\Omega(N)$ and $zv=\gamma(z)v$ for all $z\in\Zg$, there is a homomorphism $\bM(\gamma)\to N$ with
$\ket\gamma\mapsto v$, and hence $U(\cW)v$ is a quotient of $\bM(\gamma)$. The functor $\Ind$ is right exact.
\item $\bM(\gamma)$ has a unique simple quotient $\bL(\gamma)$, and a unique maximal proper submodule $N(\gamma)$. We
have $\bL(\gamma)\cong\bL(\gamma')$ if and only if $\gamma=\gamma'$. The lowest weight $h$ of $\bM(\gamma)$ and of $\bL(\gamma)$
satisfies $\bM(\gamma)_{[h]}=\bL(\gamma)_{[h]}\cong\mathbb C_\gamma$ as $\Zg$-modules, and $L_0$ acts on
$\bM(\gamma)$ semisimply, with finite-dimensional eigenspaces.
\item Every simple lower-bounded generalized $\cW$-module with finite-dimensional generalized $L_0$-eigenspaces is
isomorphic to $\bL(\gamma)$ for a unique character $\gamma$.
\end{enumerate}
\end{theorem}

\noindent Part (a) is Frobenius reciprocity. By the PBW theorem \cite[Theorem~3.14.1]{Ara07}, $U(\cW)_{>0}$ lies in the
closure of the left ideal generated by the $W_i(n)$, $n>0$, and hence it kills $\Omega(N)$. Thus, $U(\cW)_{\ge0}$ acts on
$\Omega(N)$ through $\Zh(\cW)$, and $f$ is $U(\cW)_{\ge0}$-linear. Part (c) follows from (a) and (b). The lowest
weight space of such a module lies in $\Omega$, is finite-dimensional and $\Zg$-stable, and thus it contains a
$\Zg$-eigenvector, which generates the module. By \cite[Proposition~4.17.2]{Ara07}, the image of $L_0$ in $\Zh(\cW)=\Zg$ is
$\frac1{2\kappa}\Omega_{\bg}-\frac12\big(\kappa|\rv|^2-2\langle\rb,\rv\rangle\big)$, where $\Omega_{\bg}$ is the Casimir
element. Hence, the lowest weight of $\bM(\gamma_y)$ and of $\bL(\gamma_y)$ is
\begin{equation}\label{pre:eq:Delta}
\Delta_y=\frac{|y+\rb|^2-|\rb|^2}{2\kappa}-\frac\kappa2|\rv|^2+\langle\rb,\rv\rangle .
\end{equation}

Let $\theta$ be the anti-involution of the mode algebra with
$\theta(W_i(n))=(-1)^{d_i+1}W_i(-n)$ \cite[Section~5.5]{Ara07}. Let $N$ be a lower-bounded generalized $\cW$-module with finite-dimensional generalized $L_0$-eigenspaces. For instance, any module of finite length whose composition factors are quotients of Verma modules is of this kind.
Put $D(N):=\bigoplus_h(N_{[h]})^*$, with $\langle u\cdot f,m\rangle=\langle
f,\theta(u)m\rangle$. Lower boundedness guarantees that $W_i(n)f=0$ for
$n\gg0$, which implies that $D(N)$ is again a module of this kind. The construction of \cite{Ara07}
applies verbatim to the grading by generalized $L_0$-eigenvalues.

\begin{theorem}[{\cite[Section~5.5]{Ara07}}]\label{pre:dual}
$D$ is an exact contravariant functor on lower-bounded generalized $\cW$-modules with finite-dimensional generalized
$L_0$-eigenspaces, with $D\circ D\cong\mathrm{id}$. Since $\theta(L_0)=L_0$, we have $D(N)_{[h]}=(N_{[h]})^*$.
Moreover, we have the following.
\begin{enumerate}[label=\textup{(\alph*)}]
\item $D(\bL(\gamma_y))\cong\bL(\gamma_{-w_0y})$;
\item $D(\bM(\gamma_y))$ has a unique simple submodule. It is generated by the lowest weight space
$D(\bM(\gamma_y))_{[h]}$ and is isomorphic to $\bL(\gamma_{-w_0y})$.
\end{enumerate}
\end{theorem}

For a smooth $\mathfrak g$-module $M$ of level $k$ on which $D$ acts semisimply, let
$\Hm i(M):=H^i(M\otimes\mathcal F,Q_-)$. This is a weak $\cW$-module, graded by
$D$, and $W_i(n)$ raises the $D$-degree by $n$ \cite[Sections~6.5, 7]{Ara07}. A short exact sequence of such
$\mathfrak g$-modules gives a long exact sequence of weak $\cW$-modules, since
$M\mapsto M\otimes\mathcal F$ is exact. Let $e\in\bg_1$ be the element for which $\{e,2\rv,f\}$ is an
$\mathfrak{sl}_2$-triple \cite[Section~2.1]{Ara07}, and let $\bar\chi_-$ be the character $x\mapsto(e|x)$ of $\bnm$
\cite[Section~2.4]{Ara07}. For a $\bg$-module $X$ put
$\bar H_i(X):=H_i(\bnm,X\otimes\mathbb C_{\bar\chi_-})$ \cite[Section~2.5]{Ara07}. In particular
$\bar H_0(X)=X/(\ker\bar\chi^*_-)X$ is a space of coinvariants, where $\bar\chi^*_-:=-\bar\chi_-$,
extended to an algebra homomorphism $U(\bnm)\to\mathbb C$. If $X$ is free over
$U(\bnm)$, then $X\otimes\mathbb C_{\bar\chi_-}\cong X$ as $\bnm$-modules, and we have
\begin{equation}\label{ss:eq:freeH}
\bar H_i(U(\bnm)\otimes V)=0\ (i>0),\qquad \bar H_0(U(\bnm)\otimes V)\cong V
\end{equation}
for any vector space $V$ \cite[proof of Lemma~2.5.1]{Ara07}.

\begin{theorem}[{\cite[Section~7]{Ara07}}]\label{pre:minus}
Fix $\Lambda\in\mathfrak h^*_k$.
\begin{enumerate}[label=\textup{(\alph*)}]
\item $\Hm i(X)=0$ for $i\ne0$ and all $X\in\cO_k$ \cite[Theorem~7.6.1]{Ara07}, and thus $\Hm0$ is exact on $\cO_k$
\cite[Corollary~7.6.2]{Ara07}.
\item We have $\Hm0(M(\Lambda))\cong\bM(\gamma_{-w_0\bar\Lambda})$ \cite[Theorem~7.5.1]{Ara07} and
$\Hm0(M(\Lambda)^*)\cong D(\bM(\gamma_{\bar\Lambda}))$ \cite[Theorem~7.5.3]{Ara07}. Moreover,
$\Hm0(L(\Lambda))\cong\bL(\gamma_{-w_0\bar\Lambda})$ if $\bar\Lambda$ is anti-dominant, while $\Hm0(L(\Lambda))=0$
otherwise \cite[Theorem~7.6.3]{Ara07}. These isomorphisms match the top $D$-degree $\langle\Lambda,D\rangle$ with the
lowest weight space.
\item \emph{Tops} \cite[Section~7.2]{Ara07}. Let $M$ be a smooth
$\mathfrak g$-module of level $k$ on which $D$ acts semisimply with eigenvalues in $d_0-\mathbb Z_{\ge0}$. Then
$\Hm\bullet(M)$ is concentrated in $D$-degrees $\le d_0$, and there is an isomorphism
$\Hm0(M)_{d_0}\cong\bar H_0(M_{d_0})$, natural in $M$. Moreover, as $\Zg$-modules,
$\Hm0(M(\Lambda))_{\langle\Lambda,D\rangle}\cong\mathbb C_{\gamma_{-w_0\bar\Lambda}}$.
\end{enumerate}
\end{theorem}

For the ``$+$'' reduction $\Hp$ we have the following.

\begin{theorem}[{\cite[Section~9]{Ara07}}]\label{pre:plus}
Let $\Lambda\in\mathfrak h^*_k$.
\begin{enumerate}[label=\textup{(\alph*)}]
\item $H^i_+(M(\Lambda))=0$ for $i\ne0$, and $\operatorname{ch}\Hp(M(\Lambda))=\operatorname{ch}\bM(\gamma_{\bar\Lambda-\kappa\nu(\rv)})$.
Moreover $\Hp(M(\Lambda))$ is concentrated in $\Dn$-degrees $\langle\Lambda,\Dn\rangle-n$, $n\in\mathbb Z_{\ge0}$. Its part of top degree $\langle\Lambda,\Dn\rangle$ is spanned by $|\Lambda\rangle:=[v_\Lambda\otimes\one]$, and $\Zg$ acts on it
by $\gamma_{\bar\Lambda-\kappa\nu(\rv)}$ \cite[Propositions~9.2.1, 9.2.3]{Ara07}. In particular $|\Lambda\rangle$ is a highest weight
vector, since a conformal mode $A(m)$ of $\cW$ with $m>0$ raises the $\Dn$-degree by $m$.
\item Suppose that
\begin{equation}\label{pre:eq:383}
\langle\Lambda+\rho,\beta^\vee\rangle\notin\mathbb Z\qquad\text{for all }\beta=-\alpha+n\delta\text{ with }\alpha\in\bD_+
\text{ and }1\le n\le\hgt(\alpha)
\end{equation}
\cite[Section~9.1]{Ara07}. Then every weight in $W(\Lambda)\circ\Lambda$ satisfies \eqref{pre:eq:383}. Moreover
$H^i_+(Z)=0$ for $i\ne0$ and any $Z\in\cO_k$ all of whose \textup{(}local\textup{)} composition factors are of the
form $L(w\circ\Lambda)$, $w\in W(\Lambda)$, so that $\Hp$ is exact on such modules, and we have
\[
\Hp(L(w\circ\Lambda))\cong\bL(\gamma_{\overline{w\circ\Lambda}-\kappa\nu(\rv)})\qquad(w\in W(\Lambda))
\]
\cite[Theorems~9.1.3, 9.1.4, Remark~9.1.5(i)]{Ara07}.
\end{enumerate}
\end{theorem}

\begin{remark}\label{pre:rem:plus}
Let $\eta\in P$, $\cm\in\cP$ and $\Lambda=\eta-\kappa\nu(\cm)+k\Lambda_0$. For $\beta=\alpha+n\delta$,
\eqref{ss:eq:pair} and \eqref{ss:eq:nupair} give
$\langle\Lambda+\rho,\beta^\vee\rangle=\langle\eta+\rb,\alpha^\vee\rangle+\frac{2\kappa}{(\alpha|\alpha)}\big(n-\langle\alpha,\cm\rangle\big)$,
which is an integer if and only if $n=\langle\alpha,\cm\rangle$, as $\kappa\notin\mathbb Q$. For $\alpha\in-\bD_+$ we
have $\langle\alpha,\cm\rangle\le0$, and hence no root $-\alpha+n\delta$ with $\alpha\in\bD_+$ and $n\ge1$ is integral for
$\Lambda$, and $\Lambda$ satisfies \eqref{pre:eq:383}. Here $\eta$ need not be dominant. This applies to the weights
$\Lp$ of \eqref{pre:eq:Lp} and to the weights $\lambda+k\Lambda_0$, $\lambda\in P_+$, of the Weyl modules.
\end{remark}

The two reductions play different roles below. The ``$-$'' reduction sends Verma modules to Verma modules, and is used in Sections~\ref{pre:ss:T} and~\ref{sec:ss} for everything that concerns composition factors. The ``$+$'' reduction is the
one defined by the complex in which the strong generators $W_i$ are constructed, and it restricts to the
Drinfeld--Sokolov reduction of $\KL$. It is used in Sections~\ref{sec:C1} and~\ref{sec:DS} for everything that concerns $C_1$-cofiniteness and tensor structures. Whenever we apply Theorem~\ref{pre:plus}(b), condition
\eqref{pre:eq:383} is verified explicitly, either by Remark~\ref{pre:rem:plus} or by Lemma~\ref{l71:lem:factors}(a).

\subsection{The modules \texorpdfstring{$T_{\lambda,\cm}$}{T} and Feigin--Frenkel duality}\label{pre:ss:T}
For $\lambda\in P_+$ and $\cm\in\cP$ put
\begin{equation}\label{ss:eq:Theta}
A:=\lambda+\rb,\qquad B:=\cm+\rv\in\bh,\qquad \Theta_{\lambda,\cm}:=A-\kappa\,\nu(B)\in\bh^*,\qquad
\gamma_{\lambda,\cm}:=\gamma_{\Theta_{\lambda,\cm}-\rb}=\gamma_{\lambda-\kappa\nu(\cm+\rv)},
\end{equation}
and define
\begin{equation}\label{pre:eq:T}
T_{\lambda,\cm}:=\bL(\gamma_{\lambda,\cm}).
\end{equation}
Then $\langle A,\alpha^\vee\rangle\in\mathbb Z_{>0}$ and $\langle\alpha,B\rangle\in\mathbb Z_{>0}$ for
$\alpha\in\bD_+$, and the map $(\lambda,\cm)\mapsto(A,B)$ is injective. We also put
\begin{equation}\label{pre:eq:Lp}
\Lp=\Lp_{\lambda,\cm}:=\lambda-\kappa\nu(\cm)+k\Lambda_0\in\mathfrak h^*_k\qquad(\langle\Lp,D\rangle=0).
\end{equation}

\begin{proposition}\label{pre:T}
Let $(\lambda,\cm)\in P_+\times\cP$.
\begin{enumerate}[label=\textup{(\alph*)}]
\item $T_{\lambda,\cm}\cong\Hp\big(L(\Lp_{\lambda,\cm})\big)$. In particular $T_{\lambda,0}\cong\Hp(V_k(\lambda))$, and
$T_{0,0}=\cW$.
\item $T_{\lambda,\cm}$ is isomorphic to the twisted Drinfeld--Sokolov reduction $H^0_{DS,\cm}(V_k(\lambda))$ of
\cite[Section~2.1]{ArF}.
\item $T_{\lambda,\cm}$ is a simple ordinary $\cW$-module. Its lowest weight space is one-dimensional, $\Zg$ acts on
it by $\gamma_{\lambda,\cm}$, and its lowest weight is
\begin{equation}\label{pre:eq:hlm}
h_{\lambda,\cm}=\frac{(\lambda|\lambda+2\rb)}{2\kappa}-\langle\lambda,\rv\rangle+\frac{\kappa}{2}(\cm|\cm+2\rv)
-\langle\rb,\cm\rangle-\langle\lambda,\cm\rangle .
\end{equation}
In particular $h_{\lambda,\cm}-h_{\lambda,0}-h_{0,\cm}=-\langle\lambda,\cm\rangle$.
\end{enumerate}
\end{proposition}

\begin{proof}
(a) By Remark~\ref{pre:rem:plus}, $\Lp$ satisfies \eqref{pre:eq:383}, and Theorem~\ref{pre:plus}(b) gives
$\Hp(L(\Lp))\cong\bL(\gamma_\eta)$ with
$\eta=\lambda-\kappa\nu(\cm)-\kappa\nu(\rv)=\Theta_{\lambda,\cm}-\rb$. For $\cm=0$ we have
$L(\Lp)=L(\lambda+k\Lambda_0)=V_k(\lambda)$.

(b) \cite[Theorem~4.3]{ArF} states that $H^0_{DS,\cm}(V_k(\lambda))\cong\bL(\chi(\lambda-\kappa\cm))$, with $\cm$ regarded
as an element of $\bh^*$ via $\nu$. Here $\chi(\xi)=\mathrm{ev}_\xi\circ\Upsilon_{\rm Zhu}$, where
$\Upsilon_{\rm Zhu}:\Zh(\cW)\hookrightarrow S(\bh)$ is the injective algebra homomorphism induced by the Miura map
\cite[Section~4]{ArF}. For each $z$, $\chi(\xi)(z)$ is a polynomial function of $\xi$. Thus, $\xi\mapsto\chi(\xi)$ and
$\xi\mapsto\gamma_{\xi-\kappa\nu(\rv)}$ are algebraic families of characters of $\Zh(\cW)=\Zg$. For $\lambda\in P_+$ and
$\cm=0$ they agree, by (a) and Theorem~\ref{pre:hw}(b), and $P_+$ is Zariski dense in $\bh^*$. Therefore, we have
$\chi(\xi)=\gamma_{\xi-\kappa\nu(\rv)}$ for all $\xi$, in agreement with \cite[Section~4]{ArF}, and
$H^0_{DS,\cm}(V_k(\lambda))\cong\bL(\gamma_{\lambda-\kappa\nu(\cm)-\kappa\nu(\rv)})=T_{\lambda,\cm}$.

(c) The first two sentences are Theorem~\ref{pre:hw}(b). For the lowest weight, inserting
$y+\rb=A-\kappa\nu(B)$ into \eqref{pre:eq:Delta}, we get
\[
h_{\lambda,\cm}=\frac{|A|^2-|\rb|^2}{2\kappa}-\langle A,B\rangle+\frac\kappa2\big(|B|^2-|\rv|^2\big)+\langle\rb,\rv\rangle,
\]
which is \eqref{pre:eq:hlm}.
\end{proof}

Part (b) identifies our modules with those of \cite{ArF} and \cite{AFO}.

\begin{lemma}\label{ss:lem:Tfacts}
Let $(\lambda,\cm),(\lambda',\cm')\in P_+\times\cP$ with data $A,B$ and $A',B'$ as in \eqref{ss:eq:Theta}.
\begin{enumerate}[label=(\alph*)]
\item For $u\in\bW$, we have $uA-\kappa\nu(B)\in\bW\Theta_{\lambda',\cm'}$ if and only if $u=e$ and
$(\lambda,\cm)=(\lambda',\cm')$. In particular $T_{\lambda,\cm}\cong T_{\lambda',\cm'}$ if and only if
$(\lambda,\cm)=(\lambda',\cm')$.
\item $\langle\Theta_{\lambda,\cm},\alpha^\vee\rangle\notin\mathbb Q$ for all $\alpha\in\bD$. In particular
$\Theta_{\lambda,\cm}$ is regular.
\item $D(T_{\lambda,\cm})\cong T_{\lambda^*,\cm^*}$.
\end{enumerate}
\end{lemma}

\begin{proof}
(a) Suppose $v(A'-\kappa\nu(B'))=uA-\kappa\nu(B)$ with $v\in\bW$. Here $A,A',\nu(B),\nu(B')\in \bh^*_{\mathbb Q}$,
and Lemma~\ref{ss:lem:sep} gives $vA'=uA$ and $\nu(vB')=\nu(B)$, i.e.\ $vB'=B$. As $B,B'$ are regular dominant,
$v=e$ and $B'=B$. Then $A'=uA$ with $A,A'$ regular dominant, and we get $u=e$ and $A'=A$. The converse is clear.
The second sentence follows from Theorem~\ref{pre:hw}(b), Proposition~\ref{pre:T}, and the fact that $\gamma_y=\gamma_{y'}$
if and only if $y'+\rb\in\bW(y+\rb)$.

(b) By \eqref{ss:eq:nupair}, $\langle\Theta,\alpha^\vee\rangle=\langle A,\alpha^\vee\rangle-\kappa\frac{2}{(\alpha|\alpha)}\langle\alpha,B\rangle$,
where the first term is an integer and $\langle\alpha,B\rangle\in\mathbb Z\setminus\{0\}$.

(c) By Theorem~\ref{pre:dual}(a), $D(\bL(\gamma_y))\cong\bL(\gamma_{-w_0y})$ with $y=\Theta_{\lambda,\cm}-\rb$. Since
$w_0\rb=-\rb$ and $w_0\rv=-\rv$,
\[
-w_0y+\rb=-w_0(y+\rb)=-w_0A+\kappa\,\nu(w_0B)=(\lambda^*+\rb)-\kappa\nu(\cm^*+\rv)=\Theta_{\lambda^*,\cm^*}.\qedhere
\]
\end{proof}

\begin{definition}\label{ss:def:Lambda}
For $(\lambda,\cm)\in P_+\times\cP$ let $\Lambda=\Lambda_{\lambda,\cm}\in\mathfrak h^*$ be the weight of
level $k$ with $\langle\Lambda,D\rangle=0$ and
\[
\bar\Lambda:=-w_0\Theta_{\lambda,\cm}-\rb,\qquad\text{so that}\qquad \bar\Lambda+\rb=A^*-\kappa\nu(B^*),
\]
where $A^*:=-w_0A=\lambda^*+\rb$ and $B^*:=-w_0B=\cm^*+\rv$. Also $-w_0\bar\Lambda=\Theta_{\lambda,\cm}-\rb$,
which implies $\gamma_{-w_0\bar\Lambda}=\gamma_{\lambda,\cm}$.
\end{definition}

\begin{lemma}\label{ss:lem:introots}
Let $\Lambda=\Lambda_{\lambda,\cm}$. For $\alpha\in\bD$ put $\beta(\alpha):=\alpha+\langle\alpha,B^*\rangle\delta$.
\begin{enumerate}[label=(\alph*)]
\item $\Delta(\Lambda)=\{\beta(\alpha):\alpha\in\bD\}$ and $\Delta(\Lambda)_+=\{\beta(\alpha):\alpha\in\bD_+\}$.
The map $\alpha\mapsto\beta(\alpha)$ is additive, which implies that $\Delta(\Lambda)$ is a root system isomorphic to $\bD$
with simple roots $\beta_j:=\beta(\alpha_j)$. Moreover $\langle\Lambda+\rho,\beta(\alpha)^\vee\rangle=\langle A^*,\alpha^\vee\rangle$,
which implies that $\Lambda$ is regular dominant for $\Delta(\Lambda)$.
\item For $y\in\mathfrak h^*$ of level $\kappa$ put $z(y):=\bar y+\kappa\nu(B^*)\in\bh^*$. Then
$z(s_{\beta(\alpha)}y)=s_\alpha z(y)$, and we get an isomorphism of Coxeter systems $W(\Lambda)\to\bW$,
$w\mapsto\bar w$, with $s_{\beta_j}\mapsto s_j$ and $z(wy)=\bar w\,z(y)$. It preserves length and the
Bruhat order.
\item For $w\in W(\Lambda)$, we have $\overline{w\circ\Lambda}+\rb=\bar wA^*-\kappa\nu(B^*)$. In particular
$\langle\overline{w\circ\Lambda}+\rb,\alpha^\vee\rangle\notin\mathbb Q$ for all $\alpha\in\bD$, which implies that
$\overline{w\circ\Lambda}$ is anti-dominant.
\item For $w\in W(\Lambda)$, we have $\gamma_{-w_0\overline{w\circ\Lambda}}=\gamma_{uA-\kappa\nu(B)-\rb}$ with
$u:=w_0\bar ww_0$.
\end{enumerate}
\end{lemma}

\begin{proof}
(a) Let $\beta=\alpha+n\delta$. Since $\Lambda+\rho$ has level $\kappa$, \eqref{ss:eq:pair} and
\eqref{ss:eq:nupair} give
\[
\langle\Lambda+\rho,\beta^\vee\rangle=\langle A^*,\alpha^\vee\rangle-\kappa\langle\nu(B^*),\alpha^\vee\rangle+\tfrac{2n}{(\alpha|\alpha)}\kappa
=\langle A^*,\alpha^\vee\rangle+\kappa\,\tfrac{2}{(\alpha|\alpha)}\big(n-\langle\alpha,B^*\rangle\big).
\]
Since the first term is an integer and $\kappa\notin\mathbb Q$, we have $\beta\in\Delta(\Lambda)$ if and only if
$n=\langle\alpha,B^*\rangle$, and then the pairing equals $\langle A^*,\alpha^\vee\rangle$. As $B^*$ is
regular dominant, $\langle\alpha,B^*\rangle>0$ if and only if $\alpha\in\bD_+$, which implies that $\beta(\alpha)$ is positive if and only if
$\alpha\in\bD_+$. Additivity is clear, and hence the indecomposable elements of $\Delta(\Lambda)_+$ are the
$\beta_j$. Finally $\langle A^*,\alpha^\vee\rangle\in\mathbb Z_{>0}$ for $\alpha\in\bD_+$.

(b) Let $\beta=\beta(\alpha)$. By \eqref{ss:eq:pair} and \eqref{ss:eq:nupair}, we have
$\langle y,\beta^\vee\rangle=\langle z(y),\alpha^\vee\rangle$, which implies $z(s_\beta y)=s_\alpha z(y)$. Hence, $w\mapsto\bar w$ is
a surjective homomorphism $W(\Lambda)\to\bW$ with $s_{\beta_j}\mapsto s_j$. It is injective, since an element $t_xu$ of
the affine Weyl group acts on classical parts of level-$\kappa$ weights by $\bar y\mapsto u\bar y+\kappa\nu(x)$ and
$\kappa\neq0$. Since $s_{\beta_j}\mapsto s_j$, it is an isomorphism of Coxeter systems.

(c) Since $z(\Lambda+\rho)=A^*$, (b) gives
$\overline{w\circ\Lambda}+\rb=\overline{w(\Lambda+\rho)}=\bar wA^*-\kappa\nu(B^*)$. Its pairing with $\alpha^\vee$ is an
integer minus $\kappa\frac{2}{(\alpha|\alpha)}\langle\alpha,B^*\rangle\neq0$, hence irrational.

(d) $-w_0\overline{w\circ\Lambda}+\rb=-w_0(\overline{w\circ\Lambda}+\rb)=-w_0\bar wA^*+\kappa\,w_0\nu(B^*)$.
Now $-w_0\bar wA^*=w_0\bar ww_0A$ and $w_0\nu(B^*)=\nu(w_0B^*)=-\nu(B)$.
\end{proof}

\paragraph{Exactness for filtered modules.}
Let $X$ be a smooth level-$k$ module with a finite filtration $0=X_0\subset\cdots\subset X_m=X$
such that $X_j/X_{j-1}\in\cO_k$. Then $\Hm i(X)=0$ for $i\ne0$, and $\Hm0$ is exact on
short exact sequences of such modules. Indeed, the BRST complex is exact in its module argument
degree by degree, since its underlying spaces are obtained by tensoring with fixed ghost spaces.
Apply the long exact sequence to $0\to X_{j-1}\to X_j\to X_j/X_{j-1}\to0$.
Theorem~\ref{pre:minus}(a) gives vanishing off degree zero for the quotient, and induction gives
the same vanishing for $X_j$. Exactness follows from the long exact sequence.
This argument allows generalized Cartan weight spaces in $X$.

\begin{proposition}\label{ss:prop:linkage}
Let $(\lambda,\cm)\in P_+\times\cP$, $\Lambda=\Lambda_{\lambda,\cm}$ and $\gamma=\gamma_{\lambda,\cm}$.
\begin{enumerate}[label=(\alph*)]
\item $\bM(\gamma)\cong\Hm0(M(\Lambda))$.
\item Let $X$ be a smooth $\mathfrak g$-module of level $k$ on which $D$ acts semisimply, with a finite
filtration whose subquotients are among the
$L(w\circ\Lambda)$, $w\in W(\Lambda)$. Then $\Hm i(X)=0$ for $i\ne0$, the functor $\Hm0$ is exact on short exact
sequences of such modules, and $\Hm0(X)$ has the same length as $X$, with $L(w\circ\Lambda)$
contributing $\bL(\gamma_{uA-\kappa\nu(B)-\rb})$, $u=w_0\bar ww_0$. In particular $\Hm0(X)$ is a
lower-bounded generalized $\cW$-module with finite-dimensional generalized $L_0$-eigenspaces.
\item The Verma module $\bM(\gamma)$ has finite length. Up to isomorphism, its composition factors are
the modules $\bL(\gamma_{uA-\kappa\nu(B)-\rb})$ with $u\in\bW$. For distinct $u$ these modules are non-isomorphic,
although one of them may occur with multiplicity greater than $1$. The one with $u=e$ occurs exactly
once.
\item For $(\lambda',\cm')\in P_+\times\cP$, the multiplicity $[\bM(\gamma_{\lambda,\cm}):T_{\lambda',\cm'}]$ equals $1$
if $(\lambda',\cm')=(\lambda,\cm)$ and $0$ otherwise.
\end{enumerate}
\end{proposition}

\begin{proof}
(a) is Theorem~\ref{pre:minus}(b) together with Definition~\ref{ss:def:Lambda}.

(b) Each $L(w\circ\Lambda)$ lies in $\cO_k$, and we get $\Hm i(L(w\circ\Lambda))=0$ for $i\neq0$ by
Theorem~\ref{pre:minus}(a). Moreover $\Hm0(L(w\circ\Lambda))\cong\bL(\gamma_{-w_0\overline{w\circ\Lambda}})$ by
Theorem~\ref{pre:minus}(b) and Lemma~\ref{ss:lem:introots}(c). This is a nonzero simple module, equal to
$\bL(\gamma_{uA-\kappa\nu(B)-\rb})$ by Lemma~\ref{ss:lem:introots}(d). The long exact sequences of Section~\ref{pre:ss:W} and induction on the length of the filtration give the rest.

(c) By Lemma~\ref{ss:lem:introots}(a) and Theorem~\ref{pre:fiebig}, $M(\Lambda)$ has a composition series with factors
$L(w\circ\Lambda)$, $w\in W(\Lambda)$, and $L(\Lambda)$ occurs once. Apply (a) and (b). As $w$ runs over $W(\Lambda)$,
$u=w_0\bar ww_0$ runs over $\bW$ by Lemma~\ref{ss:lem:introots}(b). Modules with distinct $u$ are
non-isomorphic. Indeed, if $v(u'A-\kappa\nu(B))=uA-\kappa\nu(B)$, then Lemma~\ref{ss:lem:sep} gives $vB=B$, hence $v=e$, and then
$u'A=uA$, hence $u'=u$.

(d) By (c) and Proposition~\ref{pre:T}, $T_{\lambda',\cm'}$ is a composition factor if and only if
$\Theta_{\lambda',\cm'}\in\bW(uA-\kappa\nu(B))$ for some $u$. By Lemma~\ref{ss:lem:Tfacts}(a) this
happens if and only if $u=e$ and $(\lambda',\cm')=(\lambda,\cm)$.
\end{proof}

\begin{example}\label{pre:ex:vir}
Let $\bg=\mathfrak{sl}_2$. Then $\cW$ is the Virasoro vertex algebra of central charge $c=13-6t-6t^{-1}$ with $t=k+2$, and by
\eqref{pre:eq:hlm} we have $T_{a\varpi,\,b\check\varpi}\cong L(h_{b+1,a+1})$, where $h_{r,s}=\frac{(rt-s)^2-(t-1)^2}{4t}$
and $L(h)$ is the simple module of lowest weight $h$.
\end{example}

We recall the Feigin--Frenkel duality.

\begin{theorem}[{\cite{FF91}}, {\cite[Theorem~2.2]{ArF}}]\label{pre:FF}
There is an isomorphism of vertex algebras $\cW^k(\bg)\cong\cW^{\check k}(\Lg)$, compatible with the conformal
vectors, where $\check k$ is the dual level \eqref{pre:eq:dual}. Under it
\[
T^k_{\lambda,\cm}\cong{}^LT^{\check k}_{\cm,\lambda}\qquad(\lambda\in P_+,\ \cm\in\cP),
\]
where ${}^LT^{\check k}_{\cm,\lambda}$ denotes the module \eqref{pre:eq:T} for $(\Lg,\check k)$, with first label
$\cm$ and second label $\lambda$.
\end{theorem}

All notions introduced in Sections~\ref{pre:ss:C1}--\ref{pre:ss:tensor} and Section~\ref{pre:ss:W}, such as generalized modules, $C_1(M)$, highest weight vectors, Verma modules, intertwining operators and tensor products, are defined in terms of the vertex operator algebra
alone, which implies that they are preserved by the isomorphism of Theorem~\ref{pre:FF}, and any statement about $\cW^k(\bg)$-modules
proved for all simple Lie algebras and all irrational levels may be applied to $(\Lg,\check k)$ and transported back;
we refer to this as \emph{duality}. To use it we need to know how the isomorphism acts on highest weights. Let
$q:\bh^*\to\bh^*/\bW$ and $q':\bh\to\bh/\bW$ be the quotient maps. Through $\gamma_\eta\mapsto q(\eta+\rb)$,
characters of $\Zg$ are the points of $\bh^*/\bW$. Similarly, through $\check\gamma_{\eta'}\mapsto q'(\eta'+\rv)$,
characters of the center of $U(\Lg)$ are the points of $\bh/\bW$. The isomorphism of Theorem~\ref{pre:FF} induces an
isomorphism of Zhu's algebras, hence an isomorphism of varieties $\phi:\bh^*/\bW\to\bh/\bW$.

\begin{lemma}\label{mc:lem:dualityY}
For all $y\in\bh^*$,
\[
\phi\big(q(y)\big)=q'\big(-\kappa^{-1}\nu^{-1}(y)\big)=q'\big(-\check\kappa\,\check\nu(y)\big).
\]
In particular, for $A\in\bh^*$, $B\in\bh$ and $u\in\bW$,
$\phi\big(q(uA-\kappa\nu(B))\big)=q'\big(u^{-1}B-\check\kappa\check\nu(A)\big)$.
\end{lemma}

\begin{proof}
Let $A\in\rb+P_+$ and $B\in\rv+\cP$. By Theorem~\ref{pre:FF}, the module with highest weight $q(A-\kappa\nu(B))$
corresponds to the module with highest weight $q'(B-\check\kappa\check\nu(A))$, the roles of the two labels being
exchanged. By \eqref{pre:eq:dualnu}, we have $B-\check\kappa\check\nu(A)=-\kappa^{-1}\nu^{-1}\big(A-\kappa\nu(B)\big)$. Thus, the two
morphisms $\phi\circ q$ and $y\mapsto q'(-\kappa^{-1}\nu^{-1}(y))$ from $\bh^*$ to $\bh/\bW$ agree on the set of all
$A-\kappa\nu(B)$, which is Zariski dense, and hence they are equal. The last assertion follows from
$-\kappa^{-1}\nu^{-1}(uA-\kappa\nu(B))=B-\check\kappa\check\nu(uA)$ and the $\bW$-equivariance of $\check\nu$.
\end{proof}

We can now define the categories studied in this paper.
Let $\cC$ be the category of lower-bounded $C_1$-cofinite generalized $\cW$-modules, and let
$\Ofin$ be the category of generalized $\cW$-modules of finite length all of whose composition factors are
isomorphic to modules $T_{\lambda,\cm}$, $(\lambda,\cm)\in P_+\times\cP$.
Let $\OL\subset\Ofin$ (resp.\ $\OR\subset\Ofin$) be the full subcategory of finite direct sums of the modules
$T_{\lambda,0}$, $\lambda\in P_+$ (resp.\ $T_{0,\cm}$, $\cm\in\cP$).
By Theorem~\ref{pre:FF}, $\OR$ for $(\bg,k)$ is $\OL$ for $(\Lg,\check k)$, while $\cC$ and $\Ofin$ are the same
categories for both descriptions of the vertex algebra.

\subsection{Chiral differential operators and the equivariant \texorpdfstring{$\cW$}{W}-algebra}\label{pre:ss:cdo}
Let $G$ be the simply connected group with Lie algebra $\bg$, put $k_o:=-k-2h^\vee$, so that
$(k+h^\vee)+(k_o+h^\vee)=0$ and $k_o\notin\mathbb Q$, and let $U:=V^{k_o}(\bg)$. Let $\Dch=\Dch_{G,k}$ be the algebra
of chiral differential operators on $G$ at level $k$ \cite{AG02}, \cite{GMS01}, \cite[Section~5]{Ara18}. It is a conformal vertex algebra
containing $V^k(\bg)\otimes U$ as a conformal subalgebra, i.e.\ its conformal vector is the sum of the two Sugawara vectors, and since $k\notin\mathbb Q$ it decomposes as a $V^k(\bg)\otimes U$-module as
\begin{equation}\label{tf:eq:cdo}
\Dch=\bigoplus_{\lambda\in P_+}M_\lambda,\qquad M_\lambda\cong V_k(\lambda)\otimes U_\lambda,
\end{equation}
where $U_\lambda$ is the Weyl module of $U$ induced from $E_\lambda^*\cong E_{\lambda^*}$. In
\cite[Theorem~2.2]{CDN} the second action is normalized so that $U_\lambda$ is induced from $E_\lambda$,
which does not affect the arguments below. The subspace of conformal weight $0$ is the algebra $\cO(G)$ of regular functions on $G$,
with its Peter--Weyl decomposition.

The reduction $\Hp$ only involves the action of $V^k(\bg)$. Hence, $C(\Dch)=\Dch\otimes\cF$ is a vertex superalgebra on
which $Q_+=G_{(0)}$ acts as a derivation commuting with $U$, and
\begin{equation}\label{tf:eq:Df}
\cD_f:=\Hp(\Dch)=\bigoplus_{\lambda\in P_+}\Hp(M_\lambda),\qquad \Hp(M_\lambda)\cong T_{\lambda,0}\otimes U_\lambda,
\end{equation}
is a vertex algebra containing $\cW\otimes U$, called the \emph{equivariant $\cW$-algebra} \cite[Section~6]{Ara18},
\cite[Theorem~2.2]{CDN}.

\begin{theorem}[{\cite[Section~6]{Ara18}}, see also {\cite[Theorem~2.2]{CDN}}]\label{pre:Dfsimple}
The vertex algebra $\cD_f$ is simple.
\end{theorem}

\noindent In \cite{Ara18} the vertex algebra $\cD_f$ is denoted by $\mathbf W^\kappa_{G,f}$, and its simplicity is stated,
for any level, after \cite[(51)]{Ara18}. The associated scheme of $\cD_f$ is the equivariant Slodowy slice
$G\times\cS_f$, where $\cS_f$ is the Slodowy slice of $f$. This is a smooth symplectic variety, and simplicity follows
from the criterion \cite[Theorem~2.2]{Ara18} of \cite{AMor}.

%======================================================================
\section{\texorpdfstring{$C_1$}{C1}-cofiniteness and maximality}\label{sec:C1}

In this section we prove Theorem~\ref{intro:thmI}. In Theorem~\ref{mc:cor:main} we show that the module $T_{\lambda,\cm}$ is the maximal $C_1$-cofinite quotient
of its Verma module. In Theorem~\ref{l71:thm:B} and Corollary~\ref{l71:cor:classes} we show that for a large class of characters $\gamma$, including all
characters for $\bg=\mathfrak{sl}_2$, the simple module $\bL(\gamma)$ is $C_1$-cofinite only if it is some $T_{\lambda,\cm}$.
We also determine the intertwining operators of type
$\binom{\bL(\gamma)}{T_{\lambda,0}\ T_{0,\cm}}$ in Theorem~\ref{fr:thm:main} and Proposition~\ref{fr:prop:anytarget}. Once
the tensor structure is available, this gives the fusion rule $T_{\lambda,0}\boxtimes T_{0,\cm}\cong T_{\lambda,\cm}$
in Corollary~\ref{fr:cor:main}.

The argument is organized as follows. In Section~\ref{h21:sec:results} we treat the case $\cm=0$, where $T_{\lambda,0}/C_1(T_{\lambda,0})\cong E_\lambda$. For general $(\lambda,\cm)$ we first show
in Section~\ref{mc:sec:structure} that maximality is equivalent to the following two conditions. Condition \textup{(C)} says that $T_{\lambda,\cm}$ is
$C_1$-cofinite, and condition \textup{(D$_j$)} says that none of the $r$ length-two quotients $Y_1,\dots,Y_r$ of the Verma module is
$C_1$-cofinite. Condition \textup{(D$_j$)} is proved in Sections~\ref{mc:ss:plusmodel}--\ref{mc:ss:main} by means of a
\emph{detector}. This is, for a quotient $Z$ of an affine Verma module $M$, a map from $\Hp(Z)$ to the Whittaker coinvariants
of $Z$ which kills $C_1$ of the image of $\Hp(M)$ and intertwines the zero modes $(W_i)_{(0)}$ with the action of the
centralizer $\bg^f$. Condition \textup{(C)} is proved in Section~\ref{mc:ss:C}. The spectral flow that defines $T_{\lambda,\cm}$ is a twist by Li's $\Delta$-operator, which turns the
vertex operator of the BRST complex into a nonzero intertwining operator of type
$\binom{T_{\lambda,\cm}}{T_{\lambda,0}\ T_{0,\cm}}$, and Miyamoto's theorem applies. The results of Section~\ref{l71:sec:star} on other simple $C_1$-cofinite modules are obtained by applying the detector in the direction of each simple
root. Finally, in Section~\ref{fr:sec:FZ} we bound the spaces of intertwining operators by Frenkel--Zhu bimodules, which are
computed with the theorem on Zhu's algebras and Kostant's Whittaker modules.

\subsection{The \texorpdfstring{$C_1$}{C1}-quotient of \texorpdfstring{$T_{\lambda,0}$}{T(lambda,0)}}\label{h21:sec:results}
In this subsection only, the level $k$ may be any complex number different from $-h^\vee$. For $\lambda\in P_+$ let
$V_k(\lambda)$ be the Weyl module of Section~\ref{pre:ss:KL} and put
\[
T_\lambda:=\Hp(V_k(\lambda)).
\]
If $k\notin\mathbb Q$, then $T_\lambda=T_{\lambda,0}$ by Proposition~\ref{pre:T}(a).

\begin{theorem}\label{h21:thm:main}
Let $\lambda\in P_+$. There is a surjection $\pi:T_\lambda\to E_\lambda$ with $\pi(C_1(T_\lambda))=0$,
and a graded subspace $U\subset T_\lambda$ such that $\pi|_U:U\to E_\lambda$ is bijective and
\[
T_\lambda=U\oplus C_1(T_\lambda).
\]
In particular $T_\lambda/C_1(T_\lambda)\cong E_\lambda$, and $T_\lambda$ is $C_1$-cofinite.
\end{theorem}

We use \cite{Ara15b}, specialized to the principal nilpotent $f$,
and we record its notation here. The good grading is the principal grading, which is even, and we have $\n=\m=\bnp$. Let $N$ be
the unipotent group with Lie algebra $\n$. We also write $\nu:\bg\to\bg^*$ for the isomorphism induced by
$(\cdot|\cdot)$, and put $\bar\chi_+:=\nu(f)$, so that $\bar\chi_+(x)=(f|x)$ is a character of $\n$. Let
$\cS:=\bar\chi_++\nu(\bg^e)\subset\bg^*$ be the Slodowy slice and $\cS_\infty$ its arc space. Let $I\subset\C[\bg^*]$
be the ideal generated by the elements $x-\bar\chi_+(x)$, $x\in\m$, so that $\C[\bg^*]/I=\C[\bar\chi_++\m^\perp]$, and
let $I_\infty\subset\C[\bg^*_\infty]$ be its arc analogue.

Let $\mathbf{KL}_k$ be the category of $\mathfrak g$-modules of level $k$ on which $D$ acts semisimply with
finite-dimensional eigenspaces, the eigenvalues lying in finitely many cosets bounded in one direction, and let
$\mathbf{KL}_k^\Delta\subset\mathbf{KL}_k$ be the full subcategory of objects with a finite filtration by Weyl
modules. Both $V^k(\bg)=V_k(0)$ and $V_k(\lambda)$ are finitely generated objects of $\mathbf{KL}_k^\Delta$.

For $M\in\mathbf{KL}_k$, let $F^\bullet M$ be Li's filtration \cite{Li05} and $\Mb:=M/F^1M=M/C_2(M)$. This is a
Poisson module over $R_{V^k(\bg)}=\C[\bg^*]$ \cite[Section~2]{Ara15b}, with $\bar a\cdot\bar m=\overline{a_{(-1)}m}$ and
with $x\in\bg$ acting by $x_{(0)}$. Following \cite[Section~2]{Ara15b}, a \emph{compatible filtration} of $M$ is a
decreasing filtration $M=\Gamma^0M\supset\Gamma^1M\supset\cdots$ with $\bigcap_p\Gamma^pM=0$, stable under the
Hamiltonian, such that $a_{(n)}\Gamma^qM\subset\Gamma^{p+q-n-1}M$ for $a\in F^pV^k(\bg)$ and all $n$, and
$a_{(n)}\Gamma^qM\subset\Gamma^{p+q-n}M$ for $n\ge0$. Li's filtration is the finest compatible filtration.

Finally, $C(M)=M\otimes\cF$ denotes the BRST complex of Section~\ref{pre:ss:W}, so that $H^0(C(M))=\Hp(M)$ and
$H^0(C(V^k(\bg)))=\cW$. It is filtered by $\Gamma^pC(M):=\sum_{r+t=p}\Gamma^rM\otimes F^t\cF$. 
Throughout this subsection we take $\Gamma^\bullet X=F^\bullet X$ for $X=V^k(\bg),V_k(\lambda)$.
We use the ordinary Sugawara grading for the PBW calculation on affine modules.
On the BRST complex and its cohomology, conformal weight refers to the shifted Hamiltonian.
Li degree is a separate grading on the associated graded spaces.

Fix $\lambda\in P_+$. Put $M:=V_k(\lambda)$, $V:=V^k(\bg)$, $T:=T_\lambda=H^0(C(M))$, and
$\cW=H^0(C(V))$, with the induced filtrations
\[
\Gamma^pT:=\operatorname{im}\big(H^0(\Gamma^pC(M))\to T\big),\qquad
\Gamma^p\cW:=\operatorname{im}\big(H^0(\Gamma^pC(V))\to\cW\big).
\]
These are the filtrations of \cite[Section~4.5]{Ara15b}. For $x\in\Gamma^pT$ write $\sigma_p(x)$ for its class
in $\gr^pT:=\Gamma^pT/\Gamma^{p+1}T$, and similarly for $\cW$.

\begin{lemma}\label{h21:lem:grH}
Let $X\in\{V,M\}$ and $H:=H^0(C(X))$, with $\Gamma^pH$ the induced filtration.
\begin{enumerate}[label=(\alph*)]
\item $H^0(\Gamma^pC(X))\to H$ is injective, with image $\Gamma^pH$.
\item The symbol map induces isomorphisms $\gr^pH\cong H^0(\gr^p_\Gamma C(X))$.
\item For any conformal weight $\Delta$, $\Gamma^pH_\Delta=0$ for $p\gg0$.
\end{enumerate}
\end{lemma}

\begin{proof}
This is \cite[Proposition~4.5.1]{Ara15b} together with the first part of the proof of \cite[Proposition~4.5.4]{Ara15b}. Part (c) also uses \cite[Proposition~4.4.5(ii), Proposition~4.5.6]{Ara15b}.
\end{proof}

\begin{lemma}\label{h21:lem:prod}
\begin{enumerate}[label=(\alph*)]
\item $\gr\cW\cong\CSi$ as bigraded commutative algebras, graded by Li degree and conformal weight. The
product on $\gr\cW$ is induced by the $(-1)$-product. Moreover $\gr^0\cW\cong\CS$. In particular every
element of $\CSi$ of positive conformal weight and Li degree $p$ is $\sigma_p(A)$ for some
$A\in\Gamma^p\cW\cap\cW_+$.
\item For $A\in\Gamma^a\cW$ and $y\in\Gamma^bT$ we have $A_{(-1)}y\in\Gamma^{a+b}T$ and
$\sigma_{a+b}(A_{(-1)}y)=\sigma_a(A)\cdot\sigma_b(y)$, where the product is the $\CSi$-module structure
of \cite[Theorem~4.4.3]{Ara15b}, transported by Lemma~\ref{h21:lem:grH}(b).
\end{enumerate}
\end{lemma}

\begin{proof}
(a) Apply Lemma~\ref{h21:lem:grH}(b) to $X=V$ and use \cite[Theorem~4.4.3]{Ara15b}. The Li-degree-zero part of
$\CSi$ is $\CS$.

(b) By the property of Li's filtrations recalled above and
$(u\otimes\phi)_{(n)}(m\otimes\phi')=\sum_j u_{(j)}m\otimes\phi_{(n-j-1)}\phi'$, we have
$\Gamma^aC(V)_{(-1)}\Gamma^bC(M)\subset\Gamma^{a+b}C(M)$, and on associated graded spaces the $(-1)$-product
induces the module structure of \cite[Theorem~4.4.3]{Ara15b}. Let $\tilde A\in\Gamma^aC(V)$ and
$\tilde y\in\Gamma^bC(M)$ be cocycles representing $A$ and $y$. Since the differential is a derivation of
all $n$-th products, $\tilde A_{(-1)}\tilde y$ is a cocycle in $\Gamma^{a+b}C(M)$ representing $A_{(-1)}y$.
Its symbol is the product of the symbols.
\end{proof}

\begin{lemma}\label{h21:lem:deg0}
\begin{enumerate}[label=(\alph*)]
\item $\Mb\cong\C[\bg^*]\otimes E_\lambda$ as $\C[\bg^*]$-modules. The element $x\in\bg$ acts by the
adjoint action on $\C[\bg^*]=S(\bg)$ and the given action on $E_\lambda$.
\item $(\Mb/I\Mb)^{\n}\cong\CS\otimes E_\lambda$ as $\CS$-modules, where $\CS=(\C[\bg^*]/I)^{\n}$.
\item $\gr^0T\cong\CS\otimes E_\lambda$ as modules over $\gr^0\cW=\CS$, and $\gr T=\CSi\cdot\gr^0T$.
\end{enumerate}
\end{lemma}

\begin{proof}
(a) As a vector space $M=U(\bg\otimes t^{-1}\C[t^{-1}])\otimes E_\lambda$. For $x\in\bg$ and $n\ge2$ we
have $x(-n)=\frac1{(n-1)!}(\partial^{n-2}x)_{(-2)}$, with $\partial$ the translation operator, and we have
$\sum_{n\ge2}(\bg\otimes t^{-n})M\subset C_2(M)$. Since $\bg\otimes t^{-2}\C[t^{-1}]$ is an ideal of
$\bg\otimes t^{-1}\C[t^{-1}]$ with abelian quotient $\bg\otimes t^{-1}$, the quotient
$M/\sum_{n\ge2}(\bg\otimes t^{-n})M$ is $S(\bg\otimes t^{-1})\otimes E_\lambda$. It follows that $\Mb$ is a quotient of
$\C[\bg^*]\otimes E_\lambda$, and $\gr_FM$ is a quotient of
$\C[\bg^*_\infty]\otimes_{\C[\bg^*]}\Mb$, hence of $\C[\bg^*_\infty]\otimes E_\lambda$. Indeed,
$\gr_FM$ is generated by $\gr^0_FM=\Mb$ over $\gr_FV=\C[\bg^*_\infty]$, by the definition of Li's
filtration. For this comparison use the affine degree, normalized to be zero on $E_\lambda$,
with $x(-n)$ of degree $n$. The Li filtration is homogeneous and finite in each such degree:
a product of Li degree at least $p$ has affine degree at least $p$.
By the PBW theorem, $\C[\bg^*_\infty]\otimes E_\lambda$ and $M$ have the same character,
with finite-dimensional graded pieces, and $\gr_FM$ has the same character as $M$. Thus, these
surjections are isomorphisms, and in Li degree zero
$\Mb\cong\C[\bg^*]\otimes E_\lambda$. The action of $x\in\bg$ is $x_{(0)}=x(0)$, which acts as stated
since $[x(0),y(-1)]=[x,y](-1)$.

(b) By (a), $\Mb/I\Mb=\C[\bar\chi_++\m^\perp]\otimes E_\lambda$ with $\n$ acting diagonally. This action
is the differential of the diagonal algebraic $N$-action induced by the coadjoint action on
$\bar\chi_++\m^\perp$ and the representation on $E_\lambda$. Indeed, $N$ preserves this affine subspace
because $\bar\chi_+|_{\m}$ is a character and $\m=\n$. By
\cite[Proposition~3.4.1]{Ara15b}, due to Kostant \cite{Kos78} for principal $f$, the coadjoint action map
$N\times\cS\to\bar\chi_++\m^\perp$ is an isomorphism, with $N$ acting by left translation on the first
factor. View elements as $E_\lambda$-valued regular functions $F(g,s)$, where invariance means
$F(ug,s)=u\cdot F(g,s)$ for $u\in N$. Then $F\mapsto\big(s\mapsto F(1,s)\big)$ is a $\CS$-linear bijection
onto $\CS\otimes E_\lambda$, with inverse $\phi\mapsto\big((g,s)\mapsto g\cdot\phi(s)\big)$. For $N$
unipotent, $\n$-invariants and $N$-invariants coincide. The case $E_\lambda=\C$ gives
$(\C[\bg^*]/I)^{\n}=\CS$.

(c) By Lemma~\ref{h21:lem:grH}(b) and \cite[Theorem~4.4.3]{Ara15b},
$\gr^0T\cong H^0(C(M)/\Gamma^1C(M))\cong(\Mb/I\Mb)^{\n}$, and the module structures agree by
Lemma~\ref{h21:lem:prod}(b). It remains to apply (b). The second statement is \cite[Proposition~4.4.4]{Ara15b}.
\end{proof}

\begin{proof}[Proof of Theorem~\ref{h21:thm:main}]
Let $\CS_+$ be the ideal of elements of positive conformal weight. Since $\CS$ is a polynomial ring in
generators of conformal weights $d_i+1\ge2$, $\CS/\CS_+=\C$, and hence by Lemma~\ref{h21:lem:deg0}(c)
$\gr^0T/\CS_+\gr^0T\cong E_\lambda$. Define
\[
\pi:\ T\twoheadrightarrow T/\Gamma^1T=\gr^0T\twoheadrightarrow\gr^0T/\CS_+\gr^0T=E_\lambda .
\]
We show $\ker\pi=C_1(T)$. Then any graded complement $U$ of $C_1(T)$ has the stated properties.

Let $A\in\cW_+$ and $y\in T$. By Lemma~\ref{h21:lem:prod}(b), $\sigma_0(A_{(-1)}y)=\sigma_0(A)\,\sigma_0(y)$,
and $\sigma_0(A)\in\CS_+$, which implies $C_1(T)\subset\ker\pi$.

Conversely, let $x\in\Gamma^pT_\Delta$, with $\sigma_0(x)\in\CS_+\gr^0T$ if $p=0$. Then
$\sigma_p(x)=\sum_ks_k\,\sigma_0(y_k)$ with $y_k\in T$ and $s_k\in\CSi$ homogeneous of Li degree $p$ and
positive conformal weight. This holds for $p=0$ by assumption, and for $p\ge1$ by Lemma~\ref{h21:lem:deg0}(c), since
elements of $\CSi$ of positive Li degree have positive conformal weight. By Lemma~\ref{h21:lem:prod}(a)
choose $A_k\in\Gamma^p\cW\cap\cW_+$ with $\sigma_p(A_k)=s_k$. By Lemma~\ref{h21:lem:prod}(b),
\[
x-\sum_k(A_k)_{(-1)}y_k\in\Gamma^{p+1}T_\Delta ,
\]
and $(A_k)_{(-1)}y_k\in C_1(T)$. We get $\ker\pi\cap T_\Delta\subset C_1(T)+\Gamma^1T_\Delta$ and
$\Gamma^pT_\Delta\subset C_1(T)+\Gamma^{p+1}T_\Delta$ for $p\ge1$. Since $\Gamma^pT_\Delta=0$ for $p\gg0$ by Lemma~\ref{h21:lem:grH}(c), we have $\ker\pi\subset C_1(T)$.
\end{proof}

\begin{remark}
The proof does not use $k\notin\mathbb Q$. For a non-principal nilpotent $f$ the same strategy should
work, since the results of \cite{Ara15b} hold for any $k$ and any $f$ and \cite[Proposition~3.4.1]{Ara15b} holds in general.
However, for non-even good gradings we have $\n\neq\m$ and the complex also contains the neutral system for $\bg_{1/2}$
\cite{KW04}, whose fields are even (symplectic bosons), so we do not carry out the details. The statement for all $(k,f)$ is
\cite[Proposition~4.1]{CDN}. There $C_1$-cofiniteness of $H^0_{DS,f}(V_k(\lambda))$, $\lambda\in P_+$, is stated for all
levels and all nilpotents $f$, and its proof, a spectral sequence argument for the BRST complex, identifies the
$C_1$-quotient with $E_\lambda$ as a vector space. For simply-laced $\bg$ the same paper derives $C_1$-cofiniteness of all
$T^k_{\lambda,\check\mu}$ at irrational level from this, via intertwining operators
\cite[Proposition~4.4]{CDN}.
\end{remark}

\subsection{The Verma module \texorpdfstring{$\bM(\gamma_{\lambda,\cm})$}{M(gamma)} and the reduction to length-two quotients}\label{mc:sec:structure}
From now on $k\notin\mathbb Q$. Fix $(\lambda,\cm)\in P_+\times\cP$, and let
\[
A=\lambda+\rb,\qquad B=\cm+\rv,\qquad \Theta=\Theta_{\lambda,\cm}=A-\kappa\nu(B),\qquad \gamma=\gamma_{\lambda,\cm}
\]
be as in \eqref{ss:eq:Theta}. For $u\in\bW$ put
\[
\bL_u:=\bL(\gamma_{uA-\kappa\nu(B)-\rb}),\qquad T:=\bL_e=T_{\lambda,\cm},\qquad S_j:=\bL_{s_j}\ (1\le j\le r).
\]
By Proposition~\ref{ss:prop:linkage}(c), the modules $\bL_u$, $u\in\bW$, are pairwise non-isomorphic, and they are, up
to isomorphism, the composition factors of $\bM(\gamma)$. Let $\Lambda=\Lambda_{\lambda,\cm}$ be the affine weight of
Definition~\ref{ss:def:Lambda}, with the integral simple roots $\beta_1,\dots,\beta_r$ of Lemma~\ref{ss:lem:introots}, so that $\bM(\gamma)\cong\Hm0(M(\Lambda))$. For $j\in\{1,\dots,r\}$ let $j^*$ be defined by $\alpha_{j^*}=-w_0\alpha_j$.

\begin{proposition}\label{mc:prop:structure}
\begin{enumerate}[label=(\alph*)]
\item Every composition factor of $\bM(\gamma)$ is isomorphic to some $\bL_u$, $u\in\bW$. Moreover, we have
$[\bM(\gamma):T]=1$ and $[\bM(\gamma):S_j]=1$ for $1\le j\le r$.
\item Let $N(\gamma)$ be the maximal submodule of $\bM(\gamma)$ and $\rad N(\gamma)$ the intersection
of the maximal submodules of $N(\gamma)$. Then $N(\gamma)$ is a sum of $r$ highest weight
submodules, and
\[
N(\gamma)/\rad N(\gamma)\cong S_1\oplus\dots\oplus S_r .
\]
\item For each $j$ there is exactly one submodule $K_j\subseteq N(\gamma)$ with $N(\gamma)/K_j\cong S_j$.
The $K_j$ are exactly the maximal submodules of $N(\gamma)$, and any submodule
$N'\subsetneq N(\gamma)$ is contained in some $K_j$.
\item $Y_j:=\bM(\gamma)/K_j$ is a highest weight module of length two, with head $T$ and socle $S_j$.
Every quotient of $\bM(\gamma)$ of length two is isomorphic to exactly one of $Y_1,\dots,Y_r$.
\end{enumerate}
\end{proposition}

\begin{proof}
We use the following elementary fact. If a module $N$ of finite length is a sum $V_1+\dots+V_r$, where $V_j$ has a
simple head $L_j$, the $L_j$ are pairwise non-isomorphic and $V_j\not\subseteq\sum_{i\neq j}V_i$, then
$N/\rad N\cong L_1\oplus\dots\oplus L_r$.

Let $\Lambda'$ be as in Theorem~\ref{pre:fiebig}. By Theorem~\ref{pre:fiebig}(a),(c), $N(\Lambda')=\sum_jM(s_{\beta'_j}\circ\Lambda')$
has finite length, and $[M(s_{\beta'_i}\circ\Lambda'):L(s_{\beta'_j}\circ\Lambda')]\neq0$ forces $s_{\beta'_i}\le s_{\beta'_j}$,
i.e.\ $i=j$. Therefore, we have
\begin{equation}\label{mc:eq:topN}
N(\Lambda')/\rad N(\Lambda')\cong\textstyle\bigoplus_{j=1}^rL(s_{\beta'_j}\circ\Lambda').
\end{equation}
By Lemma~\ref{ss:lem:introots}(a), this applies to $\Lambda'=\Lambda$ with simple roots $\beta_j$. By
Proposition~\ref{ss:prop:linkage}(b), $\Hm0$ is exact and preserves lengths on all modules occurring here, and sends
$L(w\circ\Lambda)$ to $\bL_{u(w)}$, where $u(w):=w_0\bar ww_0$ defines a bijection $W(\Lambda)\to\bW$. Note that $u(e)=e$ and $u(s_{\beta_j})=w_0s_jw_0=s_{j^*}$.

(a) Apply $\Hm0$ to $M(\Lambda)$ and use Theorem~\ref{pre:fiebig}(a), since $\bM(\gamma)\cong\Hm0(M(\Lambda))$ and the
$\bL_u$ are pairwise non-isomorphic.

(b) By exactness, $\Hm0(N(\Lambda))$ is the kernel of $\bM(\gamma)\twoheadrightarrow\Hm0(L(\Lambda))\cong T$, hence equals
$N(\gamma)$, and $N(\gamma)=\sum_jV_j$ with $V_j:=\Hm0(M(s_{\beta_j}\circ\Lambda))$, a Verma module with simple head
$\Hm0(L(s_{\beta_j}\circ\Lambda))\cong S_{j^*}$. As $\Hm0$ is exact and preserves lengths, the affine non-inclusions give
$V_j\not\subseteq\sum_{i\neq j}V_i$. Since $\bM(\gamma)$ has finite length by Proposition~\ref{ss:prop:linkage}(c), the fact above gives $N(\gamma)/\rad N(\gamma)\cong\bigoplus_jS_{j^*}=\bigoplus_iS_i$.

(c) A submodule $K\subseteq N(\gamma)$ with $N(\gamma)/K$ simple is maximal, and thus it contains
$\rad N(\gamma)$, and $K/\rad N(\gamma)$ is a submodule of $\bigoplus_iS_i$ with simple quotient. As this
semisimple module is multiplicity free, $K/\rad N(\gamma)=\bigoplus_{i\neq j}S_i$ for a unique $j$. Since
$N(\gamma)$ has finite length, any proper submodule lies in a maximal one.

(d) $Y_j$ is a quotient of $\bM(\gamma)$, hence a highest weight module with simple head $T$, and its
composition factors are $T$ and $N(\gamma)/K_j\cong S_j$. If $\bM(\gamma)/K$ has length two then
$K\subseteq N(\gamma)$ and $N(\gamma)/K$ is simple, which implies $K=K_j$ for some $j$ by (c). The socles $S_j$ are
pairwise non-isomorphic.
\end{proof}

\begin{theorem}\label{mc:thm:reduction}
The module $T=T_{\lambda,\cm}$ is the maximal $C_1$-cofinite quotient of $\bM(\gamma_{\lambda,\cm})$
in the sense of Definition~\ref{pre:def:max} if and only if
\begin{enumerate}[label=\textup{(\Alph*)}]
\item[\textup{(C)}] $T$ is $C_1$-cofinite, and
\item[\textup{(D$_j$)}] $Y_j$ is not $C_1$-cofinite, for each $j=1,\dots,r$.
\end{enumerate}
\end{theorem}

\begin{proof}
Condition (C) is part of both sides. By Proposition~\ref{mc:prop:structure}(c), any $N'\subsetneq N(\gamma)$ lies in some $K_j$, and hence $Y_j$ is a quotient of
$\bM(\gamma)/N'$, and we have $K_j\subsetneq N(\gamma)$ for each $j$. By Lemma~\ref{mc:lem:C1basic}(b), $\bM(\gamma)/N'$ is not
$C_1$-cofinite for all $N'\subsetneq N(\gamma)$ if and only if all (D$_j$) hold.
\end{proof}

\subsection{The \texorpdfstring{``$+$''}{plus} model}\label{mc:ss:plusmodel}
To detect \textup{(D$_j$)} we use the ``$+$'' reduction of a different affine weight, the weight
$\Lp=\Lp_{\lambda,\cm}=\lambda-\kappa\nu(\cm)+k\Lambda_0$ of \eqref{pre:eq:Lp}. Put
\[
\Mp:=M(\Lp),\qquad v:=v_{\Lp},\qquad \cm_j:=\langle\alpha_j,\cm\rangle\in\mathbb Z_{\ge0}.
\]

\begin{lemma}\label{mc:lem:plusroots}
\begin{enumerate}[label=(\alph*)]
\item $\Delta(\Lp)=\{\beta^+(\alpha):=\alpha+\langle\alpha,\cm\rangle\delta:\ \alpha\in\bD\}$. It is a root system
isomorphic to $\bD$ via $\alpha\mapsto\beta^+(\alpha)$, with positive roots $\beta^+(\alpha)$,
$\alpha\in\bD_+$, and simple roots $\beta^+_j=\alpha_j+\cm_j\delta$. Moreover
$\langle\Lp+\rho,\beta^+(\alpha)^\vee\rangle=\langle A,\alpha^\vee\rangle$, which implies that $\Lp$ is regular dominant.
\item There is an isomorphism of Coxeter systems $W(\Lp)\to\bW$, $w\mapsto\bar w$, with
$s_{\beta^+_j}\mapsto s_j$ and $\overline{w\circ\Lp}+\rb=\bar wA-\kappa\nu(\cm)$.
\item $\Hp(L(w\circ\Lp))\cong\bL_{\bar w}$ for $w\in W(\Lp)$. In particular $\Hp(L(\Lp))\cong T$ and
$\Hp(L(s_{\beta^+_j}\circ\Lp))\cong S_j$.
\end{enumerate}
\end{lemma}

\begin{proof}
(a) By \eqref{ss:eq:pair} and \eqref{ss:eq:nupair}, for $\beta=\alpha+n\delta$,
$\langle\Lp+\rho,\beta^\vee\rangle=\langle A,\alpha^\vee\rangle+\tfrac{2\kappa}{(\alpha|\alpha)}\big(n-\langle\alpha,\cm\rangle\big)$.
As $\langle A,\alpha^\vee\rangle\in\mathbb Z$ and $\kappa\notin\mathbb Q$, $\beta\in\Delta(\Lp)$ if and only if
$n=\langle\alpha,\cm\rangle$, and then the pairing is $\langle A,\alpha^\vee\rangle$. If $\alpha\in\bD_+$ then
$\langle\alpha,\cm\rangle\ge0$ and $\beta^+(\alpha)$ is positive. If $\alpha\in-\bD_+$ then
$\langle\alpha,\cm\rangle\le0$ and $\beta^+(\alpha)$ is negative. The map $\alpha\mapsto\beta^+(\alpha)$ is additive,
and $\langle A,\alpha^\vee\rangle>0$ for $\alpha\in\bD_+$.

(b) For $y$ of level $\kappa$ put $z(y):=\bar y+\kappa\nu(\cm)$. By \eqref{ss:eq:pair} and \eqref{ss:eq:nupair},
$\langle y,\beta^+(\alpha)^\vee\rangle=\langle z(y),\alpha^\vee\rangle$, and we get $z(s_{\beta^+(\alpha)}y)=s_\alpha z(y)$. The rest is
as in Lemma~\ref{ss:lem:introots}(b),(c), using $z(\Lp+\rho)=A$.

(c) By (a), no root $-\alpha+n\delta$ with $\alpha\in\bD_+$ and $n\ge1$ is integral for $\Lp$, which implies that $\Lp$ satisfies \eqref{pre:eq:383}, as noted in Remark~\ref{pre:rem:plus}. By Theorem~\ref{pre:plus}(b), $\Hp(L(w\circ\Lp))\cong\bL(\gamma_\eta)$ with
$\eta=\overline{w\circ\Lp}-\kappa\nu(\rv)$, and $\eta+\rb=\bar wA-\kappa\nu(\cm+\rv)=\bar wA-\kappa\nu(B)$ by (b).
\end{proof}

\begin{lemma}\label{mc:lem:Zj}
For each $j$ there is a unique submodule $K^+_j\subseteq N(\Lp)$ with
$N(\Lp)/K^+_j\cong L(s_{\beta^+_j}\circ\Lp)$. The module $Z_j:=\Mp/K^+_j$ has length two, with head
$L(\Lp)$ and socle $L(s_{\beta^+_j}\circ\Lp)$. The module $\Hp(Z_j)$ has length two, and it has the simple submodule $\Hp(N(\Lp)/K^+_j)$ isomorphic to $S_j$, with quotient isomorphic to $T$.
\end{lemma}

\begin{proof}
By Lemma~\ref{mc:lem:plusroots}(a), Theorem~\ref{pre:fiebig} applies to $\Lambda'=\Lp$, and hence \eqref{mc:eq:topN} holds for
$N(\Lp)$, and the proof of Proposition~\ref{mc:prop:structure}(c),(d) gives $K^+_j$ and the structure of $Z_j$. By Theorem~\ref{pre:plus}(b) and the proof of Lemma~\ref{mc:lem:plusroots}(c), the functor $\Hp$ is exact on modules whose composition factors are of the form $L(w\circ\Lp)$. Applying $\Hp$ and using Lemma~\ref{mc:lem:plusroots}(c), we get the last assertion.
\end{proof}

We use the ``$+$'' model, since $\Hp$ is defined through the BRST complex in which the strong generators $W_i$
are constructed.

\subsection{The \texorpdfstring{$C''$}{C''}-model of a Verma module}\label{gen:sec:model}
To relate $\Hp$ to $C_1$ we need representatives of cohomology classes on which the modes of the generators $W_i$ can
be controlled. For Verma modules they are provided by the subcomplex $C''$ of \cite[Section~4.8]{Ara07}, which we recall.

Throughout this subsection $\Lambda'\in\mathfrak h^*_k$ is arbitrary, $M:=M(\Lambda')$, $a:=\langle\Lambda',D\rangle$,
$Z$ is a quotient of $M$, $\bar v\in Z$ is the image of $v_{\Lambda'}$, and
\[
\ket{\Lambda'}_Z:=\bar v\otimes\one\in C(Z),\qquad \ket{\Lambda'}:=\ket{\Lambda'}_M .
\]
Since $D$ acts on $\cF$ with eigenvalues in $\mathbb Z_{\le0}$,
\begin{equation}\label{gen:eq:Dbound}
C(Z)=\bigoplus_{d\in a-\mathbb Z_{\ge0}}C(Z)_d .
\end{equation}
Fix a basis $\{J_a\}_{a\in\bI\sqcup\bD}$ of $\bg$, where $\bI=\{1,\dots,r\}$, $\{J_i\}_{i\in\bI}$ is a basis of $\bh$ and
$J_\alpha\in\bg_\alpha$ ($\alpha\in\bD$) are root vectors with $(J_\alpha|J_{-\alpha})=1$. Write
$[J_a,J_b]=\sum_dc^d_{a,b}J_d$, and $\bD_-:=-\bD_+$.

We recall the renormalized currents of \cite[Section~4.8]{Ara07}. For $a\in\bI\sqcup\bD$, let
\[
\widehat J_a(z)=J_a(z)-\sum_{\beta,\gamma\in\bD_+}c^\gamma_{a,\beta}\,{:}\psi_{-\beta}(z)\psi_\gamma(z){:}
=\sum_{n\in\mathbb Z}\widehat J_a(n)z^{-n-1},
\]
where $\psi_\gamma(z)=\sum_n\psi_\gamma(n)z^{-n-1}$ and $\psi_{-\beta}(z)=\sum_n\psi_{-\beta}(n)z^{-n}$
for $\beta,\gamma\in\bD_+$. We have
\begin{equation}\label{gen:eq:ghostpart}
\widehat J_a(n)=J_a(n)+g_a(n),
\end{equation}
where $g_a(n)$ acts only on the factor $\cF$, is a (normally ordered) quadratic expression in the
$\psi$'s, and has charge $0$. For $x=\sum_ax_aJ_a\in\bg$ we write $\widehat x(n):=\sum_ax_a\widehat J_a(n)$.

Let $C'\subset C_k$ (resp.\ $C''$) be the
vertex subalgebra generated by $\widehat J_\alpha(-1)\ket0,\psi_\alpha(-1)\ket0$ ($\alpha\in\bD_+$)
(resp.\ by $\widehat J_a(-1)\ket0$, $a\in\bI\sqcup\bD_-$, and $\psi_{-\alpha}(0)\ket0$,
$\alpha\in\bD_+$) \cite[Section~4.8]{Ara07}. Let
\begin{align*}
\cp&:=\operatorname{span}\{\widehat J_\alpha(n),\ \psi_\alpha(n):\ \alpha\in\bD_+,\ n\in\mathbb Z\},\\
\cpp&:=\operatorname{span}\{\widehat J_a(n),\ \psi_{-\alpha}(n):\ a\in\bI\sqcup\bD_-,\ \alpha\in\bD_+,\ n\in\mathbb Z\}\oplus\mathbb C\,\mathrm{id}.
\end{align*}
By \cite[Lemma 4.8.1]{Ara07} and the Clifford relations, $\cp$ and $\cpp$ are Lie superalgebras of
operators on $C_k$ and on any $C(Z)$. Indeed, all brackets of these modes are again in the span, the
central term in $[\widehat J_a(m),\widehat J_b(n)]$ being $(k+h^\vee)m(J_a|J_b)\delta_{m+n,0}$. We
use the subalgebras
\begin{align*}
\cp_-&:=\operatorname{span}\{\widehat J_\alpha(n),\ \psi_\alpha(n):\ \alpha\in\bD_+,\ n\le-1\},\\
\cpp_-&:=\operatorname{span}\{\widehat J_{-\alpha}(n)\ (n\le0),\ \widehat J_i(n)\ (i\in\bI,\ n\le-1),\ \psi_{-\alpha}(n)\ (n\le0):\ \alpha\in\bD_+\},\\
\cpp_{\ge0}&:=\operatorname{span}\{\widehat J_a(n),\ \psi_{-\alpha}(n):\ n\ge1\}\oplus\operatorname{span}\{\widehat J_i(0):i\in\bI\}\oplus\mathbb C\,\mathrm{id}.
\end{align*}
These are subalgebras. Indeed, a bracket of modes $m,n$ is a mode $m+n$, and the central term vanishes on
$\cp_-$ since $(J_\alpha|J_\beta)=0$ for $\alpha,\beta\in\bD_+$, and on $\cpp_-$, $\cpp_{\ge0}$
as $m+n=0$ with $m,n$ of the same sign forces $m=0$. As vector spaces, we have
$\cpp=\cpp_-\oplus\cpp_{\ge0}$.

By \cite[Theorem~4.8.5, Remark~4.8.6]{Ara07}, we have
$\cW\cong H^0(C'',Q_+)=\{c\in C'':\ \text{charge}(c)=0,\ Q_+c=0\}$, and we regard $\cW\subset C''$. The filtration $F$
of \cite[Section~4.9]{Ara07} is, on charge $0$,
\[
F_pC''^{\,0}=\bigoplus_{\nu:\ \langle\nu,\rv\rangle\ge-p}(C''^{\,0})^{\nu}\qquad(\nu\in\bh^*\text{ the $\bh$-weight}).
\]
By \cite[Proposition~4.12.1]{Ara07} the strong generators $W_1,\dots,W_r$ of $\cW$ can be chosen such that
$W_i\in F_{d_i}C''$ and $W_i-\widehat P_i(-1)\ket0\in F_{d_i-1}C''$, where $P_1,\dots,P_r$ is the basis of $\bg^f$ of
Section~\ref{pre:ss:lie}, and we fix such a choice.

By Section~\ref{pre:ss:W} and the definition of $\widehat J_a(z)$, we have
\[
(\widehat J_a(-1)\ket0)_{(n)}=\widehat J_a(n),\qquad (\psi_\alpha(-1)\ket0)_{(n)}=\psi_\alpha(n),\qquad
(\psi_{-\alpha}(0)\ket0)_{(n)}=\psi_{-\alpha}(n+1)
\]
for $a\in\bI\sqcup\bD$, $\alpha\in\bD_+$ and $n\in\mathbb Z$.

\begin{proposition}[{\cite[Proposition~4.8.3(i), Proposition~4.8.4, Lemma~4.8.2]{Ara07}}]\label{gen:I3}
With the notation above, the following hold.
\begin{enumerate}[label=\textup{(\alph*)}]
\item The map $U(\cp_-)\to C'$, $u\mapsto u\ket0$, is bijective, and $H^\bullet(C',Q_+)=\mathbb C[\ket0]$,
concentrated in charge $0$ \textup{(}see also \cite[15.2.6]{FBZ}\textup{)}.
\item For $\alpha\in\bD_+$ and $n\in\mathbb Z$, we have
$[Q_+,\psi_\alpha(n)]=\widehat J_\alpha(n)+\delta_{n,-1}(f|J_\alpha)$ and $[Q_+,\widehat J_\alpha(n)]=0$.
\item By the commutator formula \cite[Section~3.2]{Ara07} for $Q_+=G_{(0)}$, on any $C(Z)$
\[
[Q_+,A_{(n)}]=(Q_+A)_{(n)}\qquad(A\in C_k,\ n\in\mathbb Z).
\]
Moreover $Q_+C''\subseteq C''$ \cite[Section~4.8]{Ara07}.
\end{enumerate}
\end{proposition}

We put $C''_Z:=U(\cpp_-)\ket{\Lambda'}_Z\subseteq C(Z)$.

\begin{lemma}\label{gen:lem:vac}
\begin{enumerate}[label=(\alph*)]
\item For any $z\in Z$ and $y\in\bg$, we have $\widehat y(0)(z\otimes\one)=(y(0)z)\otimes\one$.
\item $\cpp_{\ge0}$ acts on $\ket{\Lambda'}_Z$ through the character $\widehat J_a(n),\psi_{-\alpha}(n)\mapsto0$
$(n\ge1)$, $\widehat J_i(0)\mapsto\Lambda'(J_i)$, $\mathrm{id}\mapsto1$. Also $\widehat J_\alpha(n)$ and $\psi_\alpha(n)$
annihilate $\ket{\Lambda'}_Z$ for $\alpha\in\bD_+$, $n\ge0$.
\item $Q_+\ket{\Lambda'}_Z=0$.
\end{enumerate}
\end{lemma}

\begin{proof}
First, in the notation of \eqref{gen:eq:ghostpart}, we have $g_a(n)\one=0$ for $n\ge0$. The $n$-th mode of
${:}\psi_{-\beta}(z)\psi_\gamma(z){:}$ is $\sum_m{:}\psi_{-\beta}(m)\psi_\gamma(n-m){:}$, and a normally
ordered product of two fermion modes kills $\one$ unless both are creation operators. By \eqref{gen:eq:fockvac} this requires $m\le0$ and $n-m\le-1$, which is impossible when $n\ge0$.

(a) $\widehat y(0)(z\otimes\one)=(y(0)z)\otimes\one+z\otimes g_y(0)\one=(y(0)z)\otimes\one$.

(b) For the bare parts, we have $J_a(n)\bar v=0$ for $n\ge1$, $J_\alpha(n)\bar v=0$ for
$\alpha\in\bD_+$, $n\ge0$, and $J_i(0)\bar v=\Lambda'(J_i)\bar v$. The ghost parts $g_a(n)$, $n\ge0$,
kill $\one$ as just shown, and the fermion modes in question kill $\one$ by \eqref{gen:eq:fockvac}.

(c) We use \eqref{mc:eq:Q}. The last sum kills $\ket{\Lambda'}_Z$ since $\psi_{-\alpha_i}(1)\one=0$. In the first sum,
$\psi_{-\alpha}(n)\one\neq0$ forces $n\le0$, and then $J_\alpha(-n)\bar v=0$. In the cubic sum
$c^\gamma_{\alpha,\beta}\ne0$ forces $\gamma=\alpha+\beta\notin\{\alpha,\beta\}$, and thus the three factors
pairwise anticommute. Such a product kills $\one$ unless all three are creation operators, i.e.\
$k,l\le0$ and $m\le-1$, which contradicts $k+l+m=0$.
\end{proof}

\begin{lemma}\label{gen:lem:pbw}
Let $\mathcal B'$ (resp.\ $\mathcal B''$) be the set of listed spanning elements of $\cp_-$
(resp.\ $\cpp_-$). They are linearly independent by the proof below, applied to monomials of length one, and hence they are bases. Fix total orders on them, and order
$\mathcal B'\sqcup\mathcal B''$ so that $\mathcal B'$ comes first.
\begin{enumerate}[label=(\alph*)]
\item The vectors $\ell_1\cdots\ell_s\ket{\Lambda'}$ with $\ell_1\le\dots\le\ell_s$ in
$\mathcal B'\sqcup\mathcal B''$, odd letters not repeated, form a basis of $C(M)$. Equivalently,
$U(\cp_-)\otimes U(\cpp_-)\to C(M)$, $u'\otimes u''\mapsto u'u''\ket{\Lambda'}$, is bijective.
\item $U(\cpp_-)\to C''_M$, $u\mapsto u\ket{\Lambda'}$, is bijective.
\end{enumerate}
\end{lemma}

\begin{proof}
Write $\cF\cong\Lambda(\mathcal C_F)$, where $\mathcal C_F$ is spanned by the fermionic creation operators, and filter $C(M)$ by the PBW degree and then by the exterior degree. Each letter acts on the
associated graded space $S(\mathfrak g_-)\otimes\Lambda(\mathcal C_F)$ as multiplication by its symbol, which implies that the ordered
monomials form a basis. This gives (a), and (b) follows from (a).
\end{proof}
\begin{lemma}\label{gen:lem:stab}
\begin{enumerate}[label=(\alph*)]
\item $C''_Z=U(\cpp)\ket{\Lambda'}_Z$, and $C''_Z$ has charge $\ge0$.
\item For any $A\in C''$ and $n\in\mathbb Z$, $A_{(n)}C''_Z\subseteq C''_Z$. In particular $C''_Z$ is
stable under all modes of all elements of $\cW\subset C''$.
\item $Q_+C''_Z\subseteq C''_Z$.
\end{enumerate}
\end{lemma}

\begin{proof}
(a) By PBW, $U(\cpp)=U(\cpp_-)U(\cpp_{\ge0})$, and by Lemma~\ref{gen:lem:vac}(b), $\cpp_{\ge0}$ acts on $\ket{\Lambda'}_Z$ by scalars. The generators of $\cpp_-$ have charge $0$ or $1$.

(b) Let $U''$ be the span of the generators $\widehat J_b(-1)\ket0$ ($b\in\bI\sqcup\bD_-$) and
$\psi_{-\beta}(0)\ket0$ ($\beta\in\bD_+$) of $C''$. By the mode identities above, any mode
$a_{(q)}$ of an element $a\in U''$ lies in $\cpp$. By definition \cite[Section~4.8]{Ara07}, $C''$ is spanned
by the vectors $\ell_1\cdots\ell_s\ket0$ with $s\ge0$, where each $\ell_t$ is a mode $a_{(q)}$
($q\in\mathbb Z$) of some $a\in U''$. Let $\mathcal S$ be the set of $A\in C''$ such that
\[
A_{(n)}x\in U(\cpp)\,x\qquad\text{for all }n\in\mathbb Z\text{ and all }x\in C(Z).
\]
It is a subspace, and $\ket0\in\mathcal S$ since $\ket0_{(n)}=\delta_{n,-1}\mathrm{id}$. Let
$B\in\mathcal S$, $a\in U''$, $q\in\mathbb Z$. By the Borcherds identity, $(a_{(q)}B)_{(n)}x$ is a
finite linear combination of the vectors $a_{(q-i)}B_{(n+i)}x$ and $B_{(q+n-i)}a_{(i)}x$, $i\ge0$. Each of them lies in
$U(\cpp)x$, the first since $B_{(n+i)}x\in U(\cpp)x$ and $a_{(q-i)}\in\cpp$, and the second as
$a_{(i)}x\in U(\cpp)x$ and $B\in\mathcal S$. It follows that $a_{(q)}B\in\mathcal S$. By induction on $s$,
each $\ell_1\cdots\ell_s\ket0$ lies in $\mathcal S$, and we get $\mathcal S=C''$. Now if $x\in C''_Z$ then
$A_{(n)}x\in U(\cpp)x\subseteq U(\cpp)\ket{\Lambda'}_Z=C''_Z$ by (a).

(c) $C''_Z$ is spanned by the vectors $\ell_1\cdots\ell_s\ket{\Lambda'}_Z$ with $\ell_t\in\mathcal B''$.
Each such $\ell_t$ is a mode $a_{(q)}$ of a generator $a\in U''$. Since $Q_+\ket{\Lambda'}_Z=0$ by Lemma~\ref{gen:lem:vac}(c) and $[Q_+,-]$ is a superderivation,
\[
Q_+(\ell_1\cdots\ell_s\ket{\Lambda'}_Z)=\sum_{t=1}^s\pm\,\ell_1\cdots\ell_{t-1}\,[Q_+,\ell_t]\,\ell_{t+1}\cdots\ell_s\ket{\Lambda'}_Z .
\]
By Proposition~\ref{gen:I3}(c), $[Q_+,a_{(q)}]=(Q_+a)_{(q)}$ with $Q_+a\in C''$, and thus each term lies in $C''_Z$, by (b) applied to $\ell_{t+1}\cdots\ell_s\ket{\Lambda'}_Z\in C''_Z$ and since $\ell_1,\dots,\ell_{t-1}\in\cpp_-$.
\end{proof}

Let $D$ act on $C_k$ with $D\ket0=0$. If $A\in C_k$ has $\bh$-weight $\nu$ and $D$-eigenvalue $-m$,
then on any $C(Z)$
\begin{equation}\label{gen:eq:shift}
A_{(n)}\ \text{maps}\ \bh\text{-weight }\zeta,\ D\text{-eigenvalue }d\ \text{ to }\ \bh\text{-weight }\zeta+\nu,\ D\text{-eigenvalue }d-m+n+1 .
\end{equation}
This holds for the generators. Indeed, $(J(-1)\ket0)_{(n)}=J(n)$ and $(\psi_\alpha(-1)\ket0)_{(n)}=\psi_\alpha(n)$
have $m=1$ and shift $D$ by $n$, $(\psi_{-\alpha}(0)\ket0)_{(n)}=\psi_{-\alpha}(n+1)$ has $m=0$ and
shifts $D$ by $n+1$, and $\ket0_{(n)}=\delta_{n,-1}\mathrm{id}$. It propagates to all of $C_k$ by the
Borcherds identity, since $(B_{(-p)}C)_{(n)}$ is a combination of
$B_{(-p-t)}C_{(n+t)}$ and $C_{(n-p-t)}B_{(t)}$, and both shift $D$ by
$-(m_B+m_C+p-1)+n+1$. If moreover $A$ has $L_0$-weight $\Delta$, i.e.\ $-\Dn A=\Delta A$, then
$m=\Delta+\langle\nu,\rv\rangle$.

\begin{lemma}\label{gen:lem:Wmodes}
Decompose $W_i=\sum_\nu W_i^\nu$ into $\bh$-weight components.
\begin{enumerate}[label=(\alph*)]
\item If $W_i^\nu\neq0$ then $\langle\nu,\rv\rangle\ge-d_i$, and
$\sum_{\langle\nu,\rv\rangle=-d_i}W_i^\nu=\widehat P_i(-1)\ket0$.
\item Let $Z$ be a quotient of $M$. On $C(Z)$, $(W_i)_{(0)}=\widehat P_i(0)+E_i$, where $\widehat P_i(0)$
preserves each $C(Z)_d$ and $E_i$ maps $C(Z)_d$ into $\bigoplus_{d'\le d-1}C(Z)_{d'}$.
\item For $n\ge1$, $(W_i)_{(-n)}$ maps $C(Z)_d$ into $\bigoplus_{d'\le d-n}C(Z)_{d'}$.
\end{enumerate}
\end{lemma}

\begin{proof}
(a) Recall that $W_i$ has charge $0$, $W_i\in F_{d_i}C''$ and $W_i-\widehat P_i(-1)\ket0\in F_{d_i-1}C''$. Since $P_i\in\bg_{-d_i}$ is a combination of the $f_\beta$ with
$\hgt\beta=d_i$, and $\widehat J_{-\beta}$ has $\bh$-weight $-\beta$, as its ghost part has the same weight, the vector $\widehat P_i(-1)\ket0$ is the sum of the components with $\langle\nu,\rv\rangle=-d_i$.

(b), (c) Each $W_i^\nu$ has $L_0$-weight $d_i+1$, as $\Dn$ commutes with $\bh$. By
\eqref{gen:eq:shift}, $(W_i^\nu)_{(n)}$ shifts $D$ by
$-(d_i+1+\langle\nu,\rv\rangle)+n+1=n-d_i-\langle\nu,\rv\rangle\le n$, with equality if and only if
$\langle\nu,\rv\rangle=-d_i$. For $n=0$ the components with equality add up to
$(\widehat P_i(-1)\ket0)_{(0)}=\widehat P_i(0)$ by (a), and all other components lower $D$. For
$n\le-1$ each component lowers $D$ by at least $-n$.
\end{proof}

\begin{definition}\label{gen:def:pi}
Let $Z$ be a quotient of $M$. By \eqref{gen:eq:Dbound}, let $\pi:C(Z)\to C(Z)_a$ be the projection along
$\bigoplus_{d<a}C(Z)_d$. Since $Z_{d}=0$ for $d>a$ and $\cF$ has $D$-eigenvalues $\le0$, we have
$C(Z)_a=Z_a\otimes\cF_0$, and by \eqref{gen:eq:F0} its charge-$0$ part is $Z_a\otimes\one$. We identify
$Z_a\otimes\one$ with $Z_a$, a $\bg$-module via $y\mapsto y(0)$.
\end{definition}

\begin{lemma}\label{gen:lem:pi}
Let $Z$ be a quotient of $M$ and $c\in C(Z)$ of charge $0$.
\begin{enumerate}[label=(\alph*)]
\item For all $i_1,\dots,i_m$, we have
$\pi\big((W_{i_1})_{(0)}\cdots(W_{i_m})_{(0)}c\big)=P_{i_1}\cdots P_{i_m}\cdot\pi(c)$.
\item For $n\ge1$, we have $\pi\big((W_i)_{(-n)}c\big)=0$.
\end{enumerate}
\end{lemma}

\begin{proof}
(a) Since $(W_i)_{(0)}$ preserves the charge, it suffices to treat $m=1$. Write $c=\pi(c)+c'$ with
$c'\in\bigoplus_{d<a}C(Z)_d$. By Lemma~\ref{gen:lem:Wmodes}(b), $(W_i)_{(0)}c'$ and $E_i\pi(c)$ lie in
$\bigoplus_{d<a}C(Z)_d$, while $\widehat P_i(0)\pi(c)\in C(Z)_a$. Since $\pi(c)\in Z_a\otimes\one$,
Lemma~\ref{gen:lem:vac}(a) gives $\widehat P_i(0)\pi(c)=P_i\cdot\pi(c)$.

(b) This follows from Lemma~\ref{gen:lem:Wmodes}(c) and \eqref{gen:eq:Dbound}.
\end{proof}

\begin{proposition}\label{gen:prop:model}
Let $\Lambda'\in\mathfrak h^*_k$, $M=M(\Lambda')$, $a=\langle\Lambda',D\rangle$ and
$C''_M=U(\cpp_-)\ket{\Lambda'}\subseteq C(M)$.
\begin{enumerate}[label=\textup{(\alph*)}]
\item $C''_M$ is a subcomplex of $C(M)$ of charge $\ge0$, stable under all modes of all elements of $\cW$. The inclusion
$C''_M\hookrightarrow C(M)$ induces an isomorphism of $\cW$-modules $H^\bullet(C''_M)\xrightarrow{\sim}H^\bullet_+(M)$,
and $H^0(C''_M)=Z^0(C''_M):=\{x\in C''_M:\ \mathrm{charge}(x)=0,\ Q_+x=0\}$. In particular each class in $\Hp(M)$ has
a unique representative in $Z^0(C''_M)$.
\item For $c\in C(M)$ of charge $0$, the component $\pi(c)$ of $D$-degree $a$ lies in $M_a\otimes\one\cong M_a$, and
$\pi\big((W_i)_{(0)}c\big)=P_i\cdot\pi(c)$, where $P_i$ acts on $M_a\cong\bar M(\bar\Lambda')$. Moreover $\pi$ vanishes
on the representatives in $Z^0(C''_M)$ of all elements of $C_1(\Hp(M))$.
\end{enumerate}
\end{proposition}

\begin{proof}
(a) The first sentence is Lemma~\ref{gen:lem:stab}. By Proposition~\ref{gen:I3}(a) let
$\phi:C'\xrightarrow{\sim}U(\cp_-)$ be the inverse of $u\mapsto u\ket0$, and define
\[
m_M:\ C'\otimes C''_M\longrightarrow C(M),\qquad c\otimes x\longmapsto\phi(c)\,x .
\]
By Lemma~\ref{gen:lem:pbw} it is bijective. We show that it is a map of complexes, where $C'\otimes C''_M$ carries the
differential $c\otimes x\mapsto Q_+c\otimes x+(-1)^{|c|}c\otimes Q_+x$, with $|c|$ the parity of $c$.

Since $u\mapsto u\ket0$ is injective, $U(\cp_-)$ acts faithfully on $C_k$, and we regard it as a subalgebra of
$\operatorname{End}(C_k)$. By Proposition~\ref{gen:I3}(b) the superderivation $[Q_+,-]$ of $\operatorname{End}(C_k)$ maps
the generators of $U(\cp_-)$ into $\cp_-+\mathbb C$, which implies that it preserves $U(\cp_-)$ and restricts to a superderivation
$\delta$ of $U(\cp_-)$. On $C(M)$ the two maps $u\mapsto[Q_+,u]$ and $u\mapsto\delta(u)$ from $U(\cp_-)$ to $\operatorname{End}(C(M))$ satisfy the same Leibniz rule and agree on generators, again by
Proposition~\ref{gen:I3}(b). Thus, we have $[Q_+,u]=\delta(u)$ on $C(M)$ for all $u\in U(\cp_-)$. As $Q_+\ket0=0$, we have
$Q_+(u\ket0)=\delta(u)\ket0$, i.e.\ $\phi(Q_+c)=\delta(\phi(c))$ for $c\in C'$. Therefore, for $c\in C'$ and
$x\in C''_M$,
\[
Q_+\big(\phi(c)x\big)=\delta(\phi(c))\,x+(-1)^{|c|}\phi(c)\,Q_+x=m_M\big(Q_+c\otimes x+(-1)^{|c|}c\otimes Q_+x\big).
\]
By the K\"unneth theorem and Proposition~\ref{gen:I3}(a),
$H^\bullet(C(M))\cong H^\bullet(C')\otimes H^\bullet(C''_M)=\mathbb C[\ket0]\otimes H^\bullet(C''_M)$. Since
$\phi(\ket0)=1$, the composite $H^\bullet(C''_M)\to H^\bullet(C(M))$ is the map induced by the inclusion
$x\mapsto m_M(\ket0\otimes x)=x$. This isomorphism is $\cW$-linear. Indeed, the modes of $\cW$ preserve $C''_M$ by Lemma~\ref{gen:lem:stab}(b), they commute with $Q_+$ since $[Q_+,A_{(n)}]=(Q_+A)_{(n)}=0$ for $A\in\cW$ by Proposition~\ref{gen:I3}(c), and they induce the $\cW$-action on $\Hp(M)$. Finally $C''_M$ has no elements
of charge $-1$, which implies that there are no coboundaries in charge $0$.

(b) The first two assertions are Definition~\ref{gen:def:pi} and Lemma~\ref{gen:lem:pi}(a). For the last one, identify
$\Hp(M)=Z^0(C''_M)$ by (a). Its elements have charge $0$, and by \eqref{pre:eq:C1W} and Lemma~\ref{gen:lem:pi}(b),
$\pi$ kills $C_1(\Hp(M))=\sum_i\sum_{n\ge1}(W_i)_{(-n)}Z^0(C''_M)$.
\end{proof}
\subsection{Whittaker coinvariants and the detector}\label{mc:sec:detector}
We now give a general way to show that $\Hp(Z)$ is not $C_1$-cofinite, for a quotient $Z$ of an affine Verma module.
The top projection $\pi$ of Proposition~\ref{gen:prop:model}(b) is only available on the complex $C''_M$ of the Verma
module itself. To pass to quotients we replace the $D$-top by a space of Whittaker coinvariants, which is right exact
in $Z$.

Define $\chi:\tg\to\mathbb C$ by
\begin{equation}\label{mc:eq:chi}
\chi(x(-n)):=-\delta_{n,1}(f|x)\qquad(x\in\bg,\ n\ge1).
\end{equation}
It is a character of the Lie algebra $\tg$, since there are no central terms, which gives $[\tg,\tg]\subseteq\bg\otimes t^{-2}\mathbb C[t^{-1}]$, and $\chi$ vanishes there. Since $f\in\bnm$, $(f|\bbm)=0$ for
$\bbm=\bnm\oplus\bh$, and hence $\chi$ vanishes on $\bbm\otimes t^{-1}\mathbb C[t^{-1}]$. For a $\mathfrak g$-module $Z$ put
\[
R_Z:=\operatorname{span}\{(X-\chi(X))z:\ X\in\tg,\ z\in Z\},\qquad \Phc(Z):=Z/R_Z
=\mathbb C_\chi\otimes_{U(\tg)}Z .
\]

\begin{lemma}\label{mc:lem:coinv}
\begin{enumerate}[label=(\alph*)]
\item For $y\in\bg^f$ the operator $y(0)$ preserves $R_Z$, which implies that $\bg^f$ acts on $\Phc(Z)$, and $\Phc$ is
a right exact functor to $\bg^f$-modules.
\item If $D$ and $\bh$ act semisimply on $Z$ (e.g.\ $Z\in\cO_k$), then $R_Z$ is graded for $\Dn=D+\rv$, and thus $\Phc(Z)$ is
$\Dn$-graded.
\item Let $\Lambda'\in\mathfrak h^*_k$, $M=M(\Lambda')$, $a=\langle\Lambda',D\rangle$. The composite
$M_a\hookrightarrow M\twoheadrightarrow\Phc(M)$ is an isomorphism of $\bg^f$-modules. Its inverse is
induced by $\tilde\varepsilon:M\to M_a$, $u\,m\mapsto\chi(u)\,m$ ($u\in U(\tg)$, $m\in M_a$), where
$\chi$ is extended to an algebra homomorphism $U(\tg)\to\mathbb C$. Under it the $\Dn$-grading becomes
the grading of $M_a\cong\bar M(\bar\Lambda')$ by $a+\langle\mathrm{wt},\rv\rangle$.
\item If $K\subseteq M$ is a submodule, then $\Phc(M/K)\cong M_a/\tilde\varepsilon(K)$.
\end{enumerate}
\end{lemma}

\begin{proof}
(a) For $x\in\bg$ and $n\ge1$ we have $[y(0),x(-n)]=[y,x](-n)\in\tg$ and
\[
\chi([y,x](-n))=-\delta_{n,1}(f|[y,x])=-\delta_{n,1}([f,y]|x)=0 .
\]
For $X\in\tg$, we have
\[
y(0)(X-\chi(X))z=(X-\chi(X))\,y(0)z+\big([y(0),X]-\chi([y(0),X])\big)z\in R_Z .
\]
Right exactness is that of $\mathbb C_\chi\otimes_{U(\tg)}-$.

(b) Let $X\in\bg_\alpha\otimes t^{-n}$ or $X\in\bh\otimes t^{-n}$. It has $\Dn$-degree $-n+\hgt(\alpha)$
(resp.\ $-n$). If $\chi(X)\neq0$ then $n=1$ and $\alpha$ is simple, as $f$ is a combination of the $f_i$, and hence $X$ has $\Dn$-degree $0$. Therefore,
for homogeneous $X$ and $z$ the vector $(X-\chi(X))z$ is homogeneous, and these span $R_Z$.

(c) Since $\mathfrak g_-=\tg\oplus\bnm$ with both summands subalgebras, PBW gives
$U(\mathfrak g_-)=U(\tg)\otimes U(\bnm)$ via multiplication. As $U(\bnm)v_{\Lambda'}=M_a$, the module $M$
is free over $U(\tg)$ on $M_a$, and we get $\mathbb C_\chi\otimes_{U(\tg)}M\cong M_a$ through $\tilde\varepsilon$.
For $y\in\bg^f$, $u\in U(\tg)$ and $m\in M_a$ we have $y(0)um=[y(0),u]m+u\,(ym)$, and
$\chi([y(0),u])=0$ by the computation in (a) and the derivation property. Then we have
$\tilde\varepsilon(y(0)um)=\chi(u)\,ym=y\,\tilde\varepsilon(um)$. By (b), $\chi(u)\neq0$ only for $u$ of
$\Dn$-degree $0$, which implies that $\tilde\varepsilon$ preserves $\Dn$-degrees.

(d) By right exactness, $\Phc(M/K)=\Phc(M)/\operatorname{im}\Phc(K)$, and the image of $\Phc(K)$ is
$\tilde\varepsilon(K)$.
\end{proof}

For $\omega\in\cF$ let $\langle\omega\rangle\in\mathbb C$ be the coefficient of $\one$ when $\omega$ is
expanded in the basis of ordered monomials in the creation operators applied to $\one$. Define
\[
p:C(Z)=Z\otimes\cF\to Z,\qquad z\otimes\omega\mapsto\langle\omega\rangle z .
\]

\begin{lemma}\label{mc:lem:vaccoef}
Let $Z$ be a smooth $\mathfrak g$-module of level $k$. If $b\in C(Z)$ has charge $-1$, then
$p(Q_+b)\in R_Z$.
\end{lemma}

\begin{proof}
By linearity let $b=z\otimes\omega$ with $\omega$ an ordered monomial of charge $-1$ in the creation
operators, applied to $\one$. We use \eqref{mc:eq:Q}. In the first sum, the term $J_\alpha(-n)\psi_{-\alpha}(n)$ contributes $\langle\psi_{-\alpha}(n)\omega\rangle J_\alpha(-n)z$.
A single fermion mode is either a creation operator, or an annihilation operator that removes at most
one creation operator. Since $\omega$ has charge $-1$, we have $\omega\neq\one$, and
$\langle\psi_{-\alpha}(n)\omega\rangle\neq0$ forces $\omega$ to be a single creation operator contracting with
$\psi_{-\alpha}(n)$, i.e.\ $\omega=\psi_\alpha(-n)\one$ with $n\ge1$, and then
$\psi_{-\alpha}(n)\psi_\alpha(-n)\one=\one$. In the cubic sum, if $c^\gamma_{\alpha,\beta}\ne0$ then $\gamma=\alpha+\beta$, and thus the modes
$\psi_{-\alpha}(k),\psi_{-\beta}(l),\psi_\gamma(m)$ pairwise anticommute. By Wick's theorem their product
can send $\omega$ to a nonzero multiple of $\one$ only if each of them annihilates a creation operator of
$\omega$. This needs $k\ge1$, $l\ge1$ to annihilate $\psi_\alpha(-k)$, $\psi_\beta(-l)$, and $m\ge0$ to annihilate $\psi_{-\gamma}(-m)$, contradicting $k+l+m=0$. In the last sum, $\langle\psi_{-\alpha_i}(1)\omega\rangle\neq0$ only for $\omega=\psi_{\alpha_i}(-1)\one$.

Therefore, $p(Q_+b)=0$ unless $\omega=\psi_\alpha(-n)\one$ with $\alpha\in\bD_+$, $n\ge1$, and in that case
$p(Q_+b)=\big(J_\alpha(-n)+\delta_{n,1}(f|J_\alpha)\big)z=\big(J_\alpha(-n)-\chi(J_\alpha(-n))\big)z\in R_Z$.
\end{proof}

\begin{definition}\label{mc:def:eps}
For $Z$ as in Lemma~\ref{mc:lem:vaccoef} let $\varepsilon_Z:\Hp(Z)\to\Phc(Z)$ be $[c]\mapsto[p(c)]$, for
cocycles $c$ of charge $0$. It is well defined by Lemma~\ref{mc:lem:vaccoef} and natural in $Z$.
\end{definition}

\begin{proposition}\label{mc:prop:detector}
Let $\Lambda'\in\mathfrak h^*_k$, $M=M(\Lambda')$, $K\subsetneq M$ a submodule, $Z=M/K$, $\bar v$ the image of
$v_{\Lambda'}$ and $y_0:=[\bar v\otimes\one]\in\Hp(Z)$. Let $\Hp(Z)'\subseteq\Hp(Z)$ be the image of the map
$q:\Hp(M)\to\Hp(Z)$ induced by $M\to Z$, which is a $\cW$-submodule containing $y_0$. Then we have the following.
\begin{enumerate}[label=(\alph*)]
\item $\varepsilon_Z(y_0)=[\bar v]$;
\item $\varepsilon_Z\big(C_1(\Hp(Z)')\big)=0$;
\item $\varepsilon_Z((W_i)_{(0)}y)=P_i\cdot\varepsilon_Z(y)$ for all $y\in\Hp(Z)'$ and $1\le i\le r$;
\item for any $\cW$-submodule $X\subseteq\Hp(Z)'$ containing $y_0$, for instance $X=U(\cW)y_0$,
\[
\dim X/C_1(X)\ \ge\ \dim U(\bg^f)[\bar v]\ \ge\ \#\{b\ge0:\ f^b[\bar v]\neq0\text{ in }\Phc(Z)\}.
\]
\end{enumerate}
If $H^1_+(K)=0$, which holds by Theorem~\ref{pre:plus}(b) if $\Lambda'$ satisfies \eqref{pre:eq:383},
then $q$ is surjective, and \textup{(b)--(d)} hold with $\Hp(Z)'=\Hp(Z)$.
\end{proposition}

\begin{proof}
The vector $\bar v\otimes\one$ is a cocycle by Lemma~\ref{gen:lem:vac}(c), and $p(\bar v\otimes\one)=\bar v$ gives (a).

We first prove (b) and (c) for $Z=M$. Let $y\in\Hp(M)$ and let $c\in Z^0(C''_M)$ be its representative given by Proposition~\ref{gen:prop:model}(a). We claim $\varepsilon_M(y)=\pi(c)$ under Lemma~\ref{mc:lem:coinv}(c). By
definition $C''_M=U(\cpp_-)\ket{\Lambda'}$, and $\widehat J_a(n)=J_a(n)+g_a(n)$ with $g_a(n)$ acting on $\cF$ only
\eqref{gen:eq:ghostpart}. Expanding, we get
\[
p(c)\in U\big(\bbm\otimes\mathbb C[t^{-1}]\big)v_{\Lambda'}=U\big(\bbm\otimes t^{-1}\mathbb C[t^{-1}]\big)\,M_a ,
\]
where the equality follows from the PBW theorem. Since $\chi$ vanishes on $\bbm\otimes t^{-1}\mathbb C[t^{-1}]$, whose elements lower the $D$-degree,
$\tilde\varepsilon(p(c))$ is the $D$-degree-$a$ component of $p(c)$. As $p$ preserves $D$-degrees and the $D$-degree-$a$
component of $c$ is $\pi(c)\in M_a\otimes\one$ by Proposition~\ref{gen:prop:model}(b), this is $\pi(c)$, proving the claim.
Now (b) and (c) for $Z=M$ follow from Proposition~\ref{gen:prop:model}(b), since the representative of
$(W_i)_{(0)}y$ is $(W_i)_{(0)}c$ by Proposition~\ref{gen:prop:model}(a) and the isomorphism of Lemma~\ref{mc:lem:coinv}(c) is
$\bg^f$-linear.

For general $Z$, the map $q$ is $\cW$-linear, $y_0=q([v_{\Lambda'}\otimes\one])$, and
$\varepsilon_Z\circ q=\Phc(M\to Z)\circ\varepsilon_M$ by naturality. Since $A_{(-1)}q(x)=q(A_{(-1)}x)$ for $A\in\cW_+$, we have
$C_1(\Hp(Z)')=q(C_1(\Hp(M)))$, and (b) follows from the case $Z=M$. For (c) write $y=q(\tilde y)$
and use that $\Phc(M)\to\Phc(Z)$ is $\bg^f$-linear. If $H^1_+(K)=0$, the long exact sequence of
$0\to K\to M\to Z\to0$ shows that $q$ is surjective.

(d) Since $X\subseteq\Hp(Z)'$, we have $C_1(X)\subseteq C_1(\Hp(Z)')$, and by (b) $\varepsilon_Z|_X$ factors through
$X/C_1(X)$. By (a), (c) its image contains
$U(\bg^f)[\bar v]$, as $P_1,\dots,P_r$ span $\bg^f$. By \eqref{mc:eq:P1}, we have $f^b[\bar v]\in U(\bg^f)[\bar v]$.
These vectors have pairwise distinct $\Dn$-degrees by Lemma~\ref{mc:lem:coinv}(b),(c), and thus the nonzero ones
are linearly independent.
\end{proof}
 
\subsection{Triangularity, and the criterion for \texorpdfstring{\textup{(D$_j$)}}{(Dj)}}\label{mc:ss:triang}
By Lemma~\ref{mc:lem:coinv}(d), to use the detector for a quotient $Z=M/K$ we have to control the image
$\tilde\varepsilon(K)$ of the submodule in the $D$-top. Recall that $\nu'\le\nu$ means $\nu-\nu'\in\bar Q_+$. For an
$\bh$-weight module $X$, $X_\nu$ denotes the weight space of weight $\nu$.

\begin{lemma}\label{mc:lem:triang}
Let $\Lambda'\in\mathfrak h^*_k$, $M=M(\Lambda')$, $a=\langle\Lambda',D\rangle$, and let $\tilde\varepsilon:M\to M_a$ be
as in Lemma~\ref{mc:lem:coinv}(c).
\begin{enumerate}[label=(\alph*)]
\item If $w\in M$ is a weight vector of $\bh$-weight $\mu$, then
$\tilde\varepsilon(w)\in\bigoplus_{\nu\le\mu}(M_a)_\nu$.
\item Let $K\subseteq M$ be a submodule of finite length, with composition factors
$L(\mu_1),\dots,L(\mu_n)$. Then
\[
\tilde\varepsilon(K)\subseteq\bigoplus_{\nu\in S(K)}(M_a)_\nu,\qquad
S(K):=\{\nu\in\bh^*:\ \nu\le\bar\mu_m\ \text{for some }m\}.
\]
\end{enumerate}
\end{lemma}

\begin{proof}
(a) Fix a basis of $\bg$ consisting of root vectors and a basis of $\bh$, and the corresponding PBW basis of
$U(\tg)$ by ordered monomials in the elements $x(-n)$. By the proof of Lemma~\ref{mc:lem:coinv}(c), $w=\sum_lu_lm_l$
with PBW monomials $u_l$ and $m_l\in M_a$. Since all spaces involved are graded by weight, we may assume that
each $u_lm_l$ has weight $\mu$ and each $m_l$ is a weight vector. Now $\tilde\varepsilon(u_lm_l)=\chi(u_l)m_l$. By
\eqref{mc:eq:chi} and \eqref{mc:eq:f}, a basis element $x(-n)$ has $\chi(x(-n))\ne0$ only if $n=1$ and $x$ is the root
vector of a \emph{simple} root, as $f\in\bigoplus_i\bg_{-\alpha_i}$. Thus, $\chi(u_l)\neq0$ forces $u_l$ to be a
monomial in the $e_{\alpha_i}(-1)$. Its weight lies in $\bar Q_+$, and $m_l$ has weight $\mu-\operatorname{wt}(u_l)\le\mu$.

(b) Choose a composition series $0=K_0\subset K_1\subset\dots\subset K_n=K$ with $K_m/K_{m-1}\cong L(\mu_m)$, and
weight vectors $w_m\in K_m$ of weight $\mu_m$ mapping to highest weight vectors. Let
$\hat{\mathfrak n}_+:=\bnp\oplus\bg\otimes t\mathbb C[t]$. Then $\hat{\mathfrak n}_+w_m\subseteq K_{m-1}$, and as
$U(\mathfrak g)=U(\mathfrak g_-)U(\mathfrak h)U(\hat{\mathfrak n}_+)$,
\[
K_m=U(\mathfrak g)w_m+K_{m-1}=U(\tg)U(\bnm)w_m+K_{m-1}.
\]
Since $\chi:U(\tg)\to\mathbb C$ is an algebra homomorphism, $\tilde\varepsilon(uy)=\chi(u)\tilde\varepsilon(y)$ for
$u\in U(\tg)$, $y\in M$. Then we have
$\tilde\varepsilon(K_m)\subseteq\tilde\varepsilon(U(\bnm)w_m)+\tilde\varepsilon(K_{m-1})$, and $U(\bnm)w_m$ is
spanned by weight vectors of weights $\le\bar\mu_m$. Now use (a) and induction on $m$.
\end{proof}

\begin{proposition}\label{mc:prop:criterion}
Let $(\lambda,\cm)\in P_+\times\cP$, let $Z_j=\Mp/K^+_j$ be as in Lemma~\ref{mc:lem:Zj}, $y_0=[\bar v\otimes\one]\in\Hp(Z_j)$
and $X:=U(\cW)y_0\subseteq\Hp(Z_j)$.
\begin{enumerate}[label=(\alph*)]
\item $y_0$ is a highest weight vector of weight $\gamma$, and hence $X$ is a quotient of $\bM(\gamma)$, and
$X$ maps onto $T$.
\item Either $X\cong T$, or $X=\Hp(Z_j)\cong Y_j$.
\item Assume \textup{(C)}, and assume that $\dim U(\bg^f)[\bar v]=\infty$ in $\Phc(Z_j)$, for instance
that $f^b[\bar v]\neq0$ in $\Phc(Z_j)$ for infinitely many $b$. Then $\Hp(Z_j)\cong Y_j$, and
\textup{(D$_j$)} holds.
\end{enumerate}
\end{proposition}

\begin{proof}
(a) Note that $\psi_{-\alpha_i}(1)$ has $D$-degree $1$ and
$\bh$-weight $-\alpha_i$. Thus, each term of \eqref{mc:eq:Q} has $\Dn$-degree $0$, and hence $\Hp$ of any module in $\cO_k$ is $\Dn$-graded. For $A\in\cW$ of
$L_0$-weight $\Delta_A$, the mode $A_{(n)}$ has $\Dn$-degree $n+1-\Delta_A$ \eqref{gen:eq:shift}, which implies that $A(m)$
has $\Dn$-degree $m$. In $C''_{\Mp}$ each letter has negative $\Dn$-degree. Indeed, $\widehat J_{-\alpha}(n)$
($n\le0$) and $\psi_{-\alpha}(n)$ ($n\le0$) have degree $n-\hgt(\alpha)\le-1$, and $\widehat J_a(n)$
($a\in\bh$, $n\le-1$) has degree $n$. Thus, $C''_{\Mp}=\mathbb C(v\otimes\one)\oplus(\text{degrees}<d_0)$
with $d_0:=\langle\bar\Lambda^+,\rv\rangle$, and by Proposition~\ref{gen:prop:model}(a) the same holds for $\Hp(\Mp)$, with top
$\mathbb C[v\otimes\one]$. By Theorem~\ref{pre:plus}(b), applicable by Remark~\ref{pre:rem:plus}, $H^1_+(K^+_j)=0$, which implies that
the map $\Hp(\Mp)\to\Hp(Z_j)$ is surjective. Therefore, $\Hp(Z_j)$
lives in degrees $\le d_0$ and its degree-$d_0$ part is $\mathbb Cy_0$.

The same holds for $\Hp(L(\Lp))\cong T$, whose degree-$d_0$ part is spanned by the image of $y_0$, which
is nonzero. By Proposition~\ref{mc:prop:detector}(a) its $\varepsilon$-image is $[\bar v]\in\Phc(L(\Lp))$,
and by Lemma~\ref{mc:lem:coinv}(d) we have $\Phc(L(\Lp))=\Mp_0/\tilde\varepsilon(N(\Lp))$. According to Theorem~\ref{pre:fiebig}(a), each composition factor of $N(\Lp)$ is some $L(y\circ\Lp)$ with $\bar y\neq e$, and Lemmas~\ref{mc:lem:plusroots}(b) and~\ref{pre:lem:F} give $\overline{y\circ\Lp}=\bar\Lambda^+-(A-\bar yA)$ with $0\neq A-\bar yA\in\bar Q_+$. By Lemma~\ref{mc:lem:triang}(b),
$\tilde\varepsilon(N(\Lp))$ has no component of $\bh$-weight $\bar\Lambda^+$, which implies $[\bar v]\neq0$. Consequently, $y_0\neq0$, $A(m)y_0=0$ for $m>0$, and
$A(0)y_0\in\mathbb Cy_0$ for all $A\in\cW$, i.e.\ $y_0$ is a highest weight vector of some weight
$\gamma'$, and so is its nonzero image $\bar y_0\in T$. As $T\cong\bL(\gamma)$ is simple,
$T=U(\cW)\bar y_0$ is a quotient of $\bM(\gamma')$, and we get $\bL(\gamma')\cong T\cong\bL(\gamma)$ and
$\gamma'=\gamma$. The rest follows from Theorem~\ref{pre:hw}.

(b) By Lemma~\ref{mc:lem:Zj}, $\Hp(Z_j)$ has a simple submodule $S_j$ with quotient $T$. If $X\cap S_j=0$,
then $X\to T$ is injective, and we have $X\cong T$. Otherwise $S_j\subseteq X$ and $X\twoheadrightarrow T$, and we get
$X=\Hp(Z_j)$. Then $\Hp(Z_j)$ is a length-two quotient of $\bM(\gamma)$ with socle $S_j$, and hence
$\Hp(Z_j)\cong Y_j$ by Proposition~\ref{mc:prop:structure}(d).

(c) By Proposition~\ref{mc:prop:detector}(d) (with $\Lambda'=\Lp$, $K=K^+_j$), $X$ is not $C_1$-cofinite. By
(C), $X\not\cong T$. By (b), $Y_j\cong X$ is not $C_1$-cofinite.
\end{proof}

\subsection{Condition \texorpdfstring{\textup{(D$_j$)}}{(Dj)}}\label{mc:ss:main}

\begin{theorem}\label{mc:thm:main}
Let $(\lambda,\cm)\in P_+\times\cP$, $1\le j\le r$, and let $Z_j=\Mp/K^+_j$ be the length-two quotient of
Lemma~\ref{mc:lem:Zj}. Then
\[
f^b[\bar v]\neq0\ \text{ in }\ \Phc(Z_j)\qquad\text{for all }b\ge0 .
\]
Consequently, we have the following.
\begin{enumerate}[label=(\alph*)]
\item for $X:=U(\cW)y_0\subseteq\Hp(Z_j)$, the vectors $L_{-1}^by_0$ ($b\ge0$) are linearly independent modulo
$C_1(X)$, where $L_{-1}$ is the translation operator of $\cW$;
\item if $T_{\lambda,\cm}$ is $C_1$-cofinite, then $\Hp(Z_j)\cong Y_j$ and $Y_j$ is not $C_1$-cofinite, for each $j$;
\item $T_{\lambda,\cm}$ is the maximal $C_1$-cofinite quotient of $\bM(\gamma_{\lambda,\cm})$ if and only if
$T_{\lambda,\cm}$ is $C_1$-cofinite.
\end{enumerate}
\end{theorem}

\begin{proof}
By Lemma~\ref{mc:lem:coinv}(d), $\Phc(Z_j)=\Mp_0/\tilde\varepsilon(K^+_j)$, and $\Mp_0\cong\bar M(\bar\Lambda^+)$.

We first determine the composition factors of $K^+_j$. By Theorem~\ref{pre:fiebig}(a), each composition factor of $\Mp$ is some
$L(y\circ\Lp)$, $y\in W(\Lp)$, and $L(\Lp)$ and $L(s_{\beta^+_j}\circ\Lp)$ occur once. Since $\Mp/N(\Lp)\cong L(\Lp)$
and $N(\Lp)/K^+_j\cong L(s_{\beta^+_j}\circ\Lp)$, the composition factors of $K^+_j$ are among the $L(y\circ\Lp)$ with
$\bar y\notin\{e,s_j\}$, in the notation of Lemma~\ref{mc:lem:plusroots}(b). By the same lemma,
\[
\overline{y\circ\Lp}=\bar\Lambda^+-(A-\bar yA).
\]

Next we compute the support of $A-\bar yA$. Let $\bar y=s_{i_1}\cdots s_{i_\ell}$ be a reduced expression and
$w_m:=s_{i_1}\cdots s_{i_m}$. Then
\[
A-\bar yA=\sum_{m=1}^{\ell}\big(w_{m-1}A-w_mA\big)=\sum_{m=1}^{\ell}\langle A,\alpha_{i_m}^\vee\rangle\,w_{m-1}\alpha_{i_m},
\]
where $\langle A,\alpha_{i_m}^\vee\rangle>0$ and $w_{m-1}\alpha_{i_m}\in\bD_+$ as the expression is reduced. If $m$ is
the first index with $i_m=i$, then $w_{m-1}\alpha_{i_m}\in\alpha_i+\sum_{l<m}\mathbb Z\alpha_{i_l}$ has coefficient $1$ at
$\alpha_i$. Thus, any simple root $\alpha_i$ with $s_i$ occurring in the expression has a positive coefficient in
$A-\bar yA$. For $\bar y\notin\{e,s_j\}$ some $s_i$ with $i\neq j$ occurs.

Now let $b\ge0$ and $\nu:=\bar\Lambda^+-b\alpha_j$. For each composition factor $L(y\circ\Lp)$ of $K^+_j$,
$\overline{y\circ\Lp}-\nu=b\alpha_j-(A-\bar yA)$ has a negative coefficient at some $\alpha_i$ with $i\ne j$, which implies
$\nu\notin S(K^+_j)$. Since $\Mp$ has finite length by Theorem~\ref{pre:fiebig}(a), Lemma~\ref{mc:lem:triang}(b) applies, and any element of $\tilde\varepsilon(K^+_j)$ has zero component in $(\Mp_0)_\nu$. The component of
$f^b\bar v=(\sum_ic_if_i)^b\bar v$ in $(\Mp_0)_\nu$ is $c_j^bf_j^b\bar v$, which is nonzero since $c_j\ne0$ and $\Mp_0$
is a Verma module. It follows that $f^b\bar v\notin\tilde\varepsilon(K^+_j)$.

(a) Since the exponent $1$ has multiplicity one and $\cW$ has no
fields of weight one, the weight-two space of $\cW$ is spanned by $W_1$, and it contains the conformal vector, which implies $(W_1)_{(0)}=c'L_{-1}$ with $c'\neq0$. By
Proposition~\ref{mc:prop:detector}(a),(c) and \eqref{mc:eq:P1}, $\varepsilon_{Z_j}(L_{-1}^by_0)=(c/c')^bf^b[\bar v]\neq0$.
These images lie in distinct $\Dn$-degrees, and $\varepsilon_{Z_j}$ vanishes on $C_1(X)\subseteq C_1(\Hp(Z_j)')$ by Proposition~\ref{mc:prop:detector}(b).

(b) is Proposition~\ref{mc:prop:criterion}(c), and (c) follows from (b) and Theorem~\ref{mc:thm:reduction}.
\end{proof}

The same argument gives a criterion for arbitrary highest weights, which is
used in Section~\ref{l71:sec:star}.

\begin{lemma}\label{mc:lem:notC1}
Let $\Lambda'\in\mathfrak h^*_k$ and $j\in\{1,\dots,r\}$. Suppose that every composition factor $L(\mu)$ of $N(\Lambda')$
satisfies $\bar\Lambda'-\bar\mu\in \bar Q_+\setminus\mathbb Z\alpha_j$. Then the highest weight module
$U(\cW)y_0\subseteq\Hp(L(\Lambda'))$ is not $C_1$-cofinite. In fact, the vectors $L_{-1}^by_0$, $b\ge0$, are linearly independent
modulo $C_1(U(\cW)y_0)$. If moreover $\Lambda'$ satisfies \eqref{pre:eq:383}, then
$U(\cW)y_0=\Hp(L(\Lambda'))\cong\bL(\gamma_{\bar\Lambda'-\kappa\nu(\rv)})$, which implies that this simple module is not $C_1$-cofinite.
\end{lemma}

\begin{proof}
By Theorem~\ref{pre:KK}, $M(\Lambda')$ has finite length. For $b\ge0$, $\nu=\bar\Lambda'-b\alpha_j$ and each composition factor $L(\mu)$ of $N(\Lambda')$, the element
$\bar\mu-\nu=b\alpha_j-(\bar\Lambda'-\bar\mu)$ is not in $\bar Q_+$, as $\bar\Lambda'-\bar\mu\in \bar Q_+$ has a positive
coefficient at some $\alpha_i$, $i\ne j$. As in the proof of Theorem~\ref{mc:thm:main}, Lemma~\ref{mc:lem:triang}(b) gives
$f^b\bar v\notin\tilde\varepsilon(N(\Lambda'))$. Now apply Proposition~\ref{mc:prop:detector}(d) to $Z=L(\Lambda')$ and
$X=U(\cW)y_0$, and argue as in Theorem~\ref{mc:thm:main}(a). Here $y_0\ne0$, since $\varepsilon(y_0)=[\bar v]\neq0$ by the case $b=0$, and $y_0$ is the image of the highest weight vector $|\Lambda'\rangle$ of Theorem~\ref{pre:plus}(a), and thus
$U(\cW)y_0$ is a highest weight module. If $\Lambda'$ satisfies \eqref{pre:eq:383}, then
$\Hp(L(\Lambda'))\cong\bL(\gamma_{\bar\Lambda'-\kappa\nu(\rv)})$ by Theorem~\ref{pre:plus}(b). This module is simple and
contains $y_0\neq0$, and hence it equals $U(\cW)y_0$.
\end{proof}

\subsection{Condition \texorpdfstring{\textup{(C)}}{(C)}: an intertwining operator of type \texorpdfstring{$\binom{T_{\lambda,\cm}}{T_{\lambda,0}\ T_{0,\cm}}$}{(T; T, T)}}\label{mc:ss:C}

We prove (C) by producing a nonzero intertwining operator of type
$\binom{T_{\lambda,\cm}}{T_{\lambda,0}\ T_{0,\cm}}$ and applying Miyamoto's theorem. The operator comes from the spectral
flow that defines the twisted reduction of \cite{ArF}. This flow is a twist by Li's $\Delta$-operator, and such twists turn
vertex operators into intertwining operators \cite{Li97}.

 Let $C_k=V^k(\bg)\otimes\cF$ be the vertex superalgebra underlying the BRST complex, with translation
operator $L_{-1}$ (see \eqref{tf:eq:L0}). It is generated by the fields $J_x(z)$ ($x\in\bg$) and $\psi_{\pm\alpha}(z)$ ($\alpha\in\bD_+$), where
$\psi_\alpha(z)=\sum_n\psi_\alpha(n)z^{-n-1}$ and $\psi_{-\alpha}(z)=\sum_n\psi_{-\alpha}(n)z^{-n}$. The differential is a
zero mode, $Q_+=G_{(0)}$ for an odd $G\in C_k$. The first two terms of \eqref{mc:eq:Q} form the zero mode
$Q_{\rm st}:=(G_{\rm st})_{(0)}$ of the standard BRST current $G_{\rm st}$. The last term is the zero mode of
$\sum_i(f|J_{\alpha_i})\psi_{-\alpha_i}$, since $(\psi_{-\alpha})_{(0)}=\psi_{-\alpha}(1)$.

Let $N$ be a $C_k$-module with a $\mathbb Z$-grading, called the charge, such that elements of $C_k$ of charge $q$ act with
degree $q$. Let $H^0(N)$ be the charge-$0$ cohomology of $G_{(0)}$ acting on $N$. Then $\cW=H^0(C_k)$ acts on $H^0(N)$.
If $\tilde A$ is a cocycle of charge $0$ representing $A\in\cW$, then $[G_{(0)},Y_N(\tilde A,z)]=Y_N(G_{(0)}\tilde A,z)=0$,
which implies that $Y_N(\tilde A,z)$ preserves cocycles and coboundaries, and the Jacobi identity is inherited from $N$. For
$N=C(Z)$ with $Z\in\cO_k$ this is $\Hp(Z)$.

Intertwining operators are as in \cite{FHL}, written with the translation operator. They are linear maps
$\mathcal I(\cdot,z):N_1\otimes N_2\to N_3\{z\}$ that are lower truncated and satisfy the Jacobi identity and
$\mathcal I(L_{-1}w,z)=\partial_z\mathcal I(w,z)$. For $C_k$ they are also required to be even.

\begin{lemma}[Li's twist]\label{mc:lem:Li}
Let $V$ be a vertex superalgebra with a conformal vector, and write $L_{-1}$ for the translation operator on $V$ and on $V$-modules. Let $h\in V$ be
even, with $h_{(n)}h\in\delta_{n,1}\mathbb C\ket0$ for $n\ge0$, such that $h_{(0)}$ acts semisimply on $V$ with integer
eigenvalues and the $h_{(n)}$, $n\ge1$, act locally nilpotently on $V$. Put
\[
\Delta(h,z):=z^{h_{(0)}}\exp\Big(\sum_{n\ge1}\frac{h_{(n)}}{-n}(-z)^{-n}\Big).
\]
\begin{enumerate}[label=(\alph*)]
\item For any $V$-module $W$, $W^{(h)}:=\big(W,\,Y_W(\Delta(h,z)\,\cdot\,,z)\big)$ is a $V$-module.
\item Let $\mathcal I$ be an intertwining operator of type $\binom{W_3}{W_1\ W_2}$. Assume that $h_{(0)}$ acts semisimply on $W_1$, with arbitrary complex eigenvalues, and that the $h_{(n)}$, $n\ge1$, act locally nilpotently on
$W_1$. Then
$\mathcal I^{(h)}(w,z):=\mathcal I(\Delta(h,z)w,z)$ is an intertwining operator of type $\binom{W_3^{(h)}}{W_1\ W_2^{(h)}}$.
\end{enumerate}
\end{lemma}

\begin{proof}
This is \cite[Section~2]{Li97}. Part (a) is the statement following (2.12) there together with Proposition~2.14, and part (b) is
Lemma~2.1. There $h$ is also assumed to be primary, but the proofs do not use this assumption. They are based on the conjugation formula \cite[(2.10)]{Li97},
\[
\Delta(h,z_2)\,Y(a,z_0)\,\Delta(h,z_2)^{-1}=Y\big(\Delta(h,z_2+z_0)a,z_0\big)\qquad(a\in V),
\]
which follows from the commutator formula for the modes $h_{(n)}$, $n\ge0$, and on the relation
$[L_{-1},h_{(n)}]=-nh_{(n-1)}$. Only the eigenvalues of $h_{(0)}$ on $V$ need to be integers. On $W_1$ the operator
$z^{h_{(0)}}$ may produce complex powers of $z$, which intertwining operators allow.
\end{proof}

\begin{lemma}\label{mc:lem:sf}
Let $\cm\in\cP$ and $p_\alpha:=\langle\alpha,\cm\rangle\in\mathbb Z$ for $\alpha\in\bD$. Put
\[
h:=-\Big(\cm(-1)\ket0\otimes\one+\ket0\otimes\sum_{\alpha\in\bD_+}p_\alpha\,\psi_\alpha(-1)\psi_{-\alpha}(0)\one\Big)\in C_k .
\]
\begin{enumerate}[label=(\alph*)]
\item $h_{(n)}h\in\delta_{n,1}\mathbb C\ket0$ for $n\ge0$. Let wt denote the total $\bh$-weight, where $\psi_{\pm\alpha}$ has weight $\pm\alpha$.
On $C_k$ the operator $h_{(0)}$ acts semisimply by $-\langle\mathrm{wt},\cm\rangle\in\mathbb Z$, as $\mathrm{wt}\in Q$. On $C(Z)$, $Z\in\cO_k$,
it acts semisimply by $-\langle\mathrm{wt},\cm\rangle$. For $Z=V_k(\lambda)$ these eigenvalues lie in
$-\langle\lambda,\cm\rangle+\mathbb Z$, and they need not be integers. For example, for $\mathfrak{sl}_2$, $\langle\varpi,\check\varpi\rangle=\frac12$.
The $h_{(n)}$, $n\ge1$, act locally nilpotently on $C_k$ and on $C(Z)$.
\item For $Z\in\cO_k$, $C(Z)^{(h)}$ is the module $\sigma_{\cm}^*(C(Z))$ of \cite[Section~2.1]{ArF}. In it the operators
$J_\alpha(n)$, $\psi_\alpha(n)$, $\psi_{-\alpha}(n)$ and $J_x(n)$ ($x\in\bh$) act as $J_\alpha(n-p_\alpha)$,
$\psi_\alpha(n-p_\alpha)$, $\psi_{-\alpha}(n+p_\alpha)$ and $J_x(n)-\delta_{n,0}\,k(\cm|x)$, respectively. The operator $G_{(0)}$
acts on it by
\[
Q_{\cm}:=Q_{\rm st}+\sum_{i=1}^r(f|J_{\alpha_i})\,\psi_{-\alpha_i}(1+\cm_i),\qquad\cm_i=p_{\alpha_i}.
\]
It follows that $H^0(C(Z)^{(h)})=H^0_{DS,\cm}(Z)$ as $\cW$-modules. In particular $H^0(C(V_k(\lambda))^{(h)})\cong T_{\lambda,\cm}$ and
$H^0(C_k^{(h)})\cong T_{0,\cm}$.
\end{enumerate}
\end{lemma}

\begin{proof}
Part (a) follows from $\cm_{(n)}\cm=\delta_{n,1}k(\cm|\cm)\ket0$ and $(j_\alpha)_{(n)}j_\beta=\delta_{\alpha\beta}\delta_{n,1}\one$
for $n\ge0$, where $j_\alpha=\psi_\alpha(-1)\psi_{-\alpha}(0)\one$. The $h_{(n)}$, $n\ge1$, act locally nilpotently, since
$h_{(n)}$ raises the $D$-eigenvalue by $n$ and the $D$-eigenvalues are bounded above. For (b), the generating fields have at most simple poles with $h$, and hence
$\Delta(h,z)$ multiplies them by the stated powers of $z$, and $\Delta(h,z)G_{\rm st}=G_{\rm st}$ by comparing weights,
charges and $D$-eigenvalues. These are the formulas defining $\sigma_{\cm}$ and $Q_{\cm}$ in \cite[Section~2.1]{ArF}.
\end{proof}

\begin{lemma}\label{mc:lem:redIO}
Let $N_1,N_2,N_3$ be charge-graded $C_k$-modules and $\mathcal I$ an intertwining operator of type $\binom{N_3}{N_1\ N_2}$
that adds charges. Then $\mathcal I$ induces an intertwining operator $\bar{\mathcal I}$ of $\cW$-modules of type
$\binom{H^0(N_3)}{H^0(N_1)\ H^0(N_2)}$. For cocycles $c_1,c_2$ of charge $0$, the coefficients of
$\bar{\mathcal I}([c_1],z)[c_2]$ are the classes of the coefficients of $\mathcal I(c_1,z)c_2$.
\end{lemma}

\begin{proof}
The commutator formula for the odd element $G$ gives
$G_{(0)}\mathcal I(c,z)-(-1)^{|c|}\mathcal I(c,z)G_{(0)}=\mathcal I(G_{(0)}c,z)$. Thus, $\mathcal I$ maps pairs of cocycles of
charge $0$ to series of such cocycles, and maps pairs in which one entry is a coboundary to series of coboundaries, which
defines $\bar{\mathcal I}$. The Jacobi identity for $A\in\cW$ follows from the one for a cocycle representing $A$. The
conformal vector of $\cW$ is represented by an element $\omega_C+\partial x$, where $\omega_C$ is the conformal vector of
$C_k$ \cite{Ara07}. Since $(\partial x)_{(0)}=0$, the operator $L_{-1}$ of $\cW$ acts on $H^0(N_1)$ through the operator $L_{-1}$ of $C_k$, and the
$L_{-1}$-derivative property of $\bar{\mathcal I}$ follows from that of $\mathcal I$.
\end{proof}

\begin{lemma}\label{mc:lem:nonvan}
Let $\lambda\in P_+$, $\cm\in\cP$ and $v:=v_\lambda\otimes\one\in C(V_k(\lambda))$. Then $Q_{\cm}v=0$, and $v$ is not a
$Q_{\cm}$-coboundary. Hence, $[v]\neq0$ in $T_{\lambda,\cm}=H^0(C(V_k(\lambda))^{(h)})$.
\end{lemma}

\begin{proof}
We have $Q_{\rm st}v=0$, as in Lemma~\ref{gen:lem:vac}(c), and $\psi_{-\alpha_i}(1+\cm_i)\one=0$. 

We recall the Wakimoto modules. Let $M_{\bg}$ be the $\beta\gamma$-system with fields $a_\beta(z)=\sum_na_\beta(n)z^{-n-1}$ and
$a^*_\beta(z)=\sum_na^*_\beta(n)z^{-n}$, $\beta\in\bD_+$. The relations are $[a_\beta(m),a^*_{\beta'}(n)]=\delta_{\beta\beta'}\delta_{m+n,0}$, and the
vacuum $\ket0$ is killed by the $a_\beta(n)$ with $n\ge0$ and the $a^*_\beta(n)$ with $n\ge1$. Let
$W_\lambda=M_{\bg}\otimes\pi_\lambda$ be the Wakimoto module of level $k$ \cite[Theorem~4.7 and Section~5]{Fre05}, \cite[Section~3]{ArF}, where $\pi_\lambda$ is a Fock module of the Heisenberg fields $b_i(z)$. Give $a_\beta$, $b_i$, $\psi_\beta$ weight
$1$ and $a^*_\beta$, $\psi_{-\beta}$ weight $0$, with $\ket\lambda$ and $\one$ of degree $0$, and let $L_0^{\rm sf}$ be the
resulting grading of $C(W_\lambda)=M_{\bg}\otimes\pi_\lambda\otimes\cF$, whose degrees are $\ge0$. In the free field formulas of
\cite[Theorem~4.7, Section~5]{Fre05} all fields $J_x(z)$, $x\in\bg$, are homogeneous of weight $1$, which implies that $J_x(n)$ has degree $-n$. We use
two further properties.

(W1) $J_{\alpha_i}(z)=a_{\alpha_i}(z)+\sum_{\beta\in\bD_+}{:}P^i_\beta(a^*(z))\,a_\beta(z){:}$ with polynomials $P^i_\beta$
\cite[Theorem~4.7]{Fre05}. The $J_\alpha$, $\alpha\in\bD_+$, are iterated $(0)$-products of the $J_{\alpha_i}$, which implies that
they are fields of $M_{\bg}$ alone, and sums of normally ordered monomials of degree $\le1$ in the $a_\beta$. Comparing
$\bh$-weights, $a_{\alpha_i}$ occurs only in $J_{\alpha_i}(z)$, and there only through a term $c_ia_{\alpha_i}(z)$ with
$c_i\in\mathbb C$. We have $c_i\neq0$, since $c_i$ is the coefficient of $\partial/\partial x_{\alpha_i}$ at the identity
of $N$ in the vector field by which $e_i$ acts on $\mathbb C[N]$.

(W2) For $k\notin\mathbb Q$, $W_\lambda\cong M(\Lambda)^*$, the dual Verma module of Section~\ref{pre:ss:affine},
$\Lambda:=\lambda+k\Lambda_0$ \cite[proof of Proposition~3.4]{ArF}. The simple socle $L(\Lambda)=V_k(\lambda)$ of $W_\lambda$ is generated
by the highest weight vector $\ket0\otimes\ket\lambda$. This gives a $\mathfrak g$-embedding
$\iota:V_k(\lambda)\to W_\lambda$ with $\iota(v_\lambda)=\ket0\otimes\ket\lambda$.

We now conjugate the twisted differential. Put
\[
u:=-\sum_ic_i^{-1}(f|J_{\alpha_i})\,a^*_{\alpha_i}(1+\cm_i),\qquad U:=\exp(u).
\]
The operator $u$ lowers the degree, and thus $U$ is defined and invertible on $C(W_\lambda)$. It commutes with all modes
except the $a_{\alpha_i}(-1-\cm_i)$, and $[u,a_{\alpha_i}(-1-\cm_i)]=c_i^{-1}(f|J_{\alpha_i})$. By (W1), for
$\alpha\in\bD_+$ and $n\in\mathbb Z$,
\[
UJ_\alpha(n)U^{-1}=J_\alpha(n)+\sum_{i=1}^{r}\delta_{\alpha,\alpha_i}\,\delta_{n,-1-\cm_i}\,(f|J_{\alpha_i}).
\]
Therefore, we have $UQ_{\rm st}U^{-1}=Q_{\cm}$
on $C(W_\lambda)$, and $U$ fixes $v^W:=\ket0\otimes\ket\lambda\otimes\one$. Hence, $v^W$ is a $Q_{\cm}$-coboundary if and only if it is a
$Q_{\rm st}$-coboundary.

We now show that $v^W$ is not a $Q_{\rm st}$-coboundary. By (W1), $Q_{\rm st}$ acts on the factor $M_{\bg}\otimes\cF$ only, with
degree $0$. The degree-$0$ part of $M_{\bg}\otimes\cF$ is spanned by monomials in the
$a^*_\beta(0)$ and $\psi_{-\beta}(0)$ applied to $\ket0\otimes\one$, and hence it contains nothing of charge $-1$. Thus,
$\ket0\otimes\one$ is not a coboundary in $M_{\bg}\otimes\cF$. Applying the projection $\pi_\lambda\to\mathbb C\ket\lambda$,
neither is $v^W$ in $C(W_\lambda)$.

Finally, $\iota\otimes\mathrm{id}:C(V_k(\lambda))\to C(W_\lambda)$ commutes with $Q_{\cm}$ and maps $v$ to $v^W$.
\end{proof}

\begin{theorem}\label{mc:thm:C}
Let $\bg$ be simple, $k\in\mathbb C\setminus\mathbb Q$, $\lambda\in P_+$ and $\cm\in\cP$. There is a nonzero intertwining
operator of $\cW$-modules of type $\binom{T_{\lambda,\cm}}{T_{\lambda,0}\ T_{0,\cm}}$. Consequently, $T_{\lambda,\cm}$ is
$C_1$-cofinite, i.e.\ \textup{(C)} holds.
\end{theorem}

\begin{proof}
Put $N:=C(V_k(\lambda))$ and let $h$ be as in Lemma~\ref{mc:lem:sf}. By skew symmetry \cite[Proposition~5.4.7]{FHL},
\[
\mathcal I_0(w,z)a:=(-1)^{|a||w|}e^{zL_{-1}}Y_N(a,-z)w
\]
is an intertwining operator of type $\binom{N}{N\ C_k}$. By Lemma~\ref{mc:lem:sf}(a) and Lemma~\ref{mc:lem:Li}(b), the operator
\[
\tilde{\mathcal I}(w,z)a:=\mathcal I_0(\Delta(h,z)w,z)a=(-1)^{|a||w|}e^{zL_{-1}}\,Y_N(a,-z)\,\Delta(h,z)w
\]
is an intertwining operator of type $\binom{N^{(h)}}{N\ C_k^{(h)}}$. It adds charges, since $h$ has charge $0$. By Lemmas~\ref{mc:lem:redIO} and~\ref{mc:lem:sf}(b) and the isomorphism $H^0(N)=\Hp(V_k(\lambda))\cong T_{\lambda,0}$ of Proposition~\ref{pre:T}(a), it induces an
intertwining operator $\bar{\mathcal I}$ of type $\binom{T_{\lambda,\cm}}{T_{\lambda,0}\ T_{0,\cm}}$.

Take $w=v=v_\lambda\otimes\one$ and $a=\ket0$. Both are cocycles of charge $0$, since $Q_+v=0$, and $Q_{\cm}\ket0=0$ by
Lemma~\ref{mc:lem:nonvan} for $\lambda=0$. As $h_{(n)}v=0$ for $n\ge1$ and $h_{(0)}v=-\langle\lambda,\cm\rangle v$,
\[
\tilde{\mathcal I}(v,z)\ket0=e^{zL_{-1}}\Delta(h,z)v=z^{-\langle\lambda,\cm\rangle}e^{zL_{-1}}v .
\]
The coefficient of $z^{-\langle\lambda,\cm\rangle}$ is $v$, whose class in $T_{\lambda,\cm}$ is nonzero by
Lemma~\ref{mc:lem:nonvan}, and we get $\bar{\mathcal I}\neq0$. The exponent need not be an integer. For $\mathfrak{sl}_2$, $\lambda=\varpi$,
$\cm=\check\varpi$ it is $-\frac12$, the difference $h_{2,2}-h_{1,2}-h_{2,1}$ of the lowest conformal weights of the three
Virasoro modules.

The coefficients of $\bar{\mathcal I}$ span a $\cW$-submodule of $T_{\lambda,\cm}$, which is simple, hence all
of it. Thus,
$\bar{\mathcal I}$ does not factor through a proper submodule, i.e.\ it is surjective in the sense of \cite{Miy}. The module
$T_{\lambda,0}$ is $C_1$-cofinite by Theorem~\ref{h21:thm:main}. So is $T_{0,\cm}$. Under the isomorphism
$\cW^k(\bg)\cong\cW^{\check k}(\Lg)$ of Theorem~\ref{pre:FF} it corresponds to ${}^LT^{\check k}_{\cm,0}$, which is
$C_1$-cofinite by Theorem~\ref{h21:thm:main} for $(\Lg,\check k)$, and $C_1$-cofiniteness is defined in terms of the
vertex operator algebra alone. All three modules are $\mathbb N$-gradable. By Theorem~\ref{pre:miy}, $T_{\lambda,\cm}$
is $C_1$-cofinite.
\end{proof}

Combining Theorem~\ref{mc:thm:C} with Theorem~\ref{mc:thm:main}(b),(c) we obtain the first main result of this section.

\begin{theorem}\label{mc:cor:main}
Let $\bg$ be a simple Lie algebra, $k\in\mathbb C\setminus\mathbb Q$ and $(\lambda,\cm)\in P_+\times\cP$. Then
$T_{\lambda,\cm}$ is the maximal $C_1$-cofinite quotient of $\bM(\gamma_{\lambda,\cm})$. More precisely,
$T_{\lambda,\cm}$ is $C_1$-cofinite, and each of the length-two quotients $Y_1,\dots,Y_r$ of
$\bM(\gamma_{\lambda,\cm})$ in Proposition~\ref{mc:prop:structure} satisfies $Y_j\cong\Hp(Z_j)$ and is not
$C_1$-cofinite.
\end{theorem}

\subsection{Simple \texorpdfstring{$C_1$}{C1}-cofinite modules}\label{l71:sec:star}
Theorem~\ref{mc:cor:main} concerns the Verma modules $\bM(\gamma_{\lambda,\cm})$ only. We expect that no other Verma
module has a nonzero $C_1$-cofinite quotient.

\begin{conjecture}\label{l71:conj}
A simple $\cW$-module $\bL(\gamma)$ is $C_1$-cofinite if and only if $\gamma=\gamma_{\lambda,\cm}$ for some
$(\lambda,\cm)\in P_+\times\cP$, i.e.\ if and only if $\bL(\gamma)\cong T_{\lambda,\cm}$.
\end{conjecture}

The ``if'' part is Theorem~\ref{mc:thm:C}. In this subsection we prove the ``only if'' part for a large class of characters $\gamma$, which contains all characters
$\gamma_{\eta-\kappa\nu(\cm+\rv)}$ with $\eta\in P$ and $\cm\in\cP$, and all characters if $\bg=\mathfrak{sl}_2$. The
proof realizes $\bL(\gamma)$ as $\Hp(L(\Lambda'))$ for a suitable affine weight $\Lambda'$ and applies the criterion of
Lemma~\ref{mc:lem:notC1} in the direction of each simple root. This needs two properties of $\Lambda'$, namely condition \eqref{pre:eq:383}, so that $\Hp(L(\Lambda'))$ is simple, and positivity of the classical parts of the positive integral
roots, so that the triangularity of Lemma~\ref{mc:lem:triang} applies. Both follow from condition~$(\star)$ below.

For $\xi\in\bh^*$ let
\[
S(\xi):=\Big\{\alpha\in\bD:\ \langle\xi,\alpha^\vee\rangle\in\mathbb Z+\tfrac{2\kappa}{(\alpha|\alpha)}\mathbb Z\Big\}.
\]
For $\alpha\in S(\xi)$ write $\langle\xi,\alpha^\vee\rangle=p_\alpha+\frac{2\kappa}{(\alpha|\alpha)}q_\alpha$ with
$p_\alpha,q_\alpha\in\mathbb Z$. They are unique, since $\kappa\notin\mathbb Q$.

\begin{lemma}\label{l71:lem:intdata}
Let $\xi\in\bh^*$ and $S=S(\xi)$.
\begin{enumerate}[label=(\alph*)]
\item For $w\in\bW$, $S(w\xi)=wS$, with $p_{w\alpha}(w\xi)=p_\alpha(\xi)$ and $q_{w\alpha}(w\xi)=q_\alpha(\xi)$.
\item $S=-S$, and $s_\alpha(S)=S$ for $\alpha\in S$. If $S$ contains all simple roots, then $S=\bD$.
\item There are $A\in\bh^*$ and $B\in\bh$ such that $\langle A,\alpha^\vee\rangle=p_\alpha$ and
$\langle\alpha,B\rangle=q_\alpha$ for all $\alpha\in S$. We can take $A\in\bh^*_{\mathbb Q}$. Then
$\xi^\perp:=\xi-A-\kappa\nu(B)$ satisfies $\langle\xi^\perp,\alpha^\vee\rangle=0$ for $\alpha\in S$.
\item There is $v\in\bW$ such that $p_\alpha(v\xi)\ge0$ for all $\alpha\in S(v\xi)\cap\bD_+$.
\end{enumerate}
\end{lemma}

\begin{proof}
(a) holds since $\langle w\xi,(w\alpha)^\vee\rangle=\langle\xi,\alpha^\vee\rangle$ and $(w\alpha|w\alpha)=(\alpha|\alpha)$.

(b) $S=-S$ is clear. Let $\alpha,\beta\in S$. Then $s_\alpha(\beta)^\vee=\beta^\vee-\langle\alpha,\beta^\vee\rangle\alpha^\vee$
and $(s_\alpha\beta|s_\alpha\beta)=(\beta|\beta)$, which gives
\[
\langle\xi,s_\alpha(\beta)^\vee\rangle=\big(p_\beta-\langle\alpha,\beta^\vee\rangle p_\alpha\big)
+\tfrac{2\kappa}{(\beta|\beta)}\big(q_\beta-\langle\beta,\alpha^\vee\rangle q_\alpha\big),
\]
using $\langle\alpha,\beta^\vee\rangle\frac{(\beta|\beta)}{(\alpha|\alpha)}=\langle\beta,\alpha^\vee\rangle$. Both brackets
are integers, and we get $s_\alpha(\beta)\in S$. If $S$ contains $\alpha_1,\dots,\alpha_r$, it is stable under
$\bW=\langle s_1,\dots,s_r\rangle$, hence contains $\bW\{\alpha_1,\dots,\alpha_r\}=\bD$.

(c) On the $\mathbb Q$-span of $\{\alpha^\vee:\alpha\in S\}$, the map $x\mapsto\langle\xi,x\rangle$ takes values in
$\mathbb Q\oplus\kappa\mathbb Q$. Its two coordinates are $\mathbb Q$-linear maps with $\alpha^\vee\mapsto p_\alpha$ and
$\alpha^\vee\mapsto\frac2{(\alpha|\alpha)}q_\alpha$. Extending them linearly to $\bh$, we get $A\in\bh^*_{\mathbb Q}$ and
$B\in\bh$ as required, since $\langle\nu(B),\alpha^\vee\rangle=\frac2{(\alpha|\alpha)}\langle\alpha,B\rangle$.

(d) Take $A$ as in (c). For $\beta\in S$ with $p_\beta>0$ we have $\langle\beta,\nu^{-1}(A)\rangle>0$, and hence there is a regular
real element $h_0\in\bh$ with $\langle\beta,h_0\rangle>0$ for all such $\beta$. Choose $v\in\bW$ with $vh_0$ dominant. If
$\alpha\in S(v\xi)\cap\bD_+$ had $p_\alpha(v\xi)<0$, then $\beta:=v^{-1}\alpha$ would satisfy $p_{-\beta}>0$ and
$\langle-\beta,h_0\rangle=-\langle\alpha,vh_0\rangle<0$, a contradiction.
\end{proof}

Fix $\xi\in\bh^*$ and $w\in\bW$. Put $S':=S(w\xi)=wS(\xi)$ and $p'_\alpha:=p_\alpha(w\xi)$,
$q'_\alpha:=q_\alpha(w\xi)$ for $\alpha\in S'$, choose $A',B'$ for $w\xi$ as in Lemma~\ref{l71:lem:intdata}(c), and put
\[
\Lambda':=w\xi-\rb+\kappa\nu(\rv)+k\Lambda_0\in\mathfrak h^*_k\qquad(\langle\Lambda',D\rangle=0).
\]
Then $\bar\Lambda'-\kappa\nu(\rv)=w\xi-\rb$, and $\gamma_{w\xi-\rb}=\gamma_{\xi-\rb}$ by \eqref{pre:eq:HC}.

\begin{lemma}\label{l71:lem:affine}
$\Delta(\Lambda')=\{\alpha+n_\alpha\delta:\ \alpha\in S'\}$ with $n_\alpha:=-q'_\alpha-\hgt(\alpha)$, and
$\langle\Lambda'+\rho,(\alpha+n_\alpha\delta)^\vee\rangle=p'_\alpha$.
\end{lemma}

\begin{proof}
The weight $\Lambda'+\rho$ has level $\kappa$ and classical part $x:=w\xi+\kappa\nu(\rv)$. For $\beta=\alpha+n\delta$,
\eqref{ss:eq:pair} and \eqref{ss:eq:nupair} give
\[
\langle\Lambda'+\rho,\beta^\vee\rangle=\langle x,\alpha^\vee\rangle+\tfrac{2n}{(\alpha|\alpha)}\kappa
=\langle w\xi,\alpha^\vee\rangle+\tfrac{2\kappa}{(\alpha|\alpha)}\big(\hgt(\alpha)+n\big).
\]
If $\alpha\notin S'$, this is never an integer. If $\alpha\in S'$, it equals
$p'_\alpha+\frac{2\kappa}{(\alpha|\alpha)}(q'_\alpha+\hgt(\alpha)+n)$, which is an integer if and only if $n=n_\alpha$, and then it
equals $p'_\alpha$.
\end{proof}

We consider the following condition on the pair $(\xi,w)$:
\[
(\star)\qquad\qquad q'_\alpha\le-\hgt(\alpha)\qquad\text{for all }\alpha\in S'\cap\bD_+ .
\]
For $\xi=\Theta_{\lambda,\cm}$ and $w=e$ it holds, since $q_\alpha(\Theta_{\lambda,\cm})=-\langle\alpha,\cm+\rv\rangle$. In this case
$\Lambda'$ is the weight $\Lp$ of \eqref{pre:eq:Lp}.

\begin{lemma}\label{l71:lem:factors}
Assume $(\star)$, and put $P':=S'\cap\bD_+$.
\begin{enumerate}[label=(\alph*)]
\item $\Delta(\Lambda')_+=\{\alpha+n_\alpha\delta:\ \alpha\in P'\}$. In particular $\Lambda'$ satisfies
\eqref{pre:eq:383}, and $\Hp(L(\Lambda'))\cong\bL(\gamma_{\xi-\rb})$.
\item Let $L(\mu)$ be a composition factor of $N(\Lambda')$, and put $\partial\mu:=\bar\Lambda'-\bar\mu$. Then
$\partial\mu\in\mathbb Z_{\ge0}P'\setminus\{0\}\subseteq\bar Q_+\setminus\{0\}$.
\item If moreover $\partial\mu\in\mathbb Z\alpha_j$ for some $j$, then $\alpha_j\in S'$, $p'_{\alpha_j}\ge1$, and
$\mu=s_\beta\circ\Lambda'$ with $\beta=\alpha_j+n_{\alpha_j}\delta$.
\end{enumerate}
\end{lemma}

\begin{proof}
(a) By $(\star)$, we have $n_\alpha\ge0$ for $\alpha\in P'$, which implies that $\alpha+n_\alpha\delta$ is positive. For $\alpha\in-P'$ we have
$n_\alpha=-n_{-\alpha}\le0$, which implies that $\alpha+n_\alpha\delta$ is negative. With Lemma~\ref{l71:lem:affine} this gives
$\Delta(\Lambda')_+$. A root $-\alpha+n\delta$ with $\alpha\in\bD_+$ and $n\ge1$ is positive and has negative classical
part, so it is not in $\Delta(\Lambda')_+$, hence not integral for $\Lambda'$. Thus, $\Lambda'$ satisfies
\eqref{pre:eq:383}, and Theorem~\ref{pre:plus}(b) gives
$\Hp(L(\Lambda'))\cong\bL(\gamma_{\bar\Lambda'-\kappa\nu(\rv)})=\bL(\gamma_{\xi-\rb})$.

(b) Here $\mu\ne\Lambda'$, as the weight space $M(\Lambda')_{\Lambda'}$ is one-dimensional. By Theorem~\ref{pre:KK} there are $m\ge1$, roots $\beta_1,\dots,\beta_m\in\Delta(\Lambda')_+$ and positive integers
$c_1,\dots,c_m$ such that, with $\mu_0:=\Lambda'$, we have $\mu_i=s_{\beta_i}\circ\mu_{i-1}=\mu_{i-1}-c_i\beta_i$ and
$\mu_m=\mu$. Then we have $\partial\mu=\sum_ic_i\bar\beta_i$, and $\bar\beta_i\in P'$ by (a).

(c) As all roots in $P'$ are positive, $\partial\mu\in\mathbb Z\alpha_j$ forces $\bar\beta_i=\alpha_j$, i.e.\
$\beta_i=\beta:=\alpha_j+n_{\alpha_j}\delta$, for all $i$. In particular $\alpha_j\in S'$. If $m\ge2$, then
$\mu_2=s_\beta\circ s_\beta\circ\Lambda'=\Lambda'$, contradicting $\mu_2=\Lambda'-c_1\beta-c_2\beta$. Hence, $m=1$,
$\mu=s_\beta\circ\Lambda'$, and $c_1=\langle\Lambda'+\rho,\beta^\vee\rangle=p'_{\alpha_j}\ge1$ by
Lemma~\ref{l71:lem:affine}.
\end{proof}

\begin{theorem}\label{l71:thm:B}
Let $\xi\in\bh^*$ and $w\in\bW$ satisfy $(\star)$. If $\bL(\gamma_{\xi-\rb})$ is $C_1$-cofinite, then
$w\xi=\Theta_{\lambda,\cm}$ for some $(\lambda,\cm)\in P_+\times\cP$, so that $\bL(\gamma_{\xi-\rb})\cong T_{\lambda,\cm}$.
\end{theorem}

\begin{proof}
Let $j\in\{1,\dots,r\}$. If no composition factor $L(\mu)$ of $N(\Lambda')$ had $\partial\mu\in\mathbb Z\alpha_j$, then
all of them would satisfy $\partial\mu\in\bar Q_+\setminus\mathbb Z\alpha_j$ by Lemma~\ref{l71:lem:factors}(b). As
$\Lambda'$ satisfies \eqref{pre:eq:383} by Lemma~\ref{l71:lem:factors}(a), Lemma~\ref{mc:lem:notC1} would then show that
$\Hp(L(\Lambda'))\cong\bL(\gamma_{\xi-\rb})$ is not $C_1$-cofinite. Therefore, for each $j$, Lemma~\ref{l71:lem:factors}(c)
gives $\alpha_j\in S'$ and $p'_{\alpha_j}\ge1$, and $(\star)$ gives $q'_{\alpha_j}\le-1$. By
Lemma~\ref{l71:lem:intdata}(b), $S'=\bD$. Then $\xi'^\perp:=w\xi-A'-\kappa\nu(B')$ is orthogonal to all coroots, which implies
$\xi'^\perp=0$ and $w\xi=A'+\kappa\nu(B')$. Put $\lambda:=A'-\rb$ and $\cm:=-B'-\rv$. As
$\langle A',\alpha^\vee\rangle=p'_\alpha\in\mathbb Z$ and $\langle\alpha,-B'\rangle=-q'_\alpha\in\mathbb Z$ for all roots $\alpha$,
with $p'_{\alpha_j}\ge1$ and $-q'_{\alpha_j}\ge1$, we get $\lambda\in P_+$ and $\cm\in\cP$. Finally
$w\xi=(\lambda+\rb)-\kappa\nu(\cm+\rv)=\Theta_{\lambda,\cm}$, and we get $\gamma_{\xi-\rb}=\gamma_{w\xi-\rb}=\gamma_{\lambda,\cm}$,
and $\bL(\gamma_{\xi-\rb})=T_{\lambda,\cm}$ by \eqref{pre:eq:T}.
\end{proof}

\begin{corollary}\label{l71:cor:classes}
\begin{enumerate}[label=(\alph*)]
\item Let $\eta\in P$ and $\cm\in\cP$. Then $\bL(\gamma_{\eta-\kappa\nu(\cm+\rv)})$ is $C_1$-cofinite if and only if
$\eta\in P_+$, i.e.\ if and only if it is $T_{\eta,\cm}$.
\item Let $\lambda\in P_+$ and $\check\zeta\in\check P$. Then $\bL(\gamma_{\lambda-\kappa\nu(\check\zeta+\rv)})$ is
$C_1$-cofinite if and only if $\check\zeta\in\cP$.
\item If $\bM(\gamma)$ is simple, then $\bL(\gamma)=\bM(\gamma)$ is not $C_1$-cofinite. This applies to
$\gamma=\gamma_{\xi-\rb}$ whenever $q_\alpha(\xi)=0$ for all $\alpha\in S(\xi)$, for instance if $S(\xi)=\emptyset$.
\item For $\bg=\mathfrak{sl}_2$, Conjecture~\ref{l71:conj} holds.
\end{enumerate}
\end{corollary}

\begin{proof}
(a) Put $\xi:=\eta+\rb-\kappa\nu(\cm+\rv)$ and $w=e$. By \eqref{ss:eq:nupair},
$\langle\xi,\alpha^\vee\rangle=\langle\eta+\rb,\alpha^\vee\rangle-\frac{2\kappa}{(\alpha|\alpha)}\langle\alpha,\cm+\rv\rangle$, and we get
$S(\xi)=\bD$ and $q_\alpha(\xi)=-\langle\alpha,\cm+\rv\rangle\le-\hgt(\alpha)$ for $\alpha\in\bD_+$. This is $(\star)$, and
$\Lambda'=\eta-\kappa\nu(\cm)+k\Lambda_0$. If $\bL(\gamma_{\xi-\rb})$ is $C_1$-cofinite, Theorem~\ref{l71:thm:B} gives
$\xi=\lambda+\rb-\kappa\nu(\cm'+\rv)$ with $(\lambda,\cm')\in P_+\times\cP$. Then $\eta-\lambda=\kappa\nu(\cm-\cm')$, where
$\eta-\lambda\in P$ and $\nu(\cm-\cm')\in\bh^*_{\mathbb Q}$. As $\kappa\notin\mathbb Q$, both sides vanish, and
$\eta=\lambda\in P_+$. The converse is Theorem~\ref{mc:thm:C}.

(b) By Lemma~\ref{mc:lem:dualityY} with $u=e$, the isomorphism of Theorem~\ref{pre:FF} matches
$\bL(\gamma_{\lambda-\kappa\nu(\check\zeta+\rv)})$, whose point is $q\big((\lambda+\rb)-\kappa\nu(\check\zeta+\rv)\big)$, with the
simple $\cW^{\check k}(\Lg)$-module whose point is $q'\big((\check\zeta+\rv)-\check\kappa\check\nu(\lambda+\rb)\big)$. For
$\Lg$ the roles of $(P,\cP,\rb,\rv,\nu,\kappa)$ are played by $(\check P,P_+,\rv,\rb,\check\nu,\check\kappa)$, and hence this is the
module of (a) for $(\Lg,\check k)$, with $\eta=\check\zeta$ and $\cm=\lambda$. Since $C_1$-cofiniteness is defined in
terms of the vertex operator algebra alone, (a) for $(\Lg,\check k)$ gives (b).

(c) Write $\gamma=\gamma_{\xi-\rb}$, and let $\Lambda':=\xi-\rb+\kappa\nu(\rv)+k\Lambda_0$, $M:=M(\Lambda')$ and
$y_0:=|\Lambda'\rangle\in\Hp(M)$. By Theorem~\ref{pre:plus}(a) and Proposition~\ref{mc:prop:detector}(a), $y_0\neq0$ is a
highest weight vector of weight $\gamma$, so $X:=U(\cW)y_0$ is a nonzero quotient of $\bM(\gamma)$, hence $X\cong\bM(\gamma)$.
Proposition~\ref{mc:prop:detector}(d) with $K=0$ gives
$\dim X/C_1(X)\ge\#\{b\ge0:f^b\bar v\ne0\text{ in }\Phc(M)\}$, and this is infinite, since $\Phc(M)\cong\bar M(\bar\Lambda')$ is a Verma module of $\bg$ by Lemma~\ref{mc:lem:coinv}(c) and $r\ge1$.

Now suppose that $q_\alpha(\xi)=0$ for all $\alpha\in S:=S(\xi)$, and choose $v$ as in Lemma~\ref{l71:lem:intdata}(d).
Put $\Lambda:=-v\xi-\rb+k\Lambda_0$. For $\beta=\alpha+n\delta$, \eqref{ss:eq:pair} gives
$\langle\Lambda+\rho,\beta^\vee\rangle=-\langle v\xi,\alpha^\vee\rangle+\frac{2\kappa}{(\alpha|\alpha)}n$. By
Lemma~\ref{l71:lem:intdata}(a) this is an integer if and only if $\alpha\in vS$ and $n=0$, and then it equals $-p_\alpha(v\xi)$. We get
$\Delta(\Lambda)_+=vS\cap\bD_+$, and $\Lambda+\rho$ pairs non-positively with all of these roots. By
Theorem~\ref{pre:KK}, $M(\Lambda)$ is simple. Moreover $\bar\Lambda$ is anti-dominant, since
$\langle\bar\Lambda+\rb,\alpha^\vee\rangle=-\langle v\xi,\alpha^\vee\rangle$ is not a positive integer for $\alpha\in\bD_+$. By
Theorem~\ref{pre:minus}(b), $\bM(\gamma_{-w_0\bar\Lambda})\cong\Hm0(M(\Lambda))=\Hm0(L(\Lambda))\cong\bL(\gamma_{-w_0\bar\Lambda})$
is simple. Finally $-w_0\bar\Lambda+\rb=w_0v\xi$, and we have $\gamma_{-w_0\bar\Lambda}=\gamma$ by \eqref{pre:eq:HC}.

(d) Let $\bg=\mathfrak{sl}_2$, with positive root $\alpha$, and let $\gamma=\gamma_{\xi-\rb}$. If $S(\xi)=\emptyset$, or if
$S(\xi)=\{\pm\alpha\}$ and $q_\alpha(\xi)=0$, apply (c). Otherwise choose $w\in\bW$ with $q_\alpha(w\xi)<0$, which is
possible by Lemma~\ref{l71:lem:intdata}(a) as $q_{-\alpha}=-q_\alpha$. As $\hgt(\alpha)=1$, this is $(\star)$, and
Theorem~\ref{l71:thm:B} applies. The ``if'' part is Theorem~\ref{mc:thm:C}.
\end{proof}

For $\bg=\mathfrak{sl}_2$, write $x=\langle\xi,\alpha^\vee\rangle$. Corollary~\ref{l71:cor:classes}(d) says that
$\bL(\gamma_{\xi-\rb})$ is $C_1$-cofinite if and only if $x\in\pm(s-\kappa r)$ with $r,s\in\mathbb Z_{\ge1}$, i.e.\ if
and only if the Virasoro module has conformal weight $h_{r,s}$ with $r,s\ge1$. This agrees with \cite{CJORY}.

\begin{corollary}\label{mc:cor:hw}
Let $\gamma$ be a character of $\Zg$.
\begin{enumerate}[label=(\alph*)]
\item If $\gamma=\gamma_{\lambda,\cm}$ for some $(\lambda,\cm)\in P_+\times\cP$, the $C_1$-cofinite quotients of
$\bM(\gamma)$ are $T_{\lambda,\cm}$ and $0$. Consequently, a highest weight $\cW$-module with simple quotient $T_{\lambda,\cm}$
is $C_1$-cofinite if and only if it is isomorphic to $T_{\lambda,\cm}$.
\item If $\bL(\gamma)$ is not $C_1$-cofinite, for instance if $\gamma\ne\gamma_{\lambda,\cm}$ for all $(\lambda,\cm)$ and
$\gamma$ is covered by Theorem~\ref{l71:thm:B} or Corollary~\ref{l71:cor:classes}, then $\bM(\gamma)$ has no nonzero
$C_1$-cofinite quotient.
\end{enumerate}
\end{corollary}

\begin{proof}
A nonzero quotient $X$ of $\bM(\gamma)$ has the quotient $\bL(\gamma)$. If $X$ is $C_1$-cofinite, then so is $\bL(\gamma)$ by Lemma~\ref{mc:lem:C1basic}(b). This proves (b). In (a), $X=\bM(\gamma)/N'$ with $N'\subseteq N(\gamma)$, and
$N'=N(\gamma)$ by Theorem~\ref{mc:cor:main}. The last assertion of (a) follows from Theorem~\ref{pre:hw}(a).
\end{proof}

\subsection{Intertwining operators of type \texorpdfstring{$\binom{\bL(\gamma)}{T_{\lambda,0}\ T_{0,\cm}}$}{(L; T, T)}}\label{fr:sec:FZ}
Theorem~\ref{mc:thm:C} provides a nonzero intertwining operator of type $\binom{T_{\lambda,\cm}}{T_{\lambda,0}\ T_{0,\cm}}$.
We now show that it is unique up to a scalar, and that no other simple module can occur as a target. All modules in
this subsection are ordinary, and by Lemma~\ref{fr:lem:nolog} intertwining operators have no logarithms.

\begin{theorem}\label{fr:thm:main}
For all $\lambda,\lambda'\in P_+$ and $\cm,\cm'\in\cP$,
\[
\dim\IO{T_{\lambda',\cm'}}{T_{\lambda,0}}{T_{0,\cm}}=\delta_{\lambda,\lambda'}\,\delta_{\cm,\cm'} .
\]
\end{theorem}

The lower bound is Theorem~\ref{mc:thm:C}. For the upper bound we put $T_{\lambda,0}$ in the bimodule slot of the Frenkel--Zhu bound of Lemma~\ref{fr:lem:FZ}. Its Frenkel--Zhu bimodule is $A(T_{\lambda,0})\cong H^0_f(E_\lambda\otimes\U)$
by \cite[Theorem~8.1]{Ara15a}, and we compute it with Kostant's Whittaker modules in Proposition~\ref{fr:prop:whittaker}. The result is that only targets whose central character is a translate of
$\gamma_{0,\cm}$ by a weight of $E_\lambda$ can occur. Since $\kappa\notin\mathbb Q$, the two labels separate by Lemma~\ref{fr:lem:sep}. Feigin--Frenkel duality gives the mirror bound, and the two bounds meet at $(\lambda,\cm)$
with multiplicity $\le1$. The proof also gives a bound for fusion with $T_{\lambda,0}$ in general, which is Proposition~\ref{fr:prop:boundmu}. It changes only the first label, and only by weights of $E_\lambda$. The extension
to arbitrary simple targets is Proposition~\ref{fr:prop:anytarget}.

Let $V$ be a vertex operator algebra with Zhu's algebra $A(V)$, and $M$ a $V$-module. For homogeneous $a\in V$ and
$w\in M$ put \cite[Section~1.5]{FZ92}
\begin{gather*}
a*w=\operatorname{Res}_zY(a,z)\tfrac{(1+z)^{\wt a}}{z}w,\qquad
w*a=\operatorname{Res}_zY(a,z)\tfrac{(1+z)^{\wt a-1}}{z}w,\\
a\circ w=\operatorname{Res}_zY(a,z)\tfrac{(1+z)^{\wt a}}{z^2}w .
\end{gather*}
Then $A(M):=M/\operatorname{span}\{a\circ w\}$ is an $A(V)$-bimodule, with $[a]*[w]=[a*w]$ and $[w]*[a]=[w*a]$. The
functor $M\mapsto A(M)$ is right exact \cite[Proposition~1.5.4]{FZ92}. For $V=\cW$ we have $A(\cW)=\Zh(\cW)=\Zg$ by Section~\ref{pre:ss:W}, and we write $Z:=\Zg$ in this subsection.

Recall that $\bnp=\bg_{>0}$ for the principal grading. Let $\bar\chi_+(y):=(f|y)$ for $y\in\bn$, and
$I_{\bar\chi_+}:=\{y-\bar\chi_+(y):y\in\bn\}$. The character $\bar\chi_+$ of $\bn$ is nondegenerate.

\begin{theorem}\label{fr:thm:Ara}
\begin{enumerate}[label=\textup{(\alph*)}]
\item For a Harish-Chandra bimodule $X$ put
$H^0_f(X):=(X\otimes_{U(\bn)}\mathbb C_{\bar\chi_+})^{\operatorname{ad}\bn}=(X/XI_{\bar\chi_+})^{\operatorname{ad}\bn}$. The functor
$H^0_f$ is exact on Harish-Chandra bimodules \cite[Theorem~3.2(ii)]{Ara15a}, \cite{Gin}, \cite{Los}. Moreover
$Z\to H^0_f(\U)=U(\bg,f)$, $z\mapsto[z]$, is an algebra isomorphism \cite[Section~2]{Kos78}, and the two $Z$-actions on
$H^0_f(X)$ are induced by left and right multiplication on $X$.
\item \cite[Theorem~8.1]{Ara15a}. For $M\in\KL$, $A(\Hp(M))\cong H^0_f(A(M))$ as $U(\bg,f)=Z$-bimodules, where $A(M)$ is
taken for the Sugawara conformal vector. In \cite{Ara15a} a shifted one is used, and the two bimodules are identified by
\cite[Proposition~5.1]{Ara15a}.
\item \cite{FZ92}. $A(V_k(\lambda))\cong E_\lambda\otimes\U$ with left action $x(e\otimes u)=xe\otimes u+e\otimes xu$
and right action $(e\otimes u)x=e\otimes ux$, the class of $e$ in the top $E_\lambda$ of
$V_k(\lambda)$ going to $e\otimes1$. For $a=x(-1)\ket{0}$ we have $w*a=x(-1)w$ and $a*w-w*a=x(0)w$, which
fixes the sides.
\end{enumerate}
\end{theorem}

For a $\bg$-module $M$ put $\Wh(M):=\{m\in M:ym=\bar\chi_+(y)m\ \ \forall y\in\bn\}$, and for $\xi\in\bh^*$ let
\[
\Yk\xi:=\U/(\U\mf_\xi+\U I_{\bar\chi_+});
\]
$Z$ acts on $\Yk\xi$ by $\gamma_\xi$.

\begin{theorem}[Kostant {\cite{Kos78}}, Mili\v{c}i\'c--Soergel {\cite{MS97}}]\label{fr:thm:Kos}
Let $\xi\in\bh^*$.
\begin{enumerate}[label=\textup{(\alph*)}]
\item $\Wh(\Yk\xi)=\mathbb C\bar1$ \cite[Theorem~3.6.1]{Kos78}.
\item For a finite-dimensional $\bg$-module $E$, $E\otimes\Yk\xi$ has a filtration by $\U$-submodules whose
subquotients are the $\Yk{\xi+\beta}$, with $\beta$ running over the weights of $E$ counted with multiplicity
\cite[Lemma~5.12]{MS97}. For nondegenerate $\bar\chi_+$ this is due to Kostant (see \cite[proof of Lemma~5.12]{MS97}).
\end{enumerate}
\end{theorem}

In the following lemma and its proof, $V$ is a $\cW$-algebra $\cW^{k'}(\mathfrak a)$ of a simple Lie algebra $\mathfrak a$, at a non-critical
level $k'$. We use $V=\cW^k(\bg)$ and $V=\cW^{\check k}(\Lg)$. For a
highest weight $V$-module $T$, any vector of degree $q>0$ relative to the lowest weight space is a sum of vectors
$b_{(m)}u''$, where $b_{(m)}$ raises the degree by some $d\ge1$ and $u''$ has degree $q-d$. This follows from the PBW
spanning set of Verma modules \cite[Section~5.1]{Ara07}.

\begin{lemma}[Frenkel--Zhu bound]\label{fr:lem:FZ}
Let $M$ be an ordinary $V$-module. Let $T_2,T_3$ be simple ordinary $V$-modules with one-dimensional lowest weight
spaces $\mathbb Cv_2$, $\mathbb Cv_3$ of weights $h_2,h_3$, on which $A(V)$ acts by characters $\gamma_2,\gamma_3$.
Put
\[
Q:=\mathbb C_{\gamma_3}\otimes_{A(V)}A(M)\otimes_{A(V)}\mathbb C_{\gamma_2}
=M\big/\operatorname{span}\{a\circ w,\ a*w-\gamma_3(a)w,\ w*a-\gamma_2(a)w\}.
\]
Then the map $\mathcal Y\mapsto\varphi_{\mathcal Y}$ constructed in the proof is an injective linear map
$\IO{T_3}{M}{T_2}\to Q^*$. In particular, if $Q$ is finite-dimensional, then $\dim\IO{T_3}{M}{T_2}\le\dim Q$.
\end{lemma}

\begin{proof}
Let $T_3'=D(T_3)$ be the contragredient module, $\langle\ ,\ \rangle$ the pairing, and $v_3^*\in T_3'$ the vector
of degree $0$ with $\langle v_3^*,v_3\rangle=1$. Both $T_2$ and $T_3'$ are simple highest weight modules. For
homogeneous $a\in V$ put $o(a)=a_{(\wt a-1)}$, which acts on $\mathbb Cv_j$ by $\gamma_j(a)$. Let
$\mathcal Y\in\IO{T_3}{M}{T_2}$. For homogeneous $w\in M$, the $L_0$-property gives
$\langle v_3^*,\mathcal Y(w,z)v_2\rangle=\varphi(w)\,z^{h_3-h_2-\wt w}$ for a scalar $\varphi(w)$. Extend
$\varphi=\varphi_{\mathcal Y}$ linearly to $M$.

The argument of \cite[Section~1.5]{FZ92} and \cite{Li99} shows that $\varphi$ factors through $Q$. Indeed, pairing the
commutator formula and the Jacobi identity for $Y(a,z_1)$ and $\mathcal Y(w,z_2)$ with $v_3^*$ and $v_2$ gives
$\varphi(a*w)=\gamma_3(a)\varphi(w)$, $\varphi(w*a)=\gamma_2(a)\varphi(w)$ and $\varphi(a\circ w)=0$. The powers of $z$ are
not integral here, but they enter only through the common factor $z^{h_3-h_2-\wt w}$.

It remains to show that $\mathcal Y\mapsto\varphi_{\mathcal Y}$ is injective. Suppose $\varphi=0$. Since $T_2$ and
$T_3'$ are generated by $v_2$ and $v_3^*$, the commutator formula expresses any matrix coefficient
$\langle u',\mathcal Y(w,z)u\rangle$, $u'\in T_3'$, $u\in T_2$, through matrix coefficients
$\langle v_3^*,\mathcal Y(w',z)v_2\rangle$, $w'\in M$, by induction on the degrees of $u'$ and $u$, and we get
$\mathcal Y=0$.
\end{proof}

\begin{proposition}\label{fr:prop:whittaker}
Let $\lambda\in P_+$, $\xi\in\bh^*$ and let $\gamma$ be a character of $Z$. Let $\beta_1,\dots,\beta_N$ be the weights of
$E_\lambda$, listed with multiplicity ($N=\dim E_\lambda$). Then
\[
\dim\ \mathbb C_\gamma\otimes_ZA(T_{\lambda,0})\otimes_Z\mathbb C_{\gamma_\xi}\ \le\
\#\{i:\ \gamma_{\xi+\beta_i}=\gamma\}.
\]
\end{proposition}

\begin{proof}
 By Theorem~\ref{fr:thm:Ara}(b),(c), $A(T_{\lambda,0})\cong H^0_f(X)$ as $Z$-bimodules, where
$X:=E_\lambda\otimes\U$ is the Harish-Chandra bimodule of Theorem~\ref{fr:thm:Ara}(c).

We first compute the right fiber. Recall that $Z$ is a polynomial algebra on generators $z_1,\dots,z_r$, and
$\mf_\xi=(z_i-\gamma_\xi(z_i))_i$. Right multiplication by $z_i-\gamma_\xi(z_i)$ is a bimodule endomorphism of $X$,
as $z_i$ is central. This gives an exact sequence of Harish-Chandra bimodules
\[
X^{\oplus r}\longrightarrow X\longrightarrow X/X\mf_\xi\longrightarrow0,\qquad
(x_i)\mapsto\textstyle\sum_ix_i\,(z_i-\gamma_\xi(z_i)).
\]
By Theorem~\ref{fr:thm:Ara}(a), $H^0_f$ is exact, and it sends right multiplication by $z$ to the right action of $z$. Therefore, we have
\[
H^0_f(X)\otimes_Z\mathbb C_{\gamma_\xi}=H^0_f(X)/H^0_f(X)\mf_\xi\cong H^0_f(X/X\mf_\xi).
\]

Next, we pass to Whittaker vectors. We have $X/X\mf_\xi=E_\lambda\otimes U_\xi$ with $U_\xi:=\U/\U\mf_\xi$, and
$(E_\lambda\otimes U_\xi)/(E_\lambda\otimes U_\xi)I_{\bar\chi_+}=E_\lambda\otimes\Yk\xi$, with the diagonal left action. For
$y\in\bn$, $\operatorname{ad}(y)[x]=[yx]-[xy]=y\cdot[x]-\bar\chi_+(y)[x]$ there. By Theorem~\ref{fr:thm:Ara}(a),
\[
H^0_f(X/X\mf_\xi)=\Wh(E_\lambda\otimes\Yk\xi),
\]
on which the left action of $Z$ is the diagonal action of $Z\subset\U$. It follows that the left-hand side of the proposition
is $\dim V/\mf_\gamma V$ with $V:=\Wh(E_\lambda\otimes\Yk\xi)$, where $\gamma=\gamma_\eta$ and $\mf_\gamma:=\mf_\eta$.

It remains to bound $\dim V/\mf_\gamma V$ using composition factors. Let $0=M_0\subset M_1\subset\dots\subset M_N=E_\lambda\otimes\Yk\xi$ be the
filtration of Theorem~\ref{fr:thm:Kos}(b), with $M_i/M_{i-1}\cong\Yk{\xi+\beta_i}$ after renumbering. The subspaces $\Wh(M_i)$
are $Z$-stable, and $\Wh(M_i)\cap M_{i-1}=\Wh(M_{i-1})$. Thus,
\[
\Wh(M_i)/\Wh(M_{i-1})\hookrightarrow\Wh(\Yk{\xi+\beta_i})=\mathbb C\bar1
\]
is $Z$-equivariant by Theorem~\ref{fr:thm:Kos}(a), and $Z$ acts on the right-hand side by $\gamma_{\xi+\beta_i}$. It follows that $V$ has
dimension $\le N$, and its composition factors as a $Z$-module are among the $\mathbb C_{\gamma_{\xi+\beta_i}}$, with
$[V:\mathbb C_\gamma]\le\#\{i:\gamma_{\xi+\beta_i}=\gamma\}$. Finally, $V=\bigoplus_{\gamma'}V^{[\gamma']}$ is the sum
of its generalized eigenspaces, and $\mf_\gamma V^{[\gamma']}=V^{[\gamma']}$ for $\gamma'\ne\gamma$. We get
$\dim V/\mf_\gamma V\le\dim V^{[\gamma]}=[V:\mathbb C_\gamma]$.
\end{proof}

\begin{lemma}\label{fr:lem:sep}
Let $\lambda',\lambda''\in P_+$, $\cm',\cm''\in\cP$ and $\beta\in P$. Then
$\gamma_{\lambda''-\kappa\nu(\cm''+\rv)+\beta}=\gamma_{\lambda'-\kappa\nu(\cm'+\rv)}$ if and only if $\cm''=\cm'$
and $\lambda'=\lambda''+\beta$.
\end{lemma}

\begin{proof}
``If'' is clear. Conversely, suppose there is $w\in\bW$ with
\[
w(\lambda''+\beta+\rb)-\kappa\,w\nu(\cm''+\rv)=\lambda'+\rb-\kappa\,\nu(\cm'+\rv).
\]
Put $a:=w(\lambda''+\beta+\rb)-\lambda'-\rb\in P$ and $b:=\nu(w(\cm''+\rv))-\nu(\cm'+\rv)$, using
$w\nu(x)=\nu(wx)$. Then $b\in\mathbb Q\otimes P$, as $\nu(\alpha_i^\vee)=2\alpha_i/(\alpha_i|\alpha_i)$ and
$(\alpha_i|\alpha_i)\in\mathbb Q$. The equation says $a=\kappa b$. In the basis of fundamental weights all
coordinates of $a$ and $b$ are rational. Since $\kappa\notin\mathbb Q$, we get $b=0$ and $a=0$, which implies
$w(\cm''+\rv)=\cm'+\rv$, where both sides are regular dominant. Thus, $w=1$ and $\cm''=\cm'$, and then
$\lambda''+\beta=\lambda'$.
\end{proof}

\begin{proposition}\label{fr:prop:boundmu}
For $\lambda,\lambda',\lambda''\in P_+$ and $\cm',\cm''\in\cP$,
\[
\dim\IO{T_{\lambda',\cm'}}{T_{\lambda,0}}{T_{\lambda'',\cm''}}\ \le\ \delta_{\cm',\cm''}\,\dim E_\lambda(\lambda'-\lambda'').
\]
\end{proposition}

\begin{proof}
Apply Lemma~\ref{fr:lem:FZ} with $M=T_{\lambda,0}$, $T_2=T_{\lambda'',\cm''}$ and $T_3=T_{\lambda',\cm'}$. By
\eqref{pre:eq:T}, $\gamma_2=\gamma_\xi$ with $\xi:=\lambda''-\kappa\nu(\cm''+\rv)$, and
$\gamma_3=\gamma_{\lambda'-\kappa\nu(\cm'+\rv)}$. Proposition~\ref{fr:prop:whittaker} shows that $Q$ is finite-dimensional, of dimension at
most $\#\{i:\gamma_{\xi+\beta_i}=\gamma_3\}$, and hence this number bounds $\dim\IO{T_{\lambda',\cm'}}{T_{\lambda,0}}{T_{\lambda'',\cm''}}$. By Lemma~\ref{fr:lem:sep} this is $0$ unless $\cm''=\cm'$. If $\cm''=\cm'$, it
is the number of $i$ with $\beta_i=\lambda'-\lambda''$, i.e.\ $\dim E_\lambda(\lambda'-\lambda'')$.
\end{proof}

\begin{proposition}\label{fr:prop:boundlambda}
For $\lambda,\lambda'\in P_+$ and $\cm,\cm'\in\cP$,
\[
\dim\IO{T_{\lambda',\cm'}}{T_{\lambda,0}}{T_{0,\cm}}\ \le\ \delta_{\lambda,\lambda'}\,\dim{}^LE_{\cm}(\cm'),
\]
where ${}^LE_{\cm}$ is the irreducible $\Lg$-module of highest weight $\cm$.
\end{proposition}

\begin{proof}
Intertwining operators are defined in terms of the vertex algebra, its conformal vector and the modules. Hence,
Theorem~\ref{pre:FF} and Section~\ref{pre:ss:tensor}(d) give
\[
\dim\IO{T_{\lambda',\cm'}}{T_{\lambda,0}}{T_{0,\cm}}
=\dim\IO{{}^LT_{\cm',\lambda'}}{{}^LT_{0,\lambda}}{{}^LT_{\cm,0}}
=\dim\IO{{}^LT_{\cm',\lambda'}}{{}^LT_{\cm,0}}{{}^LT_{0,\lambda}},
\]
where ${}^LT={}^LT^{\check k}$ for $\cW^{\check k}(\Lg)$ and $\check k\notin\mathbb Q$. Weights of $\Lg$ are
coweights of $\bg$, and coweights of $\Lg$ are weights of $\bg$. Now apply Proposition~\ref{fr:prop:boundmu} to
$(\Lg,\check k)$ with first labels $(\cm,\cm',0)$ and second labels $(\lambda',\lambda)$. It gives the bound
$\delta_{\lambda',\lambda}\dim{}^LE_{\cm}(\cm')$.
\end{proof}

\begin{proof}[Proof of Theorem~\ref{fr:thm:main}]
Propositions~\ref{fr:prop:boundmu} (with $\lambda''=0$, $\cm''=\cm$) and~\ref{fr:prop:boundlambda} give
\[
\dim\IO{T_{\lambda',\cm'}}{T_{\lambda,0}}{T_{0,\cm}}\le
\min\big(\delta_{\cm,\cm'}\dim E_\lambda(\lambda'),\ \delta_{\lambda,\lambda'}\dim{}^LE_{\cm}(\cm')\big).
\]
If $(\lambda',\cm')\ne(\lambda,\cm)$, one of the two Kronecker deltas vanishes. If $(\lambda',\cm')=(\lambda,\cm)$,
the bound is $\dim E_\lambda(\lambda)=1$, and Theorem~\ref{mc:thm:C} gives $\ge1$.
\end{proof}

\begin{proposition}\label{fr:prop:anytarget}
Let $\lambda\in P_+$, $\cm\in\cP$, and let $\gamma$ be a character of $Z$. Then
$\dim\IO{\bL(\gamma)}{T_{\lambda,0}}{T_{0,\cm}}$ is $1$ if $\bL(\gamma)\cong T_{\lambda,\cm}$, and $0$ otherwise.
\end{proposition}

\begin{proof}
Suppose the space is nonzero. Recall that $\bL(\gamma)$ is a simple ordinary module with one-dimensional lowest
weight space, on which $Z$ acts by $\gamma$. Lemma~\ref{fr:lem:FZ} and Proposition~\ref{fr:prop:whittaker}, with
$M=T_{\lambda,0}$, $T_2=T_{0,\cm}$ and $T_3=\bL(\gamma)$, give $\gamma=\gamma_{\xi+\beta}$ for some weight $\beta$ of
$E_\lambda$, where $\xi:=-\kappa\nu(\cm+\rv)$.

Now use duality, with the notation $q$, $q'$, $\check\gamma_{\eta'}$ introduced before Lemma~\ref{mc:lem:dualityY}. By
that lemma, the isomorphism of Theorem~\ref{pre:FF} matches $\bL(\gamma)$ with the simple $\cW^{\check k}(\Lg)$-module
$\bL(\check\gamma)$ whose point is $q'(-\check\kappa\check\nu(y))$, where $y:=\xi+\beta+\rb$. That is, the point of $\check\gamma$ is
\[
q'\big(\cm+\rv-\check\kappa\check\nu(\beta+\rb)\big).
\]
On the other hand, as in the proof of Proposition~\ref{fr:prop:boundlambda}, Theorem~\ref{pre:FF} and Section~\ref{pre:ss:tensor}(d) give
$\IO{\bL(\check\gamma)}{{}^LT_{\cm,0}}{{}^LT_{0,\lambda}}\ne0$. By \eqref{pre:eq:T} for $\Lg$, the character of
${}^LT_{0,\lambda}$ is $\check\gamma_{-\check\kappa\check\nu(\lambda+\rb)}$, and hence Lemma~\ref{fr:lem:FZ} and
Proposition~\ref{fr:prop:whittaker} for $(\Lg,\check k)$ give a weight $\beta'$ of ${}^LE_{\cm}$ such that the point of
$\check\gamma$ is also $q'\big(\beta'+\rv-\check\kappa\check\nu(\lambda+\rb)\big)$. Hence, there is $w\in\bW$ with
\[
\cm+\rv-w(\beta'+\rv)=\check\kappa\,\check\nu\big(\beta+\rb-w(\lambda+\rb)\big).
\]
The left-hand side lies in $\check P$. The right-hand side is $\check\kappa$ times an element of
$\mathbb Q\otimes\check P$, since $\check\nu(\alpha_i)=\kappa^{-1}\check\kappa^{-1}\nu^{-1}(\alpha_i)\in\mathbb Q\alpha_i^\vee$, as $\kappa\check\kappa=1/r^\vee$. Since $\check\kappa\notin\mathbb Q$, both sides vanish, which implies
$\beta+\rb=w(\lambda+\rb)$.

Finally, $w^{-1}\beta$ is a weight of $E_\lambda$, and we have $\lambda-w^{-1}\beta\in\mathbb Z_{\ge0}\bD_+$, the set of
nonnegative integral combinations of positive roots. On the other hand,
$w^{-1}\beta-\lambda=\rb-w^{-1}\rb\in\mathbb Z_{\ge0}\bD_+$, and we get $w^{-1}\rb=\rb$, which implies $w=1$ and $\beta=\lambda$. Thus,
$\gamma=\gamma_{\lambda-\kappa\nu(\cm+\rv)}$, and $\bL(\gamma)\cong T_{\lambda,\cm}$ by \eqref{pre:eq:T}. The dimension
is then given by Theorem~\ref{fr:thm:main}.
\end{proof}

%======================================================================
\section{Semisimplicity}\label{sec:ss}

In this section we prove that the category $\Ofin$ is semisimple. The proof uses the highest weight theory of $\cW$, the ``$-$''
reduction, the linkage principle of Section~\ref{pre:ss:T}, and the Kac--Kazhdan determinant of the affine Lie algebra.

Throughout this section, a \emph{$\cW$-module} is a generalized $\cW$-module with finite-dimensional generalized $L_0$-eigenspaces in the sense of Section~\ref{pre:ss:C1}. We do not assume that $L_0$ or any other zero mode acts semisimply.
Extensions of $\cW$-modules are $\cW$-modules.

\begin{theorem}\label{ss:thm:main}
Any $\cW$-module of finite length all of whose composition factors are isomorphic to modules $T_{\lambda,\cm}$,
$(\lambda,\cm)\in P_+\times\cP$, is a direct sum of such modules. That is, the category $\Ofin$ is semisimple.
\end{theorem}

Theorem~\ref{ss:thm:main} follows from the next two propositions by induction on the length, as shown in Section~\ref{ss:sec:proofmain}.

\begin{proposition}\label{ss:prop:distinct}
Let $T=T_{\lambda,\cm}$ and $T'=T_{\lambda',\cm'}$ with $(\lambda,\cm)\neq(\lambda',\cm')$. Then any exact
sequence of $\cW$-modules $0\to T\to N\to T'\to0$ splits.
\end{proposition}

\begin{proposition}\label{ss:prop:self}
Let $T=T_{\lambda,\cm}$. Then any exact sequence of $\cW$-modules $0\to T\to N\to T\to0$ splits.
\end{proposition}

If $\Zg$ acts semisimply on lowest weight spaces, the vanishing of self-extensions follows immediately from Lemma~\ref{ss:lem:bottom}(b). Thus, Proposition~\ref{ss:prop:self} says that no Jordan blocks occur.
The main difficulty in proving semisimplicity is to rule out nontrivial
self-extensions of the modules $T_{\lambda,\cm}$. Our strategy is to
transfer this problem to the affine setting, where the Jantzen filtration
and the Kac--Kazhdan determinant are available. A hypothetical non-split
self-extension determines a nonzero tangent vector $\tau$ to
$\operatorname{Spec}\Zg$, the spectrum of Zhu's algebra. We associate to
$\tau$ a first-order Verma module $\widetilde N_\tau$ and realize both
this module and its relevant quotient as minus reductions of affine
modules (Lemmas~\ref{ss:lem:GK164}, \ref{ss:lem:Ntilde} and
\ref{ss:lem:Ktransport}). The exactness of minus reduction on the
modules under consideration allows us to compare their composition
lengths. Finally, the Jantzen sum formula shows that the corresponding
affine quotient has length greater than two, contradicting the
existence of the original self-extension (Lemmas~\ref{ss:lem:layers}
and~\ref{ss:lem:jantzen}).

For extensions between distinct modules $T_{\lambda,\cm}$, the argument
is simpler: the linkage principle of Proposition~\ref{ss:prop:linkage},
together with the highest weight theory of $\cW$ and contragredient
duality, gives the required splitting in Section~\ref{ss:sec:distinct}.
The linkage principle itself is obtained from affine Verma modules by
minus reduction, using $\Hm0(M(\Lambda))\cong\bM(\gamma)$
\cite[Theorem~7.5.1]{Ara07}.

\subsection{Conventions and two auxiliary facts}\label{ss:sec:aux}
In this section the letter $t$ denotes a deformation parameter, not the loop variable of $\mathfrak g$, and
\[
\Rt:=\mathbb C[t]/(t^2).
\]
For a $\cW$-module $S$ with a lowest weight $h$ we call $S_{[h]}$ its \emph{lowest component}. By Proposition~\ref{pre:T}(c), the lowest component of
$T_{\lambda,\cm}$ is one-dimensional and has $\Zg$-character $\gamma_{\lambda,\cm}$. Besides the results of Section~\ref{sec:prelim} we use two classical facts.

\begin{lemma}[Jantzen {\cite[Lemma~5.1]{Jan79}}, {\cite[(9)]{GK11}}]\label{ss:lem:jantzenlemma}
Let $R$ be a discrete valuation ring with uniformizer $t$, and $B$ an $N\times N$ matrix over $R$ with $\det B\ne0$.
Let $L^m:=\{x\in R^N: Bx\in t^mR^N\}$ and let $\bar L^m$ be its image in $(R/tR)^N$. Then
$\sum_{m\ge1}\dim\bar L^m=\operatorname{ord}_t\det B$.
\end{lemma}

\begin{proof}
Write $B=P\,\mathrm{diag}(t^{a_1},\dots,t^{a_N})\,Q$ with $P,Q\in GL_N(R)$. Then $\dim\bar L^m=\#\{i:a_i\ge m\}$.
\end{proof}

\begin{lemma}[{\cite[Section~3.13]{Hum90}}]\label{ss:lem:jac}
If $f_1,\dots,f_r$ are homogeneous generators of $S(\bh)^{\bW}$, viewed as polynomial functions on $\bh^*$, then
$\det(\partial f_i/\partial y_j)=c\prod_{\alpha\in\bD_+}\alpha^\vee$ with $c\in\mathbb C^\times$.
\end{lemma}

\subsection{Extensions between non-isomorphic simple modules}\label{ss:sec:distinct}

\begin{proof}[Proof of Proposition~\ref{ss:prop:distinct}]
Let $0\to T\xrightarrow{\iota}N\xrightarrow{p}T'\to0$ be exact, with $T=T_{\lambda,\cm}$,
$T'=T_{\lambda',\cm'}$, $(\lambda,\cm)\neq(\lambda',\cm')$, lowest weights $h,h'$, and characters $\gamma:=\gamma_{\lambda,\cm}$ and $\gamma':=\gamma_{\lambda',\cm'}$, which are distinct by Lemma~\ref{ss:lem:Tfacts}(a). Let
$\ket{T'}$ span $T'_{[h']}$.

If $h'-h\notin\mathbb Z$, then $N=N^{(h+\mathbb Z)}\oplus N^{(h'+\mathbb Z)}$ as in Section~\ref{pre:ss:C1}.
The first summand is $\iota(T)$, and $p$ maps the second isomorphically onto $T'$, and thus the sequence
splits.

Suppose next $h'-h\in\mathbb Z_{<0}$, and choose $v'\in N_{[h']}$ with $p(v')=\ket{T'}$. For $n\ge1$,
$W_i(n)v'\in N_{[h'-n]}$ and $p(W_i(n)v')=0$, which implies $W_i(n)v'\in\iota(T_{[h'-n]})=0$ as $h'-n<h$, i.e.\
$v'\in\Omega(N)$. For $z\in\Zg$, $zv'-\gamma'(z)v'\in\iota(T)\cap N_{[h']}=\iota(T_{[h']})=0$. By
Theorem~\ref{pre:hw}(a) there is a map $\bM(\gamma')\to N$ with image $X:=U(\cW)v'$, and $p(X)=T'$. If
$X\cap\iota(T)=0$, then $p|_X:X\to T'$ is an isomorphism and its inverse splits the sequence. Otherwise
$X\cap\iota(T)$ is a nonzero submodule of the simple module $\iota(T)$, and we get $\iota(T)\subseteq X$ and
$X=N$. Then $T$ is a composition factor of a quotient of $\bM(\gamma')$, contradicting
Proposition~\ref{ss:prop:linkage}(d).

Now let $h'=h$. Since $T$ and $T'$ vanish below $h$, we have $N_{[h]}\subseteq\Omega(N)$, and it is a two-dimensional $\Zg$-module with composition factors
$\mathbb C_\gamma$ and $\mathbb C_{\gamma'}$. Since $\gamma\neq\gamma'$, it contains an eigenvector $v''$ of
character $\gamma'$ with $p(v'')\neq0$. By Theorem~\ref{pre:hw}, the module $X:=U(\cW)v''$ is a quotient of $\bM(\gamma')$ with $X_{[h]}=\mathbb Cv''$, and hence $X\cap\iota(T)=0$, and as in the previous case the sequence splits.

Finally let $h'-h\in\mathbb Z_{>0}$, and apply the functor $D$ of Theorem~\ref{pre:dual}. By Lemma~\ref{ss:lem:Tfacts}(c), we get an exact sequence $0\to D(T')\to D(N)\to D(T)\to0$ with $D(T)\cong T_{\lambda^*,\cm^*}$ and $D(T')\cong T_{\lambda'^*,\cm'^*}$. These are non-isomorphic, and their lowest weights are $h$ and $h'$, since
$D(N)_{[h]}=(N_{[h]})^*$. The quotient $D(T)$ now has the smaller lowest weight, and hence the case $h'-h\in \mathbb{Z}_{<0}$ applies with
the roles of the two modules exchanged. Then $D(N)$ splits, and so does $N\cong D(D(N))$.
\end{proof}

\subsection{Self-extensions}\label{ss:sec:self}

Fix $(\lambda,\cm)\in P_+\times\cP$. Put $T:=T_{\lambda,\cm}$, $\gamma:=\gamma_{\lambda,\cm}$, let $h$ be the
lowest weight of $T$, let $\ket T$ span $T_{[h]}$, and let $\Lambda:=\Lambda_{\lambda,\cm}$ be the affine weight of Definition~\ref{ss:def:Lambda}.

Let $0\to T\xrightarrow{\iota}N\xrightarrow{p}T\to0$ be exact. Then $N_{[h-n]}=0$ for $n\ge1$, and thus
$N_{[h]}\subseteq\Omega(N)$ is a two-dimensional $\Zg$-module. Put $e_1:=\iota(\ket T)$. Since $p$ maps $N_{[h]}$ onto $T_{[h]}$, we can choose $e_2\in N_{[h]}$ with $p(e_2)=\ket T$. Since $\Zg$ acts on $\iota(T_{[h]})$ and on $T_{[h]}$ by $\gamma$, there is a linear
map $\tau:\Zg\to\mathbb C$ with
\begin{equation}\label{ss:eq:jordan}
z\,e_1=\gamma(z)e_1,\qquad z\,e_2=\gamma(z)e_2+\tau(z)e_1\qquad(z\in\Zg).
\end{equation}
Comparing $(zz')e_2$ with $z(z'e_2)$ shows $\tau\in\Der_\gamma$. Replacing $e_2$ by $e_2+ce_1$ does not change $\tau$, and rescaling $e_1$ multiplies $\tau$ by a nonzero scalar. This $\tau$ plays the role of
$\Upsilon(N)$ in \cite[Section~1.6.1]{GK11}.

\begin{lemma}\label{ss:lem:bottom}
\begin{enumerate}[label=(\alph*)]
\item If the sequence does not split, any nonzero submodule of $N$ contains $\iota(T)$, hence meets
$N_{[h]}$. Moreover, we have $N=U(\cW)N_{[h]}$.
\item If $\tau=0$, the sequence splits.
\end{enumerate}
\end{lemma}

\begin{proof}
(a) Let $S\neq0$ be a submodule. If $S\cap\iota(T)=0$, then $p|_S$ is injective with image a nonzero
submodule of the simple module $T$, which implies that $p|_S:S\to T$ is an isomorphism and the sequence splits.
Otherwise $\iota(T)\subseteq S$, since $\iota(T)$ is simple. Next, $U(\cW)N_{[h]}$ contains
$U(\cW)e_1=\iota(T)$ and maps onto $U(\cW)\ket T=T$, and hence it equals $N$.

(b) If $\tau=0$, then $e_2\in\Omega(N)$ is a $\Zg$-eigenvector of character $\gamma$. By
Theorem~\ref{pre:hw}(a), $X:=U(\cW)e_2$ is a quotient of $\bM(\gamma)$, and we have $X_{[h]}=\mathbb Ce_2$. If the sequence
did not split, (a) would give $e_1\in X_{[h]}=\mathbb Ce_2$, which is false.
\end{proof}

From now on we assume that the sequence does not split. By Lemma~\ref{ss:lem:bottom}(b), $\tau\neq0$. We
derive a contradiction.

\begin{lemma}\label{ss:lem:tangent}
For $\eta\in\bh^*$ define $\tau_\eta\in\Der_\gamma$ by
$\tau_\eta(z):=\frac{d}{dt}\big|_{t=0}\gamma_{-w_0(\bar\Lambda+t\eta)}(z)$. Then $\eta\mapsto\tau_\eta$ is a
linear isomorphism $\bh^*\xrightarrow{\sim}\Der_\gamma$.
\end{lemma}

\begin{proof}
By Definition~\ref{ss:def:Lambda}, we have $-w_0(\bar\Lambda+t\eta)+\rb=\Theta-tw_0\eta$ with $\Theta=\Theta_{\lambda,\cm}$. Therefore, we have
$\tau_\eta(z)=-\langle d(\mathrm{HC}(z))_\Theta,\,w_0\eta\rangle$, which is linear in $\eta$. Let
$f_1,\dots,f_r$ be homogeneous generators of $S(\bh)^{\bW}=\mathrm{HC}(\Zg)$. If $\tau_\eta=0$, then
$\langle df_i(\Theta),w_0\eta\rangle=0$ for all $i$. By Lemma~\ref{ss:lem:jac} the Jacobian of $(f_i)$ at $\Theta$ is
$c\prod_{\alpha\in\bD_+}\langle\Theta,\alpha^\vee\rangle$, which is nonzero by
Lemma~\ref{ss:lem:Tfacts}(b), and we get $w_0\eta=0$. Both spaces have dimension $r$.
\end{proof}

For $\tau\in\Der_\gamma$ let $E_\tau:=\Rt$ with $z\in\Zg$ acting by multiplication by $\gamma(z)+t\tau(z)$,
and put
\[
\widetilde N_\tau:=\Ind(E_\tau).
\]
For $\eta\in\bh^*$, regarded as an element of $\mathfrak h^*$ that vanishes on $K$ and $D$, let
$\widehat E_\eta:=\Rt$ with $\mathfrak n_+$ acting by $0$ and $x\in\mathfrak h$ acting by multiplication
by $\Lambda(x)+t\eta(x)$. Put
\[
\naf_\eta:=U(\mathfrak g)\otimes_{U(\mathfrak b)}\widehat E_\eta .
\]
This is the affine Verma module of highest weight $\Lambda+t\eta$ over $\Rt$, which is free over
$U(\mathfrak n_-)$. Multiplication by $t$ is a $\mathfrak g$-endomorphism with
$t\naf_\eta\cong\naf_\eta/t\naf_\eta\cong M(\Lambda)$, and we have an exact sequence
\begin{equation}\label{ss:eq:affext}
0\to M(\Lambda)\to\naf_\eta\xrightarrow{\ \pi\ }M(\Lambda)\to0 .
\end{equation}
The operator $D$ acts semisimply on $\naf_\eta$ with eigenvalues in $-\mathbb Z_{\ge0}$, and
\[
(\naf_\eta)_0=U(\bnm)\otimes\widehat E_\eta=:\bar M_{\Rt}
\]
is the $\bg$-Verma module of highest weight $\bar\Lambda+t\eta$ over $\Rt$. Its generalized
$\Lambda$-weight space is $\widehat E_\eta$, on which $\bh$ acts semisimply only if $\eta=0$.

\begin{lemma}\label{ss:lem:Ntilde}
Let $\eta\in\bh^*$ and $\tau=\tau_\eta$. Then $\Hm i(\naf_\eta)=0$ for $i\ne0$, and
$\Hm0(\naf_\eta)\cong\widetilde N_\tau$. Consequently, $\widetilde N_\tau$ is an extension of $\bM(\gamma)$
by $\bM(\gamma)$, and $(\widetilde N_\tau)_{[h]}=1\otimes E_\tau$ is two-dimensional and corresponds to
the $D$-degree-$0$ part of $\Hm0(\naf_\eta)$.
\end{lemma}

\begin{proof}
See Appendix~\ref{app:proofs}.
\end{proof}

For $\tau\in\Der_\gamma$ let $K(\widetilde N_\tau)$ be the sum of all submodules of $\widetilde N_\tau$
whose component in $L_0$-degree $h$ is zero. Submodules are sums of their generalized
$L_0$-eigenspaces, and hence $K(\widetilde N_\tau)$ is again such a submodule, and it is the largest one.

\begin{lemma}[analogue of {\cite[Corollary~1.6.4]{GK11}}]\label{ss:lem:GK164}
Let $\tau$ be the derivation \eqref{ss:eq:jordan} of a non-split self-extension $N$ of $T$. Then
$N\cong\widetilde N_\tau/K(\widetilde N_\tau)$.
\end{lemma}

\begin{proof}
The map $E_\tau\to N_{[h]}$, $1\mapsto e_2$, $t\mapsto e_1$, is a $\Zg$-isomorphism by
\eqref{ss:eq:jordan}, with image in $\Omega(N)$. By Theorem~\ref{pre:hw}(a) it extends to $F:\widetilde N_\tau\to N$,
which is surjective by Lemma~\ref{ss:lem:bottom}(a). By Lemmas~\ref{ss:lem:tangent} and~\ref{ss:lem:Ntilde},
$(\widetilde N_\tau)_{[h]}=1\otimes E_\tau$, and $F$ maps it isomorphically onto $N_{[h]}$, which implies that $\ker F$
has zero degree-$h$ component, and we get $\ker F\subseteq K(\widetilde N_\tau)$. Conversely,
$F(K(\widetilde N_\tau))$ is a submodule of $N$ with zero degree-$h$ component, hence zero by
Lemma~\ref{ss:lem:bottom}(a). It follows that $\ker F=K(\widetilde N_\tau)$.
\end{proof}

From now on let $\eta\neq0$ and let $\tau=\tau_\eta$ be as in Lemma~\ref{ss:lem:tangent}. Let $\Kaf$ be the largest
$\mathfrak g$-submodule of $\naf:=\naf_\eta$ with zero $D$-degree-$0$ part, and put $\Qaf:=\naf/\Kaf$.

\begin{lemma}\label{ss:lem:claim}
Any nonzero $\bg$-submodule $Y$ of $\bar M_{\Rt}$ meets $\widehat E_\eta$. Consequently, $\Kaf$ is also
the largest submodule of $\naf$ whose generalized $\Lambda$-weight space is zero.
\end{lemma}

\begin{proof}
The submodule $t\bar M_{\Rt}\cong\bar M(\bar\Lambda)$ is simple, since $\bar\Lambda$ is anti-dominant by Lemma~\ref{ss:lem:introots}(c). If $Y\cap t\bar M_{\Rt}\ne0$, then $Y\supseteq t\bar M_{\Rt}\ni t\cdot1$.
Otherwise $Y$ maps injectively onto a nonzero submodule of the simple module
$\bar M_{\Rt}/t\bar M_{\Rt}\cong\bar M(\bar\Lambda)$, and we get $\bar M_{\Rt}=Y\oplus t\bar M_{\Rt}$ with both
summands $\cong\bar M(\bar\Lambda)$. Then $\bh$ would act semisimply on $\bar M_{\Rt}$, hence on
$\widehat E_\eta$. But $\bh$ acts on $\widehat E_\eta$ by $\bar\Lambda+t\eta$, which is not semisimple as
$\eta\neq0$. For the second statement, note that a submodule with zero $\Lambda$-weight space has a degree-$0$ part
that is a $\bg$-submodule of $\bar M_{\Rt}$ not meeting $\widehat E_\eta$, hence zero.
\end{proof}

\begin{lemma}\label{ss:lem:Ktransport}
Under the isomorphism $\widetilde N_\tau\cong\Hm0(\naf)$ of Lemma~\ref{ss:lem:Ntilde} we have
$K(\widetilde N_\tau)=\Hm0(\Kaf)$, and we get
$\widetilde N_\tau/K(\widetilde N_\tau)\cong\Hm0(\Qaf)$.
\end{lemma}

\begin{proof}
See Appendix~\ref{app:proofs}.
\end{proof}

Let $N(\Lambda)\subseteq M(\Lambda)$ be the maximal proper submodule and
$P:=\pi^{-1}(N(\Lambda))\subseteq\naf$, with $\pi$ as in \eqref{ss:eq:affext}.

\begin{lemma}\label{ss:lem:layers}
We have $\Kaf\subseteq P$ and $\Kaf\cap t\naf=tP$. Therefore, in the Grothendieck group, we have
\[
[\Qaf]=2[L(\Lambda)]+[N(\Lambda)/\pi(\Kaf)] .
\]
\end{lemma}

\begin{proof}
A submodule of $M(\Lambda)$ has zero $D$-degree-$0$ part if and only if it lies in $N(\Lambda)$. Indeed,
$N(\Lambda)_0$ is a proper submodule of the simple $\bg$-module $M(\Lambda)_0\cong\bar M(\bar\Lambda)$,
hence zero. Conversely, a submodule not contained in $N(\Lambda)$ contains $v_\Lambda$. Since $\pi$
preserves $D$-degrees, $\pi(\Kaf)\subseteq N(\Lambda)$, i.e.\ $\Kaf\subseteq P$.

For $x\in\naf$, we have $tx\in\Kaf$ if and only if $t\,U(\mathfrak g)x$ has zero degree-$0$ part. Since
$t:\naf\to t\naf$ factors through the isomorphism $M(\Lambda)\cong t\naf$, this holds if and only if
$U(\mathfrak g)\pi(x)$ has zero degree-$0$ part, if and only if $x\in P$. We get $\Kaf\cap t\naf=tP$.

The filtration $0\subseteq(t\naf+\Kaf)/\Kaf\subseteq P/\Kaf\subseteq\Qaf$ has subquotients
\[
t\naf/tP\cong M(\Lambda)/N(\Lambda),\qquad P/(t\naf+\Kaf)\cong N(\Lambda)/\pi(\Kaf),\qquad \naf/P\cong M(\Lambda)/N(\Lambda).\qedhere
\]
\end{proof}

\begin{lemma}[Gorelik--Kac {\cite[Proposition~1.6.5]{GK11}} and the Jantzen sum formula]\label{ss:lem:jantzen}
If $\eta\neq0$, then $\pi(\Kaf)\neq N(\Lambda)$.
\end{lemma}

\begin{proof}
Choose $\eta'\in\bh^*$ with $\langle\eta',\alpha^\vee\rangle\ne0$ for all $\alpha\in\bD$. Let
$R:=\mathbb C[t]_{(t)}$ and $\widehat\Lambda:=\Lambda+t\eta+t^2\eta'$, and let $M_R$ be the Verma module over $R$ of
highest weight $\widehat\Lambda$, so that $M_R/tM_R=M(\Lambda)$ and $M_R/t^2M_R=\naf$. Let $B_\zeta(\widehat\Lambda)$,
$\zeta\in\widehat Q_+$, be the Shapovalov matrices of $M_R$, let $M_R^m\subseteq M_R$ be the Jantzen filtration, that
is, the set of vectors whose Shapovalov pairings lie in $t^mR$, and let $M(\Lambda)^m$ be the image of $M_R^m$ in
$M(\Lambda)$. As in \cite{Jan79} and \cite[Section~1.6]{GK11}, the $M_R^m$ are submodules, $M(\Lambda)^1=N(\Lambda)$,
and $M_R^2/t^2M_R$ is the largest submodule of $\naf$ with zero $\Lambda$-weight space, which is $\Kaf$ by
Lemma~\ref{ss:lem:claim}, and we get $M(\Lambda)^2=\pi(\Kaf)$.

By Theorem~\ref{pre:KKdet} and Lemma~\ref{ss:lem:introots}(a), the factors of $\det B_\zeta(\widehat\Lambda)$ that vanish at $t=0$ are those attached to the roots $\beta=\alpha+n\delta\in\Delta(\Lambda)_+$ with $n'=n_\beta:=\langle\Lambda+\rho,\beta^\vee\rangle$, and such a factor equals
$(\beta|\beta)\big(t\langle\eta,\alpha^\vee\rangle+t^2\langle\eta',\alpha^\vee\rangle\big)$. Its order $c_\beta$ is
$1$ if $\langle\eta,\alpha^\vee\rangle\neq0$ and $2$ otherwise. By Lemma~\ref{ss:lem:jantzenlemma} and the linear
independence of the characters $\ch L(w\circ\Lambda)$, for any $y\in W(\Lambda)$
\begin{equation}\label{ss:eq:mult}
\sum_{m\ge1}[M(\Lambda)^m:L(y\circ\Lambda)]=\sum_{\beta\in\Delta(\Lambda)_+}c_\beta\,[M(s_\beta\circ\Lambda):L(y\circ\Lambda)].
\end{equation}

Take $y=s_{\beta_j}$. By Theorem~\ref{pre:fiebig} and Lemma~\ref{ss:lem:introots}(b),
$[M(s_\beta\circ\Lambda):L(s_{\beta_j}\circ\Lambda)]\ne0$ if and only if $s_\beta\le s_{\beta_j}$, if and only if
$\beta=\beta_j$, and this multiplicity is $1$. Indeed, by Lemma~\ref{ss:lem:introots}(b),
$s_{\beta_j}$ is a simple reflection of the Coxeter system $W(\Lambda)$, hence has
Bruhat length one. If the reflection $s_\beta$ satisfies
$s_\beta\le s_{\beta_j}$, it must equal $s_{\beta_j}$: a nonidentity
reflection has positive length, and the only element of positive length
below a simple reflection is that reflection itself. Thus $\beta=\beta_j$.
Consequently, the right-hand side of \eqref{ss:eq:mult} is $c_{\beta_j}$. Suppose
$\pi(\Kaf)=N(\Lambda)$. Then $M(\Lambda)^2=M(\Lambda)^1=N(\Lambda)$, and
$[N(\Lambda):L(s_{\beta_j}\circ\Lambda)]=1$ by Theorem~\ref{pre:fiebig}, and thus the left-hand side of \eqref{ss:eq:mult} is
$\ge2$. Hence, $c_{\beta_j}=2$, i.e.\ $\langle\eta,\alpha_j^\vee\rangle=0$, for all $j$, which implies $\eta=0$, a
contradiction.
\end{proof}

\begin{proof}[Proof of Proposition~\ref{ss:prop:self}]
Suppose $0\to T\to N\to T\to0$ does not split, and let $\tau$ be its derivation \eqref{ss:eq:jordan}. By
Lemma~\ref{ss:lem:bottom}(b), $\tau\ne0$, and by Lemma~\ref{ss:lem:tangent}, $\tau=\tau_\eta$ for a unique
$\eta\neq0$. Lemmas~\ref{ss:lem:GK164} and~\ref{ss:lem:Ktransport} give
\[
N\cong\widetilde N_\tau/K(\widetilde N_\tau)\cong\Hm0(\Qaf).
\]
The equality of lengths used below follows from Proposition~\ref{ss:prop:linkage}(b):
$\Qaf$ has a finite filtration whose factors are $L(w\circ\Lambda)$,
$w\in W(\Lambda)$ (as recalled in the proof of Lemma~\ref{ss:lem:Ktransport}).
Each such factor has vanishing higher minus-reduction cohomology and
nonzero simple degree-zero reduction. The long exact cohomology sequences
therefore turn a composition series of $\Qaf$ into a composition series
of $\Hm0(\Qaf)$, preserving its length. Hence, by Lemma~\ref{ss:lem:layers},
\[
2=\len(N)=\len(\Hm0(\Qaf))=\len(\Qaf)
 =2+\len\big(N(\Lambda)/\pi(\Kaf)\big).
\]
Thus $\pi(\Kaf)=N(\Lambda)$, contradicting Lemma~\ref{ss:lem:jantzen}.
Therefore, any self-extension of $T$ splits.
\end{proof}

\subsection{Proof of Theorem~\ref{ss:thm:main}, and remarks}\label{ss:sec:proofmain}

\begin{proof}[Proof of Theorem~\ref{ss:thm:main}]
We use induction on the length $\len(X)$, the case $\len(X)\le1$ being trivial. If $\len(X)\geq2$, choose a
simple submodule $S\subseteq X$. By induction $X/S\cong\bigoplus_{a=1}^mT_a$ with each
$T_a\cong T_{\lambda_a,\cm_a}$. For each $a$, let $X_a\subseteq X$ be the preimage of $T_a$. It is an
extension $0\to S\to X_a\to T_a\to0$, which splits by Proposition~\ref{ss:prop:distinct} or
Proposition~\ref{ss:prop:self}. Choose submodules $T'_a\subseteq X_a$ mapping isomorphically onto $T_a$. Then
$\sum_aT'_a$ maps onto $X/S$, with kernel $(\sum_aT'_a)\cap S$. If this kernel were nonzero it would be
all of $S$, and then the length of $\sum_aT'_a$, which is at most $m$, would be at least $m+1$. Therefore,
$\sum_aT'_a\cong X/S$ is a complement to $S$, and $X\cong S\oplus\bigoplus_aT_a$.
\end{proof}

\begin{remark}\label{ss:rem:GK}
Gorelik and Kac show that a self-extension of $L(\lambda)$ in direction $\mu\in\mathfrak h^*$ exists if and only if
$M(\lambda)^1=M(\lambda)^2$ for the Jantzen filtration along $\lambda+t\mu+t^2\mu'$
\cite[Corollary~1.6.4, Proposition~1.6.5]{GK11}. In our setting $\mathfrak h^*$ is replaced by the tangent space $\Der_\gamma$ of
$\operatorname{Spec}\Zg$, Lemma~\ref{ss:lem:GK164} is the analogue of \cite[Corollary~1.6.4]{GK11}, and the Jantzen
filtration and the sum formula \cite[(9)]{GK11} are used only on the affine side, in Lemmas~\ref{ss:lem:layers} and~\ref{ss:lem:jantzen}. The new step is the transport through $\Hm0$ in Lemmas~\ref{ss:lem:Ntilde} and~\ref{ss:lem:Ktransport}, which replaces a Jantzen sum formula for $\cW$. The framework of
\cite[Section~1.2]{GK11} does not apply to $\cW$ directly, since the zero modes $W_i(0)$ do not act diagonally on $U(\cW)_{<0}$
and need not commute in $U(\cW)$. Thus, we work with $\Zg$ and reprove the parts of \cite[Section~1.6]{GK11} that we need.
\end{remark}

\begin{remark}
For $\bg=\mathfrak{sl}_2$, Theorem~\ref{ss:thm:main} is \cite[Theorem~5.1.2]{CJORY}. There, self-extensions
of $L(c,h_{r,s})$ at generic $c$ are excluded by citing, among others, \cite[Lemma~5.2.2]{GK11}. In that
case Zhu's algebra is $\mathbb C[L_0]$, and $\tau$ is the $L_0$-Jordan block.
\end{remark}

%======================================================================
\section{The category \texorpdfstring{$\cC$}{C1}}\label{sec:cat}

In this section we study the category $\cC$ of lower-bounded $C_1$-cofinite generalized $\cW$-modules. In Theorem~\ref{l71:thm:fl} we show that
any object of $\cC$ has finite length and finite-dimensional generalized $L_0$-eigenspaces.
Thus, $\cC$ is the category of $C_1$-cofinite grading-restricted generalized $\cW$-modules, to which Huang's theorem
applies, and it is a braided tensor category by Theorem~\ref{l71:thm:tensor}. In Theorem~\ref{l71:thm:A} we show that an object of $\cC$ is a finite
direct sum of modules $T_{\lambda,\cm}$ as soon as all its simple quotients are of this form. Therefore, $\Ofin$ is a semisimple full subcategory of $\cC$, and $\cC=\Ofin$ if and only if
Conjecture~\ref{l71:conj} holds. The proof of Theorem~\ref{l71:thm:A} uses the maximality of Theorem~\ref{mc:cor:main} and the semisimplicity
of Theorem~\ref{ss:thm:main}. As a first application we obtain the fusion
rule $T_{\lambda,0}\boxtimes T_{0,\cm}\cong T_{\lambda,\cm}$ in Corollary~\ref{fr:cor:main}.

\subsection{Finite length and the tensor structure}\label{l71:sec:finite}

\begin{lemma}\label{l71:lem:vermafinite}
Any Verma module $\bM(\gamma)$ has finite length.
\end{lemma}

\begin{proof}
Write $\gamma=\gamma_y$ and let $\lambda\in\mathfrak h^*_k$ have classical part $\bar\lambda=-w_0y$. By Theorem~\ref{pre:minus}, we have $\bM(\gamma)\cong\Hm0(M(\lambda))$, and $\Hm0$ is exact and sends simple modules to simple modules or to $0$. Since $M(\lambda)$ has finite length by Theorem~\ref{pre:KK}, the lemma follows.
\end{proof}

\begin{proposition}[{\cite[Proposition~3.1.2]{CJORY}}]\label{l71:prop:filtration}
Let $M\in\cC$. There is a filtration $0=M_0\subset M_1\subset\dots\subset M_n=M$ by submodules, with
$n\le\dim M/C_1(M)$, such that each $M_i/M_{i-1}$ is a quotient of a Verma module.
\end{proposition}

\begin{proof}
Induction on $d(M):=\dim M/C_1(M)$. If $M\neq0$, choose $h$ with $M_{[h]}\neq0$ and $M_{[h-n]}=0$ for $n\ge1$. By
Lemma~\ref{mc:lem:C1basic}(d), $M_{[h]}$ embeds into $M/C_1(M)$, which implies that it is finite-dimensional. It lies in $\Omega(M)$, since
positive modes map it to $M_{[h-n]}=0$, and hence the commutative algebra $\Zg$ acts on it and has a common eigenvector
$w_1$. By Theorem~\ref{pre:hw}(a), $M_1:=U(\cW)w_1$ is a quotient of a Verma module. By Lemma~\ref{mc:lem:C1basic}(b), $M/M_1\in\cC$ and
$d(M/M_1)=\dim M/(C_1(M)+M_1)<d(M)$, as $w_1\in M_1\setminus C_1(M)$. Apply induction to $M/M_1$.
\end{proof}

\begin{theorem}\label{l71:thm:fl}
Any $M\in\cC$ has finite length, and its generalized $L_0$-eigenspaces are finite-dimensional. Consequently, $\cC$ is the
category of $C_1$-cofinite grading-restricted generalized $\cW$-modules.
\end{theorem}

\begin{proof}
By Proposition~\ref{l71:prop:filtration} and Lemma~\ref{l71:lem:vermafinite}, $M$ has a finite filtration with
subquotients of finite length, and hence $M$ has finite length, and its generalized $L_0$-eigenspaces are finite-dimensional,
since this holds for quotients of Verma modules by Theorem~\ref{pre:hw}(b).
\end{proof}

\begin{theorem}\label{l71:thm:tensor}
The category $\cC$ has a natural vertex tensor category structure in the sense of \cite{HLZ}. In particular it is a
braided tensor category. It is closed under the tensor product $\boxtimes=\boxtimes_{P(1)}$, which has the universal
property \eqref{tf:eq:univ} for intertwining operators. Products and iterates of intertwining operators among its
objects converge. Its associativity, unit and braiding isomorphisms are those of
Section~\ref{pre:ss:tensor}\textup{(e)}, \textup{(f)}, and $e^{2\pi iL_0}$ is a twist.
\end{theorem}

\begin{proof}
Theorem~\ref{pre:huang} for $V=\cW$, and Theorem~\ref{l71:thm:fl}.
\end{proof}

\subsection{The objects of \texorpdfstring{$\cC$}{C1}}\label{l71:sec:factors}
We first show that $T_{\lambda,\cm}$ occurs only as the head of its own Verma module.

\begin{lemma}\label{l71:lem:top}
Let $(\lambda',\cm')\in P_+\times\cP$, and let $\gamma$ be a character of $\Zg$. If $T_{\lambda',\cm'}$ is a composition
factor of $\bM(\gamma)$, then $\gamma=\gamma_{\lambda',\cm'}$.
\end{lemma}

\begin{proof}
Put $\Theta':=\Theta_{\lambda',\cm'}=A_1-\kappa\nu(B_1)$ with $A_1\in\rb+P_+$ and $B_1\in\rv+\cP$, both regular
dominant. Write $\gamma=\gamma_y$ and let $\lambda\in\mathfrak h^*_k$ have $\bar\lambda=-w_0y$, so that $\bM(\gamma)\cong\Hm0(M(\lambda))$ by Theorem~\ref{pre:minus}. By exactness of $\Hm0$ and Theorem~\ref{pre:minus}(b), some composition factor
$L(\mu)$ of $M(\lambda)$ has $\bar\mu$ anti-dominant and $\Hm0(L(\mu))\cong\bL(\gamma_{-w_0\bar\mu})\cong T_{\lambda',\cm'}$.
By Theorem~\ref{pre:KK}, $\mu=u\circ\lambda$ with $u\in W(\lambda)$ and $\mu\le\lambda$, and we get $W(\mu)=W(\lambda)$. By Theorem~\ref{pre:hw}(b),
$\gamma_{-w_0\bar\mu}=\gamma_{\Theta'-\rb}$, which implies $-w_0(\bar\mu+\rb)\in\bW\Theta'$, i.e.\ $\bar\mu+\rb=-v\Theta'$ for some $v\in\bW$.

We claim that $\mu$ is regular dominant for $\Delta(\mu)$. For $\alpha\in\bD$ and $n\in\mathbb Z$,
\[
\langle\mu+\rho,(\alpha+n\delta)^\vee\rangle=-\langle vA_1,\alpha^\vee\rangle+\tfrac{2\kappa}{(\alpha|\alpha)}\big(\langle\alpha,vB_1\rangle+n\big),
\]
which is an integer if and only if $n=-\langle\alpha,vB_1\rangle$. This $n$ is nonzero since $vB_1$ is regular, and hence
$\alpha+n\delta$ is a positive root if and only if $n>0$, if and only if $\langle v^{-1}\alpha,B_1\rangle<0$, if and only if $v^{-1}\alpha\in-\bD_+$. In
that case its pairing $-\langle A_1,(v^{-1}\alpha)^\vee\rangle$ is a positive integer. This proves the claim.

By Lemma~\ref{pre:lem:F} for $\Delta(\mu)$ and its positive system $\Delta(\mu)_+$, we get $\mu-u'\circ\mu\in\widehat Q_+$ for all
$u'\in W(\mu)$. In particular $\lambda=u^{-1}\circ\mu\le\mu$. Together with $\mu\le\lambda$ this gives $\mu=\lambda$,
and we get $\gamma=\gamma_{-w_0\bar\lambda}=\gamma_{-w_0\bar\mu}=\gamma_{\Theta'-\rb}=\gamma_{\lambda',\cm'}$.
\end{proof}

For $\gamma=\gamma_{\lambda,\cm}$ this recovers the vanishing part of Proposition~\ref{ss:prop:linkage}(d).

Call a simple $\cW$-module \emph{of type $T$} if it is isomorphic to some $T_{\lambda,\cm}$. By
Theorem~\ref{pre:hw}(c), any simple lower-bounded $\cW$-module with finite-dimensional generalized
$L_0$-eigenspaces is some $\bL(\gamma)$. For such a module $S$ let $h_S$ be its lowest weight. For
$T=T_{\lambda,\cm}$ we use the modules $S_j$ and $Y_j$ of Proposition~\ref{mc:prop:structure}. When the dependence on
$T$ matters we write $S_j(T)$.

\begin{lemma}\label{l71:lem:ext}
Let $T=T_{\lambda,\cm}$, let $S$ be a simple $\cW$-module not of type $T$, and let
$0\to S\xrightarrow{\iota}E\xrightarrow{p}T\to0$ be a non-split exact sequence of $\cW$-modules. Then $h_S-h_T\in\mathbb Z_{>0}$,
$S\cong S_j$ and $E\cong Y_j$ for some $j$, in the notation of Proposition~\ref{mc:prop:structure}.
\end{lemma}

\begin{proof}
Let $\gamma:=\gamma_{\lambda,\cm}$ and $\gamma_S$ be the characters of $T$ and $S$. We have $\gamma_S\neq\gamma$, since $S\not\cong T$.

If $h_S-h_T\notin\mathbb Z$, then, as in Section~\ref{pre:ss:C1}, $E=E^{(h_S+\mathbb Z)}\oplus E^{(h_T+\mathbb Z)}$ with the first summand $\iota(S)$, and the sequence splits.

If $h_S=h_T=:h$, then $E_{[h]}\subseteq\Omega(E)$ is two-dimensional, and $\Zg$ acts on it with the distinct characters
$\gamma_S$ and $\gamma$. Let $v''$ span the $\gamma$-eigenspace. Then $X:=U(\cW)v''$ is a quotient of $\bM(\gamma)$, and we have
$X_{[h]}=\mathbb Cv''$. If $X\cap\iota(S)\neq0$, then $\iota(S)\subseteq X$, and we get $\iota(S_{[h]})\subseteq\mathbb Cv''$, which
is false. Thus, $X\cap\iota(S)=0$, and $p|_X:X\to T$ is an isomorphism, which implies that the sequence splits.

If $h_T-h_S\in\mathbb Z_{>0}$, we apply the functor $D$ of Theorem~\ref{pre:dual}. The sequence $0\to D(T)\to D(E)\to D(S)\to0$ is non-split, and $D(S)$ has the
smaller lowest weight $h_S$. Let $x\in D(E)_{[h_S]}$ map to a lowest weight vector of $D(S)$. Positive modes map $x$ to
weights below $h_S$, where $D(E)$ vanishes, and $D(E)_{[h_S]}$ is one-dimensional, since $D(T)$ lives in weights
$\ge h_T$. Then $X:=U(\cW)x$ is a quotient of $\bM(\gamma_{D(S)})$. As the sequence does not split, $X\cap D(T)\ne0$, and hence
$D(T)\subseteq X$ and $X=D(E)$. Thus, $D(T)$ is a composition factor of $\bM(\gamma_{D(S)})$. Since $D(T)\cong T_{\lambda^*,\cm^*}$ by Lemma~\ref{ss:lem:Tfacts}(c), Lemma~\ref{l71:lem:top} gives $D(S)\cong T_{\lambda^*,\cm^*}$, hence $S\cong T$, a contradiction.

Therefore, $h_S-h_T\in\mathbb Z_{>0}$. Let $w\in E_{[h_T]}$ with $p(w)\neq0$. Then $E_{[h_T]}=\mathbb Cw$, positive modes map
$w$ to weights below $h_T$, where $E$ vanishes, and $\Zg$ acts on $w$ by $\gamma$. Hence, $U(\cW)w$ is a quotient of
$\bM(\gamma)$, and it equals $E$ as the sequence does not split. It follows that $E$ is a length-two quotient of
$\bM(\gamma)$, and Proposition~\ref{mc:prop:structure}(d) gives $E\cong Y_j$ and $S\cong S_j$ for some $j$.
\end{proof}

\begin{lemma}\label{l71:lem:ext1}
Let $T=T_{\lambda,\cm}$ and $1\le j\le r$.
\begin{enumerate}[label=(\alph*)]
\item $S_j$ is not of type $T$. If $S_j(T_{\lambda,\cm})\cong S_{j'}(T_{\lambda',\cm'})$, then
$(\lambda,\cm)=(\lambda',\cm')$ and $j=j'$.
\item In the category of $\cW$-modules, $\Ext^1(T,S_j)$ is one-dimensional, spanned by the class of $Y_j$.
\end{enumerate}
\end{lemma}

\begin{proof}
(a) Let $A=\lambda+\rb$ and $B=\cm+\rv$. If $S_j\cong T_{\lambda',\cm'}$, then
$s_jA-\kappa\nu(B)\in\bW(A'-\kappa\nu(B'))$. By Lemma~\ref{ss:lem:sep} there is $v\in\bW$ with $vB'=B$ and
$vA'=s_jA$. As $B,B'$ are regular dominant, $v=e$. Then $A'=s_jA$ with $A,A'$ regular dominant, which is
impossible. The second statement follows in the same way from $s_jA-\kappa\nu(B)\in\bW(s_{j'}A'-\kappa\nu(B'))$.
We first get $B=B'$, then $A'=s_{j'}s_jA$, which implies $A'=A$ and $s_{j'}s_j=e$.

(b) The class of $Y_j$ is nonzero, as $Y_j$ has simple socle. By (a) and Lemma~\ref{l71:lem:ext}, any non-split
extension $0\to S_j\xrightarrow{\iota}E\xrightarrow{p}T\to0$ admits an isomorphism $\phi:E\to Y_j$. Fix an inclusion
$\iota_0:S_j\to Y_j$ and a surjection $p_0:Y_j\to T$. Now $\Hom(S_j,Y_j)=\mathbb C\iota_0$, since the image of a nonzero
map is the socle $S_j$, which occurs once. Similarly, $\Hom(Y_j,T)=\mathbb Cp_0$, since $Y_j$ is generated by its lowest weight
space and $T_{[h_T]}$ is one-dimensional. We get $\phi\iota=a\iota_0$ and $p\phi^{-1}=bp_0$ with $a,b\in\mathbb C^\times$, and
the class of $E$ is a nonzero multiple of that of $Y_j$.
\end{proof}

\begin{theorem}\label{l71:thm:A}
\begin{enumerate}[label=\textup{(\alph*)}]
\item Let $M\in\cC$. If every simple quotient of $M$ is of type $T$, then $M$ is isomorphic to a finite direct sum of
modules $T_{\lambda,\cm}$.
\item $\Ofin\subseteq\cC$, and $\Ofin$ is the full subcategory of $\cC$ of the objects all of whose simple quotients are
of type $T$. It is semisimple. Its simple objects are the pairwise non-isomorphic modules $T_{\lambda,\cm}$,
$(\lambda,\cm)\in P_+\times\cP$, with $\End(T_{\lambda,\cm})=\mathbb C$. It is closed under the contragredient
functor $D$.
\item $\cC=\Ofin$ if and only if Conjecture~\ref{l71:conj} holds. This is the case for $\bg=\mathfrak{sl}_2$.
\end{enumerate}
\end{theorem}

\begin{proof}
(a) By Theorem~\ref{l71:thm:fl}, $M$ has finite length. We use induction on $\len(M)$, the case $M=0$ being trivial. Let
$S\subseteq M$ be a simple submodule. By Lemma~\ref{mc:lem:C1basic}(b), we have $M/S\in\cC$ and $\len(M/S)<\len(M)$. Any
simple quotient of $M/S$ is a simple quotient of $M$, hence of type $T$. By induction and Theorem~\ref{ss:thm:main},
$M/S\cong\bigoplus_{a=1}^mT_a$ with each $T_a$ of type $T$ ($m\ge0$). If $S$ is of type $T$, then all composition
factors of $M$ are of type $T$, and $M$ is a direct sum of them by Theorem~\ref{ss:thm:main}. Suppose that $S$ is not of type $T$. We derive a contradiction.

For each $a$ let $M_a\subseteq M$ be the preimage of $T_a$, an extension $0\to S\to M_a\to T_a\to0$. Let
$\mathcal A$ be the set of $a$ for which it does not split.

Suppose first that $\mathcal A=\emptyset$, and choose $T'_a\subseteq M_a$ mapping isomorphically onto $T_a$. Then $\sum_aT'_a$ maps
onto $M/S$, with kernel $(\sum_aT'_a)\cap S$. If this kernel were nonzero, it would be $S$, and $\sum_aT'_a$, a sum of
$m$ simple modules, would have length $m+1$. We get $M=S\oplus\sum_aT'_a$, and $S$ is a simple quotient of $M$ which is not
of type $T$, contrary to the hypothesis.

Suppose now that $\mathcal A\neq\emptyset$. For $a\in\mathcal A$, Lemma~\ref{l71:lem:ext} gives $j_a$ with
$S\cong S_{j_a}(T_a)$. By Lemma~\ref{l71:lem:ext1}(a), all $T_a$ ($a\in\mathcal A$) are isomorphic to one module
$T=T_{\lambda,\cm}$, and all $j_a$ are equal to one $j$, and we get $S\cong S_j$. Fix isomorphisms $T_a\cong T$ for
$a\in\mathcal A$. By Lemma~\ref{l71:lem:ext1}(b), in
\[
\Ext^1\Big(\bigoplus_aT_a,S\Big)=\bigoplus_a\Ext^1(T_a,S)
\]
the class of $M$ has components $c_ae$ for $a\in\mathcal A$, with $c_a\neq0$ and $e$ the class of $Y_j$, and $0$ for $a\notin\mathcal A$. After a change of basis of
$\bigoplus_{a\in\mathcal A}T_a\cong T\otimes\mathbb C^{\mathcal A}$, only one component is nonzero, and we get
$M\cong Y_j\oplus\bigoplus_{a\neq a_0}T_a$ for some $a_0$. Thus, $Y_j$ is a quotient of $M$, hence $C_1$-cofinite by Lemma~\ref{mc:lem:C1basic}(b). This contradicts Theorem~\ref{mc:cor:main}.

(b) We have $\Ofin\subseteq\cC$, since each $T_{\lambda,\cm}$ is $C_1$-cofinite by Theorem~\ref{mc:thm:C} and lower bounded, and extensions of $C_1$-cofinite modules are $C_1$-cofinite by Lemma~\ref{mc:lem:C1basic}(c). The simple quotients of an
object of $\Ofin$ are composition factors, hence of type $T$. Conversely, an object of $\cC$ all of whose simple
quotients are of type $T$ lies in $\Ofin$ by (a). The semisimplicity of $\Ofin$ is Theorem~\ref{ss:thm:main}. The modules
$T_{\lambda,\cm}$ are pairwise non-isomorphic by Lemma~\ref{ss:lem:Tfacts}(a), and $\End(T_{\lambda,\cm})=\mathbb C$
since $T_{\lambda,\cm}$ is generated by its one-dimensional lowest weight space. Closure under $D$ follows from
Lemma~\ref{ss:lem:Tfacts}(c).

(c) By Theorem~\ref{l71:thm:fl} and Theorem~\ref{pre:hw}(c), the simple objects of $\cC$ are the $C_1$-cofinite modules
$\bL(\gamma)$. Thus, Conjecture~\ref{l71:conj} says that every simple object of $\cC$ is of type $T$. If this holds, then any simple quotient of an object of $\cC$ is a simple object of $\cC$ by Lemma~\ref{mc:lem:C1basic}(b), hence of type $T$, and (b) gives $\cC=\Ofin$. Conversely, if $\cC=\Ofin$, any simple object of $\cC$ is of type $T$. For
$\bg=\mathfrak{sl}_2$ the conjecture holds by Corollary~\ref{l71:cor:classes}(d).
\end{proof}

\subsection{The fusion rule \texorpdfstring{$T_{\lambda,0}\boxtimes T_{0,\cm}\cong T_{\lambda,\cm}$}{T x T = T}}\label{fr:sec:cor}
The universal property \eqref{tf:eq:univ} computes tensor products from spaces of intertwining operators once the
tensor product is known to lie in $\Ofin$.

\begin{lemma}\label{fr:lem:target}
Let $X,Y\in\cC$, and suppose that every simple object $S$ of $\cC$ with $\IO{S}{X}{Y}\neq0$ is of type $T$. Then
$X\boxtimes Y\in\Ofin$, and
\begin{equation}\label{fr:eq:mult}
X\boxtimes Y\cong\bigoplus_{(\lambda',\cm')}T_{\lambda',\cm'}^{\oplus m(\lambda',\cm')},\qquad
m(\lambda',\cm')=\dim\Hom(X\boxtimes Y,T_{\lambda',\cm'})=\dim\IO{T_{\lambda',\cm'}}{X}{Y}.
\end{equation}
Conversely, \eqref{fr:eq:mult} holds whenever $X\boxtimes Y\in\Ofin$.
\end{lemma}

\begin{proof}
By Theorem~\ref{l71:thm:tensor}, $X\boxtimes Y\in\cC$. Let $S$ be a simple quotient of $X\boxtimes Y$. Then $S$ is a
simple object of $\cC$ by Lemma~\ref{mc:lem:C1basic}(b), and $\IO{S}{X}{Y}\cong\Hom(X\boxtimes Y,S)\neq0$ by
\eqref{tf:eq:univ}. Thus, $S$ is of type $T$, and $X\boxtimes Y\in\Ofin$ by Theorem~\ref{l71:thm:A}(a). If
$X\boxtimes Y\in\Ofin$, then by Theorem~\ref{l71:thm:A}(b) it is semisimple and $\End(T_{\lambda',\cm'})=\mathbb C$, and hence the
multiplicity of $T_{\lambda',\cm'}$ is $\dim\Hom(X\boxtimes Y,T_{\lambda',\cm'})$, which is
$\dim\IO{T_{\lambda',\cm'}}{X}{Y}$ by \eqref{tf:eq:univ}.
\end{proof}

\begin{corollary}\label{fr:cor:main}
Let $\lambda\in P_+$ and $\cm\in\cP$. In the braided tensor category $\cC$,
\[
T_{\lambda,0}\boxtimes T_{0,\cm}\cong T_{\lambda,\cm}.
\]
More generally, for $\lambda''\in P_+$ and $\cm''\in\cP$, the module $T_{\lambda,0}\boxtimes T_{\lambda'',\cm''}$ lies in
$\Ofin$, which implies that it is semisimple. Each simple summand of it is of the form $T_{\lambda',\cm''}$, and it occurs with
multiplicity at most $\dim E_\lambda(\lambda'-\lambda'')$. Similarly $T_{0,\cm}\boxtimes T_{\lambda'',\cm''}\in\Ofin$,
and each simple summand of it is of the form $T_{\lambda'',\cm'}$, with multiplicity at most
$\dim{}^LE_{\cm}(\cm'-\cm'')$.
\end{corollary}

\begin{proof}
By Theorems~\ref{l71:thm:fl} and~\ref{pre:hw}(c), any simple object of $\cC$ is a module $\bL(\gamma)$. It is ordinary,
with one-dimensional lowest weight space. By Proposition~\ref{fr:prop:anytarget}, $\IO{\bL(\gamma)}{T_{\lambda,0}}{T_{0,\cm}}$
vanishes unless $\bL(\gamma)\cong T_{\lambda,\cm}$, in which case it is one-dimensional, and Lemma~\ref{fr:lem:target}
gives the first assertion.

For the second, let $\bL(\gamma)$ be a simple object of $\cC$ with $\IO{\bL(\gamma)}{T_{\lambda,0}}{T_{\lambda'',\cm''}}\neq0$.
Lemma~\ref{fr:lem:FZ} and Proposition~\ref{fr:prop:whittaker}, with $M=T_{\lambda,0}$, $T_2=T_{\lambda'',\cm''}$ and
$T_3=\bL(\gamma)$, give $\gamma=\gamma_{\lambda''+\beta-\kappa\nu(\cm''+\rv)}$ for a weight $\beta$ of $E_\lambda$. As
$\bL(\gamma)$ is $C_1$-cofinite, Corollary~\ref{l71:cor:classes}(a) with $\eta=\lambda''+\beta$ shows that
$\lambda''+\beta\in P_+$ and $\bL(\gamma)\cong T_{\lambda''+\beta,\cm''}$. Thus, Lemma~\ref{fr:lem:target} applies, and the
multiplicities are bounded by Proposition~\ref{fr:prop:boundmu}. The third assertion follows from the second by the duality of Theorem~\ref{pre:FF}.
\end{proof}

Thus, fusion with $T_{\lambda,0}$ changes only the first label, and fusion with $T_{0,\cm}$ only the second. The
precise fusion rules of the modules $T_{\lambda,0}$ among themselves are obtained in Section~\ref{sec:DS}, as a consequence
of the tensor structure on the Drinfeld--Sokolov reduction functor. The bounds of Corollary~\ref{fr:cor:main} are not
sharp. For instance, for $\bg=\mathfrak{sl}_3$, $\lambda=\lambda''=2\varpi_1$ and $\lambda'=\varpi_1$ the bound is $1$,
since $-\varpi_1$ is a weight of $E_{2\varpi_1}$, while
$E_{2\varpi_1}\otimes E_{2\varpi_1}=E_{4\varpi_1}\oplus E_{2\varpi_1+\varpi_2}\oplus E_{2\varpi_2}$ does not contain
$E_{\varpi_1}$.

%======================================================================
\section{The Drinfeld--Sokolov reduction as a braided tensor functor}\label{sec:DS}

Throughout this section $V:=V^k(\bg)$, so that $C(V)=C_k$ and $\cW=\Hp(V)$, and
\[
H:=\Hp|_{\KL}:\KL\longrightarrow\cC
\]
is the Drinfeld--Sokolov reduction functor. It takes values in $\cC$, since $H(V_k(\lambda))=T_{\lambda,0}$ is
$C_1$-cofinite by Proposition~\ref{pre:T}(a) and Theorem~\ref{h21:thm:main}. By Theorems~\ref{pre:KL} and~\ref{l71:thm:tensor}, both $\KL$ and $\cC$ are braided tensor
categories in the sense of Huang--Lepowsky--Zhang, with the tensor
product $\boxtimes=\boxtimes_{P(1)}$ and the tensor product intertwining operators $\cY_{W_1,W_2}$
of Section~\ref{pre:ss:tensor}. In Theorem~\ref{tf:thm:main} we show that $H$ is a braided tensor functor, and an equivalence onto $\OL$.

We distinguish throughout this section between operations on BRST
complexes and those induced on cohomology. For a $V$-module $M$, let
$C(M)=M\otimes\cF$ be its BRST complex with differential $Q_+$, and
write $Z^0(C(M))$ and $B^0(C(M))$ for its charge-zero cocycles and
coboundaries. The canonical class map is
\[
\cl:Z^0(C(M))\longrightarrow H(M)=H^0(C(M),Q_+).
\]
For an intertwining operator $\cY$ among $V$-modules, its lift to
complexes is $\tY=\cY\otimes Y_{\cF}$, whereas its induced operator
on cohomology is $\Phi(\cY)$. Thus, for cocycles $u,v$,
\[
\Phi(\cY)(\cl(u),z)\cl(v)
 =\cl\bigl(\tY(u,z)v\bigr),
\]
with the class on the right taken coefficientwise. Finally,
$J_{X,Y}:H(X)\boxtimes H(Y)\to H(X\boxtimes Y)$ is a morphism
of $\cW$-modules obtained from $\Phi(\cY_{X,Y})$ by the universal
property of the tensor product. In particular, $\tY$, $\Phi(\cY)$,
and $J_{X,Y}$ are operations at the chain, cohomology, and tensor
category levels, respectively.

The tensor structure comes from the BRST reduction of intertwining operators. If $\cY$ is an intertwining operator
among $V$-modules, then $\tY:=\cY\otimes Y_{\cF}$ is an intertwining operator among the BRST complexes which commutes
with the differential, and $\Phi(\cY)([u],x)[v]:=[\tY(u,x)v]$ is an intertwining operator among the reduced modules by Proposition~\ref{tf:prop:Phi}. By the universal property of the tensor product in $\cC$ there is a unique family of
morphisms
\[
J_{X,Y}:H(X)\boxtimes H(Y)\longrightarrow H(X\boxtimes Y)\qquad(X,Y\in\KL)
\]
such that $J_{X,Y}\circ\cY_{H(X),H(Y)}=\Phi(\cY_{X,Y})$.

We first show in Theorem~\ref{tf:thm:A} that, together with the identity $\cW=H(V)$, the morphisms $J_{X,Y}$ make $H:\KL\to\cC$ a braided lax
monoidal functor whose unit morphism is an isomorphism. That is, $J$ is natural and
compatible with the associativity, unit and braiding isomorphisms of $\KL$ and of $\cC$. We then give criteria for $J$ to be invertible in Theorems~\ref{tf:thm:B} and~\ref{tf:thm:C}. The morphism $J_{X,Y}$ is surjective if and only if $\Phi$ is injective
on the spaces $I_V\binom{V_k(\nu)}{X\ Y}$, and for $X=V_k(\lambda)$ all $J_{X,Y}$ are isomorphisms if and only if the
reduction of the invariant pairing of $V_k(\lambda)$ and $V_k(\lambda^*)$ is nonzero and
$T_{\lambda,0}\boxtimes T_{\lambda^*,0}$ is semisimple. Finally, by Proposition~\ref{tf:prop:E}, the nonvanishing of the reduced pairings for all
$\lambda$ is equivalent to the simplicity of the equivariant $\cW$-algebra $\cD_f$ of Section~\ref{pre:ss:cdo}.
Since $\cD_f$ is simple by Theorem~\ref{pre:Dfsimple} and the modules
$T_{\lambda,0}\boxtimes T_{\lambda^*,0}$ are semisimple by Corollary~\ref{fr:cor:main}, each $J_{X,Y}$ is an
isomorphism, for any simple Lie algebra $\bg$.

By the universal properties, the lax structure reduces to the
compatibility of $\Phi$ with module maps, with skew symmetry, and with sewing, i.e.\ with the analytic identity
``product $=$ iterate'' that characterizes the associativity isomorphisms, proved in Proposition~\ref{tf:prop:sewing}. At the
chain level, $\tY_1\tY_2$ and $\tY_3(\tY_4)$ factor into an affine part and a ghost part, and each part satisfies
product $=$ iterate. To pass to cohomology, note that a matrix coefficient of $H(M)$ is the value of a
functional on a cohomology class, and to evaluate it on a chain-level product one needs the functional on cocycles.
The $L_0$-eigenspaces of the BRST complex are infinite-dimensional, and the functionals on cocycles that occur need
not be restrictions of finite sums $\sum_l\psi_l\otimes\varphi_l$ with $\psi_l\in M'$, $\varphi_l\in\cF'$. Thus, it is
not clear that the cohomological matrix coefficients of a product are finite combinations of factorized chain-level
ones.

The $\bh$-weight of the affine tensor factor is not preserved by the
differential, but it is preserved by any lifted operator $\tY$, and for fixed $\bh$-weight and fixed $L_0$-weight
the BRST complex is finite-dimensional by Lemma~\ref{tf:lem:fin}. Therefore, by Lemma~\ref{tf:lem:fin2}, each matrix coefficient that occurs is computed in a
finite-dimensional subspace, on which the relevant functional is a finite sum of pure tensors. 

We use $\pi_n$ for the projection onto the total $L_0$-eigenspace
of eigenvalue $n$ in the BRST complex (and for the induced projection
on cohomology). For $M\in\KL$, the total $L_0$ is semisimple on
$C(M)$, as recalled below. Since $[Q_+,L_0]=0$, the projections
$\pi_n$ commute with the BRST differential and descend to
cohomology. They must not be confused with projections onto affine
Cartan-weight spaces, which need not commute with $Q_+$.

\subsection{Setting}\label{tf:ss:setting}

Recall from Section~\ref{pre:ss:W} the differential $Q_+=G_{(0)}$, where $G\in C^1(V)$ is odd of conformal weight $1$, the
class map $\cl:Z^0(C(M))\to H(M)$, and the operators $L_0$, $L_{-1}$ on $C(M)$ defined in \eqref{tf:eq:L0}. The creation
operators $\psi_\alpha(-j-1)$ and $\psi_{-\alpha}(-j)$, $j\ge0$, of $\cF$ have $L_0^{\cF}$-degrees $1-\hgt\alpha+j$ and
$\hgt\alpha+j$. They are odd, only finitely many of them have degree $\le0$, and for each $t$ only finitely many have
degree $t$. Therefore, we have
\begin{equation}\label{tf:eq:Fgrad}
\cF=\bigoplus_{t\in\mathbb Z}\cF_t,\qquad \dim\cF_t<\infty,\qquad \cF_t=0\ \text{ for }t<t_0,
\end{equation}
where $\cF_t$ is the $L_0^{\cF}$-eigenspace and $t_0$ is the sum of all non-positive degrees of creation operators. In
particular $L_0$ acts semisimply on $C(M)$ for $M\in\KL$.

For $M\in\KL$ and $\beta\in\bh^*$ put, in the notation of Section~\ref{pre:ss:KL},
\[
C(M)^{[\beta]}:=M^\beta\otimes\cF,\qquad\text{so that}\qquad C(M)=\bigoplus_\beta C(M)^{[\beta]},
\]
where only the affine factor is weighted. The differential does not preserve this decomposition. The term
$J_\alpha(-n)\psi_{-\alpha}(n)$ of \eqref{mc:eq:Q} maps $C(M)^{[\beta]}$ into $C(M)^{[\beta+\alpha]}$.

By Theorem~\ref{pre:KL}, $\KL$ is semisimple and rigid, with simple objects $V_k(\lambda)$, and its fusion rules are
the tensor product multiplicities $c^\nu_{\lambda\mu}$ of $\bg$. By Proposition~\ref{pre:T}(c),
Lemma~\ref{ss:lem:Tfacts}(a) and Theorem~\ref{h21:thm:main}, each $T_{\lambda,0}=H(V_k(\lambda))$ is a simple
$C_1$-cofinite $\cW$-module on which $L_0$ acts semisimply with finite-dimensional eigenspaces. Moreover, we have
$\End(T_{\lambda,0})=\mathbb C$, and $T_{\lambda,0}\not\cong T_{\mu,0}$ for $\lambda\neq\mu$. By
Theorems~\ref{l71:thm:fl} and~\ref{l71:thm:tensor}, $\cC$ is the category of $C_1$-cofinite grading-restricted
generalized $\cW$-modules, and the statements of Section~\ref{pre:ss:tensor} hold for $\mathcal D=\cC$. It is closed under
finite direct sums and quotients. Below, $\mathcal D$ denotes $\KL$ with vertex algebra $V$, or $\cC$ with vertex algebra $\cW$.

We need the following properties of a $C_1$-cofinite grading-restricted generalized module.

\begin{lemma}\label{tf:lem:C1obj}
Let $W\in\cC$. Then
\begin{enumerate}[label=\textup{(\roman*)}]
\item $W$ is generated by a finite-dimensional $L_0$-stable subspace;
\item the generalized $L_0$-eigenvalues of $W$ lie in finitely many cosets of $\mathbb Z$;
\item $(L_0-L_0^{\rm ss})^K=0$ on $W$ for some $K$, where $L_0^{\rm ss}$ is the semisimple part of $L_0$.
\end{enumerate}
\end{lemma}

\begin{proof}
(i) Since $C_1(W)$ is graded and $W/C_1(W)$ is finite-dimensional, there is a finite set $E$ of generalized
eigenvalues with $W_{[h]}=C_1(W)_{[h]}$ for $h\notin E$. Put $U:=\bigoplus_{h\in E}W_{[h]}$, which is finite-dimensional
as $W$ is grading-restricted. Then $W=U+C_1(W)$. As $C_1(W)_{[h]}$ is spanned by vectors $a_{(-1)}w$ with
$a\in\cW$ homogeneous of positive weight and $w\in W_{[h-\wt a]}$, induction on $h$ within each coset of $\mathbb Z$, which is possible as $W$ is lower bounded, gives $W=\langle U\rangle$. (ii) follows from (i), since $\cW$ is
$\mathbb Z$-graded. (iii) Put $N:=L_0-L_0^{\rm ss}$. A mode $a_{(n)}$ maps $W_{[h]}$ to $W_{[h+\wt a-n-1]}$, which implies
$[L_0^{\rm ss},a_{(n)}]=(\wt a-n-1)a_{(n)}=[L_0,a_{(n)}]$ and $N$ commutes with all modes. Therefore, $N^KU=0$ implies
$N^K\langle U\rangle=0$.
\end{proof}

The associativity isomorphisms are characterized by the values of products of intertwining operators at real points
\eqref{tf:eq:assoc}. The next two lemmas show that a morphism out of a triple tensor product is determined by such
values. They are the forms we need of the uniqueness of expansions \cite[Part~V, Definition~7.5, Proposition~7.8]{HLZ},
\cite[Proposition~2.1]{Hua17} and of the spanning property \cite[Part~V, Corollary~7.17]{HLZ}. Here the exponents are complex numbers
in finitely many cosets of $\mathbb Z$, and the series are evaluated at real points only.

\begin{lemma}\label{tf:lem:expansion}
Let $R>0$, let $S\subset\mathbb C$ be contained in a finite union of sets $\sigma+\mathbb Z_{\ge0}$, let $K\ge0$, and
for $s\in S$ let $p_s$ be a polynomial of degree $\le K$. Suppose that
$\sum_{s\in S}|p_s(\ln r)|\,r^{\operatorname{Re}s}<\infty$ for all $r\in(0,R)$. If
$g(r):=\sum_{s\in S}p_s(\ln r)\,r^s$ vanishes on a nonempty open interval of $(0,R)$, then $p_s=0$ for all $s$.
\end{lemma}

\begin{proof}
We prove uniqueness for a convergent generalized power series with finitely many
exponent classes modulo $\mathbb Z$. Choose representatives
$\sigma_1,\ldots,\sigma_d$ of the distinct classes occurring in $S$, and,
after replacing each representative by an integer translate, write
\[
 S=\coprod_{j=1}^d S_j,\qquad
 S_j\subset\sigma_j+\mathbb Z_{\ge0},\qquad
 F_j(z)=\sum_{n\ge0}p_{j,n}(z)e^{(\sigma_j+n)z},
\]
where $p_{j,n}=0$ if $\sigma_j+n\notin S$. The representatives are chosen
so that no exponent is counted twice.

First, these series are holomorphic on the half-plane
$\mathcal H=\{z\in\mathbb C:\operatorname{Re}z<\log R\}$.
Indeed, fix a compact subset $D\subset\mathcal H$ and choose $K+1$
distinct real numbers $x_0,\ldots,x_K$ with
$\sup_{z\in D}\operatorname{Re}z<x_i<\log R$.
Polynomial interpolation gives a constant $C_D$ such that
$\sup_{z\in D}|p_{j,n}(z)|\le C_D\sum_i|p_{j,n}(x_i)|$.
Since the imaginary parts of the exponents belong to the finite set
$\{\operatorname{Im}\sigma_j\}$, the assumed absolute convergence at
the points $r=e^{x_i}$ implies normal convergence on $D$.
Consequently $F=\sum_jF_j$ is holomorphic on $\mathcal H$.
Its restriction to the real axis is $g(e^x)$, so the identity theorem
gives $F=0$ on $\mathcal H$.

Let $\mathsf T$ denote translation by $2\pi i$ on holomorphic functions
on $\mathcal H$, and put $a_j=e^{2\pi i\sigma_j}$. These numbers
are pairwise distinct. Since $p_{j,n}$ has degree at most $K$,
\[
 (\mathsf T-a_j)^{K+1}F_j=0.
\]
To separate the exponent classes, apply
$Q_j(\mathsf T)=\prod_{\ell\ne j}(\mathsf T-a_\ell)^{K+1}$
to $F=0$. All terms except the $j$-th vanish, so
$Q_j(\mathsf T)F_j=0$. The polynomials $Q_j(X)$ and
$(X-a_j)^{K+1}$ are relatively prime. Bezout's identity,
together with $(\mathsf T-a_j)^{K+1}F_j=0$, therefore yields
$F_j=0$.

It remains to separate the integer translates within one class.
Dividing $F_j=0$ by $e^{\sigma_jz}$ gives
\[
 \sum_{n\ge0}p_{j,n}(z)e^{nz}=0.
\]
Choose $K+1$ distinct real points $x_i<\min\{0,\log R\}$.
For real $x<\min_i x_i$, polynomial interpolation and absolute
convergence at the $x_i$ give
\[
 \left|\sum_{n\ge1}p_{j,n}(x)e^{nx}\right|
 \le C(1+|x|)^K e^x
 \sum_{i=0}^K\sum_{n\ge1}|p_{j,n}(x_i)|e^{nx_i}<\infty,
\]
where $C$ is independent of $x$. The right-hand side tends to
zero as $x\to-\infty$. Thus $p_{j,0}(x)\to0$ as
$x\to-\infty$, which forces the polynomial $p_{j,0}$ to vanish.
Dividing by $e^z$ and repeating the argument inductively shows
$p_{j,n}=0$ for every $n\ge0$. This holds for each $j$, and hence
all $p_s$ vanish.
\end{proof}

\begin{lemma}\label{tf:lem:det}
Let $W_1,W_2,W_3,W\in\cC$ and $\mathcal Z\in I_{\cW}\binom{W}{W_1\ \,W_2\boxtimes W_3}$. Suppose that
\[
\big\langle w',\mathcal Z(w_1,r_1)\cY_{W_2,W_3}(w_2,r_2)w_3\big\rangle=0
\]
for all $w_i\in W_i$, $w'\in W'$ and all $(r_1,r_2)$ in a nonempty open subset of $\{r_1>r_2>0\}$. Then
$\mathcal Z=0$. Consequently, two morphisms $f,g:W_1\boxtimes(W_2\boxtimes W_3)\to W$ such that $\overline f$ and
$\overline g$ agree on all elements $\cY_{W_1,W_2\boxtimes W_3}(w_1,r_1)\cY_{W_2,W_3}(w_2,r_2)w_3$, with $(r_1,r_2)$ in
such a set, are equal.
\end{lemma}

\begin{proof}
By Lemma~\ref{tf:lem:C1obj}, for fixed $r_1$ the matrix coefficient is a series in $r_2$ as in
Lemma~\ref{tf:lem:expansion}. Therefore, we have $\langle w',\mathcal Z(w_1,x_1)y\rangle=0$ for all coefficients $y$ of
$\cY_{W_2,W_3}(w_2,x_2)w_3$, and these span $W_2\boxtimes W_3$ by Lemma~\ref{tf:lem:span}. The last assertion follows by
applying this to $(f-g)\circ\cY_{W_1,W_2\boxtimes W_3}$.
\end{proof}

\subsection{BRST reduction of intertwining operators}\label{tf:ss:Phi}
Let $M_1,M_2,M_3$ be $V$-modules and $\cY\in I_V\binom{M_3}{M_1\ M_2}$. Define
\[
\tY(u\otimes a,x)(v\otimes b):=\cY(u,x)v\otimes Y_{\cF}(a,x)b\qquad(u\in M_1,\ v\in M_2,\ a,b\in\cF).
\]
No sign occurs, as $M_1,M_2$ are purely even.

\begin{lemma}\label{tf:lem:lift}
\begin{enumerate}[label=\textup{(\roman*)}]
\item $\tY$ is an intertwining operator of type $\binom{C(M_3)}{C(M_1)\ C(M_2)}$ for the vertex superalgebra
$C(V)$, with $L_{-1}$ as in \eqref{tf:eq:L0}.
\item $Q_+\tY(U,x)W-(-1)^{|U|}\tY(U,x)\,Q_+W=\tY(Q_+U,x)W$ for homogeneous $U\in C(M_1)$, $W\in C(M_2)$.
\item $\tY\big(C^p(M_1),x\big)C^q(M_2)\subset C^{p+q}(M_3)\{x\}[\log x]$, and if $M_i\in\KL$, then
\[
\tY\big(C(M_1)^{[\beta_1]},x\big)\,C(M_2)^{[\beta_2]}\subset C(M_3)^{[\beta_1+\beta_2]}\{x\}[\log x].
\]
\item For module maps $f:M_3\to M_3'$, $g:M_1'\to M_1$, $h:M_2'\to M_2$, the lift of $f\circ\cY\circ(g\otimes h)$ is
$(f\otimes1)\circ\tY\circ\big((g\otimes1)\otimes(h\otimes1)\big)$.
\end{enumerate}
\end{lemma}

\begin{proof}
(i) $Y_{\cF}$ is an intertwining operator of type $\binom{\cF}{\cF\ \cF}$ for $\cF$, and the tensor product of
intertwining operators for two vertex (super)algebras is an intertwining operator for the tensor product algebra.
Indeed, the proof of \cite[Proposition~4.6.1]{FHL} for tensor product modules uses only the Jacobi identities of the two
factors and applies verbatim (see also \cite[Section~2]{ADL}). No signs arise since the $M_i$ are even, and lower truncation
holds factorwise. The $L_{-1}$-derivative property follows from the product rule, since
$L_{-1}=L_{-1}^{\Sug}\otimes1+1\otimes T_{\cF}$ and both factors have the derivative property. (ii) This is the
commutator formula of (i) for the odd vector $G\in C(V)$ and the mode $0$. (iii) $Y_{\cF}$ is additive in charge. The
second assertion is \eqref{tf:eq:hweight}, since $Y_{\cF}$ acts on the second tensor factor only. (iv) is clear.
\end{proof}

\begin{proposition}\label{tf:prop:Phi}
For $\cY\in I_V\binom{M_3}{M_1\ M_2}$ there is a unique $\Phi(\cY)\in I_{\cW}\binom{H(M_3)}{H(M_1)\ H(M_2)}$ with
\[
\Phi(\cY)(\cl u,x)\,\cl v=\cl\big(\tY(u,x)v\big)\qquad\big(u\in Z^0(C(M_1)),\ v\in Z^0(C(M_2))\big),
\]
the class being taken coefficientwise. The map $\Phi$ is linear, and
$\Phi\big(f\circ\cY\circ(g\otimes h)\big)=H(f)\circ\Phi(\cY)\circ\big(H(g)\otimes H(h)\big)$ for module maps as in
Lemma~\ref{tf:lem:lift}\textup{(iv)}.
\end{proposition}

\begin{proof}
Each coefficient of $\tY(u,x)v$ is a finite sum, by lower truncation of $\cY$ and of $Y_{\cF}$. By
Lemma~\ref{tf:lem:lift}(ii),(iii), the coefficients of $\tY(u,x)v$ are cocycles of charge $0$ when $u$ and $v$ are,
and they are coboundaries if moreover $u$ or $v$ is a coboundary. For instance, we have
$\tY(Q_+t,x)v=Q_+\tY(t,x)v\pm\tY(t,x)\,Q_+v=Q_+\tY(t,x)v$. Thus, $\Phi(\cY)$ is well defined.

The vertex algebra $\cW=H(V)$ acts on $H(M)$ by $\cl(A)_{(n)}\cl(v)=\cl(A_{(n)}v)$ for $A\in Z^0(C(V))$. Elements of
charge $0$ are even. Each coefficient of the Jacobi identity for $\tY$ in Lemma~\ref{tf:lem:lift}(i), with
$A\in Z^0(C(V))$, $u\in Z^0(C(M_1))$ and $v\in Z^0(C(M_2))$, is a finite sum of terms of the form
$A_{(p)}(u_{(q)}v)$, $u_{(q)}(A_{(p)}v)$ and $(A_{(p)}u)_{(q)}v$, where $u_{(q)}$ denotes the coefficients of
$\tY(u,x)$, all of them cocycles and all signs $+1$. Taking classes gives the Jacobi identity for $\Phi(\cY)$. Since
the operator $L_{-1}$ of $\cW$ is induced by $L_{-1}$ of \eqref{tf:eq:L0}, the $L_{-1}$-derivative property of $\tY$
descends. Lower truncation is clear, and functoriality follows from Lemma~\ref{tf:lem:lift}(iv).
\end{proof}

For intertwining operators without logarithms, Proposition~\ref{tf:prop:Phi} is a special case of
Lemma~\ref{mc:lem:redIO} (see also the first half of \cite[Proposition~4.3]{CDN}).

\subsection{The finiteness lemma}\label{tf:ss:fin}
For $M\in\KL$, a finite set $B\subset\bh^*$ and $m\in\mathbb C$, put
\[
C(M)^{[B]}_m:=\bigoplus_{\beta\in B}\big(C(M)^{[\beta]}\cap C(M)_m\big),
\]
where $C(M)_m$ is the $L_0$-eigenspace for \eqref{tf:eq:L0}.

\begin{lemma}\label{tf:lem:fin}
Let $M\in\KL$. Then
\[
C(M)^{[\beta]}\cap C(M)_m=\bigoplus_{s+t=m+\beta(\rv)}M^\beta_s\otimes\cF_t,
\]
and this space is finite-dimensional, which implies that $C(M)^{[B]}_m$ is finite-dimensional for any finite $B\subset\bh^*$.
Moreover, for $M_i\in\KL$ and $\cY\in I_V\binom{M_3}{M_1\ M_2}$,
\[
\tY\big(C(M_1)^{[\beta_1]},x\big)\,C(M_2)^{[\beta_2]}\subset C(M_3)^{[\beta_1+\beta_2]}\{x\}[\log x].
\]
\end{lemma}

\begin{proof}
On $M^\beta_s\otimes\cF_t$ the operator $L_0$ of \eqref{tf:eq:L0} is the scalar $s-\beta(\rv)+t$. The eigenvalues $s$ lie
in finitely many sets $h_{\lambda_j}+\mathbb Z_{\ge0}$, and $t\ge t_0$ by \eqref{tf:eq:Fgrad}, and hence the equation
$s+t=m+\beta(\rv)$ has finitely many solutions, and each $M^\beta_s\otimes\cF_t$ is finite-dimensional. The last
assertion is Lemma~\ref{tf:lem:lift}(iii).
\end{proof}

\begin{lemma}\label{tf:lem:fin2}
Let $M\in\KL$, $B\subset\bh^*$ finite, $m\in\mathbb C$, and $w'\in(H(M)_m)^*$. There are finitely many
$\psi_l\in M'$ and $\varphi_l\in\cF'$, homogeneous for $(\bh,L_0^{\Sug})$ and for $L_0^{\cF}$ respectively, such that
\[
w'\big(\cl(c)\big)=\sum_l\langle\psi_l\otimes\varphi_l,c\rangle\qquad\text{for all }c\in Z^0(C(M))\cap C(M)^{[B]}_m .
\]
\end{lemma}

\begin{proof}
By Lemma~\ref{tf:lem:fin}, $C(M)^{[B]}_m$ is a finite direct sum of finite-dimensional spaces
$M^\beta_s\otimes\cF_t$. Extend the functional $w'\circ\cl$ from $Z^0(C(M))\cap C(M)^{[B]}_m$ to all of
$C(M)^{[B]}_m$. A linear functional on $M^\beta_s\otimes\cF_t$ is a finite sum of products of functionals on the two
factors. We extend these by zero to the other homogeneous components of $M$ and of $\cF$.
\end{proof}

\subsection{Compatibility with the genus-zero operations}\label{tf:ss:genus0}

\begin{lemma}\label{tf:lem:genus0}
\begin{enumerate}[label=\textup{(\roman*)}]
\item For a $V$-module $M$, $\Phi(Y_M)=Y_{H(M)}$, where $Y_M\in I_V\binom{M}{V\ M}$ is the module map.
\item For $\cY\in I_V\binom{M_3}{M_2\ M_1}$ and $r\in\mathbb Z$, $\Phi(\Omega_r(\cY))=\Omega_r(\Phi(\cY))$.
\end{enumerate}
\end{lemma}

\begin{proof}
(i) The lift of $Y_M$ is $Y_{C(M)}$, the $C(V)$-module structure of $C(M)$, and $\cW$ acts on $H(M)$ through it.
(ii) Let $U=u\otimes a\in C^0(M_1)$ and $W=w\otimes b\in C^0(M_2)$ be pure tensors. Then $a,b\in\cF^0$ are even. Since
$Y_{\cF}$ has integral exponents, $Y_{\cF}(b,e^{(2r+1)\pi i}x)a=Y_{\cF}(b,-x)a$, and skew symmetry in $\cF$ gives
$e^{xT_{\cF}}Y_{\cF}(b,-x)a=Y_{\cF}(a,x)b$. Therefore, with $L_{-1}$ as in \eqref{tf:eq:L0}, we have
\[
e^{xL_{-1}}\,\tY\big(W,e^{(2r+1)\pi i}x\big)U=e^{xL_{-1}^{\Sug}}\cY\big(w,e^{(2r+1)\pi i}x\big)u\otimes Y_{\cF}(a,x)b,
\]
which is the lift of $\Omega_r(\cY)$ evaluated on $(U,W)$. By linearity this holds for all $U\in C^0(M_1)$,
$W\in C^0(M_2)$. Taking classes, and using that the operator $L_{-1}$ of $\cW$ is induced by $L_{-1}$, gives the claim.
\end{proof}

The purpose of the following proposition is to show that the
analytic identities satisfied by products and iterates of intertwining
operators remain valid after BRST reduction. We establish absolute
convergence using the chain-level expansions and then pass to
cohomology, using the compatibility of $Q_+$ with the total
conformal-weight projections.

\begin{proposition}\label{tf:prop:sewing}
Let $M_1,\dots,M_6\in\KL$ and
\[
\cY_1\in I_V\binom{M_4}{M_1\ M_5},\qquad \cY_2\in I_V\binom{M_5}{M_2\ M_3},\qquad
\cY_3\in I_V\binom{M_4}{M_6\ M_3},\qquad \cY_4\in I_V\binom{M_6}{M_1\ M_2}.
\]
Let $r_1>r_2>r_1-r_2>0$, and assume that
\begin{equation}\label{tf:eq:prodit}
\big\langle m',\cY_1(m_1,r_1)\cY_2(m_2,r_2)m_3\big\rangle=\big\langle m',\cY_3\big(\cY_4(m_1,r_1-r_2)m_2,r_2\big)m_3\big\rangle
\end{equation}
for all $m_i\in M_i$ and $m'\in M_4'$. Then for all $\xi_i\in H(M_i)$ and $w'\in H(M_4)'$ the series defining
\[
\big\langle w',\Phi(\cY_1)(\xi_1,r_1)\Phi(\cY_2)(\xi_2,r_2)\xi_3\big\rangle\qquad\text{and}\qquad
\big\langle w',\Phi(\cY_3)\big(\Phi(\cY_4)(\xi_1,r_1-r_2)\xi_2,r_2\big)\xi_3\big\rangle
\]
converge absolutely, and their sums are equal.
\end{proposition}

\begin{proof}
All modules involved have semisimple $L_0$. This holds on $C(M_i)$ by \eqref{tf:eq:L0} and \eqref{tf:eq:Fgrad}, and on $H(M_i)$
since $L_0$ commutes with $Q_+$, and hence no logarithms occur. By linearity we may assume $\xi_i=\cl(u_i)$ with
$u_i\in Z^0(C(M_i))$ of $L_0$-weight $h_i$, and $w'\in(H(M_4)_m)^*$. Write
\[
u_i=\sum_{j\in S_i}m_{ij}\otimes a_{ij}\qquad(i=1,2,3,\ S_i\text{ finite}),
\]
with $m_{ij}\in M_i^{\beta_{ij}}$ homogeneous for $L_0^{\Sug}$ and $a_{ij}\in\cF$ homogeneous for $L_0^{\cF}$. Let
$B\subset\bh^*$ be the finite set of all sums $\beta_{1j_1}+\beta_{2j_2}+\beta_{3j_3}$, and let
$\vartheta=\sum_l\psi_l\otimes\varphi_l$ be as in Lemma~\ref{tf:lem:fin2} for $(M_4,B,m,w')$.

For $n\in\mathbb C$ put
\[
c_n:=\pi_m\,\tY_1(u_1,x_1)\,\pi_n\,\tY_2(u_2,x_2)u_3,\qquad
c_n':=\pi_m\,\tY_3\big(\pi_n\tY_4(u_1,x_0)u_2,x_2\big)u_3 .
\]
By $L_0$-homogeneity, $c_n$ is a vector times the monomial $x_1^{m-h_1-n}x_2^{n-h_2-h_3}$, and $c_n'$ is a vector times
$x_0^{n-h_1-h_2}x_2^{m-n-h_3}$. These vectors are cocycles by Proposition~\ref{tf:prop:Phi}. By Lemma~\ref{tf:lem:fin}
they lie in $C(M_4)^{[B]}_m$, and so does each term obtained by expanding them multilinearly in the pure tensors
$m_{ij}\otimes a_{ij}$. Here $\pi_n$ denotes projection onto the total $L_0$-eigenspace, not onto an affine Cartan-weight space. By \eqref{tf:eq:L0}, $[Q_+,L_0]=0$, so each $L_0$-eigenspace is a subcomplex and
$\pi_n Q_+=Q_+\pi_n$. Consequently $\pi_n$ preserves cocycles and coboundaries and induces the corresponding projection on cohomology:
$\cl(\pi_n c)=\pi_n\cl(c)$ for every cocycle $c$. (The projection onto the affine Cartan-weight space need not commute with $Q_+$.) Thus the $n$-th term of the first series is
\[
\big\langle w',\Phi(\cY_1)(\xi_1,r_1)\,\pi_n\,\Phi(\cY_2)(\xi_2,r_2)\xi_3\big\rangle=w'(\cl c_n)\big|_{x_i=r_i}
=\vartheta(c_n)\big|_{x_i=r_i},
\]
and the $n$-th term of the second series is $\vartheta(c_n')|_{x_0=r_1-r_2,\,x_2=r_2}$.

Now expand. If $m_2\in M_2^{\beta_2}$ and $m_3\in M_3^{\beta_3}$, then
$\cY_2(m_2,x_2)m_3\in M_5^{\beta_2+\beta_3}\{x_2\}$ by \eqref{tf:eq:hweight}, and on $M_5^{\beta_2+\beta_3}\otimes\cF$ the
projection $\pi_n$ is $\sum_{s+t=n+(\beta_2+\beta_3)(\rv)}\pi_s^{\Sug}\otimes\pi_t^{\cF}$. Therefore, $\vartheta(c_n)$ is the
sum over $l$, over $(j_1,j_2,j_3)\in S_1\times S_2\times S_3$ and over
$s+t=n+(\beta_{2j_2}+\beta_{3j_3})(\rv)$ of
\[
\big\langle\psi_l,\cY_1(m_{1j_1},x_1)\,\pi_s^{\Sug}\,\cY_2(m_{2j_2},x_2)m_{3j_3}\big\rangle\cdot
\big\langle\varphi_l,Y_{\cF}(a_{1j_1},x_1)\,\pi_t^{\cF}\,Y_{\cF}(a_{2j_2},x_2)a_{3j_3}\big\rangle .
\]
Write $j=(j_1,j_2,j_3)$, and let $A_{l,j,s}$ and $G_{l,j,t}$ be the values at $(r_1,r_2)$ of the two factors. For
fixed $l$ and $j$, $\sum_s|A_{l,j,s}|<\infty$ by the convergence condition for $\KL$ in Theorem~\ref{pre:KL}(c), and
$\sum_t|G_{l,j,t}|<\infty$. To justify the latter assertion explicitly, consider the ghost matrix coefficient
\[
\big\langle\varphi_l,Y_{\cF}(a_{1j_1},x_1)Y_{\cF}(a_{2j_2},x_2)a_{3j_3}\big\rangle.
\]
By Wick's theorem it is a rational function of the form
$g(x_1,x_2)/x_1^ax_2^b(x_1-x_2)^c$, with $g$ a polynomial and nonnegative integers $a,b,c$.
Its product expansion is obtained by expanding the factors
$(x_1-x_2)^{-c}=x_1^{-c}(1-x_2/x_1)^{-c}$ in nonnegative powers of $x_2/x_1$;
the resulting Laurent series converges absolutely whenever $0<|x_2|<|x_1|$.
Since $L_0^{\cF}$ is semisimple with finite-dimensional eigenspaces bounded below
by \eqref{tf:eq:Fgrad}, grouping this absolutely convergent expansion by the
intermediate $L_0^{\cF}$-weight gives precisely the series $\sum_tG_{l,j,t}$.
Thus $\sum_t|G_{l,j,t}|<\infty$ at $0<r_2<r_1$; this also follows from the
standard rationality and convergence argument for vertex (super)algebras
\cite[Section~3]{FHL}. The same argument for the iterate, using
$(x_2+x_0)^{-a}=x_2^{-a}(1+x_0/x_2)^{-a}$, gives absolute convergence of its
ghost-weight expansion for $0<|x_0|<|x_2|$. For fixed
$(l,j)$, each pair $(s,t)$ contributes to exactly one $n$. Therefore, we have
\[
\sum_n\big|\vartheta(c_n)|_{x_i=r_i}\big|\le\sum_{l,j}\Big(\sum_s|A_{l,j,s}|\Big)\Big(\sum_t|G_{l,j,t}|\Big)<\infty,
\]
so the double series may be summed in any grouping, and $\sum_n\vartheta(c_n)|_{x_i=r_i}$ equals
\[
\sum_l\sum_{j_1,j_2,j_3}\big\langle\psi_l,\cY_1(m_{1j_1},r_1)\cY_2(m_{2j_2},r_2)m_{3j_3}\big\rangle\,
\big\langle\varphi_l,Y_{\cF}(a_{1j_1},r_1)Y_{\cF}(a_{2j_2},r_2)a_{3j_3}\big\rangle .
\]
In the same way $\sum_n\vartheta(c_n')|_{x_0=r_1-r_2,\,x_2=r_2}$ converges absolutely to
\[
\sum_l\sum_{j_1,j_2,j_3}\big\langle\psi_l,\cY_3\big(\cY_4(m_{1j_1},r_1-r_2)m_{2j_2},r_2\big)m_{3j_3}\big\rangle\,
\big\langle\varphi_l,Y_{\cF}\big(Y_{\cF}(a_{1j_1},r_1-r_2)a_{2j_2},r_2\big)a_{3j_3}\big\rangle .
\]
The first factors agree by \eqref{tf:eq:prodit}. The second factors agree since the iterate in $\cF$ is the
expansion of the same rational function in the domain $|x_2|>|x_1-x_2|>0$, by the associativity in $\cF$, again as in \cite[Section~3]{FHL}.
\end{proof}

\subsection{The tensorators: the lax monoidal structure}\label{tf:ss:lax}

\begin{construction}\label{tf:con:J}
For $X,Y\in\KL$, $\Phi(\cY_{X,Y})$ is an intertwining operator of type $\binom{H(X\boxtimes Y)}{H(X)\ H(Y)}$, and
$H(X\boxtimes Y)\in\cC$. By \eqref{tf:eq:univ} in $\cC$ there is a unique morphism
\[
J_{X,Y}:H(X)\boxtimes H(Y)\to H(X\boxtimes Y)\qquad\text{with}\qquad J_{X,Y}\circ\cY_{H(X),H(Y)}=\Phi(\cY_{X,Y}).
\]
Let $\eta:\cW\to H(V)$ be the identity.
\end{construction}

\begin{theorem}\label{tf:thm:A}
$(H,J,\eta):\KL\to\cC$ is a braided lax monoidal functor, and $\eta$ is an isomorphism. That is, for all
$X,Y,Z\in\KL$ and all morphisms $f:X\to X'$, $g:Y\to Y'$,
\begin{align}
H(f\boxtimes g)\circ J_{X,Y}&=J_{X',Y'}\circ\big(H(f)\boxtimes H(g)\big),\label{tf:eq:nat}\\
H(A_{X,Y,Z})\circ J_{X,Y\boxtimes Z}\circ(\id\boxtimes J_{Y,Z})&=J_{X\boxtimes Y,Z}\circ(J_{X,Y}\boxtimes\id)\circ A_{H(X),H(Y),H(Z)},\label{tf:eq:hex}\\
H(l_X)\circ J_{V,X}\circ(\eta\boxtimes\id)=l_{H(X)},&\qquad H(r_X)\circ J_{X,V}\circ(\id\boxtimes\eta)=r_{H(X)},\label{tf:eq:unit}\\
H(c_{X,Y})\circ J_{X,Y}&=J_{Y,X}\circ c_{H(X),H(Y)}.\label{tf:eq:braid}
\end{align}
\end{theorem}

\begin{proof}
In \eqref{tf:eq:nat}, \eqref{tf:eq:unit} and \eqref{tf:eq:braid} both sides are morphisms out of a tensor product of
two objects, and by \eqref{tf:eq:univ} it suffices to compare them after composition with the tensor product
intertwining operator. Then \eqref{tf:eq:nat} follows from Proposition~\ref{tf:prop:Phi}, and \eqref{tf:eq:unit} from
Lemma~\ref{tf:lem:genus0}, since $\Phi(Y_X)=Y_{H(X)}$ and $r_X\circ\cY_{X,V}=\Omega_0(Y_X)$. For \eqref{tf:eq:braid}, both
sides composed with $\cY_{H(X),H(Y)}$ give $\Omega_0(\Phi(\cY_{Y,X}))$, by Lemma~\ref{tf:lem:genus0}(ii) and
Section~\ref{pre:ss:tensor}(d).

It remains to prove the compatibility with the associativity isomorphisms. Let $L$ and $R$ be the two sides of \eqref{tf:eq:hex}, which are morphisms
$H(X)\boxtimes(H(Y)\boxtimes H(Z))\to H((X\boxtimes Y)\boxtimes Z)$. Let $\xi_X\in H(X)$, $\xi_Y\in H(Y)$,
$\xi_Z\in H(Z)$ and $r_1>r_2>r_1-r_2>0$, and put
\[
\cY_1:=A_{X,Y,Z}\circ\cY_{X,Y\boxtimes Z},\qquad \cY_2:=\cY_{Y,Z},\qquad \cY_3:=\cY_{X\boxtimes Y,Z},\qquad
\cY_4:=\cY_{X,Y}.
\]
Morphisms are applied termwise to the absolutely convergent series of Section~\ref{pre:ss:tensor}(b), and each $J$
commutes with the projections $\pi_h$. Using the characterization of $\id\boxtimes J_{Y,Z}$, the definitions
of $J_{X,Y\boxtimes Z}$ and $J_{Y,Z}$, and Proposition~\ref{tf:prop:Phi} for $H(A_{X,Y,Z})$, we get
\[
\overline L\big(\cY_{H(X),H(Y)\boxtimes H(Z)}(\xi_X,r_1)\,\cY_{H(Y),H(Z)}(\xi_Y,r_2)\xi_Z\big)
=\Phi(\cY_1)(\xi_X,r_1)\,\Phi(\cY_2)(\xi_Y,r_2)\xi_Z .
\]
Using \eqref{tf:eq:assoc} in $\cC$, then the characterization of $J_{X,Y}\boxtimes\id$ and the definitions of
$J_{X\boxtimes Y,Z}$ and $J_{X,Y}$, we get
\[
\overline R\big(\cY_{H(X),H(Y)\boxtimes H(Z)}(\xi_X,r_1)\,\cY_{H(Y),H(Z)}(\xi_Y,r_2)\xi_Z\big)
=\Phi(\cY_3)\big(\Phi(\cY_4)(\xi_X,r_1-r_2)\xi_Y,r_2\big)\xi_Z .
\]
By \eqref{tf:eq:assoc} in $\KL$, the operators $\cY_1,\dots,\cY_4$ satisfy \eqref{tf:eq:prodit}, and by
Proposition~\ref{tf:prop:sewing} the two right-hand sides are equal. This holds for all $r_1>r_2>r_1-r_2>0$, an open
subset of $\{r_1>r_2>0\}$, and Lemma~\ref{tf:lem:det} gives $L=R$.

Finally, $\eta$ is the identity of $\cW=H(V)$.
\end{proof}

\subsection{When the tensorators are isomorphisms}\label{tf:ss:strong}
For $\lambda\in P_+$ put $X_\lambda:=V_k(\lambda)$. Its dual in $\KL$ is $X_\lambda^*\cong V_k(\lambda^*)$, with
evaluation $\ev_\lambda:X_\lambda^*\boxtimes X_\lambda\to V$ and coevaluation
$\coev_\lambda:V\to X_\lambda\boxtimes X_\lambda^*$. Consider the following statements.
\begin{itemize}[leftmargin=3.2em]
\item[$(I_\lambda)$] For all $\mu,\nu\in P_+$ the map
$\Phi:I_V\binom{V_k(\nu)}{V_k(\lambda)\ V_k(\mu)}\to I_{\cW}\binom{T_{\nu,0}}{T_{\lambda,0}\ T_{\mu,0}}$ is injective.
\item[$(P_\lambda)$] $\Phi$ does not vanish on the one-dimensional space $I_V\binom{V}{V_k(\lambda)\ V_k(\lambda^*)}$.
\item[$(L_\lambda)$] For all $\mu\in P_+$ the module $T_{\lambda,0}\boxtimes T_{\mu,0}$ has length at most
$\sum_\nu c^\nu_{\lambda\mu}$.
\item[$(R_\lambda)$] The morphism $H(\coev_\lambda):\cW\to H(X_\lambda\boxtimes X_\lambda^*)$ factors through
$J_{X_\lambda,X_\lambda^*}$.
\end{itemize}
The \emph{pairing condition} $(P_\lambda)$ is the case $\mu=\lambda^*$, $\nu=0$ of $(I_\lambda)$.

\begin{lemma}\label{tf:lem:ff}
$H:\KL\to\cC$ is fully faithful, and $H(X)$ is semisimple of finite length for $X\in\KL$.
\end{lemma}

\begin{proof}
By Theorem~\ref{pre:KL}(a), $\KL$ is semisimple with simple objects $V_k(\lambda)$ and
$\End(V_k(\lambda))=\mathbb C$. The functor $H$ is additive and $H(\id)=\id$, and by Section~\ref{tf:ss:setting} the
$H(V_k(\lambda))=T_{\lambda,0}$ are simple, pairwise non-isomorphic, with $\End(T_{\lambda,0})=\mathbb C$.
\end{proof}

\begin{theorem}\label{tf:thm:B}
Let $X,Y\in\KL$. Then $J_{X,Y}$ is surjective if and only if, for all $\nu\in P_+$, the map
$\Phi:I_V\binom{V_k(\nu)}{X\ Y}\to I_{\cW}\binom{T_{\nu,0}}{H(X)\ H(Y)}$ is injective.
\end{theorem}

\begin{proof}
By Lemma~\ref{tf:lem:ff}, $B:=H(X\boxtimes Y)$ is semisimple of finite length, with simple summands among the
$T_{\nu,0}$. A morphism $J:A\to B$ into such a $B$ is surjective if and only if
$-\circ J:\Hom(B,S)\to\Hom(A,S)$ is injective for all simple $S$. Indeed, if $J$ is not surjective, then
$B=\operatorname{im}J\oplus B'$ with $B'\ne0$, and a projection of $B'$ onto a simple summand $S$ gives a nonzero
element of the kernel. Moreover $\Hom(B,S)=0$ unless $S\cong T_{\nu,0}$ for some $\nu$. For $S=T_{\nu,0}$ we have the
bijections
\[
\Hom(B,T_{\nu,0})\xleftarrow[\ \cong\ ]{H}\Hom_V\big(X\boxtimes Y,V_k(\nu)\big)\xrightarrow[\ \cong\ ]{-\circ\cY_{X,Y}}
I_V\binom{V_k(\nu)}{X\ Y},
\]
\[
\Hom\big(H(X)\boxtimes H(Y),T_{\nu,0}\big)\xrightarrow[\ \cong\ ]{-\circ\cY_{H(X),H(Y)}}I_{\cW}\binom{T_{\nu,0}}{H(X)\ H(Y)},
\]
by Lemma~\ref{tf:lem:ff} and \eqref{tf:eq:univ}. Under these identifications $-\circ J_{X,Y}$ becomes $\Phi$, since
$H(f)\circ J_{X,Y}\circ\cY_{H(X),H(Y)}=H(f)\circ\Phi(\cY_{X,Y})=\Phi(f\circ\cY_{X,Y})$ by
Proposition~\ref{tf:prop:Phi}.
\end{proof}

\begin{remark}\label{tf:rem:Omega}
By Lemma~\ref{tf:lem:genus0}(ii), $\Phi\circ\Omega_0=\Omega_0\circ\Phi$, and
$\Omega_0:\IO{W_3}{W_2}{W_1}\to\IO{W_3}{W_1}{W_2}$ is bijective by Section~\ref{pre:ss:tensor}(d). Thus, $\Phi$ is injective
on $I_V\binom{V_k(\nu)}{V_k(\lambda)\ V_k(\mu)}$ if and only if it is injective on
$I_V\binom{V_k(\nu)}{V_k(\mu)\ V_k(\lambda)}$. In particular $(P_\lambda)$ is equivalent to $(P_{\lambda^*})$, i.e.\ to
$\Phi\neq0$ on $I_V\binom{V}{V_k(\lambda^*)\ V_k(\lambda)}$.
\end{remark}

A \emph{left dual} of an object $W$ of a monoidal category with unit $\mathbf 1$ is a triple $(W^\vee,e,i)$, with
$e:W^\vee\boxtimes W\to\mathbf 1$ and $i:\mathbf 1\to W\boxtimes W^\vee$, such that
\begin{align}
r_W\circ(\id_W\boxtimes e)\circ A^{-1}_{W,W^\vee,W}\circ(i\boxtimes\id_W)\circ l_W^{-1}&=\id_W,\label{tf:eq:zig1}\\
l_{W^\vee}\circ(e\boxtimes\id_{W^\vee})\circ A_{W^\vee,W,W^\vee}\circ(\id_{W^\vee}\boxtimes i)\circ r^{-1}_{W^\vee}&=\id_{W^\vee}.\label{tf:eq:zig2}
\end{align}
In a braided monoidal category a left dual is also a right dual, and hence an object is rigid if and only if it has a left
dual. By Theorem~\ref{pre:KL}(d) we may fix a left dual $(X^*,\ev_X,\coev_X)$ of each $X\in\KL$. For
$X=V_k(\lambda)$ we have $X^*\cong V_k(\lambda^*)$. For $X\in\KL$ put
\[
\varepsilon_X:=H(\ev_X)\circ J_{X^*,X}:H(X^*)\boxtimes H(X)\longrightarrow\cW,\quad\text{so that}\quad
\varepsilon_X\circ\cY_{H(X^*),H(X)}=\Phi(\ev_X\circ\cY_{X^*,X}).
\]
We use \eqref{tf:eq:unit} (with $\eta=\id$) and \eqref{tf:eq:hex} in the forms
\begin{equation}\label{tf:eq:inv}
\begin{gathered}
J_{V,Z}\circ l^{-1}_{H(Z)}=H(l_Z^{-1}),\qquad J_{Z,V}\circ r^{-1}_{H(Z)}=H(r_Z^{-1}),\\
J_{Z_1,Z_2\boxtimes Z_3}\circ(\id\boxtimes J_{Z_2,Z_3})\circ A^{-1}_{H(Z_1),H(Z_2),H(Z_3)}
=H(A^{-1}_{Z_1,Z_2,Z_3})\circ J_{Z_1\boxtimes Z_2,Z_3}\circ(J_{Z_1,Z_2}\boxtimes\id).
\end{gathered}
\end{equation}

\begin{proposition}\label{tf:prop:dual}
Let $X\in\KL$, and write $P:=H(X)$, $P^\vee:=H(X^*)$. For a morphism $c:\cW\to P\boxtimes P^\vee$ the following are
equivalent:
\begin{enumerate}[label=\textup{(\roman*)}]
\item $J_{X,X^*}\circ c=H(\coev_X)$;
\item $(P^\vee,\varepsilon_X,c)$ is a left dual of $P$ in $\cC$.
\end{enumerate}
If such a $c$ exists, then $J_{X,Y}$ is an isomorphism for any $Y\in\KL$, with inverse
\[
K_{X,Y}:=(\id_P\boxtimes\beta_Y)\circ A^{-1}_{P,P^\vee,H(X\boxtimes Y)}\circ\big(c\boxtimes\id_{H(X\boxtimes Y)}\big)\circ
l^{-1}_{H(X\boxtimes Y)},
\]
where $\beta_Y:=H(g_Y)\circ J_{X^*,X\boxtimes Y}$ and
$g_Y:=l_Y\circ(\ev_X\boxtimes\id_Y)\circ A_{X^*,X,Y}:X^*\boxtimes(X\boxtimes Y)\to Y$. Conversely, if $J_{X,X^*}$ is an
isomorphism, then $c:=J_{X,X^*}^{-1}\circ H(\coev_X)$ satisfies \textup{(i)}.
\end{proposition}

\begin{proof}
For $g\in\Hom(\cW,H(X\boxtimes X^*))$ put
\[
\Psi(g):=H\big(r_X\circ(\id_X\boxtimes\ev_X)\circ A^{-1}_{X,X^*,X}\big)\circ J_{X\boxtimes X^*,X}\circ(g\boxtimes\id_P)\circ
l_P^{-1}\ \in\End(P).
\]

We first show that, for any $c$, the left-hand side of \eqref{tf:eq:zig1} for $(P,P^\vee,\varepsilon_X,c)$ is
$\Psi(J_{X,X^*}\circ c)$. By \eqref{tf:eq:unit} and \eqref{tf:eq:nat},
\begin{align*}
r_P\circ(\id_P\boxtimes\varepsilon_X)&=H(r_X)\circ J_{X,V}\circ\big(\id_P\boxtimes H(\ev_X)J_{X^*,X}\big)\\
&=H\big(r_X\circ(\id_X\boxtimes\ev_X)\big)\circ J_{X,X^*\boxtimes X}\circ(\id_P\boxtimes J_{X^*,X}),
\end{align*}
and by \eqref{tf:eq:inv},
$J_{X,X^*\boxtimes X}\circ(\id_P\boxtimes J_{X^*,X})\circ A^{-1}_{P,P^\vee,P}=H(A^{-1}_{X,X^*,X})\circ
J_{X\boxtimes X^*,X}\circ(J_{X,X^*}\boxtimes\id_P)$. Composing with $(c\boxtimes\id_P)\circ l_P^{-1}$ gives the claim.

Next, we show that $\Psi$ is injective and $\Psi(H(\coev_X))=\id_P$. For a morphism $g_0:V\to X\boxtimes X^*$,
\eqref{tf:eq:nat} and \eqref{tf:eq:inv} give
$J_{X\boxtimes X^*,X}\circ(H(g_0)\boxtimes\id_P)\circ l_P^{-1}=H\big((g_0\boxtimes\id_X)\circ l_X^{-1}\big)$, hence
$\Psi(H(g_0))=H(\psi(g_0))$ with
$\psi(g_0):=r_X\circ(\id_X\boxtimes\ev_X)\circ A^{-1}_{X,X^*,X}\circ(g_0\boxtimes\id_X)\circ l_X^{-1}$. Since
$(X^*,\ev_X,\coev_X)$ is a left dual, $\psi:\Hom(V,X\boxtimes X^*)\to\End(X)$ is bijective and
$\psi(\coev_X)=\id_X$. As $H$ is fully faithful by Lemma~\ref{tf:lem:ff}, any $g$ is of the form $H(g_0)$, and
$\Psi$ is injective.

We now prove that (i) implies (ii). By these two facts, the left-hand side of \eqref{tf:eq:zig1} is
$\Psi(H(\coev_X))=\id_P$. In the same way, using \eqref{tf:eq:unit}, \eqref{tf:eq:nat} and \eqref{tf:eq:hex} for
$(X^*,X,X^*)$, the left-hand side of \eqref{tf:eq:zig2} for $(P,P^\vee,\varepsilon_X,c)$ equals
\[
H\big(l_{X^*}\circ(\ev_X\boxtimes\id_{X^*})\circ A_{X^*,X,X^*}\big)\circ J_{X^*,X\boxtimes X^*}\circ
\big(\id_{P^\vee}\boxtimes J_{X,X^*}c\big)\circ r^{-1}_{P^\vee},
\]
and by (i), \eqref{tf:eq:nat} and \eqref{tf:eq:inv} this is $H$ applied to the left-hand side of
\eqref{tf:eq:zig2} for $(X^*,\ev_X,\coev_X)$, i.e.\ $\id_{P^\vee}$.

Conversely, assume (ii). By \eqref{tf:eq:zig1} and these two facts,
$\Psi(J_{X,X^*}\circ c)=\id_P=\Psi(H(\coev_X))$, and we get $J_{X,X^*}\circ c=H(\coev_X)$.

It remains to show that $K_{X,Y}$ is inverse to $J_{X,Y}$. Put $R:=H(X\boxtimes Y)$ and $Q:=H(Y)$. By \eqref{tf:eq:nat}, then
\eqref{tf:eq:inv} for $(X,X^*,X\boxtimes Y)$, then (i), \eqref{tf:eq:nat} and \eqref{tf:eq:inv},
\begin{align*}
J_{X,Y}\circ K_{X,Y}&=H(\id_X\boxtimes g_Y)\circ J_{X,X^*\boxtimes(X\boxtimes Y)}\circ(\id_P\boxtimes J_{X^*,X\boxtimes Y})\circ
A^{-1}_{P,P^\vee,R}\circ(c\boxtimes\id_R)\circ l_R^{-1}\\
&=H\big((\id_X\boxtimes g_Y)\circ A^{-1}_{X,X^*,X\boxtimes Y}\big)\circ J_{X\boxtimes X^*,X\boxtimes Y}\circ
\big(J_{X,X^*}c\boxtimes\id_R\big)\circ l_R^{-1}\\
&=H\big((\id_X\boxtimes g_Y)\circ A^{-1}_{X,X^*,X\boxtimes Y}\circ(\coev_X\boxtimes\id_{X\boxtimes Y})\circ
l^{-1}_{X\boxtimes Y}\big).
\end{align*}
By the naturality of $A$ and $l$ and Mac~Lane's coherence theorem, the morphism of $\KL$ in the last line equals the
left-hand side of \eqref{tf:eq:zig1} for $(X,X^*,\ev_X,\coev_X)$, tensored with $\id_Y$, and hence it is the identity.
Similarly, by the naturality of $l$ and $A$,
\[
K_{X,Y}\circ J_{X,Y}=\big(\id_P\boxtimes\beta_Y(\id_{P^\vee}\boxtimes J_{X,Y})\big)\circ A^{-1}_{P,P^\vee,P\boxtimes Q}\circ
(c\boxtimes\id_{P\boxtimes Q})\circ l^{-1}_{P\boxtimes Q},
\]
and by \eqref{tf:eq:hex} for $(X^*,X,Y)$, \eqref{tf:eq:nat} and \eqref{tf:eq:unit},
$\beta_Y\circ(\id_{P^\vee}\boxtimes J_{X,Y})=l_Q\circ(\varepsilon_X\boxtimes\id_Q)\circ A_{P^\vee,P,Q}$. Thus, again by
naturality and coherence, $K_{X,Y}\circ J_{X,Y}$ is the left-hand side of \eqref{tf:eq:zig1} for
$(P,P^\vee,\varepsilon_X,c)$, tensored with $\id_Q$, which is the identity by (ii). The last assertion is clear.
\end{proof}

\begin{lemma}\label{tf:lem:gen}
Let $\mathcal S$ be a set of objects of $\KL$ such that every simple object is a direct summand of an iterated tensor
product of objects of $\mathcal S$. If $J_{X,Y}$ is an isomorphism for all $X\in\mathcal S$ and $Y\in\KL$, then
$J_{X,Y}$ is an isomorphism for all $X,Y\in\KL$.
\end{lemma}

\begin{proof}
Let $\mathcal S'$ be the class of all $X$ such that $J_{X,Y}$ is invertible for all $Y$. By \eqref{tf:eq:unit},
$V\in\mathcal S'$. By naturality \eqref{tf:eq:nat}, applied to inclusions and projections, and additivity of $H$ and
$\boxtimes$, $\mathcal S'$ is closed under finite direct sums and direct summands. If $X_1,X_2\in\mathcal S'$, then in
\eqref{tf:eq:hex} with $(X,Y,Z)=(X_1,X_2,Y)$ every morphism except $J_{X_1\boxtimes X_2,Y}$ is invertible, hence so is
$J_{X_1\boxtimes X_2,Y}$. Therefore, $\mathcal S'$ contains all direct summands of iterated tensor products of objects of
$\mathcal S$, i.e.\ all objects.
\end{proof}

\begin{theorem}\label{tf:thm:C}
\begin{enumerate}[label=\textup{(\arabic*)}]
\item Let $\lambda\in P_+$ and $X=V_k(\lambda)$. The following are equivalent:
\begin{enumerate}[label=\textup{(\alph*)}]
\item $J_{X,Y}$ and $J_{Y,X}$ are isomorphisms for all $Y\in\KL$;
\item $(R_\lambda)$ holds;
\item $(P_\lambda)$ holds, and $T_{\lambda,0}$ has a left dual in $\cC$ isomorphic to $T_{\lambda^*,0}$;
\item $(P_\lambda)$ holds, and $T_{\lambda,0}\boxtimes T_{\lambda^*,0}$ is semisimple;
\item $(I_\lambda)$ and $(L_\lambda)$ hold.
\end{enumerate}
In this case $(I_\lambda)$ holds, and
$T_{\lambda,0}\boxtimes T_{\mu,0}\cong\bigoplus_\nu T_{\nu,0}^{\oplus c^\nu_{\lambda\mu}}$ for all $\mu\in P_+$.
\item Let $S\subset P_+$ be such that every $E_\nu$, $\nu\in P_+$, is a direct summand of a tensor product of modules
$E_\lambda$, $\lambda\in S$ \textup{(}for example the set of fundamental weights\textup{)}. Then every $J_{X,Y}$ is an
isomorphism if and only if the conditions in \textup{(1)} hold for all $\lambda\in S$. In this case
$H:\KL\to\OL$ is an equivalence of braided tensor categories, $\OL$ is rigid with
$T_{\lambda,0}^*\cong T_{\lambda^*,0}$, and the conditions in \textup{(1)} hold for all $\lambda\in P_+$.
\end{enumerate}
\end{theorem}

\noindent Since $\cC$ is braided, (c) says that $T_{\lambda,0}$ is rigid with dual isomorphic to $T_{\lambda^*,0}$.

\begin{proof}
(1) By \eqref{tf:eq:braid}, $J_{Y,X}=H(c_{X,Y})\circ J_{X,Y}\circ c^{-1}_{H(X),H(Y)}$, and hence in (a) it suffices to
consider $J_{X,Y}$. Put $P:=T_{\lambda,0}=H(X)$ and $P^\vee:=H(X^*)\cong T_{\lambda^*,0}$.

(a)$\Leftrightarrow$(b) is Proposition~\ref{tf:prop:dual}.

(a)$\Rightarrow$(c),(d),(e). By Theorem~\ref{tf:thm:B}, (a) implies $(I_\lambda)$, hence $(P_\lambda)$. By (a) and
Theorem~\ref{pre:KL}(c),
$P\boxtimes T_{\mu,0}\cong H(X\boxtimes V_k(\mu))\cong\bigoplus_\nu T_{\nu,0}^{\oplus c^\nu_{\lambda\mu}}$ for all
$\mu$. This gives $(L_\lambda)$ and the semisimplicity in (d). Proposition~\ref{tf:prop:dual}, applied to
$c:=J_{X,X^*}^{-1}\circ H(\coev_X)$, gives the left dual in (c).

(c)$\Rightarrow$(b). Let $(D,e,i)$ be a left dual of $P$ with $D\cong T_{\lambda^*,0}$. The map
$\Hom(P^\vee,D)\to\Hom(P^\vee\boxtimes P,\cW)$, $\phi\mapsto e\circ(\phi\boxtimes\id_P)$, is bijective. By
Remark~\ref{tf:rem:Omega}, $(P_\lambda)$ says that
$\varepsilon_X\circ\cY_{P^\vee,P}=\Phi(\ev_X\circ\cY_{X^*,X})$ is nonzero, i.e.\ $\varepsilon_X\neq0$. Hence,
$\varepsilon_X=e\circ(\phi\boxtimes\id_P)$ with $\phi\neq0$. Both $P^\vee$ and $D$ are isomorphic to the simple module
$T_{\lambda^*,0}$, which implies that $\phi$ is an isomorphism, and $(P^\vee,\varepsilon_X,(\id_P\boxtimes\phi^{-1})\circ i)$ is a left
dual of $P$. By Proposition~\ref{tf:prop:dual}, $(R_\lambda)$ holds.

(d)$\Rightarrow$(b). As $\KL$ is semisimple and $V$ occurs in $X\boxtimes X^*$ with multiplicity
$c^0_{\lambda\lambda^*}=1$, there is $\pi:X\boxtimes X^*\to V$ with $\pi\circ\coev_X=\id_V$, and
$\pi\circ\cY_{X,X^*}$ spans $I_V\binom{V}{X\ X^*}$. By $(P_\lambda)$,
$H(\pi)\circ J_{X,X^*}\circ\cY_{P,P^\vee}=\Phi(\pi\circ\cY_{X,X^*})\neq0$, which implies that
$H(\pi)\circ J_{X,X^*}:P\boxtimes P^\vee\to\cW$ is nonzero. Since $P\boxtimes P^\vee$ is semisimple and $\cW$ is
simple, this morphism restricts to an isomorphism from a simple direct summand of $P\boxtimes P^\vee$ onto $\cW$. Thus,
there is $\sigma:\cW\to P\boxtimes P^\vee$ with $H(\pi)\circ J_{X,X^*}\circ\sigma=\id_{\cW}$. By
Lemma~\ref{tf:lem:ff} and Theorem~\ref{pre:KL}, we have
$\Hom(\cW,H(X\boxtimes X^*))=H\big(\Hom(V,X\boxtimes X^*)\big)=\mathbb C\,H(\coev_X)$, and we get
$J_{X,X^*}\circ\sigma=a\,H(\coev_X)$ for some $a\in\mathbb C$, and applying $H(\pi)$ gives $a=1$. Hence, $c:=\sigma$
satisfies $(R_\lambda)$.

(e)$\Rightarrow$(a). Let $\mu\in P_+$ and $Y=V_k(\mu)$. By $(I_\lambda)$ and Theorem~\ref{tf:thm:B}, $J_{X,Y}$ is
surjective onto $H(X\boxtimes Y)\cong\bigoplus_\nu T_{\nu,0}^{\oplus c^\nu_{\lambda\mu}}$, which has length
$\sum_\nu c^\nu_{\lambda\mu}$. By $(L_\lambda)$ the source has at most this length.
Both source and target have finite length, and the short exact sequence
$0\to\ker J_{X,Y}\to P\boxtimes T_{\mu,0}\xrightarrow{J_{X,Y}}H(X\boxtimes Y)\to0$
gives, by additivity of composition length,
\[
\len(P\boxtimes T_{\mu,0})=\len(\ker J_{X,Y})+\sum_\nu c^\nu_{\lambda\mu}.
\]
The length bound therefore forces $\len(\ker J_{X,Y})=0$, so $J_{X,Y}$ is an isomorphism.
By additivity, this holds for all $Y\in\KL$.

The final assertions of (1) were shown in the proof of (a)$\Rightarrow$(c),(d),(e).

(2) If every $J_{X,Y}$ is an isomorphism, (a) holds for all $\lambda$. Conversely, suppose (a) holds for
$\lambda\in S$. By Theorem~\ref{pre:KL}(c) the fusion rules of $\KL$ are the tensor product multiplicities of $\bg$,
and hence Lemma~\ref{tf:lem:gen} applies with $\mathcal S=\{V_k(\lambda):\lambda\in S\}$, and every $J_{X,Y}$ is an
isomorphism. Then $(H,J,\eta)$ is a braided monoidal functor, fully faithful by Lemma~\ref{tf:lem:ff}, with essential
image $\OL$. Thus, $\OL$ is closed under $\boxtimes$, $H$ is a braided monoidal equivalence onto it, and the rigidity of $\KL$ in Theorem~\ref{pre:KL}(d) transfers along this equivalence, with
$T_{\lambda,0}^*\cong H(V_k(\lambda)^*)\cong T_{\lambda^*,0}$.
\end{proof}

\subsection{The pairing condition and the equivariant \texorpdfstring{$\cW$}{W}-algebra}\label{tf:ss:pairing}
We use the notation of Section~\ref{pre:ss:cdo}, namely $U=V^{k_o}(\bg)$, the algebra of chiral differential operators
$\Dch=\bigoplus_\lambda M_\lambda$ with $M_\lambda\cong V_k(\lambda)\otimes U_\lambda$, and the equivariant
$\cW$-algebra $\cD_f=\Hp(\Dch)=\bigoplus_\lambda H(M_\lambda)$ with $H(M_\lambda)\cong T_{\lambda,0}\otimes U_\lambda$.
The vertex operator of $\cD_f$ is induced by $Y_{\Dch}\otimes Y_{\cF}$, the vertex operator of $C(\Dch)$. Note that
$Y_{\Dch}$ and its components are not intertwining operators among $V$-modules in the sense of
Section~\ref{pre:ss:tensor}(a). Their $L_{-1}$-derivative property holds for $L_{-1}^V+L_{-1}^U$, not for $L_{-1}^V$.
However, the cohomological part of the construction of $\Phi$ in
Proposition~\ref{tf:prop:Phi} uses only lower truncation and the Jacobi
identity with respect to $V$: these give the commutator with the BRST
zero mode $Q_+$, so that the lifted series maps cocycles to cocycles and
coboundaries to coboundaries, coefficientwise. The components of
$Y_{\Dch}$ satisfy these two properties, and the projections onto the
$M_\lambda$ are $V$-module maps commuting with $Q_+$. Hence their
BRST reductions and the corresponding functoriality identities are
well defined. The $L_{-1}$-derivative property is needed only when
asserting that the reduced series is an intertwining operator for
$\cW$; it is not used for this descent to cohomology. In this sense
$\Phi$ is defined on $Y_{\Dch}$ and its components, and the vertex
operator of $\cD_f$ is $\Phi(Y_{\Dch})$.

\begin{proposition}\label{tf:prop:E}
The vertex algebra $\cD_f$ is simple if and only if $(P_\lambda)$ holds for all $\lambda\in P_+$. Consequently, by
Theorem~\ref{pre:Dfsimple}, $(P_\lambda)$ holds for all $\lambda\in P_+$.
\end{proposition}

\begin{proof}
The key observation is that simplicity of $\cD_f$ can be detected by
the vacuum components of products between its simple
$\cW\otimes U$-submodules and their dual counterparts. For each
$\lambda\in P_+$ we consider the component of the vertex operator
\[
 H(M_{\lambda^*})\otimes H(M_\lambda)
 \longrightarrow H(M_0)\{z\},
\]
where $H(M_0)=\cW\otimes U$ is the vacuum component. We show that
this component is nonzero exactly when $(P_\lambda)$ holds. If all
these pairings are nonzero, every nonzero ideal contains the vacuum;
if one pairing vanishes, its radical gives a nonzero proper ideal.

Let $p_0$ be the projection of $\Dch$ onto $M_0=V\otimes U$, and also the projection $H(p_0)$ of $\cD_f$ onto
$H(M_0)=\cW\otimes U$. For $\lambda,\mu\in P_+$, the restriction
$\mathcal Z_{\mu\lambda}:=p_0\circ Y_{\Dch}|_{M_\mu\otimes M_\lambda}$ is an intertwining operator of type
$\binom{M_0}{M_\mu\ M_\lambda}$ for $V\otimes U$, the affine vertex algebra of $\bg\oplus\bg$ at the irrational levels
$(k,k_o)$. These three modules are irreducible Weyl modules for $\bg\oplus\bg$, and hence, as in Theorem~\ref{pre:KL}(b)
\cite{FZ92,Li99}, such intertwining operators correspond to the $\bg\oplus\bg$-invariant linear forms on the tensor
product of the tops of $M_\mu$ and $M_\lambda$. There are none unless $\mu=\lambda^*$, and for $\mu=\lambda^*$ they form
a one-dimensional space, spanned by $\cY\otimes\cY'$ with
\[
0\neq\cY\in I_V\binom{V}{V_k(\lambda^*)\ V_k(\lambda)},\qquad 0\neq\cY'\in I_U\binom{U}{U_{\lambda^*}\ U_\lambda}.
\]
Therefore, $\mathcal Z_{\mu\lambda}=0$ for $\mu\neq\lambda^*$, and $\mathcal Z_{\lambda^*\lambda}=a\,\cY\otimes\cY'$ for some
$a\in\mathbb C$. In fact $a\neq0$. On the tops, which have conformal weight $0$, $\mathcal Z_{\lambda^*\lambda}$ is the
multiplication $\cO(G)_{\lambda^*}\otimes\cO(G)_\lambda\to\cO(G)_0=\mathbb C$ of matrix coefficients, which is nonzero.

By the functoriality of $\Phi$, the restriction of $p_0\circ Y_{\cD_f}$ to $H(M_\mu)\otimes H(M_\lambda)$ is
$\Phi(\mathcal Z_{\mu\lambda})$. The lift of $\cY\otimes\cY'$ to $C(M_{\lambda^*})=C(V_k(\lambda^*))\otimes U_{\lambda^*}$,
$C(M_\lambda)$ and $C(M_0)$ is $\tY\otimes\cY'$, which implies $\Phi(\cY\otimes\cY')=\Phi(\cY)\otimes\cY'$. Thus, the components
$p_0(b_{(n)}u)$, for $b\in\cD_f$, $n\in\mathbb Z$ and $u\in H(M_\lambda)$, all vanish if $\Phi(\cY)=0$, and some of them
are nonzero if $\Phi(\cY)\neq0$. Note that $\Phi(\cY)\neq0$ is $(P_{\lambda^*})$, which is equivalent to $(P_\lambda)$ by Remark~\ref{tf:rem:Omega}.
Thus the vacuum-component pairing in $\cD_f$ is obtained by applying
BRST reduction to the corresponding pairing in $\Dch$. The latter is
a nonzero scalar multiple of the tensor product of the affine pairing
and the pairing for $U$. Since the $U$-factor remains nonzero under
reduction, the reduced pairing is nonzero precisely when the BRST
reduction of the affine pairing is nonzero, namely when $(P_\lambda)$
holds.

Suppose that $\cD_f$ is simple, and let $R$ be the space of all $v\in\cD_f$ such that $p_0(b_{(n)}v)=0$ for all
$b\in\cD_f$ and $n\in\mathbb Z$. This is the radical of the
vacuum-component pairing: its vectors have zero vacuum projection
when multiplied by any element of $\cD_f$ in any mode. By weak associativity \cite{LL}, any vector $b_{(n)}b'_{(m)}v$ is a finite linear
combination of vectors $(b_{(i)}b')_{(j)}v$, which implies that $R$ is a left ideal. It is stable under $L_{-1}=\omega_{(0)}$, and hence
it is an ideal by skew symmetry. It does not contain the vacuum, which implies $R=0$. If $(P_\lambda)$ failed, $R$ would contain
$H(M_\lambda)=T_{\lambda,0}\otimes U_\lambda\neq0$.

Conversely, suppose that $(P_\lambda)$ holds for all $\lambda$, and let $I\neq0$ be an ideal. It is a
$\cW\otimes U$-submodule. Since
$\cD_f=\bigoplus_{\lambda\in P_+}H(M_\lambda)$ is a multiplicity-free
direct sum of pairwise non-isomorphic simple $\cW\otimes U$-modules,
$I$ is the direct sum of a subset of these summands. In particular,
$p_0(I)\subseteq I$, and $H(M_\lambda)\subset I$ for some $\lambda$.
By the nonvanishing of the vacuum-component pairing established above,
there exist $u\in H(M_\lambda)$, $b\in H(M_{\lambda^*})$ and
$n\in\mathbb Z$ with $p_0(b_{(n)}u)\ne0$.
Since $I$ is an ideal, $b_{(n)}u\in I$, and hence
$0\ne p_0(b_{(n)}u)\in I\cap H(M_0)$.
The simplicity of $H(M_0)$ as a $\cW\otimes U$-module now gives
$H(M_0)\subseteq I$. Thus the vacuum belongs to $I$ and $I=\cD_f$.
\end{proof}

\subsection{The main theorem}\label{tf:ss:main}

\begin{theorem}\label{tf:thm:main}
Let $\bg$ be a simple Lie algebra and $k\in\mathbb C\setminus\mathbb Q$. Every $J_{X,Y}$, $X,Y\in\KL$, is an
isomorphism. Therefore, $(H,J,\eta):\KL(\bg)\to\cC$ is a braided tensor functor, and it restricts to an equivalence of
braided tensor categories
\[
H:\KL(\bg)\xrightarrow{\ \sim\ }\OL .
\]
Consequently, we have the following.
\begin{enumerate}[label=\textup{(\roman*)}]
\item $\OL$ is closed under $\boxtimes$, and
$T_{\lambda,0}\boxtimes T_{\mu,0}\cong\bigoplus_{\nu\in P_+}T_{\nu,0}^{\oplus c^\nu_{\lambda\mu}}$ for all
$\lambda,\mu\in P_+$;
\item for all $\lambda,\mu,\nu\in P_+$ the map
\[
\Phi:I_V\binom{V_k(\nu)}{V_k(\lambda)\ V_k(\mu)}\longrightarrow I_{\cW}\binom{T_{\nu,0}}{T_{\lambda,0}\ T_{\mu,0}}
\]
is bijective, and
$\dim\IO{T_{\nu,\check\nu}}{T_{\lambda,0}}{T_{\mu,0}}=\delta_{\check\nu,0}\,c^\nu_{\lambda\mu}$ for all $\check\nu\in\cP$;
\item $\OL$ is rigid, with $T_{\lambda,0}^*\cong T_{\lambda^*,0}$.
\end{enumerate}
\end{theorem}

\begin{proof}
By Proposition~\ref{tf:prop:E}, $(P_\lambda)$ holds for all $\lambda\in P_+$. By Corollary~\ref{fr:cor:main}, with
$\lambda''=\lambda^*$ and $\cm''=0$, the object $T_{\lambda,0}\boxtimes T_{\lambda^*,0}$ of $\cC$ lies in $\Ofin$, and hence it is
semisimple. Thus, condition (d) of
Theorem~\ref{tf:thm:C}(1) holds for all $\lambda\in P_+$, and Theorem~\ref{tf:thm:C}(2) gives the first assertions,
(i) and (iii), and $(I_\lambda)$ for all $\lambda$. For (ii), $\Phi$ is injective by $(I_\lambda)$, its source has
dimension $c^\nu_{\lambda\mu}$ by Theorem~\ref{pre:KL}(b), and by (i) and \eqref{fr:eq:mult} the dimension of
$\IO{T_{\nu,\check\nu}}{T_{\lambda,0}}{T_{\mu,0}}$ is the multiplicity of $T_{\nu,\check\nu}$ in
$T_{\lambda,0}\boxtimes T_{\mu,0}$, which is $\delta_{\check\nu,0}c^\nu_{\lambda\mu}$.
\end{proof}

\begin{remark}\label{tf:rem:twist}
For $M\in\KL$ put $\varepsilon_M:=e^{-2\pi i\rv_{(0)}}$. On $V_k(\lambda)$ it is the scalar
$\varepsilon_\lambda:=e^{-2\pi i\langle\lambda,\rv\rangle}=\pm1$, since the weights of $V_k(\lambda)$ lie in $\lambda+\bar Q$, and $2\rv\in\check Q$. Thus, $\varepsilon$ is an automorphism of the identity functor of $\KL$. It is monoidal,
$\varepsilon_{X\boxtimes Y}=\varepsilon_X\boxtimes\varepsilon_Y$, since $\nu\in\lambda+\mu+\bar Q$ whenever
$c^\nu_{\lambda\mu}\neq0$, and it commutes with the braiding. Since $L_0^{\cF}$ has integral eigenvalues,
\eqref{tf:eq:L0} gives $e^{2\pi iL_0}=e^{2\pi iL_0^{\Sug}}\varepsilon_M\otimes1$ on $C(M)$, hence
\[
\theta_{H(M)}=H(\theta_M\,\varepsilon_M).
\]
Thus, $(H,J)$ carries the twist $\theta\varepsilon$ of $\KL$, not $\theta$, to the twist of $\cC$. The equivalence of
Theorem~\ref{tf:thm:main} is a braided, but in general not a ribbon, equivalence for the twists $e^{2\pi iL_0}$. The
character $\varepsilon$ of $P/\bar Q$ is trivial if and only if $\rv\in\check Q$ (e.g.\ for $\mathfrak{sl}_3$). For
$\mathfrak{sl}_2$ we have $\varepsilon_\lambda=(-1)^\lambda$. Fusion rules, braidings and monodromies are not affected, as
they must be by \eqref{tf:eq:braid}. Categorical dimensions change by the sign $\varepsilon_\lambda$.
\end{remark}

\begin{remark}\label{tf:rem:CDN}
For simply-laced $\bg$, a braided tensor equivalence $\KL\simeq\OL$ is stated in \cite[Theorem~5.2]{CDN}, together with
the fusion rules of Theorem~\ref{tf:thm:main}(i) \cite[Theorem~4.6]{CDN}, which are proved there using a coset
realization of $\cW$ and Feigin--Frenkel duality, available only in types $ADE$. Theorem~\ref{tf:thm:main} gives this
equivalence for any $\bg$ and for the functor $H$ itself, with its canonical structure $(J,\eta)$. The coherence of
$J$ with the associativity isomorphisms is Theorem~\ref{tf:thm:A}, and neither a coset realization nor a mirror
equivalence is used. The injectivity asserted in \cite[Proposition~4.3]{CDN} is $(I_\lambda)$ for all $\lambda$ and arbitrary nilpotent elements. In the principal case it is part of Theorem~\ref{tf:thm:main}. We note that the
vectors $v\otimes\one$ with $v$ in the top $E_\lambda$ of $V_k(\lambda)$ are in general not cocycles, since
$Q_+(v\otimes\one)=\sum_{\alpha\in\bD_+}J_\alpha(0)v\otimes\psi_{-\alpha}(0)\one$ vanishes only for highest weight
vectors $v$.
\end{remark}

\begin{remark}\label{tf:rem:nilp}
The results of Sections~\ref{tf:ss:Phi}--\ref{tf:ss:lax} go through for $\cW^k(\bg,f)$ with $f$ any nilpotent element and a
good grading with grading element $x$ in place of $\rv$. One replaces $\cF$ by the tensor product of the charged
fermions for $\bg_{>0}$ and the neutral system for $\bg_{1/2}$ of \cite{KW04}, which consists of even fields
(symplectic bosons) of conformal weight $\frac12$. Then \eqref{tf:eq:Fgrad} holds with $\frac12\mathbb Z$ in place of
$\mathbb Z$, parity is still the charge modulo $2$, and the $C_1$-cofiniteness of $H^0_f(V_k(\lambda))$ is
\cite[Proposition~4.1]{CDN}. One needs the target category of $C_1$-cofinite $\cW^k(\bg,f)$-modules to carry the structure
of \cite{HLZ}. This is \cite{Hua25} when $\cW^k(\bg,f)$ is $\mathbb Z$-graded. Remark~\ref{tf:rem:twist} has to be
modified when conformal weights are half-integral.
\end{remark}

%======================================================================
\section{Consequences}\label{sec:cons}

We now combine the results of the previous sections. Theorem~\ref{tf:thm:main}, applied to the Langlands dual Lie
algebra and transported by Feigin--Frenkel duality, gives the braided tensor category version of the conjecture of Aganagic, Frenkel and Okounkov for any simple Lie algebra at irrational levels. Together with the fusion rule
$T_{\lambda,0}\boxtimes T_{0,\cm}\cong T_{\lambda,\cm}$ it shows that $\Ofin$ is closed under $\boxtimes$ and rigid, determines
its fusion ring, and exhibits $\Ofin$ as a product of two Kazhdan--Lusztig categories. This completes the proofs of the results stated in
the Introduction. We end by characterizing the shifts for which the conjectured braided equivalence holds.

We distinguish three types of tensor equivalences in this section.
Drinfeld--Sokolov reduction, together with Feigin--Frenkel duality,
gives braided tensor equivalences
\[
\KL(\bg)\simeq\OL,\qquad
\mathrm{KL}_{\check k}(\Lg)\simeq\OR.
\]
The tensor product functor
\[
F:\OL\boxtimes_{\mathrm D}\OR\longrightarrow\Ofin,
\qquad (A,B)\longmapsto A\boxtimes B,
\]
is a tensor equivalence, but is braided only after modifying the
componentwise braiding by the bicharacter arising from the monodromy
between the two factors (Corollary~\ref{cons:cor:prod}).
Section~\ref{cons:ss:forms} characterizes the global forms for which
the two factors centralize each other. Finally,
the equivalences between Kazhdan--Lusztig categories at shifted levels
are braided precisely under the condition of
Theorem~\ref{cons:thm:AFO64}. These constructions serve different
purposes: the first identifies the two tensor subcategories, the
second describes the full category, and the third characterizes the
admissible level shifts.

We emphasize that these braided equivalences need not preserve the
standard ribbon twists. In particular, Drinfeld--Sokolov reduction
preserves the twist only after the sign modification described in
Remark~\ref{tf:rem:twist}.

\subsection{The conjecture of Aganagic--Frenkel--Okounkov}\label{cons:ss:AFO}
Recall the dual level $\check k$ of \eqref{pre:eq:dual} and the categories $\OL$ and $\OR$ of Section~\ref{pre:ss:T}. We
write ${}^LV_{\check k}(\cm)$, $\cm\in\cP$, for the Weyl modules of $\Lg$ at level $\check k$, $\mathrm{KL}_{\check k}(\Lg)$
for the category of their finite direct sums, and
\[
{}^LH:\mathrm{KL}_{\check k}(\Lg)\longrightarrow\mathcal C_1\big(\cW^{\check k}(\Lg)\big)
\]
for the Drinfeld--Sokolov reduction functor of $\Lg$ at level $\check k$, with the tensor structure ${}^LJ$ of
Section~\ref{tf:ss:lax}, where $\mathcal C_1(\cW^{\check k}(\Lg))$ is the category $\cC$ for the vertex operator algebra
$\cW^{\check k}(\Lg)$.

\begin{theorem}\label{cons:thm:AFO}
Let $\bg$ be a simple Lie algebra and $k\in\mathbb C\setminus\mathbb Q$. Under the isomorphism
$\cW^{\check k}(\Lg)\cong\cW^k(\bg)$ of Theorem~\ref{pre:FF}, the functor $({}^LH,{}^LJ)$ is an equivalence of braided
tensor categories
\[
\mathrm{KL}_{\check k}(\Lg)\xrightarrow{\ \sim\ }\OR ,\qquad {}^LV_{\check k}(\cm)\longmapsto T_{0,\cm}.
\]
In particular $\OR$ is closed under $\boxtimes$, it is rigid with $T_{0,\cm}^*\cong T_{0,\cm^*}$, and
\begin{equation}\label{cons:eq:Rfusion}
T_{0,\cm}\boxtimes T_{0,\cm'}\cong\bigoplus_{\check\nu\in\cP}T_{0,\check\nu}^{\oplus\check c^{\check\nu}_{\cm\cm'}}
\qquad(\cm,\cm'\in\cP).
\end{equation}
\end{theorem}

\begin{proof}
Since $\check k\notin\mathbb Q$, Theorem~\ref{tf:thm:main} applies to $(\Lg,\check k)$, and $({}^LH,{}^LJ)$ is an
equivalence of braided tensor categories from $\mathrm{KL}_{\check k}(\Lg)$ onto the full subcategory of
$\mathcal C_1(\cW^{\check k}(\Lg))$ of finite direct sums of the modules
${}^LT^{\check k}_{\cm,0}={}^LH({}^LV_{\check k}(\cm))$. This subcategory is closed under $\boxtimes$, it is rigid, and
its fusion rules are the tensor product multiplicities $\check c^{\check\nu}_{\cm\cm'}$ of $\Lg$. As recalled in Section~\ref{pre:ss:tensor}, the category $\cC$, its tensor product, and its associativity, unit and braiding isomorphisms are defined in terms of the vertex operator algebra alone. Hence, the isomorphism of Theorem~\ref{pre:FF} identifies the braided tensor
categories $\mathcal C_1(\cW^{\check k}(\Lg))$ and $\cC=\mathcal C_1(\cW^k(\bg))$, and it sends
${}^LT^{\check k}_{\cm,0}$ to $T_{0,\cm}$, and hence the subcategory above becomes $\OR$.
\end{proof}

Let us compare Theorem~\ref{cons:thm:AFO} with \cite{AFO}. In \cite[Section~6]{AFO} the $\cW$-algebra is written
$\cW_\beta(\bg)$, and with $\beta=r^\vee(k+h^\vee)$ it is our $\cW^k(\bg)$ \cite[Section~1.1.1]{AFO}, the lacing number $r^\vee$
being denoted by $m$ there. The category $\cW_\beta(\bg)\text{-mod}^0$ of \cite[Section~6.4]{AFO} consists of the modules of
finite length whose
composition factors are the Drinfeld--Sokolov reductions of the Weyl modules of the affine Kac--Moody algebra of $\Lg$
at the level $\check k$ determined by $\beta=1/(\check k+{}^Lh^\vee)$ \cite[(6.5)]{AFO}, which is the relation
\eqref{pre:eq:dual}. By Theorem~\ref{pre:FF} these composition factors are the modules $T_{0,\cm}$, and by
Theorem~\ref{ss:thm:main} any module of finite length with such composition factors is a direct sum of them. Thus,
\[
\cW_\beta(\bg)\text{-mod}^0=\OR .
\]
Thus Theorem~\ref{cons:thm:AFO} establishes the braided tensor category assertion of
\cite[Conjecture~6.2]{AFO} for every simple Lie algebra at irrational levels, with the reduction functor proposed there.
The argument does not address negative rational parameters or construct an equivalence of chiral categories.
Applying the same duality to the dual Lie algebra recovers the braided equivalence in
Theorem~\ref{tf:thm:main}. For simply-laced $\bg$ a braided tensor equivalence of this form was obtained in \cite[Theorem~5.2]{CDN} (see
Remark~\ref{tf:rem:CDN}).

\subsection{The fusion ring and rigidity}\label{cons:ss:ring}

\begin{theorem}\label{cons:thm:ring}
For all $\lambda,\lambda'\in P_+$ and $\cm,\cm'\in\cP$,
\[
T_{\lambda,\cm}\boxtimes T_{\lambda',\cm'}\ \cong\bigoplus_{\nu\in P_+,\ \check\nu\in\cP}
T_{\nu,\check\nu}^{\oplus\, c^{\nu}_{\lambda\lambda'}\,\check c^{\check\nu}_{\cm\cm'}} .
\]
Equivalently, $\dim\IO{T_{\nu,\check\nu}}{T_{\lambda,\cm}}{T_{\lambda',\cm'}}=c^{\nu}_{\lambda\lambda'}\,\check c^{\check\nu}_{\cm\cm'}$
for all $\nu\in P_+$ and $\check\nu\in\cP$. Therefore, $\Ofin$ is closed under $\boxtimes$. As it contains the unit object
$\cW=T_{0,0}$, it is a braided tensor subcategory of $\cC$, and its Grothendieck ring is the tensor product of the
representation rings of $\bg$ and of $\Lg$.
\end{theorem}

\begin{proof}
By Corollary~\ref{fr:cor:main}, $T_{\lambda,\cm}\cong T_{\lambda,0}\boxtimes T_{0,\cm}$ and
$T_{\lambda',\cm'}\cong T_{\lambda',0}\boxtimes T_{0,\cm'}$. By Theorem~\ref{l71:thm:tensor}, the associativity and braiding isomorphisms of $\cC$ give
\[
T_{\lambda,\cm}\boxtimes T_{\lambda',\cm'}\cong\big(T_{\lambda,0}\boxtimes T_{\lambda',0}\big)\boxtimes
\big(T_{0,\cm}\boxtimes T_{0,\cm'}\big).
\]
The first factor is $\bigoplus_\nu T_{\nu,0}^{\oplus c^\nu_{\lambda\lambda'}}$ by Theorem~\ref{tf:thm:main}(i), and the
second is $\bigoplus_{\check\nu}T_{0,\check\nu}^{\oplus\check c^{\check\nu}_{\cm\cm'}}$ by \eqref{cons:eq:Rfusion}. The
tensor product is additive in both arguments, and $T_{\nu,0}\boxtimes T_{0,\check\nu}\cong T_{\nu,\check\nu}$ by
Corollary~\ref{fr:cor:main} again. The statement on intertwining operators follows from \eqref{fr:eq:mult} in Lemma~\ref{fr:lem:target}, and the last assertion from Theorem~\ref{l71:thm:A}(b).
\end{proof}

\begin{theorem}\label{cons:thm:rigid}
The braided tensor category $\Ofin$ is rigid. The dual of $T_{\lambda,\cm}$ is its contragredient module
$D(T_{\lambda,\cm})\cong T_{\lambda^*,\cm^*}$, and with the twist $\theta=e^{2\pi iL_0}$ the category $\Ofin$ is a
semisimple ribbon category.
\end{theorem}

\begin{proof}
By Theorem~\ref{tf:thm:main}(iii), $T_{\lambda,0}$ is rigid in $\OL$, hence in $\cC$, with dual $T_{\lambda^*,0}$. By
Theorem~\ref{cons:thm:AFO}, $T_{0,\cm}$ is rigid with dual $T_{0,\cm^*}$. In a monoidal category the tensor product
of two rigid objects $X$, $Y$ is rigid, with dual $Y^*\boxtimes X^*$. Therefore,
$T_{\lambda,\cm}\cong T_{\lambda,0}\boxtimes T_{0,\cm}$ is rigid, with dual
\[
T_{0,\cm^*}\boxtimes T_{\lambda^*,0}\cong T_{\lambda^*,0}\boxtimes T_{0,\cm^*}\cong T_{\lambda^*,\cm^*}
\]
by the braiding and Corollary~\ref{fr:cor:main}. This module is $D(T_{\lambda,\cm})$ by
Lemma~\ref{ss:lem:Tfacts}(c). Finite direct sums of rigid objects are rigid, and any object of $\Ofin$ is a finite
direct sum of modules $T_{\lambda,\cm}$ by Theorem~\ref{l71:thm:A}(b), and thus $\Ofin$ is rigid. Finally, $\theta$ is a twist by Theorem~\ref{l71:thm:tensor}, and $\theta_{X^*}=(\theta_X)^*$ for any simple object $X$, since both sides are
the scalar $e^{2\pi ih}$, where $h$ is the common lowest weight of $X$ and $D(X)$.
\end{proof}

\subsection{The product decomposition}\label{cons:ss:prod}
By Theorems~\ref{tf:thm:main} and~\ref{cons:thm:AFO}, $\OL$ and $\OR$ are full subcategories of $\cC$ which are closed
under $\boxtimes$ and contain the unit object $\cW=T_{0,0}$. Hence, they are braided tensor subcategories, equivalent to
$\KL(\bg)$ and to $\mathrm{KL}_{\check k}(\Lg)$. They intersect in the multiples of the unit object, and by
Corollary~\ref{fr:cor:main} they generate $\Ofin$. For two semisimple $\mathbb C$-linear categories $\mathcal A$,
$\mathcal B$ with finite-dimensional morphism spaces we write $\mathcal A\boxtimes_{\mathrm D}\mathcal B$ for Deligne's tensor
product \cite[Section~1.11]{EGNO}. It is semisimple, and its simple objects are the pairs $(A,B)$ of simple objects. If
$\mathcal A$ and $\mathcal B$ are braided tensor categories, so is $\mathcal A\boxtimes_{\mathrm D}\mathcal B$, with the
componentwise tensor product and braiding.

For $\lambda\in P_+$ and $\cm\in\cP$ let $M_{\lambda,\cm}$ denote the double braiding
\[
M_{\lambda,\cm}:=c_{T_{0,\cm},T_{\lambda,0}}\circ c_{T_{\lambda,0},T_{0,\cm}}\in\End\big(T_{\lambda,0}\boxtimes T_{0,\cm}\big).
\]

\begin{corollary}\label{cons:cor:prod}
\begin{enumerate}[label=\textup{(\alph*)}]
\item The functor
\[
F:\OL\boxtimes_{\mathrm D}\OR\longrightarrow\Ofin,\qquad (A,B)\longmapsto A\boxtimes B,
\]
with the tensor structure defined by the associativity and braiding isomorphisms of $\cC$, is an equivalence of
tensor categories. Consequently,
\[
\Ofin\ \simeq\ \KL(\bg)\boxtimes_{\mathrm D}\mathrm{KL}_{\check k}(\Lg)
\]
as tensor categories.
\item $M_{\lambda,\cm}=e^{-2\pi i\langle\lambda,\cm\rangle}\,\mathrm{id}$. The map
$(\lambda,\cm)\mapsto e^{-2\pi i\langle\lambda,\cm\rangle}$ is a bicharacter of $P/\bar Q\times\check P/\check Q$, and
$F$ becomes an equivalence of braided tensor categories when the componentwise braiding of $\OL\boxtimes_{\mathrm D}\OR$ is
multiplied, on the pair of simple objects $(T_{\lambda,0},T_{0,\cm})$, $(T_{\lambda',0},T_{0,\cm'})$, by the scalar
$e^{-2\pi i\langle\lambda,\cm'\rangle}$. In particular $F$ is braided for the componentwise braiding if and only if
$P=\bar Q$, i.e.\ if and only if $\bg$ is of type $E_8$, $F_4$ or $G_2$.
\end{enumerate}
\end{corollary}

\begin{proof}
(a) For any braided tensor category, the tensor product functor is a tensor functor from the product of the category
with itself \cite{JS93}. Its structure isomorphisms
\[
\tau_{(A,B),(A',B')}:(A\boxtimes B)\boxtimes(A'\boxtimes B')\longrightarrow(A\boxtimes A')\boxtimes(B\boxtimes B')
\]
are composed of associativity isomorphisms and of the braiding $c_{B,A'}:B\boxtimes A'\to A'\boxtimes B$, and the
required compatibility with the associativity isomorphisms follows from the hexagon identities. Restricting to
$\OL\times\OR$ and extending linearly we obtain the tensor functor $F$. By Corollary~\ref{fr:cor:main}, $F$ sends the
simple object $(T_{\lambda,0},T_{0,\cm})$ to $T_{\lambda,0}\boxtimes T_{0,\cm}\cong T_{\lambda,\cm}$. Thus, $F$ takes values in
$\Ofin$, which is closed under $\boxtimes$ by Theorem~\ref{cons:thm:ring}. By Theorem~\ref{l71:thm:A}(b) these are, up to
isomorphism, all the simple objects of $\Ofin$, they are pairwise non-isomorphic, and their endomorphism algebras are
$\mathbb C$. Since moreover $\Ofin$ is semisimple, $F$ is an equivalence
of categories, and a tensor functor which is an equivalence of categories is an equivalence of tensor categories.
The last assertion follows from Theorems~\ref{tf:thm:main} and~\ref{cons:thm:AFO}.

(b) The twist $\theta=e^{2\pi iL_0}$ satisfies the balancing identity
$\theta_{X\boxtimes Y}=c_{Y,X}\circ c_{X,Y}\circ(\theta_X\boxtimes\theta_Y)$. For $X=T_{\lambda,0}$ and $Y=T_{0,\cm}$ the
three modules $X$, $Y$ and $X\boxtimes Y\cong T_{\lambda,\cm}$ are simple, and $\theta$ acts on them by
$e^{2\pi ih_{\lambda,0}}$, $e^{2\pi ih_{0,\cm}}$ and $e^{2\pi ih_{\lambda,\cm}}$. Hence,
\[
M_{\lambda,\cm}=e^{2\pi i(h_{\lambda,\cm}-h_{\lambda,0}-h_{0,\cm})}=e^{-2\pi i\langle\lambda,\cm\rangle}
\]
by Proposition~\ref{pre:T}(c). Since $\langle\bar Q,\check P\rangle\subset\mathbb Z$ and
$\langle P,\check Q\rangle\subset\mathbb Z$, this is a bicharacter of $P/\bar Q\times\check P/\check Q$.

We now identify the transported braiding, rather than inferring it from
the monodromy scalar alone. Write $X=(A,B)$ and $Y=(A',B')$, and denote
by $c^{\mathrm{prod}}$ the componentwise braiding. With the convention
that the tensor structure of $F$ is
$\tau_{X,Y}:F(X)\boxtimes F(Y)\to F(X\boxtimes Y)$, the braiding
transported from $\Ofin$ is characterized by
\[
 F(c^{\mathrm{tr}}_{X,Y})
 =\tau_{Y,X}\circ c_{F(X),F(Y)}\circ\tau_{X,Y}^{-1}.
\]
This definition automatically satisfies the hexagon identities, since
$F$ is a tensor equivalence. It remains to calculate it.

The tensor structure $\tau_{X,Y}$ moves $B$ past $A'$ by $c_{B,A'}$.
First consider $X=(A,\cW)$ and $Y=(\cW,B')$. Then
$\tau_{X,Y}=\id$, while $\tau_{Y,X}=c_{B',A}$ (up to unit
constraints). Thus the transported braiding on this pair is precisely
\[
 c^{\mathrm{tr}}_{(A,\cW),(\cW,B')}
 =c_{B',A}\circ c_{A,B'}=M_{A,B'},
\]
where the right side is understood through the canonical identification
of $F((A,\cW)\boxtimes(\cW,B'))$ with $A\boxtimes B'$.
For the opposite ordered pair, $\tau_{X,Y}=c_{B,A'}$ and
$\tau_{Y,X}=\id$, so the two crossings cancel and the transported
braiding is the componentwise one. On pairs within $\OL$ or within
$\OR$, it is also the componentwise braiding.

Every $(A,B)$ is a tensor product of $(A,\cW)$ and $(\cW,B)$.
Applying the hexagon identities to these factors (equivalently, using
the braided interchange calculation of \cite{JS93}) shows that for
simple $A=T_{\lambda,0}$ and $B'=T_{0,\cm'}$ the only additional
factor in $c^{\mathrm{tr}}_{(A,B),(A',B')}$ is the cross-monodromy
$M_{A,B'}$. By the calculation above this is
$e^{-2\pi i\langle\lambda,\cm'\rangle}$. Hence
\[
 c^{\mathrm{tr}}_{(T_{\lambda,0},T_{0,\cm}),
 (T_{\lambda',0},T_{0,\cm'})}
 =e^{-2\pi i\langle\lambda,\cm'\rangle}
 c^{\mathrm{prod}}_{(T_{\lambda,0},T_{0,\cm}),
 (T_{\lambda',0},T_{0,\cm'})}.
\]
The bicharacter property ensures compatibility with tensor products;
the transported-braiding construction proves coherence without any
additional choice of half-braiding. Semisimplicity extends this formula
by direct sums. Thus the scalar correction in the statement is valid,
not merely the formula for double braiding. These scalars are all
trivial if and only if $\langle P,\check P\rangle\subset\mathbb Z$,
that is, the inverse of the Cartan matrix is integral, i.e.\ $P=\bar Q$.
\end{proof}

Thus, $\OL$ and $\OR$ centralize each other only up to the bicharacter $e^{-2\pi i\langle\lambda,\cm\rangle}$. More
precisely, the objects of $\Ofin$ whose double braiding with every object of $\OL$ is trivial are the direct sums of
the modules $T_{0,\cm}$ with $\cm\in\check Q$. On the summand $T_{\lambda+\lambda',\cm}$ of
$T_{\lambda',0}\boxtimes T_{\lambda,\cm}$ the double braiding is
$e^{2\pi i(h_{\lambda+\lambda',\cm}-h_{\lambda',0}-h_{\lambda,\cm})}=e^{2\pi i((\lambda|\lambda')/\kappa-\langle\lambda',\cm\rangle)}$
by \eqref{pre:eq:hlm}, and this equals $1$ for all $\lambda'\in P_+$ only if $\lambda=0$ and $\cm\in\check Q$.
Similarly, the objects centralizing $\OR$ are the direct sums of the modules $T_{\lambda,0}$ with $\lambda\in\bar Q$.
For $\bg=\mathfrak{sl}_2$ the bicharacter expresses the familiar fact that the Virasoro modules
$L(h_{1,2})=T_{\varpi,0}$ and $L(h_{2,1})=T_{0,\check\varpi}$ have monodromy $-1$.

\subsection{Global forms and Langlands duality}\label{cons:ss:forms}

The correction in Corollary~\ref{cons:cor:prod}(b) disappears when we
restrict the two sets of labels to the character and cocharacter lattices
of the same group. We first describe the restriction for arbitrary
intermediate lattices
\[
 \bar Q\subseteq L\subseteq P,\qquad
 \check Q\subseteq M\subseteq\check P.
\]
Write $L_+=L\cap P_+$ and $M_+=M\cap\cP$. Let $\mathcal A_L$,
$\mathcal B_M$ and $\mathcal O_k^{\mathrm{fin}}(L,M)$ be the full
subcategories of $\Ofin$ consisting of finite direct sums of the
following simple objects, respectively:
\[
 T_{\lambda,0},\qquad T_{0,\cm},\qquad T_{\lambda,\cm}
 \qquad(\lambda\in L_+,\ \cm\in M_+).
\]
These are rigid tensor subcategories. Indeed, $c^\nu_{\lambda\mu}\ne0$
implies $\nu-\lambda-\mu\in\bar Q$, and the analogous assertion holds
for the dual multiplicities with $\check Q$ in place of $\bar Q$.
Both lattices are Weyl invariant by the reflection formula, so they
are stable under passage to dual highest weights. The assertions now
follow from Theorems~\ref{cons:thm:ring} and~\ref{cons:thm:rigid}.
By Corollary~\ref{cons:cor:prod}(a), multiplication restricts to a
tensor equivalence
\[
 F_{L,M}:\mathcal A_L\boxtimes_{\mathrm D}\mathcal B_M
 \xrightarrow{\sim}\mathcal O_k^{\mathrm{fin}}(L,M).
\]
Indeed, the restriction is fully faithful and its image contains every
simple object of the target by the mixed fusion rule.

Let $G$ be a connected simple complex algebraic group with Lie algebra
$\bg$ and maximal torus $T$, and let $\check G$ be its Langlands dual.
Put $\Lambda=X^*(T)$ and $\check\Lambda=X_*(T)$, the latter being the
character lattice of the dual torus. Write $\KL(G)$ and
$\mathrm{KL}_{\check k}(\check G)$ for the full subcategories of
$\KL(\bg)$ and $\mathrm{KL}_{\check k}(\Lg)$ consisting of finite
direct sums of Weyl modules with highest weights in $\Lambda_+$ and
$\check\Lambda_+$, respectively. These are rigid tensor subcategories
by Theorem~\ref{pre:KL} and the same lattice argument. Set
$\mathcal O_k^{\mathrm{fin}}(G)=
\mathcal O_k^{\mathrm{fin}}(\Lambda,\check\Lambda)$.

\begin{theorem}[Braided decomposition for global forms]\label{cons:thm:forms}
At irrational dual levels $k,\check k$ as in \eqref{pre:eq:dual},
the two reduction functors followed by multiplication give an
equivalence of rigid braided tensor categories
\[
 \KL(G)\boxtimes_{\mathrm D}\mathrm{KL}_{\check k}(\check G)
 \xrightarrow{\sim}\mathcal O_k^{\mathrm{fin}}(G),
 \qquad
 V_k(\lambda)\boxtimes_{\mathrm D}{}^LV_{\check k}(\cm)
 \longmapsto T_{\lambda,\cm},
\]
where the source has the componentwise braiding.
\end{theorem}

\begin{proof}
Theorems~\ref{tf:thm:main} and~\ref{cons:thm:AFO} restrict to braided
equivalences onto $\mathcal A_\Lambda$ and $\mathcal B_{\check\Lambda}$,
respectively. For $\lambda\in\Lambda$ and $\cm'\in\check\Lambda$,
the composite $\lambda\circ\cm':\mathbb G_m\to\mathbb G_m$ is the
power map with integral exponent $\langle\lambda,\cm'\rangle$.
Thus the scalar $e^{-2\pi i\langle\lambda,\cm'\rangle}$ in
Corollary~\ref{cons:cor:prod}(b) is one. Hence
$F_{\Lambda,\check\Lambda}$ is braided, proving the assertion.
\end{proof}

For instance, for $G=SL_2$ and $\check G=PGL_2$, the labels are
$m\varpi$ and $2n\check\varpi$ with $m,n\ge0$. Their pairing is
$mn$, so the sign occurring at the end of the preceding subsection
disappears.

Define $L^\vee=\{y\in\check P\mid\langle L,y\rangle\subseteq\mathbb Z\}$
and define $M^\vee\subseteq P$ analogously. These are the full dual
lattices, since $\bar Q$ and $\check P$ are dual, as are $P$ and
$\check Q$. In particular $(L^\vee)^\vee=L$.

\begin{proposition}[Criterion for the componentwise braiding]\label{cons:prop:forms}
For intermediate lattices $L,M$ as above, the following are equivalent.
\begin{enumerate}[label=\textup{(\alph*)}]
\item $F_{L,M}$ is braided for the componentwise braiding.
\item $\mathcal A_L$ and $\mathcal B_M$ centralize each other in $\Ofin$.
\item $\langle L,M\rangle\subseteq\mathbb Z$.
\item $M\subseteq L^\vee$.
\end{enumerate}
\end{proposition}

\begin{proof}
The two factors centralize each other in the Deligne product, so
(a) implies (b). By Corollary~\ref{cons:cor:prod}(b), condition (b)
is equivalent to integrality on $L_+\times M_+$. Every $\lambda\in L$
is the difference $(\lambda+2N\rb)-2N\rb$ of two elements of $L_+$
for sufficiently large $N$, since $2\rb\in\bar Q$ is strictly dominant.
The same argument with $2\rv\in\check Q$ applies to $M$. Bilinearity
therefore gives (c). Conversely, (c) makes the correction in the
transported braiding trivial, giving (a). Conditions (c) and (d)
are equivalent by definition.
\end{proof}

\begin{corollary}[Maximality of Langlands dual pairs]\label{cons:cor:forms}
Among pairs of intermediate lattices satisfying
Proposition~\ref{cons:prop:forms}, ordered by inclusion in each
component, the maximal pairs are precisely $(L,L^\vee)$.
Equivalently, for the fixed dual root systems these are the pairs
of character lattices of Langlands dual global forms.
\end{corollary}

\begin{proof}
Every admissible pair $(L,M)$ is contained in $(L,L^\vee)$, which
is itself admissible. If $(L,L^\vee)$ is contained in another
admissible pair $(L',M')$, then
\[
 L^\vee\subseteq M'\subseteq (L')^\vee\subseteq L^\vee.
\]
Dualizing gives $L'=L$, and $M'=L^\vee$. Finally, each intermediate
lattice $L$ is the character lattice of the quotient of the simply
connected group by the subgroup of its center annihilated by
$L/\bar Q\subseteq P/\bar Q$. The dual root datum has character
lattice $L^\vee$, as claimed.
\end{proof}

\subsection{The conjecture for shifted levels}\label{cons:ss:rem}

\begin{theorem}[The shifted AFO conjecture]\label{cons:thm:AFO64}
Let $k\in\mathbb C\setminus\mathbb Q$, $\kappa=k+h^\vee$ and $N\in\mathbb Z$.
Define $k^\sharp$ by
\[
 \beta=r^\vee\kappa=\frac{1}{k^\sharp+{}^Lh^\vee}+Nr^\vee .
\]
There is a $\mathbb C$-linear braided tensor equivalence
$\cW_\beta(\bg)\text{-mod}^0\simeq\mathrm{KL}_{k^\sharp}(\Lg)$
if and only if
\begin{equation}\label{cons:eq:nec}
 e^{\pi iN(\cm|\cm)}=1\qquad\text{for all }\cm\in\check P .
\end{equation}
When it exists, the equivalence can be chosen to send $T_{0,\cm}$ to the
Weyl module of highest weight $\cm$ for every $\cm\in\cP$.
\end{theorem}

\begin{proof}
Write $B$ for the restriction of $(\cdot|\cdot)$ to the coweight space of $\bg$.
Thus $B$ gives the short roots of $\Lg$ squared length $2$.
In this proof $\alpha_i$ are the simple roots of $\Lg$ and $\lambda,\mu$ are
weights of $\Lg$. Put $d_i=B(\alpha_i,\alpha_i)/2$.
By Theorem~\ref{cons:thm:AFO} it suffices to compare the Kazhdan--Lusztig
categories of $\Lg$ at levels $\check k$ and $k^\sharp$.
Their quantum group parameters, including the choice of logarithm, are
\[
 \frac{1}{r^\vee(\check k+{}^Lh^\vee)}=\kappa,\qquad
 \frac{1}{r^\vee(k^\sharp+{}^Lh^\vee)}=\kappa-N.
\]
We use the Drinfeld--Kazhdan--Lusztig equivalence in the conventions of
\cite[Section~2.2, Theorem~2.9]{Mor21}. Denote by $\mathcal C_t$ the category
of finite-dimensional type~$1$ modules of $U_{\exp(\pi i t)}(\Lg)$, with
braiding given by $R(t)$ followed by the flip. More precisely, in the
notation of \cite[Section~2.2]{Mor21},
\[
 R(t)=(\Theta\circ f_t)^{-1},\qquad
 f_t(v_x\otimes w_y)=e^{-\pi i tB(x,y)}v_x\otimes w_y
\]
for weight vectors $v_x,w_y$ of weights $x,y$. The nonconstant terms
of $\Theta$ belong to
$U_q(\mathfrak n_-)\otimes U_q(\mathfrak n_+)$, so they annihilate
$v_x\otimes w_\mu$ when $w_\mu$ is a highest weight vector. Hence
\[
 c_t(v_x\otimes w_\mu)
 =e^{\pi i tB(x,\mu)}w_\mu\otimes v_x.
\]
This is the braiding corresponding to the Kazhdan--Lusztig category
under \cite[Theorem~2.9]{Mor21}, not the reverse braiding defined by
$R_{21}(t)^{-1}$ (cf.\ \cite[Corollary~2.10]{Mor21}).

\emph{Necessity.}
Suppose a braided equivalence from $\mathcal C_\kappa$ to $\mathcal C_{\kappa-N}$
sends the simple object of highest weight $\lambda$ to that of highest weight
$\lambda'$. Write $C_\nu=B(\nu,\nu+2\rho_L)$, where $\rho_L$ is the half-sum
of the positive roots of $\Lg$. By balancing, the double braiding on a simple
summand of highest weight $\nu$ in the tensor square has eigenvalue
$\exp(\pi i\kappa(C_\nu-2C_\lambda))$.
If the corresponding summand has highest weight $\nu'$, then
\[
 \kappa(C_\nu-2C_\lambda)-(\kappa-N)(C_{\nu'}-2C_{\lambda'})\in2\mathbb Z.
\]
All Casimir values are rational. Since $\kappa\notin\mathbb Q$, equality
of the eigenvalues forces
\[
 C_\nu-2C_\lambda=C_{\nu'}-2C_{\lambda'}.
\]
The Cartan component $L(2\lambda)$ occurs with multiplicity one in
$L(\lambda)\otimes L(\lambda)$. For any other highest weight $\nu$
of a constituent, $2\lambda-\nu\in Q_+\setminus\{0\}$, and
\[
 C_{2\lambda}-C_\nu
 =B(2\lambda-\nu,2\lambda+\nu+2\rho_L)>0.
\]
Indeed, the second factor is strictly dominant, and the first is a
nonzero sum of positive roots. Hence $C_\nu-2C_\lambda$ has a unique
maximum at $\nu=2\lambda$. The equality above shows that the
braided equivalence must match this summand with the Cartan component
$L(2\lambda')$ in the target tensor square. Since
$C_{2\lambda}-2C_\lambda=2B(\lambda,\lambda)$, we obtain
$B(\lambda,\lambda)=B(\lambda',\lambda')$.
On the multiplicity-one Cartan component the self-braiding is the
scalar $e^{\pi i\kappa B(\lambda,\lambda)}$, as is seen on the tensor
product of highest weight vectors. Preservation of the braiding thus
gives
\[
 e^{\pi i\kappa B(\lambda,\lambda)}
 =e^{\pi i(\kappa-N)B(\lambda',\lambda')},
 \qquad e^{\pi iNB(\lambda,\lambda)}=1.
\]
This holds for every dominant integral weight $\lambda$. For dominant
$\lambda,\mu$, applying it also to $\lambda+\mu$ gives
$NB(\lambda,\mu)\in\mathbb Z$ by polarization. Every element of the
weight lattice is a difference of dominant weights; expanding its
squared length now proves $NB(x,x)\in2\mathbb Z$ for every
$x\in\check P$, as required.

\emph{Sufficiency.}
Set $t=\kappa-N$, $q=e^{\pi i t}$ and $q'=e^{\pi i(t+N)}$.
By polarization, \eqref{cons:eq:nec} implies $NB(\check P,\check P)\subset\mathbb Z$.
The bicharacter $s(x,y)=(-1)^{NB(x,y)}$ is alternating. Choose a bicharacter
$b:\check P\times\check P\to\{\pm1\}$ such that
\[
 b(x,y)/b(y,x)=s(x,y).
\]
For instance, on an ordered basis take $b$ equal to $s$ strictly above the
diagonal and to $1$ elsewhere, and extend bimultiplicatively.

We construct $\Phi:\mathcal C_t\to\mathcal C_{t+N}$ on the same weight spaces
and with the same linear maps on morphisms. Put $q_i=q^{d_i}$,
$\sigma_i=(-1)^{Nd_i}$, so $q_i'=\sigma_iq_i$. On a vector $v$ of weight $x$ set
\[
 \begin{aligned}
 K_i'v&=s(\alpha_i,x)K_iv,\\
 E_i'v&=b(\alpha_i,x)E_iv,\\
 F_i'v&=\sigma_i b(\alpha_i,\alpha_i)b(x,\alpha_i)^{-1}F_iv .
 \end{aligned}
\]
Then $K_i'$ acts by $(q_i')^{\langle x,\alpha_i^\vee\rangle}$, giving the
Cartan relations. For $i\ne j$ the factors in $E_i'F_j'$ and $F_j'E_i'$
agree by bimultiplicativity. For $i=j$ one obtains
\[
 [E_i',F_i']v=\sigma_i s(\alpha_i,x)[E_i,F_i]v
 =\frac{K_i'-(K_i')^{-1}}{q_i'-(q_i')^{-1}}v .
\]
For the Serre relations, fix $i\ne j$ and put $n=1-a_{ij}$.
The symmetric quantum binomial coefficients satisfy
\[
 {n\brack u}_{q_i'}=\sigma_i^{u(n-u)}{n\brack u}_{q_i}.
\]
Consider the transformed word $(E_i')^{n-u}E_j'(E_i')^u$
on a weight vector. Its scalar factor relative to the corresponding
unprimed word depends on the order of the simple-root steps.
Moving $E_j'$ past $u$ copies of $E_i'$ changes that factor, relative
to the case $u=0$, by
\[
 s(\alpha_i,\alpha_j)^u
 =(-1)^{NuB(\alpha_i,\alpha_j)}
 =\sigma_i^{ua_{ij}},
\]
where $B(\alpha_i,\alpha_j)=d_i a_{ij}$.
The $E_i'$--$E_i'$ crossings contribute no further sign because
$s(\alpha_i,\alpha_i)=1$. Multiplying by the change in the quantum
binomial coefficient, the relative factor in the $u$-th Serre term is
\[
 \sigma_i^{u(n-u+a_{ij})}=\sigma_i^{u(1-u)}=1.
\]
Thus all terms acquire the same nonzero scalar, and the $E$-Serre
relation follows from the original one.
For the $F$-Serre relation, the weight steps are $-\alpha_i$ and
$-\alpha_j$, and the transformation uses $b(x,\alpha_i)^{-1}$.
The corresponding crossing factor is
$s(\alpha_i,\alpha_j)^{-u}=s(\alpha_i,\alpha_j)^u$, since it is a sign.
The same binomial calculation therefore proves the $F$-Serre relation.
Repeating the transformation restores the original
action, so $\Phi$ is an equivalence.

Use $\Delta(E_i)=E_i\otimes1+K_i\otimes E_i$ and
$\Delta(F_i)=F_i\otimes K_i^{-1}+1\otimes F_i$. Define
\[
 J_{V,W}:\Phi(V)\otimes\Phi(W)\longrightarrow\Phi(V\otimes W),
 \qquad v_x\otimes w_y\longmapsto b(x,y)v_x\otimes w_y .
\]
We verify that $J_{V,W}$ intertwines the two coproduct actions.
Write $a=\alpha_i$ and let $v_x,w_y$ be weight vectors. For $E_i$,
the coefficients of the $E_iv_x\otimes w_y$ and
$K_iv_x\otimes E_iw_y$ terms in
$J_{V,W}\Delta_{q'}(E_i)(v_x\otimes w_y)$ are, respectively,
\[
 b(a,x)b(x+a,y)=b(a,x)b(a,y)b(x,y)
\]
and
\[
 s(a,x)b(a,y)b(x,y+a)
 =b(a,x)b(a,y)b(x,y).
\]
These agree with the two coefficients in the transformed action
$E_i'J_{V,W}(v_x\otimes w_y)$ on $\Phi(V\otimes W)$.
For $F_i$, the coefficients of the
$F_iv_x\otimes K_i^{-1}w_y$ and $v_x\otimes F_iw_y$ terms in
$J_{V,W}\Delta_{q'}(F_i)(v_x\otimes w_y)$ are
\[
 \begin{aligned}
 &\sigma_i b(a,a)b(x,a)^{-1}s(a,y)b(x-a,y)\\
 &\qquad=\sigma_i b(a,a)\frac{b(x,y)}{b(x,a)b(y,a)},\\
 &\sigma_i b(a,a)b(y,a)^{-1}b(x,y-a)\\
 &\qquad=\sigma_i b(a,a)\frac{b(x,y)}{b(x,a)b(y,a)}.
 \end{aligned}
\]
They are precisely the coefficients in $F_i'J_{V,W}(v_x\otimes w_y)$.
The $K_i$ relations are immediate from the weight grading. Hence $J$
is a natural isomorphism of module tensor products.
The unit constraints and the pentagon follow from bimultiplicativity.

For the braiding we use the $R$-matrix convention fixed above:
its non-Cartan terms act by positive-root operators on the second
factor, so they annihilate a highest weight vector there. In this
convention, for $W$ simple with highest vector $w_\mu$, the equality
\[
 J_{W,V}c_{t+N}=\Phi(c_t)J_{V,W}
\]
on $v_x\otimes w_\mu$ reduces to
$b(\mu,x)e^{\pi i NB(x,\mu)}=b(x,\mu)$.
These vectors generate $\Phi(V)\otimes\Phi(W)$: if the generated submodule
contains $\Phi(V)\otimes w$ for a weight vector $w$, applying $\Delta(F_i')$
and subtracting the first term gives $\Phi(V)\otimes F_i'w$.
Thus the equality holds everywhere, and semisimplicity removes the
assumption on $W$. The inverse braided equivalence preserves highest weights.
Composing it with Theorem~\ref{cons:thm:AFO} proves the assertion.
\end{proof}

\begin{corollary}\label{cons:cor:shift-types}
With the notation of Theorem~\ref{cons:thm:AFO64}, the following table gives
the necessary and sufficient condition on $N$ for the braided equivalence
in that theorem. The type is that of $\bg$, and $\check P$ is its coweight
lattice. The middle column lists the squared lengths of representatives
of generators of $\check P/\check Q$, where $\check Q$ is the coroot lattice.
\[
\begin{array}{@{}lll@{}}
\toprule
\text{Type of }\bg & \text{Squared lengths} & \text{Condition on }N\\
\midrule
A_{n-1}\ (n\ge2) & (n-1)/n &
 \begin{cases}n\mid N & n\text{ odd},\\ 2n\mid N & n\text{ even}\end{cases}\\[3pt]
B_n\ (n\ge2) & 1 & 2\mid N\\
C_n\ (n\ge2) & n/2 & 4\mid nN\\
D_n\ (n\ge4) & 1,\ n/4 &
 \begin{cases}
 8\mid N & n\text{ odd},\\
 4\mid N & n\equiv2\pmod4,\\
 2\mid N & n\equiv0\pmod4
 \end{cases}\\[3pt]
E_6 & 4/3 & 3\mid N\\
E_7 & 3/2 & 4\mid N\\
E_8,\ F_4,\ G_2 & \text{trivial quotient} & N\in\mathbb Z\\
\bottomrule
\end{array}
\]
\end{corollary}

\begin{proof}
The coroot lattice is even and $(\check P|\check Q)\subset\mathbb Z$.
Thus $(\cm|\cm)$ modulo $2\mathbb Z$ depends only on the class of $\cm$.
For a cyclic quotient it suffices to test a generator, since the squared
length of its $j$-fold multiple is multiplied by $j^2$.

In type $A_{n-1}$ take $e_1-\frac1n\sum_i e_i$ in the standard Euclidean
realization. In type $B_n$ the quotient is $\mathbb Z^n$ modulo the
even-sum lattice, with generator $e_1$. In type $C_n$ realize the roots
as $\pm e_i\pm e_j$ and $\pm2e_i$ with $(e_i|e_j)=\delta_{ij}/2$.
The coroot lattice is generated by $2e_i$, and the nonzero class is
represented by $\sum_i e_i$. In type $D_n$ use orthonormal $e_i$.
The vector $v=e_1$ and the spin weight $s=\frac12\sum_i e_i$ generate
the quotient. The remaining class is represented by $s-v$, of the same
length as $s$. Hence one needs both $2\mid N$ and $8\mid nN$.
In types $E_6$ and $E_7$ the quotients have orders $3$ and $2$,
respectively. A minuscule fundamental coweight generates each quotient,
and the corresponding diagonal entries of the inverse Cartan matrices
are $4/3$ and $3/2$. The other exceptional types have Cartan determinant
one. Applying \eqref{cons:eq:nec} gives the stated conditions.
\end{proof}

For shifts with a nontrivial quadratic form, see \cite[Conjecture~A and
Main Theorem~A]{Mor21} for the quantum group formulation with an abelian
cocycle twist and \cite[Corollary~5.5]{CDN} for the modified statement in type $ADE$.

%======================================================================
\appendix

\section{Proofs of technical lemmas}\label{app:proofs}
We give here the proofs of Lemmas~\ref{ss:lem:Ntilde} and~\ref{ss:lem:Ktransport}.

\begin{proof}[Proof of Lemma~\ref{ss:lem:Ntilde}]
The two outer terms of \eqref{ss:eq:affext} belong to $\cO_k$.
Thus the filtered-module argument preceding Proposition~\ref{ss:prop:linkage} applies even when
the Cartan action on the middle term has a nontrivial Jordan block. We first apply $\Hm\bullet$ to \eqref{ss:eq:affext}. By Theorem~\ref{pre:minus}(a), $\Hm i(M(\Lambda))=0$ for $i\neq0$, and by
Theorem~\ref{pre:minus}(b) and Proposition~\ref{ss:prop:linkage}(a), $\Hm0(M(\Lambda))\cong\bM(\gamma)$. The long exact sequence gives
$\Hm i(\naf_\eta)=0$ for $i\ne0$ and an exact sequence
$0\to\bM(\gamma)\to\Hm0(\naf_\eta)\to\bM(\gamma)\to0$. Therefore, we have
$\ch\Hm0(\naf_\eta)=2\ch\bM(\gamma)$.

By Theorem~\ref{pre:minus}(c), $\Hm0(\naf_\eta)$ lives in $D$-degrees $\le0$, and its degree-$0$ part is
$E':=\bar H_0(\bar M_{\Rt})$, which is isomorphic to $\widehat E_\eta\cong\Rt$ by \eqref{ss:eq:freeH}, as
$\bar M_{\Rt}=U(\bnm)\otimes\widehat E_\eta$. Since positive modes raise the $D$-degree,
$E'\subseteq\Omega(\Hm0(\naf_\eta))$.

Multiplication by $t$ is a $\mathfrak g$-endomorphism of $\naf_\eta$,
and hence $\Hm0(t)$ commutes with $\cW$. Therefore, $\Zg$ acts $\Rt$-linearly on the free rank-one $\Rt$-module $E'$,
i.e.\ by a character $\tilde\gamma:\Zg\to\Rt$. To compute $\tilde\gamma$, let
$M_{\mathbb C[t]}:=U(\mathfrak g)\otimes_{U(\mathfrak b)}\mathbb C[t]_{\Lambda+t\eta}$ be the analogous module
over $\mathbb C[t]$. By the same reasoning, we have $\Hm0(M_{\mathbb C[t]})_0\cong\bar H_0(U(\bnm)\otimes\mathbb C[t])\cong\mathbb C[t]$,
and $\Zg$ acts on it by a character $\hat\gamma:\Zg\to\mathbb C[t]$. Here $\Hm0(M_{\mathbb C[t]})$ is only
a weak $\cW$-module, but its degree-$0$ part lies in $\Omega$, on which Zhu's algebra acts. For
$t_0\in\mathbb C$, the quotient
map $M_{\mathbb C[t]}\to M_{\mathbb C[t]}\otimes_{\mathbb C[t]}\mathbb C_{t_0}=M(\Lambda+t_0\eta)$
induces a $\Zg$-equivariant map on $D$-degree-$0$ parts of $\Hm0$. By Theorem~\ref{pre:minus}(c) this map is
$\bar H_0$ of the quotient map, i.e.\ the surjection $\mathbb C[t]\to\mathbb C_{t_0}$, as coinvariants
commute with base change. By Theorem~\ref{pre:minus}(c) applied to $M(\Lambda+t_0\eta)$,
\[
\hat\gamma(z)(t_0)=\gamma_{-w_0(\bar\Lambda+t_0\eta)}(z)\qquad\text{for all } t_0\in\mathbb C .
\]
Therefore, we have $\hat\gamma(z)=\gamma_{-w_0(\bar\Lambda+t\eta)}(z)$ in $\mathbb C[t]$. The same base-change argument
for $\naf_\eta=M_{\mathbb C[t]}\otimes_{\mathbb C[t]}\Rt$ gives
$\tilde\gamma(z)=\hat\gamma(z)\bmod t^2=\gamma(z)+t\tau_\eta(z)$, which implies $E'\cong E_\tau$ as $\Zg$-modules.

Next we show that $E'$ generates $\Hm0(\naf_\eta)$. The submodule $\Hm0(t\naf_\eta)\cong\bM(\gamma)$ has degree-$0$
part $\bar H_0(t\bar M_{\Rt})=tE'\subseteq E'$, and it is generated by it. The quotient
$\Hm0(M(\Lambda))\cong\bM(\gamma)$ is generated by its degree-$0$ part, which is the image of $E'$.

Since $E'$ lies in $\Omega(\Hm0(\naf_\eta))$ and generates $\Hm0(\naf_\eta)$, Theorem~\ref{pre:hw}(a) shows that the
isomorphism $E_\tau\cong E'$ extends to a surjection
$\widetilde N_\tau\twoheadrightarrow\Hm0(\naf_\eta)$. Right exactness of $\Ind$ applied to
$0\to\mathbb C_\gamma\to E_\tau\to\mathbb C_\gamma\to0$ gives an exact sequence
$\bM(\gamma)\to\widetilde N_\tau\to\bM(\gamma)\to0$, and we have $\ch\widetilde N_\tau\le2\ch\bM(\gamma)$
coefficientwise. Together with $\ch\Hm0(\naf_\eta)=2\ch\bM(\gamma)$, the surjection is bijective, since all graded pieces are
finite-dimensional.

Finally, since $\ch\Hm0(\naf_\eta)=2\ch\bM(\gamma)$, the degree-$h$ component of $\Hm0(\naf_\eta)$ is two-dimensional. It contains $E'$, since
$L_0$ acts on $E'$ through $\tilde\gamma$, with generalized eigenvalue $\gamma(L_0)=h$. Therefore, it
equals $E'$, which is the image of $1\otimes E_\tau$.
\end{proof}

\begin{proof}[Proof of Lemma~\ref{ss:lem:Ktransport}]
The modules $\naf$, $\Kaf$, $\Qaf$ and the module $\nafd$ defined below have finite filtrations with subquotients
$L(w\circ\Lambda)$, $w\in W(\Lambda)$. This holds for $M(\Lambda)$ by Theorem~\ref{pre:fiebig}, and for $M(\Lambda)^*$ since $L(w\circ\Lambda)^*\cong L(w\circ\Lambda)$, hence for extensions, submodules and quotients. All
four modules are smooth of level $k$, with $D$ acting semisimply with eigenvalues in $-\mathbb Z_{\ge0}$, and hence
Proposition~\ref{ss:prop:linkage}(b) applies to all of them. In particular $\Hm0$ is exact on the short exact
sequences below.

The module $\Kaf$ has $D$-degrees $\le-1$, which implies that $\Hm0(\Kaf)$ has $D$-degrees $\le-1$ by Theorem~\ref{pre:minus}(c). By
exactness it is a submodule of $\Hm0(\naf)$. Its degree-$h$ component is zero by
Lemma~\ref{ss:lem:Ntilde}, and we get $\Hm0(\Kaf)\subseteq K(\widetilde N_\tau)$.

Next we embed $\Qaf$ into a dual module. Let
$\nafd:=\bigoplus_{\xi\in\mathfrak h^*}(\naf_{[\xi]})^*$, the restricted dual over generalized
weight spaces, with $(Xf)(v)=f(X^{\mathsf T}v)$ as in \cite[Section~6.1]{Ara07}, where $X\mapsto X^{\mathsf T}$ is
the anti-involution written $X^t$ there. Dualizing \eqref{ss:eq:affext} gives
$0\to M(\Lambda)^*\to\nafd\to M(\Lambda)^*\to0$. Any nonzero submodule $Y\subseteq\nafd$
has nonzero $D$-degree-$0$ part. Indeed, if $Y_0=0$, then $Y^\perp\subseteq\naf$ is a submodule containing
$\naf_0$, hence $Y^\perp=\naf$ and $Y=0$.

Since $x^{\mathsf T}=x$ for $x\in\mathfrak h$, the space $(\nafd)_{[\Lambda]}=\widehat E_\eta^{\,*}$ carries
the transposed $\mathfrak h$-action. It is killed by $\mathfrak n_+$, as $\Lambda$ is the highest
weight. In the dual basis $1^*,t^*$ we have $x\cdot1^*=\Lambda(x)1^*$ and
$x\cdot t^*=\eta(x)1^*+\Lambda(x)t^*$. Thus, $1\mapsto t^*$, $t\mapsto1^*$ is a $\mathfrak b$-isomorphism
$\widehat E_\eta\to\widehat E_\eta^{\,*}$, and it extends to $\Phi:\naf\to\nafd$. Since
$\ker\Phi\cap\widehat E_\eta=0$, Lemma~\ref{ss:lem:claim} gives $(\ker\Phi)_0=0$, which implies $\ker\Phi\subseteq\Kaf$.
Conversely, $\Phi(\Kaf)$ has zero degree-$0$ part, which implies $\Phi(\Kaf)=0$, and we get $\ker\Phi=\Kaf$ and
$\Qaf\hookrightarrow\nafd$.

We now show that any nonzero submodule of $\Hm0(\nafd)$ meets the lowest component. By Theorem~\ref{pre:minus}(a),(b) and the
long exact sequence, $0\to D(\bM(\gamma_{\bar\Lambda}))\to\Hm0(\nafd)\to D(\bM(\gamma_{\bar\Lambda}))\to0$
is exact. The lowest weight of $D(\bM(\gamma_{\bar\Lambda}))$ is $h$. By Theorem~\ref{pre:dual}(b) its unique
simple submodule is generated by its lowest component and is isomorphic to
$\bL(\gamma_{-w_0\bar\Lambda})=\bL(\gamma)\cong T$, whose lowest weight is $h$. Alternatively, the lowest
weight of $\bM(\gamma_y)$ depends only on $|y+\rb|^2$ \cite[Section~5.6]{Ara07}, and
$|{-w_0}\bar\Lambda+\rb|=|\bar\Lambda+\rb|$. A submodule $Y\neq0$ has
finite length, and hence it contains a simple submodule $S$. If $S$ lies in the submodule
$D(\bM(\gamma_{\bar\Lambda}))$, it is that module's unique simple submodule, which contains the lowest
component by Theorem~\ref{pre:dual}(b). Otherwise $S$ maps injectively onto the unique simple submodule of the
quotient, which again contains the lowest component. In both cases $S_{[h]}\ne0$.

Finally, since $\Qaf\hookrightarrow\nafd$ and $\Hm0$ is exact, we have $\Hm0(\Qaf)\hookrightarrow\Hm0(\nafd)$, and hence any nonzero submodule of
$\Hm0(\Qaf)$ meets degree $h$. Now $\widetilde N_\tau/\Hm0(\Kaf)\cong\Hm0(\Qaf)$ by exactness, and
$K(\widetilde N_\tau)/\Hm0(\Kaf)$ is a submodule with zero degree-$h$ component, and hence it vanishes.
\end{proof}

\end{document}